\documentclass[11pt,a4paper]{amsart}
\usepackage[margin=3cm]{geometry}
\usepackage{amsmath,amssymb,amsthm,mathtools}
\usepackage{enumitem}
\usepackage{xcolor}
\usepackage{tikz}
\usetikzlibrary{arrows.meta}
\usepackage{pgfplots}
\pgfplotsset{compat=1.16}
\usepackage{float}
\usepackage[colorlinks,linkcolor=blue,citecolor=blue,urlcolor=blue]{hyperref}
\allowdisplaybreaks[1]

\newtheorem{theorem}{Theorem}[section]
\newtheorem{lemma}[theorem]{Lemma}
\newtheorem{proposition}[theorem]{Proposition}
\newtheorem{corollary}[theorem]{Corollary}
\theoremstyle{definition}
\newtheorem{definition}[theorem]{Definition}

\theoremstyle{remark}
\newtheorem{remark}[theorem]{Remark}
\numberwithin{equation}{section}
\newcommand{\E}{\mathbb E}
\newcommand{\PP}{\mathbb P}
\newcommand{\R}{\mathbb R}
\newcommand{\N}{\mathbb N}
\newcommand{\dd}{\,\mathrm d}
\newcommand{\one}{\mathbf 1}
\newcommand{\Law}{\operatorname{Law}}
\newcommand{\Var}{\operatorname{Var}}
\newcommand{\Leb}{\operatorname{Leb}}
\newcommand{\y}{\mathsf y}
\newcommand{\m}{\mathsf m}
\newcommand{\cN}{\mathcal N}
\newcommand{\cF}{\mathcal F}
\newcommand{\cG}{\mathcal G}
\newcommand{\cW}{\mathcal W}
\newcommand{\cE}{\mathcal E}
\newcommand{\PU}{\mathrm{PU}}
\newcommand{\cflat}{c_\flat}
\newcommand{\xt}{\tilde x}
\newcommand{\xh}{\hat x}
\newcommand{\ds}{\,\mathrm{d}s}

\newcommand{\etan}{\eta_n}
\newcommand{\yzero}{\y_0}
\newcommand{\cQ}{c_{\rm Q}}
\newcommand{\Catom}{C_\alpha}
\newcommand{\cL}{c_\alpha}
\newcommand{\cS}{c_S}
\newcommand{\Mkappa}{M_\kappa}
\newcommand{\Aone}{\mathsf A_1}
\newcommand{\Bone}{\mathsf B_1}
\newcommand{\betastar}{\beta_*}
\newcommand{\Phisharp}{\Phi_\sharp}
\newcommand{\Aflat}{A_\flat}
\newcommand{\pflat}{p_\flat}
\newcommand{\lflat}{\lambda_\flat}
\newcommand{\CD}{C_D}
\newcommand{\Ceta}{C_\eta}
\newcommand{\thr}{\psi_{\y}}
\newcommand{\Eq}[1]{E_{#1}}
\DeclareRobustCommand{\Pone}{\hyperref[def:family_P1]{(P1)}}
\DeclareRobustCommand{\Ponef}{\hyperref[def:family_P1flat]{(P1$^\flat$)}}
\DeclareRobustCommand{\Ptwo}{\hyperref[def:family_P2]{(P2)}}
\DeclareRobustCommand{\Hzero}{\hyperref[thm:VH_H0]{(H0)}}
\DeclareRobustCommand{\Hone}{\hyperref[thm:VH_H1]{(H1)}}
\DeclareRobustCommand{\Qone}{\hyperref[thm:Q1]{(Q1)}}
\DeclareRobustCommand{\Mone}{\hyperref[cor:M1pulse]{(M1)}}
\DeclareRobustCommand{\MPb}{\hyperref[thm:MP]{(MP)}}

\title[Pathwise non-uniqueness of rough CIR and rough Heston]{Pathwise Non-Uniqueness of the Rough CIR and the Rough Heston Model}
\author{Florian Huber}
\address{Lausanne, Switzerland}
\email{dr.huber.florian@gmail.com}
\email{fhuber@univie.ac.at}
\date{}

\begin{document}

\begin{abstract}
Let $\alpha\in(0,\frac12)$. We study pathwise uniqueness for the rough Cox--Ingersoll--Ross equation
\[
X_t=x_0+\int_0^t(t-s)^{-\alpha}\big((b-\lambda X_s)\dd s+\nu\sqrt{X_s}\dd B_s\big),\qquad t\ge0,
\]
with $x_0,b,\lambda\ge0$ and $\nu>0$. For $x_0=\lambda=0$ and $b,\nu>0$ we prove that it is not pathwise unique among nonnegative continuous solutions: on some filtered probability space carrying a Brownian motion $B$ there are two such solutions that differ with positive probability. The proof approximates the kernel from below by finite sums of exponentials, replaces the drift by immigrants placed at the points of a Poisson process independent of $B$, and shows that pathwise uniqueness would force a counting functional of surviving immigrants to vanish in probability. A marked Paley--Zygmund argument shows that it does not. The same estimates give a direct construction: two copies of the scheme with independent immigration, driven by the same Brownian motion, converge along a subsequence to two different solutions. Using the atom of rough CIR at $0$ (Bourdon--Jeannin, Friesen--Gerhold--Wiedermann), we show that pathwise uniqueness would bound the atom uniformly over inputs with a positive density, and apply this bound at the zeros of a solution. With a perturbation argument for the mean reversion, the equation is pathwise unique if and only if $x_0=b=0$. Consequently the rough Heston model is not pathwise unique, although it is unique in law.
\end{abstract}

\maketitle
\tableofcontents

\section{Introduction}\label{sec:intro}

\subsection{The problem}
Fix $\alpha\in(0,\frac12)$ and put $k(t):=t^{-\alpha}$ for $t>0$. We study the stochastic Volterra equation
\begin{equation}\label{eq:rcir_general}
X_t=x_0+\int_0^tk(t-s)\big(b-\lambda X_s\big)\dd s+\nu\int_0^tk(t-s)\sqrt{X_s}\dd B_s ,\qquad t\ge0,
\end{equation}
with $x_0,b,\lambda\ge0$ and $\nu>0$, the rough Cox--Ingersoll--Ross (CIR) equation. For $\alpha=0$ it is the classical CIR (Feller) diffusion. For $\alpha>0$ the singular kernel gives the solution a memory, and the classical Markovian tools are not available. The Hurst parameter of the kernel is $H=\frac12-\alpha$.

Nonnegative weak solutions of \eqref{eq:rcir_general} exist and are unique in law by the theory of affine Volterra processes of Abi Jaber, Larsson and Pulido \cite[Thm.~6.1]{AJLP}. Weak existence for stochastic Volterra equations of convolution type is treated in general in \cite{AJCLP21,AJ21}, and nonnegativity of solutions in \cite{Alf25}. The question addressed here is pathwise uniqueness (PU): do two nonnegative continuous solutions driven by the same Brownian motion on the same filtered probability space coincide almost surely? Pathwise uniqueness is what turns weak solutions into strong ones (Yamada--Watanabe, in the general form of Kurtz \cite{Kur}), and pathwise arguments (couplings of solutions on one noise, comparison, convergence in probability of approximations) rest on it.

\subsection{Known results}
For Markovian equations ($\alpha=0$, Feller's CIR process) the square root is exactly the Yamada--Watanabe borderline, and pathwise uniqueness holds by \cite{IW}. For Volterra equations with a singular kernel $k(t)=t^{-\alpha}$ and H\"older diffusion coefficient $|x|^\xi$, Mytnik and Salisbury \cite[Thm.~1.1]{MS} (with a drift that does not depend on the solution) and Pr\"omel and Scheffels \cite[Thm.~2.3]{PS} (with a drift that may depend on the solution) prove pathwise uniqueness when $\xi>\frac1{2(1-\alpha)}$. This threshold exceeds $\frac12$, so the square root is not covered. In a forthcoming paper, currently in preparation, we will address the remaining part of the range ($\xi\in(\frac12,\frac1{2(1-\alpha)})$). For regular kernels the picture is different: pathwise uniqueness holds for $\xi\ge\frac12$ for smooth kernels bounded away from $0$ \cite[Prop.~8.1]{MS}, for sufficiently regular kernels and locally H\"older diffusion coefficients \cite{PS23}, and, for kernels in $C^2$ with $k(0)>0$, also with jumps \cite{AS25}.

\subsection{Main results}
Most of the paper treats the case $x_0=\lambda=0$ of \eqref{eq:rcir_general},
\begin{equation}\label{eq:rcir}
X_t=b\,K(t)+\nu\int_0^tk(t-s)\sqrt{X_s}\dd B_s ,\qquad t\ge0,
\end{equation}
where $K(t):=\int_0^tk(s)\ds=t^{1-\alpha}/(1-\alpha)$. The general cases are then handled separately.

\begin{theorem}\label{thm:main}
Let $\alpha\in(0,\frac12)$, $b>0$ and $\nu>0$. Pathwise uniqueness fails for \eqref{eq:rcir} among nonnegative continuous solutions: there are a filtered probability space satisfying the usual conditions, a Brownian motion $B$ on it, and two continuous adapted nonnegative solutions $X$, $X'$ of \eqref{eq:rcir} driven by $B$ with $\PP(X\ne X')>0$.
\end{theorem}

The definitions can be found in Section~\ref{sec:setting} (Definition~\ref{def:sol}). The main proof is by contradiction. A second proof (Section~\ref{app:coupling}, Theorem~\ref{thm:coupling}) obtains, for small $b$, two different solutions on one Brownian motion as a joint limit of two copies of the approximating scheme with independent immigration. The scaling of Lemma~\ref{lem:scal} gives all $b,\nu>0$. Section~\ref{sec:general} extends the result to every initial value and to mean reversion:

\begin{theorem}[Theorem~\ref{thm:main2}]
Let $\alpha\in(0,\frac12)$, $\nu>0$, $\lambda\ge0$ and $x_0,b\ge0$. The equation \eqref{eq:rcir_general} is pathwise unique among nonnegative continuous solutions if and only if $x_0=b=0$.
\end{theorem}

\noindent The extension uses all immigrant-side results of Sections~\ref{sec:Q1}--\ref{sec:MP}, together with Lemma~\ref{lem:markPZ} and the constructions of Section~\ref{sec:poisson}. What is new is an atom bound under pathwise uniqueness (Theorem~\ref{thm:atomG}), a perturbation of the immigrant side for the mean reversion (Lemma~\ref{lem:pertG}), and a transfer at the zeros of a solution, where restarted problems have a conditional atom close to $1$ (Section~\ref{sec:general}). It uses \cite{AJEE} (Theorem~\ref{thm:VH}) and standard conditioning arguments. The atom with mean reversion and $x_0\ge0$ is derived from the result of Friesen, Gerhold and Wiedermann (Theorem~\ref{thm:FGW}) by comparison (Lemma~\ref{lem:atomG}).

Three features make this interesting. First, the memory alone destroys the Yamada--Watanabe mechanism: for $\alpha=0$ the same equation is pathwise unique, for every $\alpha\in(0,\frac12)$ and $b>0$ it is not. Second, uniqueness in law holds, so the non-uniqueness is invisible at the level of laws: the two solutions have the same law and differ only in how they are coupled to the noise. Third, the result shows that the threshold $\frac1{2(1-\alpha)}$ of Mytnik--Salisbury and Pr\"omel--Scheffels is not an artefact of their method at the square root. The mechanism is related to known non-uniqueness phenomena for nonnegative solutions of stochastic PDEs \cite{BMP10,Chen15}: the drift acts as a small immigration, and the singular kernel lets single immigrants survive with positive probability on a macroscopic scale.

\subsection{The atom at zero}
A striking recent result on rough CIR is due to Friesen, Gerhold and Wiedermann \cite{FGW}: the process has an atom at $0$, i.e.\ $\PP(X_t=0)>0$ for every $t>0$, and for the pure fractional kernel without mean reversion they compute it explicitly (Theorem~\ref{thm:FGW}). In the normalisation of \eqref{eq:rcir} their formula becomes
\[
\PP(X_t=0)=\exp\Big(-\frac{b\,\Catom}{\alpha}\,t^{\alpha}\Big),\qquad \Catom=\frac{2(1-2\alpha)\Gamma(\alpha)}{\Gamma(2\alpha)\Gamma(1-\alpha)}
\]
(Proposition~\ref{prop:atom} and Remark~\ref{rem:Calpha}). The atom was also obtained, by different methods, by Bourdon and Jeannin \cite[Thm.~3]{BJ}. This is a genuinely rough phenomenon: for Feller's CIR process ($\alpha=0$) with $b>0$ the law of $X_t$ has no atom, and the atom disappears as $\alpha\downarrow0$. It shows that the zero set of rough CIR is large, and it is the first indication that the behaviour at $0$, which the Yamada--Watanabe argument controls for $\alpha=0$, is different in the rough case. In our proof the atom plays two roles. It gives the uniform first-moment bound \Qone{} of Step~2 below through the limit Riccati profile, and it drives the transfer at the zeros of a solution in Section~\ref{sec:general}, which is what extends non-uniqueness to every initial value. In the proof the atom enters only through the limit equation, so no atom is needed for the approximating equations. In the transfer at zeros only the positivity of the atom is used (Lemma~\ref{lem:atomG}).

\subsection{Application: the rough Heston model}
In the Heston model \cite{Hes93} the instantaneous variance of an asset follows a CIR process \cite{CIR85}. Estimating volatility from high-frequency data, Gatheral, Jaisson and Rosenbaum \cite{GJR18} found that log-volatility behaves essentially like a fractional Brownian motion with Hurst exponent $H$ of order $0.1$, and rough volatility models, driven by fractional noise with $H<\frac12$, reproduce both historical and implied volatilities well \cite{BFG16,GJR18}. The rough Heston model of El Euch and Rosenbaum \cite{EER19,EER18} combines this roughness with the tractability of the Heston model: the price is $\dd S_t=S_t\sqrt{X_t}\dd W_t$, where $W=\rho B+\sqrt{1-\rho^2}B^\perp$ with $\rho\in[-1,1]$ and a Brownian motion $B^\perp$ independent of $B$, and the variance $X$ solves \eqref{eq:rcir_general} with $\alpha=\frac12-H$ (the normalising constant $1/\Gamma(1-\alpha)$ of the fractional kernel is absorbed into $b,\lambda,\nu$). The model arises as a scaling limit of nearly unstable heavy-tailed Hawkes processes, which gives it a microstructural foundation \cite{JR16,EFR18}. Its characteristic function is given by a fractional Riccati equation \cite{EER19}; perfect hedging strategies are available through the forward variance curve \cite{EER18}; and it is the prototype of the affine Volterra processes of \cite{AJLP}. Its Markovian structure and multi-factor approximations by finite-dimensional Markovian models are studied in \cite{AJEE,AJE19}.

By Theorem~\ref{thm:main2}, the rough Heston pair $(S,X)$ is not pathwise unique for any correlation $\rho$, unless $x_0=b=0$ (Corollary~\ref{cor:hestonG}). Distributional quantities, such as option prices, are not affected, since the pair is unique in law \cite{AJEE}. What changes are pathwise statements: two solutions on one Brownian motion need not coincide, and couplings, comparison arguments or convergence in probability of approximation schemes for the rough Heston model cannot be based on pathwise uniqueness.

\subsection{Strategy}\label{subsec:strategy}
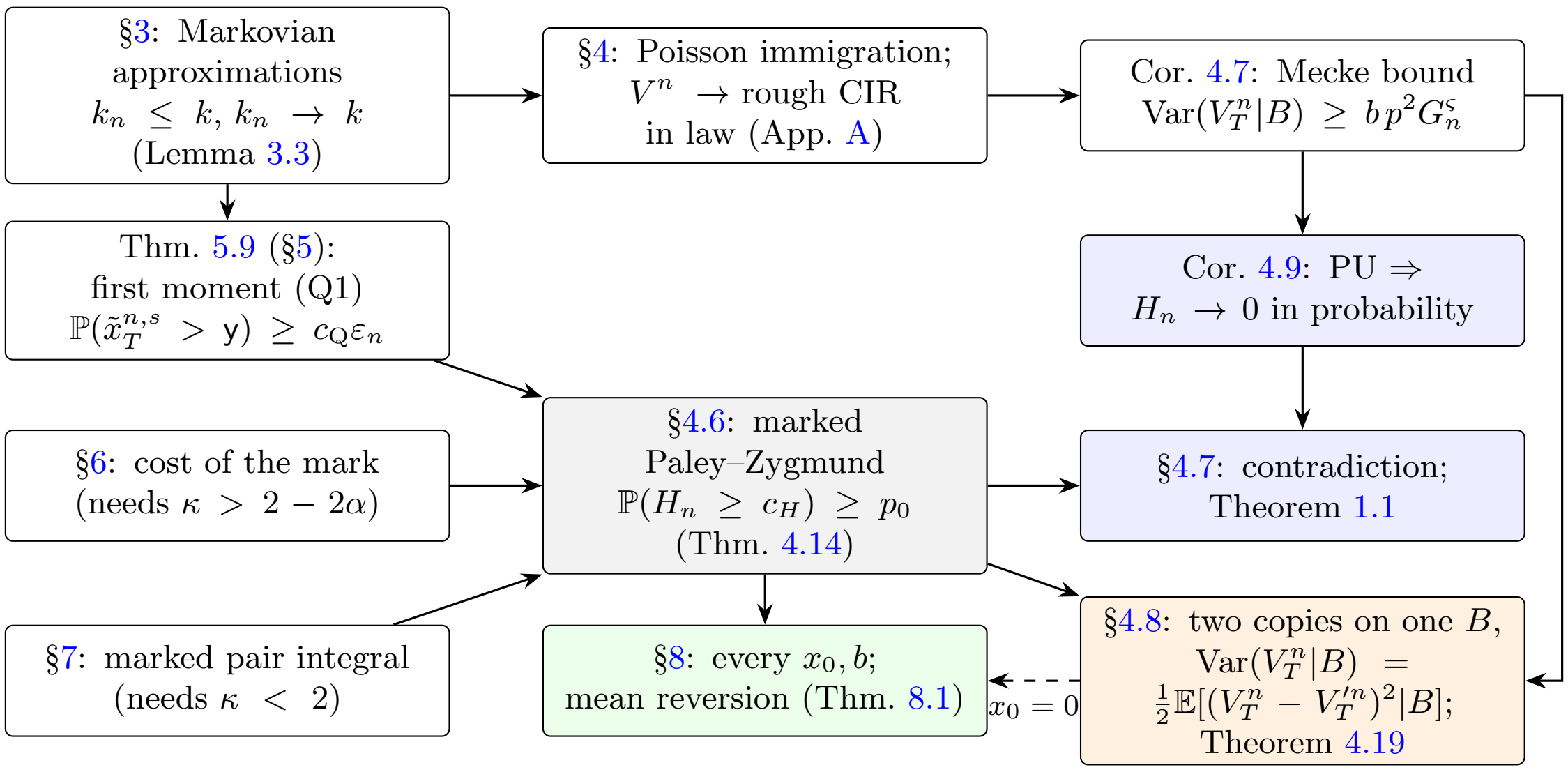
\begin{figure}[H]
\centering
\begin{tikzpicture}[x=1cm,y=1cm,
  box/.style={draw,rounded corners=2pt,align=center,font=\footnotesize,inner sep=3pt,text width=4.0cm,minimum height=1.05cm},
  main/.style={box,fill=blue!7},
  app/.style={box,fill=orange!12},
  arr/.style={-{Stealth[length=2mm]},semithick},
  darr/.style={arr,dashed}]
\node[box]  (mk)  at (0,0)    {\S\ref{sec:markov}: Markovian approximations\\ $k_n\le k$, $k_n\to k$ (Lemma~\ref{lem:famB})};
\node[box]  (ps)  at (5.1,0)  {\S\ref{sec:poisson}: Poisson immigration;\\ $V^n\to$ rough CIR in law ({App.~\ref{app:conv}})};
\node[box]  (lb)  at (10.2,0) {Cor.~\ref{cor:lb}: Mecke bound\\ $\Var(V^n_T|B)\ge b\,p^2G^\varsigma_n$};
\node[box]  (q1)  at (0,-1.85)  {Thm.~\ref{thm:Q1} ({\S\ref{sec:Q1}}): first moment (Q1)\\ $\PP(\xt^{n,s}_T>\y)\ge c_{\rm Q}\varepsilon_n$};
\node[box]  (m1)  at (0,-3.7)   {\S\ref{sec:M1}: cost of the mark\\ (needs $\kappa>2-2\alpha$)};
\node[box]  (mp)  at (0,-5.55)  {\S\ref{sec:MP}: marked pair integral\\ (needs $\kappa<2$)};
\node[box,fill=gray!10] (pz) at (5.1,-3.7) {\S\ref{sec:PZ}: marked Paley--Zygmund\\ $\PP(H_n\ge c_H)\ge p_0$ (Thm.~\ref{thm:markPZ})};
\node[main] (pu)  at (10.2,-1.85) {Cor.~\ref{cor:PUH}: PU $\Rightarrow$\\ $H_n\to0$ in probability};
\node[main] (con) at (10.2,-3.7)  {\S\ref{sec:conclusion}: contradiction;\\ Theorem~\ref{thm:main}};
\node[app]  (cp)  at (10.2,-5.55) {{\S\ref{app:coupling}}: two copies on one $B$,\\ $\Var(V^n_T|B)=\frac12\E[(V^n_T-V'^n_T)^2|B]$;\\ Theorem~\ref{thm:coupling}};
\node[box,fill=green!8] (gen) at (5.1,-5.55) {\S\ref{sec:general}: every $x_0,b$;\\ mean reversion (Thm.~\ref{thm:main2})};
\draw[arr] (mk)--(ps); \draw[arr] (ps)--(lb);
\draw[arr] (mk)--(q1);
\draw[arr] (q1)--(pz.north west); \draw[arr] (m1)--(pz); \draw[arr] (mp)--(pz.south west);
\draw[arr] (lb)--(pu); \draw[arr] (pu)--(con); \draw[arr] (pz)--(con);
\draw[arr] (lb.east)--++(0.35,0)|-(cp.east);
\draw[arr] (pz)--(cp.north west);
\draw[arr] (pz)--(gen);
\draw[darr] (cp)--node[below,font=\scriptsize]{$x_0=0$}(gen);
\end{tikzpicture}
\caption{Structure of the proofs. }\label{fig:map}
\end{figure}

This subsection outlines the proof. Figure~\ref{fig:map} illustrates how the steps fit together. The steps refer to objects that are introduced later.

Our approach uses Markovian (multi-factor) approximations of the rough kernel by finite sums of exponentials. The idea of representing a Volterra process through an infinite-dimensional Markov process goes back to Carmona and Coutin \cite{CC98}. Markovian lifts of affine Volterra processes were developed systematically by Cuchiero and Teichmann \cite{CT19,CT20} (see also \cite{Hub24}), and finite-dimensional approximations of this type are by now classical for rough volatility \cite{AJE19,AJEE}.

Throughout the proof we assume $\nu=1$. Lemma~\ref{lem:scal} transfers the result to every $\nu$. We work along a sequence of kernels $k_n=\sum_{j=1}^{m_n}c_{n,j}e^{-\lambda_{n,j}t}$ with $k_n\le k$ and $k_n\to k$ (property \Pone{}), and two further properties \Ponef{} and \Ptwo{} (Definition~\ref{def:family}). An explicit family with all three is constructed in Lemma~\ref{lem:famB}. The cutoff time $\etan:=k_n(0)^{-1/\alpha}$ is the time scale below which $k_n$ no longer resembles $t^{-\alpha}$. The immigrant mass is $\varepsilon_n:=\etan$ and the pulse width is $w_n:=\etan^2$.

\emph{Step 1 (Poisson immigration; Section~\ref{sec:poisson} and Appendix~\ref{app:conv}).} The drift $b\,K=k*b$ is replaced by $k_n*\vartheta$, where $\vartheta$ is a sum of pulses of mass $\varepsilon_n$ and width $w_n$ placed at the points of a Poisson process $\Pi_n$ of intensity $(b/\varepsilon_n)\dd s$, independent of $B$. The solutions $V^n$ of these equations converge in law to rough CIR (Proposition~\ref{prop:H3}). If PU held, they would converge in probability to the strong solution, so the conditional variance of $V^n_T$ given $B$ would tend to $0$. A first-chaos (Mecke) lower bound for that conditional variance, combined with monotonicity of the solution in the input, bounds it below by $b\,p^2G^\varsigma_n$, where $p$ is a conditional probability of $\{V^n_T\le\varsigma\}$ and $G^\varsigma_n$ is a functional of $B$ alone, built from the \emph{lone immigrants} $\xt^{n,s}$, i.e.\ the solutions with a single pulse at time $s$. On the event $\{X_T\le\varsigma/2\}$, which has probability at least $1-2bK(T)/\varsigma$ by Markov's inequality, $p$ is close to $1$; letting $b\downarrow0$ (the functional does not depend on $b$) removes the exceptional event. This step does not use the atom. Hence PU forces $G^\varsigma_n\to0$ and then the counting functional
\[
H_n:=\frac{\y^2}{\varepsilon_n}\Leb\{s\in[0,T/2]:\xt^{n,s}_T>\y\}
\]
to tend to $0$ in probability (Corollary~\ref{cor:PUH}).

\begin{figure}[H]
\centering
\begin{tikzpicture}
\begin{axis}[width=12cm,height=5.6cm,xmin=0,xmax=1,ymin=0,ymax=7,
  xlabel={$t-s$},ylabel={$x^s_t$},
  y coord trafo/.code={\pgfmathparse{sqrt(#1)}},
  y coord inv trafo/.code={\pgfmathparse{(#1)^2}},
  ytick={0,0.05,0.25,1,2,4,6},yticklabels={$0$,$0.05$,$0.25$,$1$,$2$,$4$,$6$},
  tick label style={font=\footnotesize},label style={font=\small}]
\addplot[gray!65,thin] coordinates {(0.000,0.01022) (0.005,0.0667) (0.010,0) (0.015,1.057e-05) (0.020,0) (0.025,0) (0.030,0) (0.035,0) (0.040,0) (0.045,0) (0.050,0) (0.055,0) (0.060,0) (0.065,0) (0.070,0) (0.075,0) (0.080,0) (0.085,0) (0.090,0) (0.095,0) (0.100,0) (0.105,0) (0.110,0) (0.115,0) (0.120,0) (0.125,0) (0.130,0) (0.135,0) (0.140,0) (0.145,0) (0.150,0) (0.155,0) (0.160,0) (0.165,0) (0.170,0) (0.175,0) (0.180,0) (0.185,0) (0.190,0) (0.195,0) (0.200,0) (0.205,0) (0.210,0) (0.215,0) (0.220,0) (0.225,0) (0.230,0) (0.235,0) (0.240,0) (0.245,0) (0.250,0) (0.255,0) (0.260,0) (0.265,0) (0.270,0) (0.275,0) (0.280,0) (0.285,0) (0.290,0) (0.295,0) (0.300,0) (0.305,0) (0.310,0) (0.315,0) (0.320,0) (0.325,0) (0.330,0) (0.335,0) (0.340,0) (0.345,0) (0.350,0) (0.355,0) (0.360,0) (0.365,0) (0.370,0) (0.375,0) (0.380,0) (0.385,0) (0.390,0) (0.395,0) (0.400,0) (0.405,0) (0.410,0) (0.415,0) (0.420,0) (0.425,0) (0.430,0) (0.435,0) (0.440,0) (0.445,0) (0.450,0) (0.455,0) (0.460,0) (0.465,0) (0.470,0) (0.475,0) (0.480,0) (0.485,0) (0.490,0) (0.495,0) (0.500,0) (0.505,0) (0.510,0) (0.515,0) (0.520,0) (0.525,0) (0.530,0) (0.535,0) (0.540,0) (0.545,0) (0.550,0) (0.555,0) (0.560,0) (0.565,0) (0.570,0) (0.575,0) (0.580,0) (0.585,0) (0.590,0) (0.595,0) (0.600,0) (0.605,0) (0.610,0) (0.615,0) (0.620,0) (0.625,0) (0.630,0) (0.635,0) (0.640,0) (0.645,0) (0.650,0) (0.655,0) (0.660,0) (0.665,0) (0.670,0) (0.675,0) (0.680,0) (0.685,0) (0.690,0) (0.695,0) (0.700,0) (0.705,0) (0.710,0) (0.715,0) (0.720,0) (0.725,0) (0.730,0) (0.735,0) (0.740,0) (0.745,0) (0.750,0) (0.755,0) (0.760,0) (0.765,0) (0.770,0) (0.775,0) (0.780,0) (0.785,0) (0.790,0) (0.795,0) (0.800,0) (0.805,0) (0.810,0) (0.815,0) (0.820,0) (0.825,0) (0.830,0) (0.835,0) (0.840,0) (0.845,0) (0.850,0) (0.855,0) (0.860,0) (0.865,0) (0.870,0) (0.875,0) (0.880,0) (0.885,0) (0.890,0) (0.895,0) (0.900,0) (0.905,0) (0.910,0) (0.915,0) (0.920,0) (0.925,0) (0.930,0) (0.935,0) (0.940,0) (0.945,0) (0.950,0) (0.955,0) (0.960,0) (0.965,0) (0.970,0) (0.975,0) (0.980,0) (0.985,0) (0.990,0) (0.995,0) (1.000,0)};
\addplot[gray!65,thin] coordinates {(0.000,0.01022) (0.005,0.1524) (0.010,0.005265) (0.015,0.007675) (0.020,0) (0.025,0) (0.030,0) (0.035,0) (0.040,5.931e-06) (0.045,0) (0.050,0.1081) (0.055,0.01165) (0.060,0.004353) (0.065,0.003385) (0.070,0) (0.075,0) (0.080,0) (0.085,0) (0.090,6.721e-06) (0.095,0) (0.100,0) (0.105,0) (0.110,0) (0.115,0) (0.120,0) (0.125,0) (0.130,0) (0.135,0) (0.140,0) (0.145,0) (0.150,0) (0.155,0) (0.160,0) (0.165,4.578e-05) (0.170,0) (0.175,0) (0.180,0) (0.185,0) (0.190,0) (0.195,0) (0.200,0) (0.205,0) (0.210,0) (0.215,0) (0.220,0) (0.225,0) (0.230,0) (0.235,0) (0.240,0) (0.245,0) (0.250,0) (0.255,0) (0.260,0) (0.265,0) (0.270,0) (0.275,0) (0.280,0) (0.285,0) (0.290,0) (0.295,0) (0.300,0) (0.305,0) (0.310,0) (0.315,0) (0.320,0) (0.325,0) (0.330,0) (0.335,0) (0.340,0) (0.345,0) (0.350,0) (0.355,0) (0.360,0) (0.365,0) (0.370,0) (0.375,0) (0.380,0) (0.385,0) (0.390,0) (0.395,0) (0.400,0) (0.405,0) (0.410,0) (0.415,0) (0.420,0) (0.425,0) (0.430,0) (0.435,0) (0.440,0) (0.445,0) (0.450,0) (0.455,0) (0.460,0) (0.465,0) (0.470,0) (0.475,0) (0.480,0) (0.485,0) (0.490,0) (0.495,0) (0.500,0) (0.505,0) (0.510,0) (0.515,0) (0.520,0) (0.525,0) (0.530,0) (0.535,0) (0.540,0) (0.545,0) (0.550,0) (0.555,0) (0.560,0) (0.565,0) (0.570,0) (0.575,0) (0.580,0) (0.585,0) (0.590,0) (0.595,0) (0.600,0) (0.605,0) (0.610,0) (0.615,0) (0.620,0) (0.625,0) (0.630,0) (0.635,0) (0.640,0) (0.645,0) (0.650,0) (0.655,0) (0.660,0) (0.665,0) (0.670,0) (0.675,0) (0.680,0) (0.685,0) (0.690,0) (0.695,0) (0.700,0) (0.705,0) (0.710,0) (0.715,0) (0.720,0) (0.725,0) (0.730,0) (0.735,0) (0.740,0) (0.745,0) (0.750,0) (0.755,0) (0.760,0) (0.765,0) (0.770,0) (0.775,0) (0.780,0) (0.785,0) (0.790,0) (0.795,0) (0.800,0) (0.805,0) (0.810,0) (0.815,0) (0.820,0) (0.825,0) (0.830,0) (0.835,0) (0.840,0) (0.845,0) (0.850,0) (0.855,0) (0.860,0) (0.865,0) (0.870,0) (0.875,0) (0.880,0) (0.885,0) (0.890,0) (0.895,0) (0.900,0) (0.905,0) (0.910,0) (0.915,0) (0.920,0) (0.925,0) (0.930,0) (0.935,0) (0.940,0) (0.945,0) (0.950,0) (0.955,0) (0.960,0) (0.965,0) (0.970,0) (0.975,0) (0.980,0) (0.985,0) (0.990,0) (0.995,0) (1.000,0)};
\addplot[gray!65,thin] coordinates {(0.000,0.01022) (0.005,0.2525) (0.010,0.1312) (0.015,0.2026) (0.020,0.1833) (0.025,0.1474) (0.030,0.03403) (0.035,0.02815) (0.040,0.00177) (0.045,0) (0.050,0) (0.055,0) (0.060,0) (0.065,0.008658) (0.070,0.04146) (0.075,0.001019) (0.080,0) (0.085,0) (0.090,0) (0.095,0.01061) (0.100,0.2673) (0.105,0.1801) (0.110,0.1573) (0.115,0.1842) (0.120,0.03391) (0.125,0.331) (0.130,0.2353) (0.135,0.3762) (0.140,0.6914) (0.145,0.4912) (0.150,0.2457) (0.155,0.0515) (0.160,0.1412) (0.165,0.03073) (0.170,0.09444) (0.175,0.01828) (0.180,0.0002403) (0.185,0.0001853) (0.190,0.00189) (0.195,0) (0.200,0) (0.205,0) (0.210,0.001447) (0.215,0) (0.220,0.008002) (0.225,0.0008748) (0.230,0) (0.235,0.003327) (0.240,0) (0.245,0) (0.250,0.0003724) (0.255,0.0003428) (0.260,2.546e-06) (0.265,9.053e-05) (0.270,0) (0.275,0) (0.280,0) (0.285,0) (0.290,0) (0.295,0) (0.300,0) (0.305,0) (0.310,0) (0.315,0) (0.320,0) (0.325,0) (0.330,0) (0.335,0) (0.340,0) (0.345,0) (0.350,0) (0.355,0) (0.360,0) (0.365,0) (0.370,0) (0.375,0) (0.380,0) (0.385,0) (0.390,0) (0.395,0) (0.400,0) (0.405,0) (0.410,0) (0.415,0) (0.420,0) (0.425,0) (0.430,0) (0.435,0) (0.440,0.0006889) (0.445,0) (0.450,6.913e-05) (0.455,0) (0.460,0) (0.465,0) (0.470,0) (0.475,0) (0.480,0) (0.485,0) (0.490,0) (0.495,0) (0.500,0) (0.505,0) (0.510,0) (0.515,0) (0.520,0) (0.525,0) (0.530,0) (0.535,0) (0.540,0) (0.545,0) (0.550,0) (0.555,0.001365) (0.560,0) (0.565,0) (0.570,0) (0.575,0) (0.580,0) (0.585,0) (0.590,0) (0.595,0) (0.600,0) (0.605,0) (0.610,0) (0.615,0) (0.620,0) (0.625,0) (0.630,0) (0.635,0) (0.640,0) (0.645,0) (0.650,0) (0.655,0) (0.660,0) (0.665,5.471e-05) (0.670,0) (0.675,0) (0.680,0) (0.685,0) (0.690,0) (0.695,0) (0.700,0) (0.705,0) (0.710,0) (0.715,0) (0.720,0) (0.725,0) (0.730,0) (0.735,0) (0.740,0) (0.745,0) (0.750,0) (0.755,0) (0.760,0) (0.765,0) (0.770,0) (0.775,0) (0.780,0) (0.785,0) (0.790,0) (0.795,0) (0.800,0) (0.805,0) (0.810,0) (0.815,0) (0.820,0) (0.825,0) (0.830,0) (0.835,0) (0.840,0) (0.845,0) (0.850,0.000247) (0.855,0) (0.860,0) (0.865,0) (0.870,0) (0.875,0) (0.880,0) (0.885,0) (0.890,0) (0.895,0) (0.900,0) (0.905,0) (0.910,0) (0.915,0) (0.920,0) (0.925,0) (0.930,0) (0.935,0) (0.940,0) (0.945,0) (0.950,0) (0.955,0) (0.960,0) (0.965,0) (0.970,0) (0.975,0) (0.980,0) (0.985,0) (0.990,0) (0.995,0) (1.000,0)};
\addplot[gray!65,thin] coordinates {(0.000,0.01022) (0.005,0.2679) (0.010,0.01037) (0.015,0.07948) (0.020,0.07101) (0.025,0.03297) (0.030,0.03074) (0.035,0.1186) (0.040,0.001191) (0.045,0) (0.050,0.02458) (0.055,0.1253) (0.060,0.01031) (0.065,0) (0.070,0.00167) (0.075,0) (0.080,0) (0.085,0) (0.090,0) (0.095,0.0003802) (0.100,0.01866) (0.105,0) (0.110,0.0001809) (0.115,0) (0.120,0) (0.125,0) (0.130,0) (0.135,0) (0.140,0) (0.145,0) (0.150,0.0001959) (0.155,0) (0.160,0) (0.165,0) (0.170,0) (0.175,0) (0.180,0) (0.185,5.265e-06) (0.190,0) (0.195,0) (0.200,0) (0.205,0) (0.210,0) (0.215,0) (0.220,0) (0.225,0) (0.230,0) (0.235,0) (0.240,0) (0.245,0) (0.250,0) (0.255,0) (0.260,0) (0.265,0) (0.270,0) (0.275,0) (0.280,0) (0.285,0) (0.290,0) (0.295,0) (0.300,0) (0.305,0) (0.310,0) (0.315,0) (0.320,0) (0.325,0) (0.330,0) (0.335,0) (0.340,0) (0.345,0) (0.350,0) (0.355,0) (0.360,0) (0.365,0) (0.370,0) (0.375,0) (0.380,0) (0.385,0) (0.390,0) (0.395,0) (0.400,0) (0.405,0) (0.410,0) (0.415,0.08975) (0.420,0.06018) (0.425,0.3546) (0.430,0.1155) (0.435,0.007973) (0.440,0.1056) (0.445,0.01538) (0.450,0.001271) (0.455,0.0006524) (0.460,0.2857) (0.465,0.9275) (0.470,1.066) (0.475,0.7847) (0.480,1.221) (0.485,0.9241) (0.490,0.7561) (0.495,0.8842) (0.500,1.141) (0.505,1.422) (0.510,1.08) (0.515,1.905) (0.520,2.932) (0.525,2.813) (0.530,2.205) (0.535,1.685) (0.540,1.537) (0.545,1.327) (0.550,2.193) (0.555,2.616) (0.560,1.845) (0.565,1.646) (0.570,1.83) (0.575,2.143) (0.580,1.761) (0.585,2.336) (0.590,1.809) (0.595,0.9897) (0.600,1.159) (0.605,0.4318) (0.610,0.5719) (0.615,0.1994) (0.620,0.2492) (0.625,0.121) (0.630,0.1702) (0.635,0.2379) (0.640,0.3891) (0.645,0.4132) (0.650,0.4048) (0.655,0.3484) (0.660,0.449) (0.665,0.4292) (0.670,0.3558) (0.675,0.08935) (0.680,0.07418) (0.685,0.04735) (0.690,0.1321) (0.695,0.3644) (0.700,0.385) (0.705,0.6078) (0.710,0.1057) (0.715,0.2552) (0.720,0.3485) (0.725,0.7754) (0.730,0.9029) (0.735,0.5372) (0.740,0.3918) (0.745,1.127) (0.750,1.044) (0.755,1.058) (0.760,0.9325) (0.765,1.088) (0.770,0.9688) (0.775,0.5511) (0.780,0.1944) (0.785,0.1834) (0.790,0.1558) (0.795,0.3049) (0.800,0.49) (0.805,0.2607) (0.810,0.09689) (0.815,0.2342) (0.820,0.2416) (0.825,0.102) (0.830,0.0967) (0.835,0.05525) (0.840,0.07246) (0.845,0) (0.850,0.001805) (0.855,0.09863) (0.860,0.2379) (0.865,0.6468) (0.870,0.504) (0.875,1.806) (0.880,1.145) (0.885,0.9453) (0.890,0.2952) (0.895,0.7839) (0.900,1.093) (0.905,0.4243) (0.910,0.2951) (0.915,0.06136) (0.920,0.015) (0.925,0.01962) (0.930,0.03611) (0.935,0.05919) (0.940,0.07991) (0.945,0) (0.950,0.01447) (0.955,0.001494) (0.960,0.0003971) (0.965,0.001948) (0.970,0.01026) (0.975,0.002439) (0.980,0.006524) (0.985,0.02123) (0.990,0.07896) (0.995,0.0001327) (1.000,0)};
\addplot[red!75!black,thin] coordinates {(0.000,0.01022) (0.005,0.2359) (0.010,0.3608) (0.015,0.3347) (0.020,0.1615) (0.025,0.08966) (0.030,0.08334) (0.035,0.1558) (0.040,0.3734) (0.045,0.4745) (0.050,0.1676) (0.055,0.1265) (0.060,0.3219) (0.065,0.03135) (0.070,0.0334) (0.075,0.008195) (0.080,0.001016) (0.085,0.0001901) (0.090,0.0008697) (0.095,0.0004754) (0.100,0.0521) (0.105,0) (0.110,0) (0.115,0.02566) (0.120,0.0007131) (0.125,0) (0.130,0) (0.135,0.03998) (0.140,0.01877) (0.145,3.998e-05) (0.150,0) (0.155,0.002115) (0.160,0.000973) (0.165,0.04558) (0.170,1.622e-05) (0.175,0) (0.180,0) (0.185,0) (0.190,0) (0.195,0) (0.200,1.776e-05) (0.205,0) (0.210,0) (0.215,0) (0.220,0) (0.225,0) (0.230,0) (0.235,0) (0.240,0) (0.245,0) (0.250,0) (0.255,0) (0.260,0) (0.265,0) (0.270,0) (0.275,0) (0.280,0) (0.285,0.001717) (0.290,0.00847) (0.295,0) (0.300,0) (0.305,0) (0.310,0) (0.315,0) (0.320,0) (0.325,0.0002472) (0.330,0) (0.335,0) (0.340,0) (0.345,0) (0.350,0) (0.355,0) (0.360,0) (0.365,0) (0.370,0) (0.375,0) (0.380,0) (0.385,0) (0.390,0) (0.395,0) (0.400,0) (0.405,0) (0.410,0) (0.415,0) (0.420,0) (0.425,0) (0.430,0) (0.435,0) (0.440,0) (0.445,0) (0.450,0) (0.455,0) (0.460,0) (0.465,0.01483) (0.470,0.009153) (0.475,0) (0.480,0.001564) (0.485,0.06654) (0.490,0) (0.495,6.98e-05) (0.500,0) (0.505,0) (0.510,0) (0.515,0) (0.520,0) (0.525,0) (0.530,0) (0.535,0) (0.540,0) (0.545,0) (0.550,0) (0.555,0) (0.560,0) (0.565,0) (0.570,0) (0.575,0) (0.580,0.002558) (0.585,0) (0.590,0) (0.595,0) (0.600,0) (0.605,0) (0.610,0) (0.615,3.799e-07) (0.620,0) (0.625,0) (0.630,0) (0.635,0) (0.640,0) (0.645,0) (0.650,0) (0.655,6.887e-07) (0.660,0) (0.665,0) (0.670,0) (0.675,0) (0.680,0) (0.685,0) (0.690,0) (0.695,0) (0.700,0) (0.705,0) (0.710,0) (0.715,0) (0.720,0) (0.725,0) (0.730,0) (0.735,0) (0.740,0) (0.745,0.1362) (0.750,0.4799) (0.755,0.4449) (0.760,0.56) (0.765,0.1874) (0.770,0.1594) (0.775,0.173) (0.780,0.2899) (0.785,0.35) (0.790,0.4401) (0.795,0.2876) (0.800,0.1432) (0.805,0.004702) (0.810,0.02677) (0.815,0.251) (0.820,0.2334) (0.825,0.2386) (0.830,0.1792) (0.835,0.1028) (0.840,0.05397) (0.845,0.1395) (0.850,0.1967) (0.855,0.001341) (0.860,0.04266) (0.865,0.03237) (0.870,0.252) (0.875,0.2847) (0.880,0.06813) (0.885,0.08033) (0.890,0.1353) (0.895,0.01716) (0.900,0.0126) (0.905,0) (0.910,0.0006146) (0.915,0.0009415) (0.920,0.005389) (0.925,0) (0.930,0) (0.935,8.435e-05) (0.940,0) (0.945,0.00342) (0.950,0) (0.955,0) (0.960,0.07072) (0.965,0.09352) (0.970,0.04621) (0.975,0.1541) (0.980,0.03576) (0.985,0) (0.990,0.003738) (0.995,0.08531) (1.000,0.1154)};
\addplot[red!75!black,thin] coordinates {(0.000,0.01022) (0.005,0.2167) (0.010,0.2705) (0.015,0.3572) (0.020,0.3784) (0.025,0.2112) (0.030,0.7543) (0.035,0.7249) (0.040,0.9068) (0.045,0.6006) (0.050,0.3031) (0.055,0.1769) (0.060,0.008714) (0.065,0.02102) (0.070,0.0201) (0.075,0) (0.080,0) (0.085,0.01681) (0.090,0.2018) (0.095,0.09185) (0.100,0.02207) (0.105,0.002098) (0.110,0.00109) (0.115,0.005933) (0.120,0.2196) (0.125,0.2596) (0.130,0.1211) (0.135,0.4526) (0.140,0.3102) (0.145,0.1336) (0.150,0.3238) (0.155,0.8798) (0.160,2.23) (0.165,1.516) (0.170,1.25) (0.175,1.577) (0.180,1.309) (0.185,0.8713) (0.190,1.269) (0.195,0.8074) (0.200,1.025) (0.205,1.427) (0.210,1.463) (0.215,1.492) (0.220,0.5175) (0.225,0.1427) (0.230,0.1518) (0.235,0.09706) (0.240,0.04344) (0.245,0.02325) (0.250,0.1059) (0.255,0.03218) (0.260,0.001544) (0.265,0.0005443) (0.270,0) (0.275,0.0548) (0.280,0.05951) (0.285,0.002915) (0.290,0.1426) (0.295,0.01366) (0.300,0.01095) (0.305,0.03109) (0.310,0.1631) (0.315,0.23) (0.320,0.1198) (0.325,0.2646) (0.330,0.05911) (0.335,0.1023) (0.340,0.1195) (0.345,0.4418) (0.350,0.2302) (0.355,0.1726) (0.360,0.1161) (0.365,0.2287) (0.370,0.1029) (0.375,0.08257) (0.380,0.5222) (0.385,0.5681) (0.390,0.7238) (0.395,1.305) (0.400,1.948) (0.405,1.407) (0.410,1.805) (0.415,2.361) (0.420,2.727) (0.425,3.07) (0.430,3.925) (0.435,3.855) (0.440,3.668) (0.445,5.219) (0.450,3.003) (0.455,3.402) (0.460,3.819) (0.465,3.072) (0.470,3.377) (0.475,3.373) (0.480,3.045) (0.485,2.357) (0.490,1.868) (0.495,3.931) (0.500,2.32) (0.505,1.903) (0.510,2.034) (0.515,2.724) (0.520,1.921) (0.525,2.541) (0.530,3.153) (0.535,1.978) (0.540,4.246) (0.545,4.564) (0.550,4.733) (0.555,3.48) (0.560,5.59) (0.565,5.173) (0.570,5.143) (0.575,3.643) (0.580,3.005) (0.585,2.625) (0.590,3.31) (0.595,2.286) (0.600,2.795) (0.605,2.119) (0.610,2.5) (0.615,2.845) (0.620,2.6) (0.625,1.952) (0.630,1.639) (0.635,1.514) (0.640,1.229) (0.645,0.6894) (0.650,1.006) (0.655,1.06) (0.660,0.4581) (0.665,0.5953) (0.670,0.6689) (0.675,0.3298) (0.680,0.6721) (0.685,1.12) (0.690,2.44) (0.695,2.445) (0.700,1.989) (0.705,1.443) (0.710,2.319) (0.715,1.594) (0.720,1.076) (0.725,0.7192) (0.730,0.7568) (0.735,0.2545) (0.740,0.2576) (0.745,0.3303) (0.750,1.205) (0.755,0.74) (0.760,0.7974) (0.765,0.2436) (0.770,0.2106) (0.775,0.101) (0.780,0.2354) (0.785,0.538) (0.790,0.709) (0.795,0.6076) (0.800,0.4598) (0.805,0.2594) (0.810,0.4974) (0.815,0.3349) (0.820,1.022) (0.825,0.8094) (0.830,0.9711) (0.835,0.1731) (0.840,0.1454) (0.845,0.05946) (0.850,0.1619) (0.855,0.4105) (0.860,0.04373) (0.865,0.07248) (0.870,0.03102) (0.875,0.03322) (0.880,0.02634) (0.885,0.1167) (0.890,0.1134) (0.895,0.07028) (0.900,0.1202) (0.905,0.006022) (0.910,0.07532) (0.915,0.02075) (0.920,0.003759) (0.925,0.01392) (0.930,0) (0.935,0.02343) (0.940,0.003925) (0.945,0.09551) (0.950,0) (0.955,0.1213) (0.960,0.2103) (0.965,0.2751) (0.970,0.1462) (0.975,0.2642) (0.980,0.3629) (0.985,0.2084) (0.990,0.04103) (0.995,0.4289) (1.000,0.3659)};
\addplot[red!75!black,thin] coordinates {(0.000,0.01022) (0.005,0.1408) (0.010,0.2623) (0.015,0.255) (0.020,0.2732) (0.025,0.0553) (0.030,0.07202) (0.035,0.1319) (0.040,0) (0.045,0.0002179) (0.050,0) (0.055,0.004428) (0.060,0) (0.065,0) (0.070,0) (0.075,0) (0.080,0.05305) (0.085,0.1938) (0.090,0.3994) (0.095,0.7942) (0.100,0.7084) (0.105,1.043) (0.110,1.002) (0.115,1.297) (0.120,1.364) (0.125,0.3898) (0.130,0.8029) (0.135,0.4869) (0.140,0.637) (0.145,1.172) (0.150,0.5254) (0.155,1.049) (0.160,1.777) (0.165,1.217) (0.170,1.105) (0.175,0.8988) (0.180,0.6499) (0.185,0.7679) (0.190,0.6094) (0.195,0.3936) (0.200,0.3837) (0.205,0.7828) (0.210,0.702) (0.215,1.205) (0.220,1.257) (0.225,1.035) (0.230,0.5677) (0.235,1.226) (0.240,1.04) (0.245,0.7054) (0.250,0.5945) (0.255,0.3201) (0.260,0.1706) (0.265,0.4139) (0.270,0.6594) (0.275,0.6467) (0.280,0.8127) (0.285,0.4483) (0.290,0.4282) (0.295,0.3075) (0.300,0.589) (0.305,0.6818) (0.310,0.7434) (0.315,0.9225) (0.320,2.232) (0.325,2.048) (0.330,1.369) (0.335,1.832) (0.340,1.854) (0.345,2.164) (0.350,2.3) (0.355,2.951) (0.360,3.209) (0.365,2.705) (0.370,4) (0.375,2.076) (0.380,2.943) (0.385,2.926) (0.390,4.204) (0.395,3.848) (0.400,2.868) (0.405,3.836) (0.410,3.393) (0.415,2.664) (0.420,2.36) (0.425,1.887) (0.430,1.784) (0.435,2.092) (0.440,1.476) (0.445,2.208) (0.450,1.958) (0.455,1.638) (0.460,1.284) (0.465,0.8808) (0.470,1.003) (0.475,2.109) (0.480,1.482) (0.485,1.895) (0.490,1.934) (0.495,2.538) (0.500,2.002) (0.505,1.966) (0.510,1.682) (0.515,1.527) (0.520,1.202) (0.525,1.255) (0.530,1.234) (0.535,1.155) (0.540,1.157) (0.545,1.47) (0.550,1.102) (0.555,1.332) (0.560,1.255) (0.565,0.9685) (0.570,1.129) (0.575,0.7593) (0.580,1.099) (0.585,1.375) (0.590,0.7378) (0.595,0.3638) (0.600,0.699) (0.605,0.3858) (0.610,0.6974) (0.615,0.05635) (0.620,0.03176) (0.625,0.167) (0.630,0.3365) (0.635,0.04852) (0.640,0.02509) (0.645,0.01169) (0.650,0.2157) (0.655,0.8504) (0.660,1.266) (0.665,0.3502) (0.670,0.272) (0.675,0.501) (0.680,0.8237) (0.685,1.517) (0.690,0.7133) (0.695,0.4455) (0.700,0.948) (0.705,0.8616) (0.710,0.5415) (0.715,0.3278) (0.720,0.09796) (0.725,0.5513) (0.730,0.6992) (0.735,1.293) (0.740,0.9105) (0.745,0.5196) (0.750,0.5386) (0.755,0.6136) (0.760,0.7323) (0.765,0.8533) (0.770,1.033) (0.775,1.217) (0.780,1.518) (0.785,1.554) (0.790,1.563) (0.795,1.389) (0.800,1.187) (0.805,1.63) (0.810,1.537) (0.815,1.862) (0.820,1.472) (0.825,1.165) (0.830,0.8393) (0.835,1.646) (0.840,1.902) (0.845,2.106) (0.850,1.683) (0.855,1.196) (0.860,1.68) (0.865,1.308) (0.870,1.067) (0.875,1.53) (0.880,0.9984) (0.885,1.65) (0.890,1.428) (0.895,0.9292) (0.900,0.8793) (0.905,1.625) (0.910,1.406) (0.915,1.884) (0.920,1.763) (0.925,1.515) (0.930,1.496) (0.935,1.204) (0.940,1.311) (0.945,0.9952) (0.950,0.5343) (0.955,0.6658) (0.960,0.9412) (0.965,0.4356) (0.970,0.8975) (0.975,0.7493) (0.980,1.061) (0.985,0.4399) (0.990,0.8438) (0.995,0.5533) (1.000,1.229)};
\addplot[densely dashed,black,thin,domain=0:1,samples=2] {0.05};
\end{axis}
\end{tikzpicture}
\caption{Simulated lone point immigrants \eqref{eq:seed}: solutions of the approximating equation started by a single immigrant of mass $\varepsilon_n=\etan$, all driven by Brownian motion alone (illustration only; square-root scale). \emph{What to see:} almost every immigrant dies out (grey, some after large excursions), but a fraction of order $\varepsilon_n$ survives and reaches values of order one (red; dashed: the level $0.05$). \emph{Why it matters:} this is the first-moment bound \Qone{}, $\PP(\xt^{n,s}_T>\y)\ge \cQ\varepsilon_n$ uniformly in $n$ (Theorem~\ref{thm:Q1}). Since immigrants arrive at rate $b/\varepsilon_n$, an order-one number of them survives, and which ones do depends on the Poisson arrivals, not only on $B$. This keeps the conditional variance of the immigration scheme given $B$ away from $0$, which pathwise uniqueness would force to vanish.}\label{fig:seeds}
\end{figure}
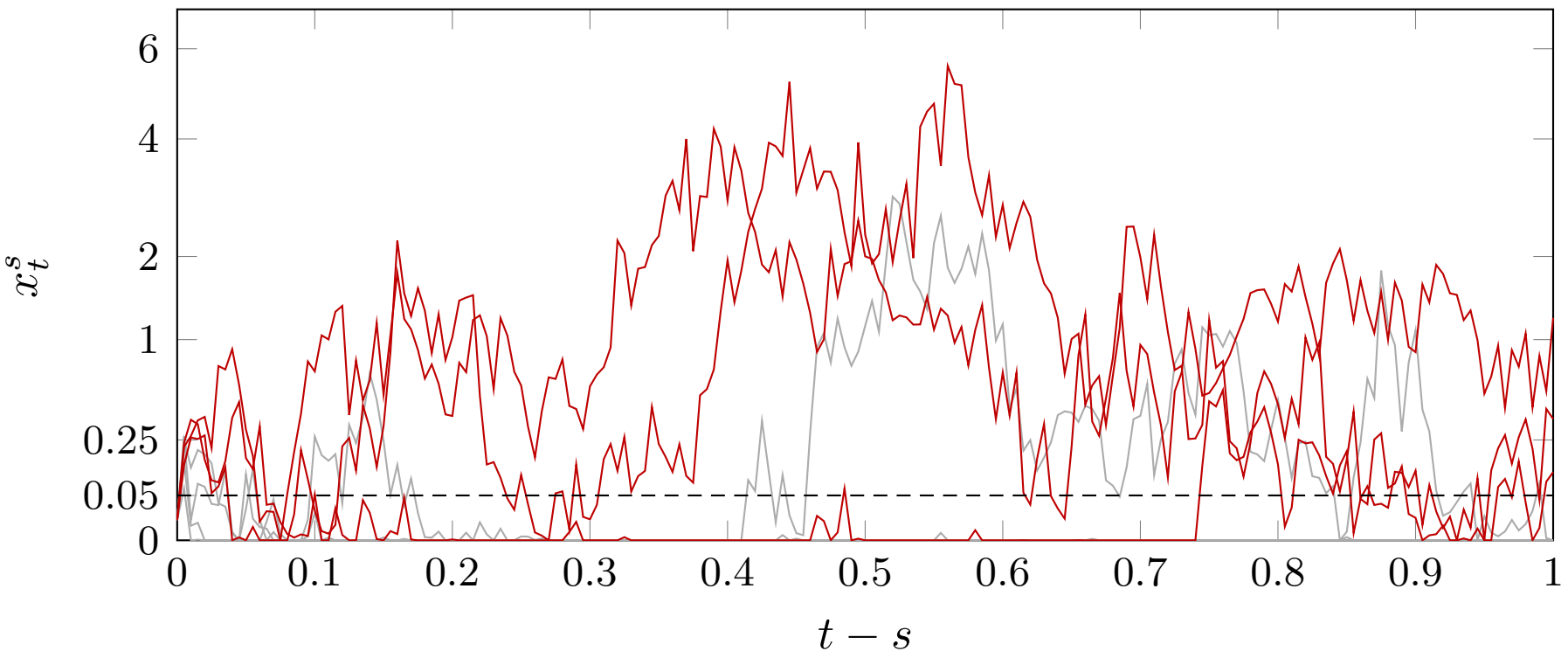

\emph{Step 2 (the first moment; Section~\ref{sec:Q1}).} A lone immigrant exceeds a fixed level $\y\le\yzero$ at time $T$ with probability at least $\cQ\varepsilon_n$, uniformly in $n$ (Theorem~\ref{thm:Q1}). So $\E H_n\ge\y^2\cQ|I|$ stays bounded away from $0$. The proof uses only the Riccati equation at fixed Laplace arguments, where the solutions for $k_n$ converge to the one for $k$, and the finiteness of the limit Riccati profile $\varphi_\infty$ at positive times. For the power kernel the latter is equivalent to the atom, and this is the only place where the proof of Theorem~\ref{thm:main} uses the atom. Figure~\ref{fig:seeds} illustrates this: almost all lone immigrants die, a fraction of order $\varepsilon_n$ survives with values of order one, and since immigrants arrive at rate $b/\varepsilon_n$, the survivors are an order-one random population that $B$ alone does not determine.

\emph{Step 3 (marked Paley--Zygmund; Section~\ref{sec:PZ}).} The plain second moment of $H_n$ is not bounded uniformly in $n$ (heuristically it carries a factor $\log\frac1{\etan}$), so the Paley--Zygmund inequality cannot be applied to $H_n$ directly. Instead, each immigrant carries a mark $E_s$ (Remark~\ref{rem:markexample}), and $H_n$ is split into a marked part, controlled in $L^2$ by the pair integral over marked immigrants, and an unmarked part, controlled in $L^1$ by the one-immigrant cost $\beta_n$ of the mark. If $\beta_n$ is smaller than the \Qone{} mass and the marked pair integral is bounded, $H_n$ does not tend to $0$ in probability (Theorem~\ref{thm:markPZ}).

\emph{Step 4 (the cost of the mark; Section~\ref{sec:M1}).} The mark requires the integral of the point immigrant of mass $2\varepsilon_n$ born at $s$ to exceed $u\ell^\kappa$ at the dyadic lags $\ell\in[\etan,T/4]$, with $\kappa\in(2-2\alpha,2)$. An immigrant whose mass up to the lag $\ell$ is below $\m$ carries at most a constant times $\varepsilon_n\sqrt\m\,\ell^{\alpha-1}$ of mean at time $T$ (Theorem~\ref{thm:M1}). Summed over the lags, the cost is at most $\Bone\sqrt u$ (Corollary~\ref{cor:M1pulse}). This needs $\kappa>2-2\alpha$.

\emph{Step 5 (the marked pair integral; Section~\ref{sec:MP}).} If the older immigrant (born at $s$) is marked, its mass on $[s,s']$ is at least $\m(s'-s)$, an event fixed at the birth time $s'$ of the newer immigrant. It has probability $O(\varepsilon_n\m^{-1/2})$ by a kernel-free L\'evy tail bound (Lemma~\ref{lem:levy}). The newer immigrant is a functional of the Brownian increments after $s'$, hence independent of that event. So a marked pair costs at most the product of two one-immigrant probabilities, and the marked pair integral is bounded if $\int\m(r)^{-1/2}\dd r<\infty$, i.e.\ $\kappa<2$ (Theorem~\ref{thm:MP}).

The window $(2-2\alpha,2)$ for $\kappa$ is nonempty exactly because $\alpha>0$. Section~\ref{sec:conclusion} assembles the steps. Figure~\ref{fig:map} shows how the steps, and the two proofs, fit together.

\paragraph{Sanity check.}
For $\alpha=0$ (Feller's CIR, which is pathwise unique) the argument must fail. Steps~1 and 2 remain valid there: Step~1 does not use the atom, and \Qone{} holds for Feller immigrants because $\varphi_\infty(t)=2/t$ is finite for $t>0$, although there is no atom. So pathwise uniqueness of Feller's CIR implies that the Feller counting functional tends to $0$ in probability while its mean stays of order one. This is a consequence of Steps~1--2. The argument breaks only at Steps~4--5: the window $(2-2\alpha,2)$ for $\kappa$ is empty, and both the cost bound and the pair bound diverge logarithmically. More precisely, the two bounds can be finite simultaneously only if $\sum_k(2^{-k}/K(2^{-k}))^{1/2}<\infty$, which holds for $t^{-\alpha}$ and fails for $k\equiv1$. Details are recorded in Remark~\ref{rem:calib}.

\begin{remark}[Independent related work]\label{rem:neuman}
While the final version of this paper was being prepared, we learned that E.~Neuman~\cite{Neu26} had independently obtained pathwise non-uniqueness for the rough Heston variance equation, that is, \eqref{eq:rcir_general} with $x_0>0$, $b>0$ and $\lambda>0$, in the same range of roughness (his kernel $t^{\alpha'-1}/\Gamma(\alpha')$ with $\alpha'\in(\frac12,1)$ corresponds to $\alpha=1-\alpha'$). His proof is formalised in the Lean~4 proof assistant and accompanied by a short write-up, and an arXiv version is expected shortly. The two works were obtained independently and at the same time. The present paper gives a detailed proof by different methods, which also covers $x_0=0$, $b=0<x_0$ and $\lambda=0$. His approach is of independent interest. Both proofs replace the drift by small immigrants, use the affine transform of~\cite{AJLP} and the atom of~\cite{FGW,BJ}, and obtain two solutions on one Brownian motion from approximations with different immigration. The mechanisms are different. In~\cite{Neu26}, following Chen~\cite{Chen15}, the approximating solution is decomposed into immigrant clusters with orthogonal martingale parts and coupled to a solution with constant immigration. One cluster is size-biased, and a Girsanov argument, together with the estimate $\PP(X_{t+h}>0\mid X_t=0)\le Ch^{\eta}$, shows that it can grow while the competing solution stays at $0$. In the present paper the lone immigrants are solutions of the full equation driven by the same Brownian motion. The argument uses monotonicity in the input, a first-chaos lower bound for the conditional variance given $B$ and a marked Paley--Zygmund inequality, and it does not use the additivity of the square-root equation over immigrants. Theorem~\ref{thm:main2} also covers $x_0=0$, $b=0<x_0$ and $\lambda=0$, and shows that $x_0=b=0$ is the only pathwise unique case.
\end{remark}

\subsection{Organisation}
Section~\ref{sec:setting} fixes the notion of solution and the scaling lemma. Section~\ref{sec:markov} introduces the Markovian approximations: the family of kernels, the memory function of a finite exponential sum, and the equations with kernel $k_n$, point immigrants and pulses. Section~\ref{sec:poisson} contains the reduction: it introduces the Poisson-immigration solutions and the counting functional $H_n$, shows that pathwise uniqueness forces $H_n\to0$ in probability, states the marked Paley--Zygmund criterion, and proves Theorem~\ref{thm:main} assuming three inputs: the first moment \Qone{}, the cost of the mark \Mone{} and the marked pair bound \MPb{}. These are proved in Sections~\ref{sec:Q1}, \ref{sec:M1} and \ref{sec:MP}. Section~\ref{sec:general} treats nonzero data, mean reversion and the rough Heston model. Section~\ref{sec:discussion} discusses where $\alpha$ enters, the calibration at $\alpha=0$, and open problems. Section~\ref{app:coupling} gives a second proof, which constructs the two solutions directly, and Appendix~\ref{app:conv} contains the convergence of the Poisson-immigration solutions.

\section{Setting and scaling}\label{sec:setting}

\subsection{Notation}
Throughout, $\alpha\in(0,\frac12)$ is fixed, $k(t)=t^{-\alpha}$, $K(t)=t^{1-\alpha}/(1-\alpha)$, $H:=\frac12-\alpha$ (so $2H=1-2\alpha\in(0,1)$), and $Q_R:=\int_0^Rk^2(s)\dd s=R^{2H}/(2H)$. A horizon $T>0$ is fixed, and $I:=[0,T/2]$. 
For a random variable $Y$ and $p>0$ we write $\|Y\|_p:=(\E|Y|^p)^{1/p}$ (a norm for $p\ge1$), and $\mathsf c_p$ denotes the constant in the Burkholder--Davis--Gundy inequality $\E\sup_{t\le\tau}|M_t|^p\le\mathsf c_p^p\,\E\langle M\rangle_\tau^{p/2}$ for continuous local martingales $M$ with $M_0=0$.

\emph{Kernel notation.} We write $k$ for the kernel and $K(t)=\int_0^tk(s)\dd s$ for its integral. $k_n$ denotes the $n$-th term of a Markovian approximation of $k$ (a finite sum of exponentials $c\,e^{-\lambda t}$ with $c>0$, $\lambda\ge0$, Definition~\ref{def:family}) and $K_n(t)=\int_0^tk_n(s)\dd s$. $\mathrm k$ denotes a generic finite exponential sum (the kernel of a Markovian equation) and $\mathrm K(t)=\int_0^t\mathrm k (s)\dd s$. Convolution on $[0,\infty)$ is $(f*g)(t)=\int_0^tf(t-u)g(u)\dd u$. For a process $Z$ and a kernel $\tilde k$, $\tilde k*(Z\dd B)$ denotes $t\mapsto\int_0^t\tilde k(t-u)Z_u\dd B_u$, and $(h*_sz)(t):=\int_s^th(t-u)z_u\dd u$. $C([0,\infty))$ carries the topology of uniform convergence on compacts and we recall that it is Polish. ``Filtered space'' means a filtered probability space satisfying the usual conditions. For a filtration $(\cF_t)$, a process $B$ is an $(\cF_t)$-Brownian motion if it is a continuous adapted process with $B_0=0$ whose increments $B_{t+\cdot}-B_t$ are independent of $\cF_t$ and have the Wiener law. $\mathsf c_q$ denotes the Burkholder--Davis--Gundy (BDG) constant: $\E\sup_{t\le\tau}|N_t|^q\le\mathsf c_q^q\,\E\langle N\rangle_\tau^{q/2}$ for continuous local martingales $N$ with $N_0=0$, $q>0$. Constants called $\cS$, $\cQ$, $\cflat$, $\Aone$, $\Bone$, $\mathsf C_q$ are defined where they first appear and keep their meaning.

\subsection{Solutions and pathwise uniqueness}

The next definition fixes the objects of Theorem~\ref{thm:main} and is used in every statement about pathwise uniqueness.

\begin{definition}[Solutions, $\PU_\nu(b)$]\label{def:sol}
Let $b\ge0$ and $\nu>0$. A \emph{solution of \eqref{eq:rcir} with data $(b,\nu)$} is a tuple $(\Omega,\mathcal A,(\cF_t),\PP,B,X)$ where $(\Omega,\mathcal A,(\cF_t),\PP)$ is a filtered space, $B$ is an $(\cF_t)$-Brownian motion and $X$ is a continuous, $(\cF_t)$-adapted, nonnegative process with
\[
X_t=b\,K(t)+\nu\int_0^tk(t-s)\sqrt{X_s}\dd B_s\qquad\text{a.s., for every }t\ge0 .
\]
$\PU_\nu(b)$ holds if any two solutions $X,X'$ with data $(b,\nu)$ on one filtered space with one Brownian motion $B$ satisfy $X=X'$ a.s. We define $\PU(b):=\PU_1(b)$.
\end{definition}

The stochastic integral exists because $\int_0^tk(t-s)^2X_s\dd s<\infty$ a.s.\ for a continuous $X$. Since $X\ge0$, $\sqrt X=\sqrt{X^+}$. Theorem~\ref{thm:main} states that $\PU_\nu(b)$ fails for all $b,\nu>0$.

The next lemma records a symmetry of \eqref{eq:rcir} that we use. It reduces Theorem~\ref{thm:main} to $\nu=1$ (Section~\ref{sec:conclusion}) and transports $\PU(b)$ from one $b$ to all $b$ (Proposition~\ref{prop:red}).

\begin{lemma}[Scaling]\label{lem:scal}
Let $c,\lambda>0$, and let $X$ be a solution with data $(b,\nu)$ on $(\Omega,\mathcal A,(\cF_t),\PP)$ with Brownian motion $B$. Put $\cG_t:=\cF_{\lambda t}$, $B^\lambda_t:=\lambda^{-1/2}B_{\lambda t}$ and $Y_t:=cX_{\lambda t}$. Then $B^\lambda$ is a $(\cG_t)$-Brownian motion and $Y$ is a solution with data $(b',\nu')=(c\lambda^{1-\alpha}b,\ c^{1/2}\lambda^H\nu)$ for $(\cG_t)$ and $B^\lambda$. Consequently $\PU_\nu(b)\Leftrightarrow\PU_{\nu'}(b')$. In particular $\PU_\nu(b)\Leftrightarrow\PU(b/\nu^2)$ (take $c=\nu^{-2}$, $\lambda=1$), and $\PU(b)\Leftrightarrow\PU(\lambda^\alpha b)$ for every $\lambda>0$ (take $c=\lambda^{-2H}$).
\end{lemma}

\begin{proof}
The idea is to substitute $s=\lambda r$ in both integrals of the equation at time $\lambda t$. The only non-elementary step is the time change of the stochastic integral.

\emph{Step 1 (time change).}\phantomsection\label{lem:scal_proof_step_1} $(\cG_t)$ satisfies the usual conditions, and by Brownian scaling $B^\lambda$ is a $(\cG_t)$-Brownian motion. By the time-change formula for It\^o integrals (see \cite[Sec.~8.5]{Oks03} or \cite{RY}), for every $(\cF_t)$-progressive $f$ with $\int_0^{\lambda t}f^2<\infty$ a.s., $r\mapsto f(\lambda r)$ is $(\cG_r)$-progressive and
\begin{equation}\label{eq:timechange}
\int_0^{\lambda t}f(s)\dd B_s=\lambda^{1/2}\int_0^tf(\lambda r)\dd B^\lambda_r\quad\text{a.s.}
\end{equation}

\emph{Step 2 (the equation).}\phantomsection\label{lem:scal_proof_step_2} Fix $t$. Since $K(\lambda t)=\lambda^{1-\alpha}K(t)$, the equation at time $\lambda t$ multiplied by $c$ yields $Y_t=c\lambda^{1-\alpha}b\,K(t)+c\nu\int_0^{\lambda t}(\lambda t-s)^{-\alpha}\sqrt{X_s}\dd B_s$. Apply \eqref{eq:timechange} with $f(s)=(\lambda t-s)^{-\alpha}\sqrt{X_s}\one_{\{s<\lambda t\}}$, for which $f(\lambda r)=\lambda^{-\alpha}(t-r)^{-\alpha}c^{-1/2}\sqrt{Y_r}$:
\[
c\nu\int_0^{\lambda t}f\dd B=c\nu\lambda^{1/2-\alpha}c^{-1/2}\int_0^tk(t-r)\sqrt{Y_r}\dd B^\lambda_r=\nu'\int_0^tk(t-r)\sqrt{Y_r}\dd B^\lambda_r .
\]
So $Y$ is a continuous, nonnegative and $(\cG_t)$-adapted solution with coefficients $(b',\nu')$.

\emph{Step 3 (PU).}\phantomsection\label{lem:scal_proof_step_3} The map $(X,B,(\cF_t))\mapsto(Y,B^\lambda,(\cG_t))$ has an inverse of the same form, with $(c^{-1},\lambda^{-1})$. It maps two solutions on one filtered space with one Brownian motion to two such solutions, and preserves equality of paths. For the special cases: $c=\nu^{-2}$, $\lambda=1$ gives $\nu'=1$, $b'=b/\nu^2$; $c=\lambda^{-2H}$ gives $\nu'=\nu$ and $b'=\lambda^{1-\alpha-2H}b=\lambda^\alpha b$.
\end{proof}

\begin{remark}[Strong solutions]\label{rem:kurtz}
We use the Yamada--Watanabe theorem in the general form of Kurtz \cite[Thm.~1.5]{Kur}, for \eqref{eq:rcir} and for the other equations below (equations with a deterministic continuous input, the equations with kernel $k_n$ of Proposition~\ref{prop:wp}, and the lift systems in their proofs), among nonnegative continuous solutions: if weak solutions exist and pathwise uniqueness holds (among solutions on filtered spaces satisfying the usual conditions), then there is a Borel map $F:C([0,\infty))\to C([0,\infty))$ such that every solution, on every filtered space, satisfies $X=F(B)$ a.s., and conversely, on every filtered space with an $(\cF_t)$-Brownian motion $B$, $F(B)$ is a solution. The nonnegativity constraint is a condition on the joint law of $(X,B)$, which is allowed in \cite{Kur}.
\end{remark}

\section{Markovian approximations}\label{sec:markov}

\subsection{The kernel family}

The proof runs along a sequence of finite exponential sums that approximate $k$ from below. The next definition collects the three properties used and such a family is constructed in Lemma~\ref{lem:famB}.

\begin{definition}[Markovian approximation; admissible family]\label{def:family}
Consider finite exponential sums $k_n(t)=\sum_{j=1}^{m_n}c_{n,j}e^{-\lambda_{n,j}t}$, $n\in\N$, with $c_{n,j}>0$ and distinct $\lambda_{n,j}\ge0$. Put
\begin{gather*}
C_n:=k_n(0),\qquad\etan:=C_n^{-1/\alpha},\qquad a_n:=\frac{|k_n'(0)|}{C_n}=\frac{\sum_{j=1}^{m_n}c_{n,j}\lambda_{n,j}}{C_n},\\
K_n(t):=\int_0^tk_n(s)\dd s .
\end{gather*}
We call $\etan$ the cutoff time. It is the time at which $k$ reaches the height of $k_n$ at $0$, i.e.\ $k(\etan)=k_n(0)$ (see Remark~\ref{rem:family}). The properties are:
\begin{itemize}
\item[(P1)]\phantomsection\label{def:family_P1} $k_n\le k$ on $(0,\infty)$ and $k_n\to k$ pointwise on $(0,\infty)$.
\item[(P1$^\flat$)]\phantomsection\label{def:family_P1flat} There are $\cflat>0$ and $n_\flat$ with $K_n(t)\ge\cflat t^{1-\alpha}$ for all $t\in[\etan,T]$ and $n\ge n_\flat$.
\item[(P2)]\phantomsection\label{def:family_P2} $a_*:=\sup_na_n\etan<\infty$.
\end{itemize}
We call $(k_n)$ a Markovian approximation of $k$ if \Pone{} holds, and admissible if moreover \Ponef{} and \Ptwo{} hold. We fix the immigrant mass and the pulse width as functions of the cutoff time: $\varepsilon_n:=\etan$ and $w_n:=\etan^2$.
\end{definition}

\begin{remark}\label{rem:family}
\emph{The cutoff time.} A finite exponential sum is bounded, $k_n\le k_n(0)=C_n$, whereas $k(t)=t^{-\alpha}$ exceeds $C_n$ exactly for $t<\etan$. So on $(0,\etan)$ the approximation cannot follow the singularity of $k$: there $k-k_n\ge t^{-\alpha}-C_n>0$, and $k_n$ is, in effect, $k$ cut off at the height $C_n$. Above $\etan$, \Ponef{} requires $k_n$ to carry a fixed fraction of the mass of $k$, $K_n(t)\ge\cflat t^{1-\alpha}$. Thus $\etan$ is the time scale below which $k_n$ no longer resembles $k$, and all the difficulty of the limit $n\to\infty$ sits at times of order $\etan$ and smaller.

\emph{Elementary consequences.} \Pone{} forces $C_n\to\infty$, since $C_n\ge k_n(t)\to t^{-\alpha}$ for every $t>0$. Hence, $\etan\to0$, $\varepsilon_n\to0$, $w_n\to0$. Also $K_n\le K$ and, by dominated convergence, $\int_0^R(k-k_n)^2\to0$ for every $R$. \Pone{} is used throughout, \Ponef{} in Theorem~\ref{thm:M1} and Corollary~\ref{cor:M1pulse} and \Ptwo{} only in Corollary~\ref{cor:M1pulse}. With the choice $\varepsilon_n=\etan$, $w_n=\etan^2$, $\varepsilon_nC_n=\etan^{1-\alpha}$, $\varepsilon_nC_n^2=\etan^{1-2\alpha}$ and $w_nC_n=\etan^{2-\alpha}$ all tend to $0$. The second limit uses $\alpha<\frac12$. These are the conditions \eqref{eq:coupling} of Section~\ref{sec:poisson}: the first two make the immigration input converge to $bK$ (Lemma~\ref{lem:shot}), and the third makes a pulse behave like a point immigrant (Theorem~\ref{thm:pp}).
\end{remark}

The spectral measure of $k$ is $\mathfrak m(\dd\lambda):=\lambda^{\alpha-1}\dd\lambda/\Gamma(\alpha)$ on $(0,\infty)$. Indeed $\int_0^\infty e^{-\lambda t}\mathfrak m(\dd\lambda)=t^{-\alpha}$. Set $\varpi_\alpha:=\Gamma(1+\alpha)^{1/\alpha}$. The next lemma shows that right-endpoint quadratures of $\mathfrak m$ on geometric grids whose ratio tends to $1$ form an admissible family.

\begin{lemma}[Family B]\label{lem:famB}
For $n\in\N$ let $\lambda_{0,n}>0$, $q_n>1$, $N_n\in\N$, put $y_0:=0$, $y_j:=\lambda_{0,n}q_n^{j-1}$ for $1\le j\le N_n+1$, $R_n:=y_{N_n+1}$, and
\[
k_n(t):=\sum_{j=1}^{N_n+1}\mathfrak m\big((y_{j-1},y_j]\big)e^{-y_jt}.
\]
So $m_n=N_n+1$, $c_{n,j}=\mathfrak m\big((y_{j-1},y_j]\big)$ and $\lambda_{n,j}=y_j$ in the notation of Definition~\ref{def:family}.
Assume $\lambda_{0,n}\to0$, $q_n\to1$ and $R_n\to\infty$ (for instance $\lambda_{0,n}=1/n$, $q_n=1+1/n$, $N_n=n^2$). Then:
\begin{enumerate}[label=(\alph*)]
\item\label{lem:famB_a} $C_n=R_n^\alpha/\Gamma(1+\alpha)$, $\etan=\varpi_\alpha/R_n\le1/R_n$, and $a_n\etan\le\varpi_\alpha\le1$, so \Ptwo{} holds with $a_*\le1$.
\item\label{lem:famB_b} \Pone{} holds.
\item\label{lem:famB_c} $k_n(t)\ge e^{-1}q_n^{-\alpha}t^{-\alpha}$ for $t\in[\etan,1/\lambda_{0,n}]$, so \Ponef{} holds with $\cflat=e^{-1}2^{-\alpha}$ and any $n_\flat$ such that $q_n\le2$ and $\lambda_{0,n}\le1/T$ for $n\ge n_\flat$.
\end{enumerate}
\end{lemma}

\begin{proof}
(a)\phantomsection\label{lem:famB_proof_a} The cells $(y_{j-1},y_j]$, $1\le j\le N_n+1$, partition $(0,R_n]$, so $C_n=k_n(0)=\sum_{j=1}^{N_n+1}\mathfrak m((y_{j-1},y_j])=\mathfrak m((0,R_n])$. The mass of an initial interval under the spectral measure is
\begin{equation}\label{eq:famB-mass}
\mathfrak m((0,y])=\frac1{\Gamma(\alpha)}\int_0^y\lambda^{\alpha-1}\dd\lambda=\frac{y^\alpha}{\alpha\Gamma(\alpha)}=\frac{y^\alpha}{\Gamma(1+\alpha)},\qquad y>0,
\end{equation}
so $C_n=R_n^\alpha/\Gamma(1+\alpha)$ and $\etan=C_n^{-1/\alpha}=\varpi_\alpha/R_n$.Moreover
\begin{equation}\label{eq:famB-gamma}
\Gamma(1+\alpha)\le1\qquad\text{for }\alpha\in(0,1),
\end{equation}
since $\Gamma$ is log-convex on $(0,\infty)$ with $\Gamma(1)=\Gamma(2)=1$, so $\log\Gamma\le0$ on $[1,2]$. Hence $\varpi_\alpha=\Gamma(1+\alpha)^{1/\alpha}\le1$ and $\etan\le1/R_n$. The rates are distinct and at most $R_n$, so $a_n\le R_n$ and $a_n\etan\le\varpi_\alpha\le1$.

(b)\phantomsection\label{lem:famB_proof_b} \emph{$k_n\le k$.} For $\lambda\in(y_{j-1},y_j]$, $e^{-y_jt}\le e^{-\lambda t}$. Summing over the cells, $k_n(t)\le\int_{(0,R_n]}e^{-\lambda t}\mathfrak m(\dd\lambda)\le k(t)$.

\emph{Convergence.} Fix $t>0$ and $R'>0$, and let $n$ be so large that $R_n>2R'$ and $q_n\le2$. Put $\mathrm{mesh}_n:=\max\{y_j-y_{j-1}:y_{j-1}<R'\}\le\max(\lambda_{0,n},(q_n-1)R')$ (for $j\ge2$, $y_j-y_{j-1}=y_{j-1}(q_n-1)$). Cells with $y_{j-1}<R'$ lie in $(0,2R']$, and on them $0\le e^{-\lambda t}-e^{-y_jt}\le t(y_j-\lambda)\le t\,\mathrm{mesh}_n$. Cells with $y_{j-1}\ge R'$ lie in $(R',\infty)$. Hence
\[
0\le k(t)-k_n(t)\le t\,\mathrm{mesh}_n\,\mathfrak m((0,2R'])+2\int_{(R',\infty)}e^{-\lambda t}\mathfrak m(\dd\lambda).
\]
Let $n\to\infty$ ($\mathrm{mesh}_n\to0$), then $R'\to\infty$.

(c)\phantomsection\label{lem:famB_proof_c} \emph{$t\in[1/R_n,1/\lambda_{0,n}]$.} Then $1/t\in[y_1,y_{N_n+1}]$. Let $j:=\max\{i\ge1:y_i\le1/t\}$. If $j\le N_n$, then $1/t<y_{j+1}=q_ny_j$. If $j=N_n+1$, then $y_j=R_n\ge1/t$. In both cases $y_j\ge1/(tq_n)$. For $i\le j$, $y_it\le1$, so by \eqref{eq:famB-mass} and \eqref{eq:famB-gamma}
\[
k_n(t)\ge\sum_{i\le j}\mathfrak m((y_{i-1},y_i])e^{-y_it}\ge e^{-1}\mathfrak m((0,y_j])=\frac{e^{-1}y_j^\alpha}{\Gamma(1+\alpha)}\ge e^{-1}(tq_n)^{-\alpha}.
\]
\emph{$t\in[\etan,1/R_n)$.} All rates satisfy $y_it\le1$, so $k_n(t)\ge e^{-1}C_n=e^{-1}\etan^{-\alpha}\ge e^{-1}t^{-\alpha}$.

\emph{\Ponef{}.} For $n\ge n_\flat$, $[\etan,T]\subset[\etan,1/\lambda_{0,n}]$ and $q_n^{-\alpha}\ge2^{-\alpha}$. $k_n$ is nonincreasing, so $K_n(t)\ge tk_n(t)\ge e^{-1}2^{-\alpha}t^{1-\alpha}$.
\end{proof}

\subsection{The memory function of a finite exponential sum}

In the rest of this section, unless said otherwise, $\tilde k=k_n$ is one finite exponential sum. To lighten notation we write
\begin{gather*}
\mathrm k(t)=\sum_{j=1}^mc_je^{-\lambda_jt},\quad c_j>0,\ \lambda_1>\dots>\lambda_m\ge0,\\
C:=\mathrm k(0),\qquad a:=\frac{\sum_jc_j\lambda_j}C,\qquad \mathrm K(t):=\int_0^t\mathrm k(s)\dd s .
\end{gather*}
The next lemma rewrites the memory of $\mathrm k$ as a convolution with a nonnegative kernel $h$. It turns the Volterra equation into a one-dimensional equation with a path-dependent drift (Lemma~\ref{lem:drift}), and every comparison argument below rests on $h\ge0$.

\begin{lemma}[Kernel identity]\label{lem:kid}
If $m\ge2$, there are $\zeta_i\in(\lambda_{i+1},\lambda_i)$ and $\gamma_i>0$, $1\le i\le m-1$, such that $h(t):=\sum_{i=1}^{m-1}\gamma_ie^{-\zeta_it}$ satisfies
\begin{equation}\label{eq:kid}
\mathrm k'(t)=-a\,\mathrm k(t)+(h*\mathrm k)(t)\qquad(t\ge0),
\end{equation}
and
\begin{equation}\label{eq:rho0}
\rho_0:=a-\sum_{i=1}^{m-1}\frac{\gamma_i}{\zeta_i}=\frac C{\int_0^\infty\mathrm k}\ \ge0\qquad(\rho_0=0\text{ iff }\lambda_m=0).
\end{equation}
If $m=1$, \eqref{eq:kid} holds with $h\equiv0$, and $\rho_0:=a$. In all cases $h\ge0$ is nonincreasing, $h\le h(0)<\infty$, $\int_0^\infty h=a-\rho_0\le a$, and
\begin{equation}\label{eq:kidhat}
\frac C{\hat{\mathrm k}(z)}=z+a-\hat h(z)=z+\rho_0+\int_0^\infty(1-e^{-zw})h(w)\dd w\qquad(z>0).
\end{equation}
\end{lemma}

\begin{proof}
 In Laplace variables \eqref{eq:kid} becomes $z-C/\hat{\mathrm k}(z)=-a+\hat h(z)$. The zeros of the rational function $\hat{\mathrm k}$ interlace with its poles, so $C/\hat{\mathrm k}$ has simple poles with negative residues, and partial fractions give $\hat h$ with positive coefficients. The case $m=1$ is $\mathrm k'=-\lambda_1\mathrm k$, $a=\lambda_1$.

\emph{Step 1 (zeros of $\hat{\mathrm k}$).}\phantomsection\label{lem:kid_proof_step_1} $\hat{\mathrm k}(z)=\sum_ic_i/(z+\lambda_i)=P(z)/Q(z)$ with $Q(z)=\prod_i(z+\lambda_i)$ and $P$ a polynomial of degree $m-1$ with leading coefficient $C$. On each interval $(-\lambda_j,-\lambda_{j+1})$, $\hat{\mathrm k}$ is continuous and strictly decreasing ($\hat{\mathrm k}'=-\sum_ic_i(z+\lambda_i)^{-2}<0$), with limits $+\infty$ and $-\infty$ at the ends. So it has exactly one zero $-\zeta_j$ there. These $m-1$ distinct zeros are all the zeros of $P$, and none is a zero of $Q$.

\emph{Step 2 (partial fractions).}\phantomsection\label{lem:kid_proof_step_2} $C/\hat{\mathrm k}=CQ/P=\prod_i(z+\lambda_i)/\prod_j(z+\zeta_j)$ has degree $1$ at infinity and simple poles at $-\zeta_j$ with residues $C/\hat{\mathrm k}'(-\zeta_j)<0$. Write $-\gamma_j$ for them. As $z\to\infty$, $\hat{\mathrm k}(z)=Cz^{-1}-aCz^{-2}+O(z^{-3})$, so $C/\hat{\mathrm k}(z)=z+a+O(z^{-1})$. Hence
\[
\frac C{\hat{\mathrm k}(z)}=z+a-\sum_j\frac{\gamma_j}{z+\zeta_j},\qquad\text{i.e.}\qquad z-\frac C{\hat{\mathrm k}(z)}=-a+\hat h(z).
\]
\emph{Step 3 (back to time).}\phantomsection\label{lem:kid_proof_step_3} Multiplying by $\hat{\mathrm k}(z)$, $z\hat{\mathrm k}(z)-C=-a\hat{\mathrm k}(z)+\hat h(z)\hat{\mathrm k}(z)$ for real $z>0$. The left side is the Laplace transform of $\mathrm k'$ (as $\mathrm k(0)=C$), the right side that of $-a\mathrm k+h*\mathrm k$. Both functions are continuous and of exponential order, so they agree. This is \eqref{eq:kid}.

\emph{Step 4 (\eqref{eq:rho0}).}\phantomsection\label{lem:kid_proof_step_4} If $\lambda_m>0$, evaluate the identity of Step~2 at $z=0$: $C/\hat{\mathrm k}(0)=a-\sum_j\gamma_j/\zeta_j$ and $\hat{\mathrm k}(0)=\int_0^\infty\mathrm k$. If $\lambda_m=0$, $\hat{\mathrm k}(z)\to\infty$ as $z\downarrow0$, so $a-\sum_j\gamma_j/\zeta_j=\lim_{z\downarrow0}C/\hat{\mathrm k}(z)=0$. The remaining claims follow from $\gamma_j,\zeta_j>0$ and $\int_0^\infty h=\sum_j\gamma_j/\zeta_j=a-\rho_0$: the first equality in \eqref{eq:kidhat} is Step~2, and the second is $a-\hat h(z)=\rho_0+\int_0^\infty(1-e^{-zw})h(w)\dd w$. For $m=1$, $C/\hat{\mathrm k}(z)=z+\lambda_1=z+a$.
\end{proof}

\noindent\emph{Sanity check.} For $m=2$, $c_1=c_2=1$, $\lambda_1=4$, $\lambda_2=1$: $\hat{\mathrm k}(z)=\frac{2z+5}{(z+4)(z+1)}$, $\zeta_1=\frac52$, $a=\frac52$, $\frac C{\hat{\mathrm k}}=\frac{2(z+4)(z+1)}{2z+5}=z+\frac52-\frac{9/4}{z+5/2}$, so $\gamma_1=\frac94$ and $\rho_0=\frac52-\frac9{10}=\frac85=C/\int_0^\infty\mathrm k$.

\begin{remark}[Relation to the resolvent of the first kind]\label{rem:kid}
Lemma~\ref{lem:kid} is a time-domain form of a classical fact. Let $L$ be the resolvent of the first kind of $\mathrm k$, i.e.\ $\mathrm k*L=1$, or $z\hat{\mathrm k}(z)\hat L(z)=1$. By \eqref{eq:kidhat},
\[
L(\dd t)=C^{-1}\big(\delta_0(\dd t)+\ell(t)\dd t\big),\qquad \ell(t):=\rho_0+\int_t^\infty h(w)\dd w,
\]
and conversely $h=-\ell'$. So the existence of $h\ge0$ with \eqref{eq:kid} is equivalent to $L$ being an atom at $0$ plus a nonincreasing density. For completely monotone kernels this structure of the resolvent of the first kind is known \cite[Thm.~5.5.4]{GLS}. 
Equivalently, \eqref{eq:kidhat} says that $C/\hat{\mathrm k}$ is a complete Bernstein function, $C/\hat{\mathrm k}(z)=\rho_0+z+\int_0^\infty(1-e^{-zt})h(t)\dd t$, with drift $1$, constant term (``killing term'' in the terminology of \cite{SSV10}) $\rho_0=C/\int_0^\infty\mathrm k$ and completely monotone L\'evy density $h$, in accordance with the duality between Stieltjes and complete Bernstein functions \cite[Chs.~6--7]{SSV10}. What the lemma adds is the explicit form for finite exponential sums with $h\ge0$, which is what the comparison arguments below use: through Lemma~\ref{lem:drift}, a solution becomes a one-dimensional semimartingale whose drift depends on its past monotonically.
\end{remark}

The cost estimate of Theorem~\ref{thm:M1} needs the memory function at positive lags, and the integral of a related function near $0$, uniformly along the family. The next lemma bounds both by the kernel's own integral $\mathrm K$. It is the Laplace form of \eqref{eq:kid}.

\begin{lemma}[Bernstein form and two bounds]\label{lem:bern}
Put $\bar H(t):=\int_t^\infty h$ and $\Theta(t):=(\rho_0+\bar H(t))/C$ for $t\ge0$. Then $\Theta$ is continuous, nonnegative and nonincreasing, and:
\begin{enumerate}[label=(\alph*)]
\item\label{lem:bern_a} $\int_0^\infty e^{-zt}\Theta(t)\dd t=\dfrac1{z\hat{\mathrm k}(z)}-\dfrac1C$ for $z>0$;
\item\label{lem:bern_b} $\int_0^\ell\Theta\le e^2\ell/\mathrm K(\ell)$ for $\ell>0$;
\item\label{lem:bern_c} $h(t)/C\le2e^2/\big(t\,\mathrm K(t/2)\big)$ for $t>0$.
\end{enumerate}
\end{lemma}

\begin{proof}
\emph{(a).}\phantomsection\label{lem:bern_proof_a} Start from \eqref{eq:kidhat}. Write $1-e^{-zw}=z\int_0^we^{-zt}\dd t$; Tonelli's theorem gives $\int_0^\infty(1-e^{-zw})h(w)\dd w=z\int_0^\infty e^{-zt}\bar H(t)\dd t$. Divide by $Cz$ and use $\rho_0/(Cz)=\int_0^\infty e^{-zt}(\rho_0/C)\dd t$. Monotonicity and continuity of $\Theta$ follow from $h\ge0$ continuous, $\rho_0\ge0$.

\emph{(b).}\phantomsection\label{lem:bern_proof_b} $e^{-t/\ell}\ge e^{-1}$ on $[0,\ell]$, so by (a) at $z=1/\ell$, $\int_0^\ell\Theta\le e\int_0^\infty e^{-t/\ell}\Theta(t)\dd t\le e\ell/\hat{\mathrm k}(1/\ell)$. And $\hat{\mathrm k}(1/\ell)\ge\int_0^\ell e^{-t/\ell}\mathrm k(t)\dd t\ge e^{-1}\mathrm K(\ell)$.

\emph{(c).}\phantomsection\label{lem:bern_proof_c} $h$ is nonincreasing, so $h(t)\le\frac2t\int_{t/2}^th=\frac{2C}t\big(\Theta(t/2)-\Theta(t)\big)\le\frac{2C}t\Theta(t/2)$. $\Theta$ is nonincreasing, so by (b) $\Theta(t/2)\le\frac2t\int_0^{t/2}\Theta\le\frac2t\cdot\frac{e^2t/2}{\mathrm K(t/2)}$.
\end{proof}

\noindent\emph{Interpretation.} (a) says that $C/\hat{\mathrm k}$ is a Bernstein function with drift $1$, killing rate $\rho_0$ and L\'evy density $h$. For $\mathrm k=k_n$, $n\ge n_\flat$ and $2\etan\le t\le2T$, (c) and \Ponef{} give $h_n(t)/C_n\le2^{2-\alpha}e^2/(\cflat t^{2-\alpha})$, uniformly in $n$; this is the order $t^{\alpha-2}$ of the L\'evy density of a $(1-\alpha)$-stable subordinator.

\subsection{Equations with kernel $\mathrm k$}

All processes below live on a filtered space with an $(\cF_t)$-Brownian motion $B$. We consider three kinds of inputs:
\begin{itemize}
\item \emph{density inputs} $\mathrm k*\vartheta$ with $\vartheta\ge0$ deterministic, measurable and locally bounded; the equation is
\begin{equation}\label{eq:Kn}
X_t=(\mathrm k*\vartheta)(t)+\int_0^t\mathrm k(t-u)\sqrt{X_u^+}\dd B_u ;
\end{equation}
\item \emph{pulses}: for $\varepsilon,w>0$ and $s\ge0$, the density input with $\vartheta=\varepsilon w^{-1}\one_{[s,s+w]}$; its solution is the \emph{pulse immigrant} $\xt^s$ of mass $\varepsilon$, width $w$, born at $s$;
\item \emph{point immigrants}: for $\varepsilon>0$ and $s\ge0$, the process $x^s$ which is $0$ on $[0,s)$ and solves
\begin{equation}\label{eq:seed}
x^s_t=\varepsilon\,\mathrm k(t-s)+\int_s^t\mathrm k(t-u)\sqrt{(x^s_u)^+}\dd B_u ,\qquad t\ge s .
\end{equation}
\end{itemize}
After the shift $t\mapsto s+t$, with the $(\cF_{s+t})$-Brownian motion $B_{s+\cdot}-B_s$, \eqref{eq:seed} is an equation on $[0,\infty)$ with the continuous input $\varepsilon\mathrm k$; statements proved for continuous inputs on $[0,\infty)$ apply to it.

The next lemma supplies integrability for every solution with a bounded kernel. It is used in all martingale arguments of this section.

\begin{lemma}[A priori moments]\label{lem:apriori}
Let $R>0$, let $g$ be an $\cF_0$-measurable random element of $C([0,\infty))$ such that $\sup_{t\le R}|g(t)|\le\Gamma_R$ a.s.\ for a deterministic constant $\Gamma_R$, and let $X$ be continuous and adapted with $X_t=g(t)+\int_0^t\mathrm k(t-u)\sqrt{X_u^+}\dd B_u$ a.s.\ for every $t$. Then $\E\sup_{t\le R}|X_t|^q<\infty$ for all $q>0$ (the proof uses $g$ only on $[0,R]$). If $g$ is deterministic, then $\E X_t=g(t)$ and $\E X_t^2=g(t)^2+\int_0^t\mathrm k(t-r)^2\E X^+_r\dd r$.
\end{lemma}

\begin{proof}

\emph{Step 1 (pathwise bound).}\phantomsection\label{lem:apriori_proof_step_1} Put $N_t:=\int_0^t\sqrt{X^+_u}\dd B_u$. For fixed $t$, It\^o's product rule \cite{RY} for $u\mapsto\mathrm k(t-u)N_u$ gives $\int_0^t\mathrm k(t-u)\dd N_u=C N_t+\int_0^t\mathrm k'(t-u)N_u\dd u$ a.s. Both sides are continuous in $t$, so this holds for all $t$ a.s. Since $\int_0^t|\mathrm k'|=C-\mathrm k(t)\le C$,
\begin{equation}\label{eq:pathbound}
|X_t|\le\Gamma_R+2C\sup_{u\le t}|N_u|\qquad\text{for all }t\le R,\ \text{a.s.}
\end{equation}
\emph{Step 2 (localisation).}\phantomsection\label{lem:apriori_proof_step_2} Fix $p\ge1$ and $R$. Let $\tau_m:=\inf\{t:|X_t|\ge m\}$ and $\psi_m(t):=\E\sup_{u\le t\wedge\tau_m}|N_u|^{2p}$, which is finite by BDG since $\langle N\rangle_{t\wedge\tau_m}\le mt$. By BDG, H\"older's inequality and \eqref{eq:pathbound},
\[
\psi_m(t)\le\mathsf c_{2p}^{2p}\,t^{p-1}\,\E\int_0^{t\wedge\tau_m}|X_u|^p\dd u\le\mathsf c_{2p}^{2p}t^{p-1}2^{p-1}\int_0^t\Big(\Gamma_R^p+(2C)^p\E\sup_{v\le u\wedge\tau_m}|N_v|^p\Big)\dd u ,
\]
and $\E\sup_{v\le u\wedge\tau_m}|N_v|^p\le\psi_m(u)^{1/2}\le1+\psi_m(u)$. So $\psi_m(t)\le A+B\int_0^t\psi_m$ for $t\le R$ with $A,B$ independent of $m$, and Gr\"onwall's lemma gives $\psi_m(R)\le Ae^{BR}$. Since $\tau_m\uparrow\infty$, monotone convergence gives $\E\sup_{u\le R}|N_u|^{2p}<\infty$, and \eqref{eq:pathbound} gives the moment bound.

\emph{Step 3 (means).}\phantomsection\label{lem:apriori_proof_step_3} By Step~2, $\E\int_0^t\mathrm k(t-u)^2|X_u|\dd u<\infty$, so $s\mapsto\int_0^s\mathrm k(t-u)\sqrt{X^+_u}\dd B_u$, $s\le t$, is an $L^2$-martingale. Its value at $s=t$ has mean $0$ and second moment $\int_0^t\mathrm k(t-r)^2\E X^+_r\dd r$ (It\^o's isometry).
\end{proof}

\begin{lemma}[Drift form]\label{lem:drift}
\begin{enumerate}[label=(\alph*)]
\item\label{lem:drift_a} Let $X$ be a continuous adapted solution of \eqref{eq:Kn}. Then a.s., for all $t\ge0$,
\[
X_t=\int_0^t\Big(C\vartheta(u)-aX_u+(h*X)(u)\Big)\dd u+C\int_0^t\sqrt{X^+_u}\dd B_u .
\]
\item\label{lem:drift_b} Let $x$ be a continuous adapted solution of \eqref{eq:seed} on $[s,\infty)$. Then a.s., for all $t\ge s$,
\[
x_t=C\varepsilon+\int_s^t\Big(-ax_u+(h*_sx)(u)\Big)\dd u+C\int_s^t\sqrt{x^+_u}\dd B_u .
\]
\end{enumerate}
\end{lemma}

\begin{proof}

(a)\phantomsection\label{lem:drift_proof_a} Let $A_t:=\int_0^t\vartheta(s)\dd s+\int_0^t\sqrt{X^+(s)}\dd B_{s}$ and $U^j_t:=\int_0^te^{-\lambda_j(t-u)}\dd A_u$. It\^o's product rule for $e^{-\lambda_jt}\int_0^te^{\lambda_ju}\dd A_u$ gives $\dd U^j=\dd A-\lambda_jU^j\dd t$. Since $X=\sum_jc_jU^j$, $\dd X=C\dd A-\sum_jc_j\lambda_jU^j_t\dd t$, and $-\sum_jc_j\lambda_jU^j_t=\int_0^t\mathrm k'(t-u)\dd A_u$. By \eqref{eq:kid},
\begin{align*}
\int_0^t\mathrm k'(t-u)\dd A_u&=-a\int_0^t\mathrm k(t-u)\dd A_u+\int_0^t(h*\mathrm k)(t-u)\dd A_u\\
&=-aX_t+\int_0^th(t-v)X_v\dd v .
\end{align*}
The last equality exchanges $\int_0^t\int_u^t\,h(t-v)\mathrm k(v-u)\dd v\dd A_u$ via Fubini's theorem for the $\vartheta\dd u$ part and the stochastic Fubini theorem \cite{Ver} for the $\dd B$ part, whose integrand is $h(t-v)\mathrm k(v-u)\one_{\{u\le v\}}\sqrt{X_u^+}$ with a bounded deterministic factor. The identity holds a.s.\ for each $t$, and both sides are continuous in $t$.

(b)\phantomsection\label{lem:drift_proof_b} The same computation with $\dd A:=\varepsilon\delta_s+\sqrt{x^+}\dd B$ on $[s,\infty)$, $U^j_t=\varepsilon e^{-\lambda_j(t-s)}+\int_s^te^{-\lambda_j(t-u)}\sqrt{x_u^+}\dd B_u$, $U^j_s=\varepsilon$, $x_s=C\varepsilon$.
\end{proof}

The next lemma is the comparison principle behind uniqueness, monotonicity in the input, and the domination of pulses by point immigrants (Theorem~\ref{thm:pp}).

\begin{lemma}[Comparison]\label{lem:cmp}
Let $t_0\in[0,T)$, $\Lambda\in\cF_{t_0}$, $\bar a\ge0$, $\bar C>0$, and $\mathfrak h:[0,\infty)\to[0,\infty)$ bounded and measurable. For $i=1,2$ let $Y^i$ be continuous adapted processes on $[t_0,T]$ with $\sup_{t_0\le t\le T}\E|Y^i_t|<\infty$ and
\[
Y^i_t=Y^i_{t_0}+\int_{t_0}^t\Big(g^i_u-\bar aY^i_u+\int_{t_0}^u\mathfrak h(u-w)Y^i_w\dd w\Big)\dd u+\bar C\int_{t_0}^t\sqrt{(Y^i_u)^+}\dd B_u ,
\]
with progressive $g^i$, $\int_{t_0}^T|g^i_u|\dd u<\infty$ a.s. If, on $\Lambda$, $Y^1_{t_0}\le Y^2_{t_0}$ and $g^1_u\le g^2_u$ for all $u\in[t_0,T]$, then $Y^1\le Y^2$ on $[t_0,T]$ a.s.\ on $\Lambda$.
\end{lemma}

\begin{proof}
We will use Tanaka's formula for the positive part of the difference of the two solutions. 

\emph{Step 1 (the difference on $\Lambda$).}\phantomsection\label{lem:cmp_proof_step_1} Put $\Delta:=\one_\Lambda(Y^1-Y^2)$. Since $\Lambda\in\cF_{t_0}$, $\one_\Lambda$ can be moved inside the integrals:
\begin{multline*}
\Delta_t=\Delta_{t_0}+\int_{t_0}^t\one_\Lambda\Big(g^1_u-g^2_u-\bar a\Delta_u+\int_{t_0}^u\mathfrak h(u-w)\Delta_w\dd w\Big)\dd u\\
+\bar C\int_{t_0}^t\one_\Lambda\big(\sqrt{(Y^1_u)^+}-\sqrt{(Y^2_u)^+}\big)\dd B_u .
\end{multline*}
\emph{Step 2 (no local time).}\phantomsection\label{lem:cmp_proof_step_2} $(\sqrt{x^+}-\sqrt{y^+})^2\le|x-y|$ for real $x,y$, so $\dd\langle\Delta\rangle_u\le\bar C^2|\Delta_u|\dd u$, and $\int\one_{\{\Delta>0\}}\Delta^{-1}\dd\langle\Delta\rangle\le\bar C^2T$. By the local-time lemma \cite{RY}, $L^0(\Delta)\equiv0$.

\emph{Step 3 (Tanaka and signs).}\phantomsection\label{lem:cmp_proof_step_3} $\Delta^+_{t_0}=0$. By Tanaka's formula \cite{RY} and Step~2,
\[
\Delta^+_t=\int_{t_0}^t\one_{\{\Delta_u>0\}}\Big(g^1_u-g^2_u-\bar a\Delta_u+\int_{t_0}^u\mathfrak h(u-w)\Delta_w\dd w\Big)\dd u+N_t ,
\]
where $N$ is the stochastic integral of $\one_{\{\Delta>0\}}\bar C(\sqrt{(Y^1)^+}-\sqrt{(Y^2)^+})$, whose square is at most $\bar C^2(|Y^1|+|Y^2|)$, integrable on $[t_0,T]\times\Omega$. Hence, we have that $\E N_t=0$. On $\{\Delta_u>0\}\subset\Lambda$: $g^1_u-g^2_u\le0$, $-\bar a\Delta_u\le0$, and $\int \mathfrak h(u-w)\Delta_w\dd w\le\|\mathfrak h\|_\infty\int_{t_0}^u\Delta^+_w\dd w$. Set $\phi(t):=\E\Delta^+_t$, then  $\phi(t)\le\|\mathfrak h\|_\infty T\int_{t_0}^t\phi(s)\dd s$.

\emph{Step 4 (Gr\"onwall).}\phantomsection\label{lem:cmp_proof_step_4} $\phi$ is bounded on $[t_0,T]$ by hypothesis, so $\phi\equiv0$. Hence $\Delta_t\le0$ a.s.\ for each $t$, and for all $t$ by continuity.
\end{proof}

The next proposition gives existence, uniqueness, sign and the strong form of the solutions; it is used for every immigrant and every deterministic configuration below.

\begin{proposition}[Well-posedness]\label{prop:wp}
\begin{enumerate}[label=(\alph*)]
\item\label{prop:wp_a} Let $\vartheta\ge0$ be deterministic, measurable and locally bounded, and $g:=\mathrm k*\vartheta$. On every filtered space with a Brownian motion $B$, \eqref{eq:Kn} has a continuous adapted solution, and any two such solutions are indistinguishable. The solution is nonnegative, and $X=\Psi_\vartheta(B)$ a.s.\ for a Borel map $\Psi_\vartheta:C([0,\infty))\to C([0,\infty))$ that depends only on $(\mathrm k,\vartheta)$. For every $t$, $X_t$ is a.s.\ equal to a $\sigma(B_r:r\le t)$-measurable variable. Moreover $\E\sup_{t\le R}X_t^q<\infty$, $\E X_t=g(t)$ and $\E X_t^2=g(t)^2+\int_0^t\mathrm k(t-r)^2g(r)\dd r$.
\item\label{prop:wp_b} If $\vartheta\le\vartheta'$ are as in (a), the solutions on one $B$ satisfy $X\le X'$ a.s.
\item\label{prop:wp_c} Let $\varepsilon>0$ and $s\ge0$. \eqref{eq:seed} has a continuous adapted solution on $[s,\infty)$, unique up to indistinguishability, which is nonnegative and  $x^s_{s+\cdot}=\Psi^{\rm pt}_\varepsilon(B_{s+\cdot}-B_s)$ a.s.\ for a Borel map $\Psi^{\rm pt}_\varepsilon$ that does not depend on $s$. In particular $x^s$ on $[s,\infty)$ is independent of $\cF_s$. Moreover $\E\sup_{s\le t\le T}(x^s_t)^q<\infty$ and $\E x^s_t=\varepsilon\mathrm k(t-s)$.
\end{enumerate}
\end{proposition}

\begin{proof}
\emph{(a), existence.}\phantomsection\label{prop:wp_proof_a} The input $g$ is continuous. Consider the system
\[
\dd V^j_t=-\lambda_jV^j_t\dd t+\sqrt{\Big(g(t)+\sum_ic_iV^i_t\Big)^+}\dd B_t,\qquad V^j_0=0,\quad1\le j\le m,
\]
whose coefficients are continuous with linear growth. By standard weak existence results (see \cite{IW,SV}) it has a weak solution on some filtered space with a Brownian motion $W$. By It\^o's product rule, $V^j_t=\int_0^te^{-\lambda_j(t-u)}\sqrt{X_u^+}\dd W_u$ with $X:=g+\sum_jc_jV^j$, so $X=g+\mathrm k*(\sqrt{X^+}\dd W)$.

\emph{(a), uniqueness.} Let $X,X'$ be continuous adapted solutions on one $B$. By Lemma~\ref{lem:apriori} (deterministic input), they have all moments. By Lemma~\ref{lem:drift}(a), both have the drift form with $g^1=g^2=C\vartheta$. Lemma~\ref{lem:cmp} ($t_0=0$, $\Lambda=\Omega$, $\bar a=a$, $\bar C=C$, $\mathfrak h=h$) gives $X\le X'$ and $X'\le X$ on $[0,T]$, for every $T$.

\emph{(a), sign.} Let $X$ be a solution. $\dd\langle X\rangle=C^2X^+\dd t$ vanishes on $\{X<0\}$, so the local time of $-X$ at $0$ vanishes \cite{RY}. Tanaka's formula for $X^-=(-X)^+$ and Lemma~\ref{lem:drift}(a) give
\[
X^-_t=\int_0^t\one_{\{X_u<0\}}\big(-C\vartheta(u)+aX_u-(h*X)(u)\big)\dd u-C\int_0^t\one_{\{X_u<0\}}\sqrt{X_u^+}\dd B_u ;
\]
the stochastic integral vanishes because its integrand does. On $\{X_u<0\}$, $-C\vartheta\le0$, $aX_u\le0$, and $-(h*X)(u)\le(h*X^-)(u)\le h(0)\int_0^uX^-$. So $X^-_t\le h(0)T\int_0^tX^-$ for $t\le T$, pathwise, and Gr\"onwall's lemma yields $X^-\equiv0$.

\emph{(a), strong form and moments.} Two solutions $V,V'$ of the system on one Brownian motion give two solutions $X,X'$ of \eqref{eq:Kn}, so $X=X'$ and then $V^j=V'^j$ (each $V^j$ is determined by $X$ and $B$). So the system is pathwise unique and has weak solutions. By the Yamada--Watanabe theorem (Remark~\ref{rem:kurtz}) there is a Borel $F$ with $V=F(B)$ for every solution on every filtered space, and $F(B)$ is a solution on every filtered space with a Brownian motion $B$ (second half of the Yamada--Watanabe theorem, Remark~\ref{rem:kurtz}). This gives existence on the given space, and $\Psi_\vartheta:=g+\sum_jc_jF_j$. Applying this on the augmented filtration of $B$ gives the measurability claim. The moments and the means come from Lemma~\ref{lem:apriori}, with $X^+=X$ and $\E X_r=g(r)$.

\emph{(b).}\phantomsection\label{prop:wp_proof_b} By Lemma~\ref{lem:drift}(a), Lemma~\ref{lem:cmp} applies with $Y^1=X$, $Y^2=X'$, $g^1=C\vartheta\le g^2=C\vartheta'$, $Y^1_0=Y^2_0=0$, $\Lambda=\Omega$.

\emph{(c).}\phantomsection\label{prop:wp_proof_c} Existence: the lift system above with $g\equiv0$, started at time $s$ from $V^j_s=\varepsilon$, has a weak solution (see \cite{IW,SV}). $x:=\sum_jc_jV^j$ satisfies $V^j_t=\varepsilon e^{-\lambda_j(t-s)}+\int_s^te^{-\lambda_j(t-u)}\sqrt{x^+_u}\dd W_u$, hence \eqref{eq:seed}. Uniqueness and sign: as in (a), with Lemma~\ref{lem:drift}(b), Lemma~\ref{lem:cmp} with $t_0=s$ and equal values $C\varepsilon$ at $s$, Lemma~\ref{lem:apriori} after the shift. Strong form for $s=0$: as in (a), giving $\Psi^{\rm pt}_\varepsilon$. For general $s$: $W:=B_{s+\cdot}-B_s$ is an $(\cF_{s+u})_u$-Brownian motion. Set $Y:=0$ on $[0,s)$ and $Y_{s+u}:=\Psi^{\rm pt}_\varepsilon(W)_u$. By the time shift of stochastic integrals, $\int_s^{s+u}\mathrm k(s+u-r)\sqrt{Y^+_r}\dd B_r=\int_0^u\mathrm k(u-v)\sqrt{Y^+_{s+v}}\dd W_v$, so $Y$ solves \eqref{eq:seed}, and uniqueness gives $x^s=Y$. Independence of $\cF_s$ follows since $W$ is independent of $\cF_s$. The moments and $\E x^s_t=\varepsilon\mathrm k(t-s)$ are Lemma~\ref{lem:apriori} after the shift.
\end{proof}

The counting functional of the introduction integrates pulse immigrants over their birth time, so the pulses must form a jointly measurable family. The next lemma shows that they are shifts of one Borel functional.

\begin{lemma}[Pulses are shifts of one functional]\label{lem:pulseshift}
Fix $\varepsilon,w>0$ and write $\xt^s$ for the pulse immigrant of mass $\varepsilon$ and width $w$ born at $s$. There is a Borel map $\tilde\Psi:C([0,\infty))\to C([0,\infty))$ such that for every $s\ge0$, a.s., $\xt^s=0$ on $[0,s]$ and $\xt^s_{s+u}=\tilde\Psi(B_{s+\cdot}-B_s)_u$ for all $u\ge0$. Consequently $(s,\omega)\mapsto\tilde\Psi(B_{s+\cdot}-B_s)_{T-s}\one_{\{s<T\}}$ is jointly measurable and, for every $s$, a version of $\xt^s_T$ and $\xt^s_T$ is independent of $\cF_s$.
\end{lemma}

\begin{proof}
Let $\tilde\Psi:=\Psi_{\vartheta_0}$ (Proposition~\ref{prop:wp}(a)) for $\vartheta_0:=\varepsilon w^{-1}\one_{[0,w]}$. Fix $s$, let $W:=B_{s+\cdot}-B_s$ (an $(\cF_{s+u})_u$-Brownian motion), $Z:=\tilde\Psi(W)$, $Y:=0$ on $[0,s]$ and $Y_{s+u}:=Z_u$. $Y$ is continuous ($Z_0=0$) and adapted. For $t\le s$ the right side of \eqref{eq:Kn} with $\vartheta=\varepsilon w^{-1}\one_{[s,s+w]}$ at $Y$ is $0$. For $t=s+u$ the input is $(\mathrm k*\vartheta_0)(u)$, and the time shift of stochastic integrals gives $\int_0^{s+u}\mathrm k(s+u-r)\sqrt{Y_r^+}\dd B_r=\int_0^u\mathrm k(u-v)\sqrt{Z_v^+}\dd W_v$. So $Y$ solves the pulse equation and equals $\xt^s$ by Proposition~\ref{prop:wp}(a). For each $\omega$, $s\mapsto B_{s+\cdot}(\omega)-B_s(\omega)$ is continuous into $C([0,\infty))$, and for each $s$ measurable in $\omega$, so it is jointly measurable, and composing with $\tilde\Psi$ and the continuous evaluation $(z,u)\mapsto z_u$ gives the measurability claim.
\end{proof}

The Poisson-immigration solution of Section~\ref{sec:poisson} is built from solutions with rounded immigrant times and we need to control the error of the rounding at fixed $\mathrm k$.

\begin{lemma}[$L^1$-stability in the input density]\label{lem:stab}
Let $\vartheta,\vartheta'$ be as in Proposition~\ref{prop:wp}(a), and $X,X'$ the solutions on one $B$. For $R>0$ put $\mathsf d:=\int_0^R|\vartheta(s)-\vartheta'(s)|\dd s$. Then
\begin{gather*}
\E\sup_{t\le R}|X_t-X'_t|\le L(R)\,(\mathsf d+\mathsf d^{1/2}),\\
L(R):=Ce^{h(0)R^2}\big(1+(a+h(0)R)R+\mathsf c_1(RC)^{1/2}\big).
\end{gather*}
In particular, if $\vartheta=\vartheta'$ a.e.\ on $[0,R]$, then $X=X'$ on $[0,R]$ a.s.
\end{lemma}

\begin{proof}
Once again, the proof heavily relies on Tanaka's formula.

\emph{Step 1 (difference).}\phantomsection\label{lem:stab_proof_step_1} By Lemma~\ref{lem:drift}(a) and Proposition~\ref{prop:wp}(a) ($X,X'\ge0$), $\Delta:=X-X'$ satisfies
\[
\Delta_t=\int_0^t\big(C(\vartheta-\vartheta')(r)-a\Delta_r+(h*\Delta)(r)\big)\dd r+C\int_0^t\big(\sqrt{X_r}-\sqrt{X'_r}\big)\dd B_r .
\]
\emph{Step 2 ($\E|\Delta|$).}\phantomsection\label{lem:stab_proof_step_2} Since $(\sqrt x-\sqrt y)^2\le|x-y|$, $\dd\langle\Delta\rangle\le C^2|\Delta|\dd t$, so $L^0(\Delta)\equiv0$ by the local-time lemma \cite{RY}, and Tanaka's formula (with $\operatorname{sgn}(0):=-1$) gives $|\Delta_t|=\int_0^t\operatorname{sgn}(\Delta_r)\dd\Delta_r$. The stochastic part has mean $0$ (its integrand has square $\le C^2(X+X')$, integrable by Proposition~\ref{prop:wp}(a)). In the drift, $\operatorname{sgn}(\Delta)(-a\Delta)\le0$ and $\operatorname{sgn}(\Delta)(h*\Delta)\le h*|\Delta|$. With $f(t):=\E|\Delta_t|$ and $0\le h\le h(0)$,
\[
f(t)\le C\mathsf d+h(0)R\int_0^tf(r)\dd r\quad(t\le R),\qquad\text{hence}\qquad f(t)\le C\mathsf d\,e^{h(0)R^2}\ \ (t\le R).
\]
\emph{Step 3 (supremum).}\phantomsection\label{lem:stab_proof_step_3} From Step~1, with $N_t:=\int_0^t(\sqrt{X_r}-\sqrt{X'_r})\dd B_r$,
\[
\sup_{t\le R}|\Delta_t|\le C\mathsf d+(a+h(0)R)\int_0^R|\Delta_r|\dd r+C\sup_{t\le R}|N_t| .
\]
By BDG, Jensen's inequality and $(\sqrt x-\sqrt y)^2\le|x-y|$,
\[
\E\sup_{t\le R}|N_t|\le\mathsf c_1\Big(\int_0^Rf(s)\dd s\Big)^{1/2}\le\mathsf c_1\big(RC\mathsf d\,e^{h(0)R^2}\big)^{1/2}.
\]
Insert Step~2 and use $e^{x/2}\le e^x$.
\end{proof}

\section{\texorpdfstring{Poisson immigration and the reduction}{Poisson immigration and the reduction}}\label{sec:poisson}

\subsection{Setting}\label{subsec:poisetting}
From now on, $(k_n)$ is a sequence of finite exponential sums satisfying \Pone{} (Definition~\ref{def:family}). For each $n$ the objects of Sections~\ref{sec:markov} and \ref{sec:Q1} for $\mathrm k=k_n$ carry an index $n$: $C_n$, $a_n$, $h_n$ (and, from Section~\ref{sec:Q1} on, $\varphi^{(n)}_v:=\varphi^{k_n}_v$). Immigrant masses $\varepsilon_n>0$ and pulse widths $w_n>0$ are given, and $b>0$ is fixed. We assume
\begin{equation}\label{eq:coupling}
\varepsilon_nC_n^2\to0,\qquad w_nC_n\to0,\qquad\bar e:=\sup_n\varepsilon_nC_n<\infty ;
\end{equation}
by Remark~\ref{rem:family} the coupling $\varepsilon_n=\etan$, $w_n=\etan^2$ satisfies \eqref{eq:coupling}. Put $\iota_n:=w_n^{-1}\one_{[0,w_n]}$, $\bar\iota_n(v):=\min(v^+/w_n,1)=\int_{-\infty}^v\iota_n$, and $p_n:=k_n*\iota_n$ (extended by $0$ to $(-\infty,0]$); $0\le p_n\le C_n$.

\begin{definition}[Configurations, inputs and lone immigrants]\label{def:config}
\begin{enumerate}[label=(\alph*)]
\item\label{def:config_a} A configuration is a counting measure $\mu$ on $[0,\infty)$ with $\mu[0,t]<\infty$ for all $t$. $\cN$ denotes the set of configurations, with the $\sigma$-field generated by the maps $\mu\mapsto\mu(A)$, $A\subset[0,\infty)$ Borel.
\item\label{def:config_b} For $\mu\in\cN$ the immigration density and the input are
\[
\vartheta^\mu_n:=\varepsilon_n\sum_{s\in\mu}\iota_n(\cdot-s),\qquad g^\mu_n:=k_n*\vartheta^\mu_n=\varepsilon_n\sum_{s\in\mu}p_n(\cdot-s),
\]
with points counted with multiplicity.
\item\label{def:config_c} $F_n(B,\mu)$ denotes the solution of Proposition~\ref{prop:wp}(a) with kernel $k_n$ and density $\vartheta=\vartheta^\mu_n$, and $\Psi_{n,\mu}$ the corresponding Borel map, so that $F_n(B,\mu)=\Psi_{n,\mu}(B)$ a.s.
\item\label{def:config_d} The lone pulse immigrant born at $s\ge0$ is $\xt^{n,s}:=F_n(B,\delta_s)$: a single pulse of mass $\varepsilon_n$ and width $w_n$, with kernel $k_n$.
\end{enumerate}
\end{definition}

\noindent Since $\mu$ has finitely many points in every bounded interval and $\iota_n$ is bounded, $\vartheta^\mu_n\ge0$ is locally bounded, so Proposition~\ref{prop:wp}(a) applies.

Let $\Pi_n$ be a Poisson process on $[0,\infty)$ with intensity $(b/\varepsilon_n)\dd s$, independent of $B$, and $(\cF_t)$ be the augmentation of $\sigma(\Pi_n)\vee\sigma(B_r:r\le t)$. $B$ is an $(\cF_t)$-Brownian motion because $\Pi_n$ is independent of $B$.

\subsection{Construction}

Solutions with the random input $g^{\Pi_n}_n$ need the solution map to depend measurably on the configuration. The next lemma constructs it from countably many deterministic configurations.

\begin{lemma}[The Poisson-immigration solution]\label{lem:meas}
Fix $n$.
\begin{enumerate}[label=(\alph*)]
\item\label{lem:meas_a} There is a Borel map $\Phi_n:\cN\times C([0,\infty))\to C([0,\infty))$ such that, for every configuration $\mu$ and every Brownian motion $B$ on every filtered space, $\Phi_n(\mu,B)=F_n(B,\mu)$ a.s.
\item\label{lem:meas_b} Let $\Lambda$ be an $\cN$-valued random variable independent of $B$, and $(\cF^\Lambda_t)$ the augmentation of $\sigma(\Lambda)\vee\sigma(B_r:r\le t)$ (it satisfies the usual conditions: conditionally on $\Lambda$, $B$ is a Brownian motion, and the augmented Brownian filtration is right-continuous by Blumenthal's zero--one law). Then $B$ is an $(\cF^\Lambda_t)$-Brownian motion, and $V:=\Phi_n(\Lambda,B)$ is continuous, nonnegative and $(\cF^\Lambda_t)$-adapted, and $V_t=g^\Lambda_n(t)+\int_0^tk_n(t-r)\sqrt{V_r}\dd B_r$ a.s.\ for every $t$. For every measurable $f\ge0$ on $\cN\times C([0,\infty))^2$, $\E f(\Lambda,V,B)=\int\E f(\mu,\Phi_n(\mu,B),B)\,\PP_\Lambda(\dd\mu)$.
\item\label{lem:meas_c} If $\mu\le\mu'$ are configurations, then $\Phi_n(\mu,B)\le\Phi_n(\mu',B)$ a.s. For $\Lambda$ as in (b), $(s,\omega)\mapsto\Phi_n(\Lambda+\delta_s,B)$ is jointly measurable, and for every $s\ge0$, a.s., $\Phi_n(\Lambda,B)\le\Phi_n(\Lambda+\delta_s,B)$ and $\Phi_n(\delta_s,B)\le\Phi_n(\Lambda+\delta_s,B)$.
\end{enumerate}
\end{lemma}
\begin{proof}
We first round the immigrant times up to a dyadic grid. Restricted to a bounded window the rounded configurations take countably many values, so the solution maps compose to a Borel map. Lemma~\ref{lem:stab} shows that the rounded solutions converge to the true one fast enough for an almost sure limit. For the random configuration, the equation is verified through left Riemann sums, which are jointly measurable and do not involve the filtration.

\emph{Step 1 (rounded configurations).}\phantomsection\label{lem:meas_proof_step_1} For $k\ge1$ let $u_k(s):=2^{-k}\lceil2^ks\rceil\ge s$ and $\varrho_k(\mu):=\mu\circ u_k^{-1}$, a measurable map $\cN\to\cN$. For $R\in\N$ let $\pi_R(\mu):=\mu|_{[0,R+1]}$. Then $\pi_R\circ\varrho_k$ takes values in the countable set $\mathcal D_{k,R}$ of finite counting measures on $2^{-k}\N_0\cap[0,R+1]$, and
\[
\Phi^{k,R}(\mu,{\mathfrak w}):=\sum_{\nu\in\mathcal D_{k,R}}\one_{\{\pi_R\varrho_k(\mu)=\nu\}}\Psi_{n,\nu}({\mathfrak w})
\]
is a Borel map on $\cN\times C([0,\infty))$.

\emph{Step 2 (rounding error on $[0,R]$).}\phantomsection\label{lem:meas_proof_step_2} Fix $\mu,k,R$ and $\mu^{k,R}:=\pi_R\varrho_k(\mu)$. For $t\le R$, points $s>R$ of $\mu$ and points $u_k(s)>R$ contribute nothing to the densities at $t$, since $\iota_n(t-s)=0$ for $s>t$. Points $s\le R$ have $u_k(s)\le s+2^{-k}\le R+1$ and are kept by $\pi_R$. Single shifted pulses cost little in $L^1$: for $u,s\ge0$,
\begin{equation}\label{eq:meas-shift}
\begin{split}
\int_\R|\iota_n(t-u)-\iota_n(t-s)|\dd t&=\frac{\Leb\big([u,u+w_n]\,\triangle\,[s,s+w_n]\big)}{w_n}\\
&=\frac{2\min(|u-s|,w_n)}{w_n}\le\frac{2|u-s|}{w_n}.
\end{split}
\end{equation}
Summing \eqref{eq:meas-shift} over the points of $\mu$ in $[0,R]$, with $u=u_k(s)$ and $u_k(s)-s\le2^{-k}$,
\[
\int_0^R\big|\vartheta^\mu_n-\vartheta^{\mu^{k,R}}_n\big|\le\varepsilon_n\sum_{s\in\mu\cap[0,R]}\frac{2(u_k(s)-s)}{w_n}\le \mathsf d_k:=\frac{2\varepsilon_n\mu[0,R]}{w_n}2^{-k}.
\]

\emph{Step 3 (a.s.\ convergence for fixed $\mu$).}\phantomsection\label{lem:meas_proof_step_3} By Lemma~\ref{lem:stab} and Step~2, $\E\sup_{t\le R}|\Phi^{k,R}(\mu,B)_t-F_n(B,\mu)_t|\le L_n(R)(\mathsf d_k+\mathsf d_k^{1/2})$, which is summable in $k$. By Markov's inequality and the Borel--Cantelli lemma, $\Phi^{k,R}(\mu,B)\to F_n(B,\mu)$ uniformly on $[0,R]$, a.s., for every $\mu$ and $R$.

\emph{Step 4 ((a)).}\phantomsection\label{lem:meas_proof_step_4} Let $A$ be the set of $(\mu,{\mathfrak w})$ such that for every $R\in\N$ the restrictions of $\Phi^{k,R}(\mu,{\mathfrak w})$ to $[0,R]$ are Cauchy in $C([0,R])$ and the limits $\phi_R$ satisfy $\phi_{R'}|_{[0,R]}=\phi_R$ for $R<R'$. $A$ is Borel. On $A$ let $\Phi_n(\mu,{\mathfrak w})$ be the path whose restriction to $[0,R]$ is $\phi_R$ and outside of $A$ let $\Phi_n:=0$. By Step~3, $(\mu,B)\in A$ a.s.\ and $\Phi_n(\mu,B)=F_n(B,\mu)$ a.s.

\emph{Step 5 ((b): Brownian motion, sign, adaptedness, law).}\phantomsection\label{lem:meas_proof_step_5} Since $\Lambda$ is independent of $B$ and $B$ has independent increments, $B_{t+h}-B_t$ is independent of $\sigma(\Lambda)\vee\sigma(B_r:r\le t)$, hence of its augmentation $\cF^\Lambda_t$, so $B$ is an $(\cF^\Lambda_t)$-Brownian motion. By Fubini's theorem over the product law of $(\Lambda,B)$ and (a), $V\ge0$ a.s., and the identity for $\E f(\Lambda,V,B)$ holds. For $t\le R$ each $\Psi_{n,\nu}(B)_t$ is a.s.\ equal to a $\sigma(B_r:r\le t)$-measurable variable (Proposition~\ref{prop:wp}(a)), so $\Phi^{k,R}(\Lambda,B)_t$ is $\cF^\Lambda_t$-measurable, and so is its limit $V_t$ (by Fubini's theorem and Step~4, $(\Lambda,B)\in A$ a.s., so $\Phi^{k,R}(\Lambda,B)_t\to V_t$ a.s.).

\emph{Step 6 ((b): the equation).}\phantomsection\label{lem:meas_proof_step_6} We use the following fact on left Riemann sums \cite{RY}: if $W$ is an $(\mathcal G_r)$-Brownian motion and $H$ is continuous and $(\mathcal G_r)$-adapted on $[0,t]$, then $\sum_{i<k}H_{t_i}(W_{t_{i+1}}-W_{t_i})\to\int_0^tH_r\dd W_r$ in probability as $k\to\infty$, for $t_i:=it/k$. Fix $t$ and put
\[
S_k(\mu,{\mathfrak w}):=\sum_{i<k}k_n(t-t_i)\sqrt{\Phi_n(\mu,{\mathfrak w})_{t_i}^+}\,(\mathfrak w_{t_{i+1}}-\mathfrak w_{t_i}),
\]
a Borel function. 

\emph{Fixed $\mu$:} by (a), $\Phi_n(\mu,B)=F_n(B,\mu)$ a.s., which is continuous and adapted to the augmented filtration of $B$. The above fact, with $H_r=k_n(t-r)\sqrt{F_n(B,\mu)_r}$, and the equation of $F_n(B,\mu)$ give $p_k(\mu):=\PP(|S_k(\mu,B)-(\Phi_n(\mu,B)_t-g^\mu_n(t))|>\delta)\to0$ for every $\delta>0$.

\emph{Random $\Lambda$:} by Fubini's theorem and dominated convergence ($0\le p_k\le1$), $\PP(|S_k(\Lambda,B)-(V_t-g^\Lambda_n(t))|>\delta)=\int p_k\dd\PP_\Lambda\to0$. On the other hand, $V$ is continuous and $(\cF^\Lambda_t)$-adapted (Step~5) and $B$ is an $(\cF^\Lambda_t)$-Brownian motion, so the fact above with $H_r=k_n(t-r)\sqrt{V^+_r}$ (which equals $k_n(t-r)\sqrt{V_r}$, as $V\ge0$ a.s.\ by Step~5) gives $S_k(\Lambda,B)\to\int_0^tk_n(t-r)\sqrt{V_r}\dd B_r$ in probability. Limits in probability are a.s.\ unique, which gives the equation.

\emph{Step 7 ((c)).}\phantomsection\label{lem:meas_proof_step_7} For $\mu\le\mu'$, $\vartheta^\mu_n\le\vartheta^{\mu'}_n$, and Proposition~\ref{prop:wp}(b) with (a) gives the first claim. $(s,\mu)\mapsto\mu+\delta_s$ is measurable, which gives joint measurability. For fixed $s$, $\Lambda\le\Lambda+\delta_s$ and $\delta_s\le\Lambda+\delta_s$. Now Fubini's theorem over $(\Lambda,B)$ and the first claim yield the inequalities.
\end{proof}

\begin{remark}[Versions]\label{rem:versions}
From now on we set $V^n:=\Phi_n(\Pi_n,B)$. For each $s$, $\Phi_n(\delta_s,B)$ and the version of $\xt^{n,s}$ given by Lemma~\ref{lem:pulseshift} are both versions of $F_n(B,\delta_s)$, and both are jointly measurable in $(s,\omega)$. Due to Fubini's theorem they agree for a.e.\ $s$, a.s. So integrals over $s$ of functionals of $\xt^{n,s}_T$ do not depend on the version, up to a null set.
\end{remark}

\subsection{\texorpdfstring{The counting functionals}{The counting functionals}}\label{sec:criterion}

We keep the Setting of Section~\ref{subsec:poisetting}. For $\varsigma>0$ and a level $\y>0$ put
\begin{gather*}
G_n:=\frac1{\varepsilon_n}\int_0^T(\xt^{n,s}_T)^2\dd s,\qquad G^\varsigma_n:=\frac1{\varepsilon_n}\int_0^T\big((\xt^{n,s}_T-\varsigma)^+\big)^2\dd s,\\
H_n:=\frac{\y^2}{\varepsilon_n}\Leb\{s\in I:\xt^{n,s}_T>\y\},
\end{gather*}
with the jointly measurable version of Lemma~\ref{lem:pulseshift} (Remark~\ref{rem:versions}). These are functionals of $B$ alone and do not depend on $b$. Since $\y^2\one_{\{x>\y\}}\le x^2$ and $I\subset[0,T]$,
\begin{equation}\label{eq:HG}
0\le H_n\le G_n,\qquad0\le G^\varsigma_n\le G_n .
\end{equation}
For the Poisson-immigration solution put $p^\varsigma_n:=\PP(V^n_T\le\varsigma\,|\,B)$ and let $\Var(V^n_T|B)$ be the conditional variance. Concretely, with $f_{\mathfrak w}(\mu):=\Phi_n(\mu,{\mathfrak w})_T$, independence of $\Pi_n$ and $B$ gives the regular versions $p^\varsigma_n=\PP_{\Pi_n}(f_B(\Pi_n)\le\varsigma)$ and $\Var(V^n_T|B)=\Var_{\PP_{\Pi_n}}(f_B(\Pi_n))$ (where finite).

\subsection{A conditional lower bound}

For a Poisson process $\eta$ with intensity $\lambda$ and $F=f(\eta)$, the difference operator (or add-one cost) at $x$ is $D_xF:=f(\eta+\delta_x)-f(\eta)$, the change of $F$ when a point is added at $x$, and for a function $g$ the first-order Wiener--It\^o integral (compensated Poisson integral) is $I(g):=\int g(x)\,\eta(\dd x)-\int g(x)\,\lambda(\dd x)$ \cite{LP17}. The next lemma bounds the variance of $F$ from below by the integrated squared mean of its add-one cost. Corollary~\ref{cor:lb} applies it conditionally on $B$, where the add-one cost is the increase of $V^n_T$ caused by one additional immigrant.

\begin{lemma}[First-chaos lower bound]\label{lem:mecke}
Let $\eta$ be a Poisson process on a measurable space $(\mathbb X,\mathcal X)$ with $\sigma$-finite intensity measure $\lambda$, and $f$ a measurable function on the space of counting measures with $F:=f(\eta)\in L^2$. Assume $\E|f(\eta+\delta_x)|<\infty$ for $\lambda$-a.e.\ $x$, and put $\bar g(x):=\E f(\eta+\delta_x)-\E f(\eta)$. Then $\int\bar g^2\dd\lambda\le\Var F$.
\end{lemma}

\begin{proof}
We test $F$ against the first-order Wiener--It\^o integral $I(\bar g)$. By Mecke's formula their covariance is $\int\bar g^2\dd\lambda$, and by Campbell's formula the variance of $I(\bar g)$ is also $\int\bar g^2\dd\lambda$. The Cauchy--Schwarz inequality then yields the claim. A truncation makes all integrals finite.

\emph{Step 1 (truncation).}\phantomsection\label{lem:mecke_proof_step_1} Choose $A_k\uparrow\mathbb X$ with $\lambda(A_k)<\infty$ and put $g_k:=\bar g\one_{A_k\cap\{|\bar g|\le k\}}$ ($\bar g$ is measurable by Fubini's theorem and finite $\lambda$-a.e.). Then $g_k$ is bounded, vanishes off $A_k$, $g_k\bar g=g_k^2$ and $g_k^2\uparrow\bar g^2$ $\lambda$-a.e.

\emph{Step 2 (covariance).}\phantomsection\label{lem:mecke_proof_step_2} By Campbell's formula \cite{LP17}, $\int|g_k|\dd\eta\in L^2$, so $\E[|F|\int|g_k|\dd\eta]<\infty$. By Mecke's formula \cite{LP17} with $h=|g_k(x)||f(\eta)|$, $\int|g_k(x)|\E|f(\eta+\delta_x)|\lambda(\dd x)<\infty$, so Mecke's formula applies to $h=g_k(x)f(\eta)$, and with $I(g_k):=\int g_k\dd\eta-\int g_k\dd\lambda$,
\[
\operatorname{Cov}\big(F,I(g_k)\big)=\int g_k(x)\big(\E f(\eta+\delta_x)-\E F\big)\lambda(\dd x)=\int g_k^2\dd\lambda .
\]
\emph{Step 3 (Cauchy--Schwarz).}\phantomsection\label{lem:mecke_proof_step_3} By Campbell's formula $\E I(g_k)^2=\int g_k^2\dd\lambda$, so $(\int g_k^2\dd\lambda)^2\le\Var F\int g_k^2\dd\lambda$ and $\int g_k^2\dd\lambda\le\Var F$. Monotone convergence finishes the statement.
\end{proof}

\begin{remark}
Lemma~\ref{lem:mecke} is the first term of the chaos expansion of Poisson functionals \cite{LP11}. It is a lower bound on the variance. The Poisson--Poincar\'e inequality is the corresponding upper bound $\Var F\le\E\int(f(\eta+\delta_x)-f(\eta))^2\lambda(\dd x)$, which would be useless here.
\end{remark}

The add-one cost of an immigrant is bounded below by the lone immigrant on the event where the base solution is small and needs only monotonicity in the input. 

\begin{lemma}[Comparison below a threshold]\label{lem:cmpthr}
Let $\Lambda$ be as in Lemma~\ref{lem:meas}(b), $s\ge0$, $t\ge0$ and $\varsigma\ge0$. Then a.s.
\[
\Phi_n(\Lambda+\delta_s,B)_t-\Phi_n(\Lambda,B)_t\ \ge\ \big(\Phi_n(\delta_s,B)_t-\varsigma\big)^+\,\one_{\{\Phi_n(\Lambda,B)_t\le\varsigma\}}\ \ge0 .
\]
\end{lemma}

\begin{proof}
By Lemma~\ref{lem:meas}(c), the left side is $\ge0$, and on $\{\Phi_n(\Lambda,B)_t\le\varsigma\}$ it is $\ge\Phi_n(\Lambda+\delta_s,B)_t-\varsigma\ge\Phi_n(\delta_s,B)_t-\varsigma$. The maximum of the two lower bounds is the claim.
\end{proof}

\begin{corollary}[Conditional lower bound]\label{cor:lb}
Assume \eqref{eq:coupling}. For every $n$ and $\varsigma>0$, a.s., $b\,(p^\varsigma_n)^2G^\varsigma_n\le\Var(V^n_T\,|\,B)$.
\end{corollary}

\begin{proof}
  We write $\mathfrak w$ for a generic element of $C([0,\infty))$, i.e.\ a deterministic path. Maps such as $\Phi_n(\mu,\mathfrak w)$ are Borel functions of a configuration and a path, and statements ``for $\PP_B$-a.e.\ $\mathfrak w$'' are statements about the possible values of $B$.
We apply Lemma~\ref{lem:mecke} for fixed $B={\mathfrak w}$ to $f_{\mathfrak w}(\Pi_n)$, and bound the mean add-one cost by Lemma~\ref{lem:cmpthr}.

\emph{Step 1 (integrability).}\phantomsection\label{cor:lb_proof_step_1} By Proposition~\ref{prop:H5} and Fubini's theorem over the product law of $(\Pi_n,B)$ (and over $s\in[0,T]$), for $\PP_B$-a.e.\ ${\mathfrak w}$: $f_{\mathfrak w}(\Pi_n)\in L^2$ and $\E|f_{\mathfrak w}(\Pi_n+\delta_s)|<\infty$ for a.e.\ $s\in[0,T]$. For $s\ge T$ and every $\mu$, $\vartheta^{\mu+\delta_s}_n=\vartheta^\mu_n$ on $[0,T)$, so Lemma~\ref{lem:stab} gives $\Phi_n(\mu+\delta_s,B)_T=\Phi_n(\mu,B)_T$ a.s. By Fubini's theorem, for a.e.\ ${\mathfrak w}$ and a.e.\ $s\ge T$, $f_{\mathfrak w}(\Pi_n+\delta_s)=f_{\mathfrak w}(\Pi_n)$ a.s.

\emph{Step 2 (the add-one cost).}\phantomsection\label{cor:lb_proof_step_2} By Lemma~\ref{lem:cmpthr} with $\Lambda=\Pi_n$, $t=T$, and Fubini's theorem, for a.e.\ ${\mathfrak w}$ and a.e.\ $s\in[0,T]$, a.s.\ in $\Pi_n$,
\[
f_{\mathfrak w}(\Pi_n+\delta_s)-f_{\mathfrak w}(\Pi_n)\ge\big(\Phi_n(\delta_s,{\mathfrak w})_T-\varsigma\big)^+\one_{\{f_{\mathfrak w}(\Pi_n)\le\varsigma\}} .
\]
Taking the expectation over $\Pi_n$: $\bar g_{\mathfrak w}(s)\ge(\Phi_n(\delta_s,{\mathfrak w})_T-\varsigma)^+p^\varsigma_n({\mathfrak w})\ge0$, and $\bar g_{\mathfrak w}(s)=0$ for a.e.\ $s\ge T$.

\emph{Step 3 (Lemma~\ref{lem:mecke}).}\phantomsection\label{cor:lb_proof_step_3} With $\lambda=(b/\varepsilon_n)\dd s$ on $[0,\infty)$, for a.e.\ ${\mathfrak w}$,
\[
\Var(V^n_T|B={\mathfrak w})\ge\frac b{\varepsilon_n}\int_0^T\bar g_{\mathfrak w}(s)^2\dd s\ge b\,p^\varsigma_n({\mathfrak w})^2\,\frac1{\varepsilon_n}\int_0^T\big((\Phi_n(\delta_s,{\mathfrak w})_T-\varsigma)^+\big)^2\dd s ,
\]
and the last integral is $G^\varsigma_n$ by Remark~\ref{rem:versions}.
\end{proof}

\subsection{Pathwise uniqueness forces $H_n\to0$}

The next proposition is the core of the reduction: under PU the Poisson-immigration solutions converge in probability, so their conditional variance vanishes, and Corollary~\ref{cor:lb} forces $G^\varsigma_n\to0$ on the event $\{X_T\le\varsigma/2\}$, which has probability close to $1$ when $b$ is small, by Markov's inequality. We do not need the atom for the following arguments.

\begin{proposition}[PU forces $G^\varsigma_n\to0$]\label{prop:red}
Let $(k_n)$ satisfy \Pone{} and let \eqref{eq:coupling} hold. If $\PU(b_0)$ holds for one $b_0>0$, then $G^\varsigma_n\to0$ in probability for every $\varsigma>0$.
\end{proposition}

\begin{proof}
\emph{Step 0 (all $b$).}\phantomsection\label{prop:red_proof_step_0} By Lemma~\ref{lem:scal}, $\PU(b_0)\Leftrightarrow\PU(\lambda^\alpha b_0)$ for every $\lambda>0$, so $\PU(b)$ holds for every $b>0$. Fix $b>0$ and $\varsigma>0$, and let $F^b$ be the Borel map of Remark~\ref{rem:kurtz} for \eqref{eq:rcir} with data $(b,1)$ (a solution exists by Lemma~\ref{lem:close}(b) with $\gamma_n=bK_n$, see the remark after that lemma). Put $X:=F^b(B)$ on our probability space.

\emph{Step 1 ($V^n\to X$ in probability).}\phantomsection\label{prop:red_proof_step_1} Let $d\le1$ be a complete metric for $C([0,\infty))$ and $\delta>0$. By Lusin's theorem there is a compact $A$ with $\PP(B\in A)>1-\delta$ on which $F^b$ is continuous, and by Dugundji's extension theorem \cite{Dug51} ($C([0,\infty))$ is a locally convex metrisable space) $F^b|_A$ has a continuous extension $\tilde F$. The function $(y,w)\mapsto d(y,\tilde F(w))$ is bounded and continuous, so Proposition~\ref{prop:H3}(b) gives $\E d(V^n,\tilde F(B))\to\E d(F^b(W),\tilde F(W))\le\PP(W\notin A)<\delta$. Hence $\limsup_n\E d(V^n,X)\le\limsup_n\E d(V^n,\tilde F(B))+\E d(\tilde F(B),X)\le2\delta$. So $V^n\to X$ in probability, in particular $V^n_T\to X_T$.

\emph{Step 2 ($L^2$ and the conditional variance).}\phantomsection\label{prop:red_proof_step_2} By Proposition~\ref{prop:H5} and Fatou's lemma along an a.s.\ convergent subsequence, $\E X_T^4\le\sup_n\E(V^n_T)^4<\infty$, and likewise
\begin{equation}\label{eq:meanX}
\E X_T\le\liminf_n\E V^n_T=\liminf_n b\,(K_n*\iota_n)(T)\le b\,K(T),
\end{equation}
since $\E V^n_T=\int g^\mu_n(T)\,\PP_{\Pi_n}(\dd\mu)=b(K_n*\iota_n)(T)$ (Lemma~\ref{lem:meas}(b), Proposition~\ref{prop:wp}(a), Lemma~\ref{lem:shot}). Hence, $((V^n_T-X_T)^2)_n$ is bounded in $L^2$, hence uniformly integrable, and $\E(V^n_T-X_T)^2\to0$ (Vitali's theorem). Since $X_T$ is $\sigma(B)$-measurable, $\Var(V^n_T|B)\le\E[(V^n_T-X_T)^2|B]$. With Corollary~\ref{cor:lb},
\begin{equation}\label{eq:pg}
b\,\E\big[(p^\varsigma_n)^2G^\varsigma_n\big]\le\E\Var(V^n_T|B)\le\E(V^n_T-X_T)^2\to0 .
\end{equation}
\emph{Step 3 ($p^\varsigma_n\to1$ on $\{X_T\le\varsigma/2\}$).}\phantomsection\label{prop:red_proof_step_3} $\{X_T\le\varsigma/2\}\in\sigma(B)$, so
\begin{equation}\label{eq:p1}
\E\big[(1-p^\varsigma_n)\one_{\{X_T\le\varsigma/2\}}\big]=\PP(\{V^n_T>\varsigma\}\cap \{X_T\le\varsigma/2\})\le\PP(|V^n_T-X_T|>\varsigma/2)\to0 .
\end{equation}
\emph{Step 4 (conclusion).}\phantomsection\label{prop:red_proof_step_4} Let $\delta>0$. On $\{G^\varsigma_n>\delta\}\cap\{X_T\le\varsigma/2\}$, either $p^\varsigma_n\ge\frac12$, and then $(p^\varsigma_n)^2G^\varsigma_n>\delta/4$, or $p^\varsigma_n<\frac12$, and then $1-p^\varsigma_n>\frac12$. By Markov's inequality, \eqref{eq:meanX}, \eqref{eq:pg} and \eqref{eq:p1},
\begin{gather*}
\PP(G^\varsigma_n>\delta)\le\PP(X_T>\varsigma/2)+\frac4\delta\E\big[(p^\varsigma_n)^2G^\varsigma_n\big]+2\E\big[(1-p^\varsigma_n)\one_{\{X_T\le\varsigma/2\}}\big],\\
\PP(X_T>\varsigma/2)\le\frac{2b\,K(T)}\varsigma .
\end{gather*}
So $\limsup_n\PP(G^\varsigma_n>\delta)\le2bK(T)/\varsigma$. $G^\varsigma_n$ does not depend on $b$, and $b>0$ is arbitrary. Letting $b\downarrow0$ gives $\limsup_n\PP(G^\varsigma_n>\delta)=0$.
\end{proof}

\begin{corollary}[PU forces $G_n\to0$ and $H_n\to0$]\label{cor:PUH}
Under the hypotheses of Proposition~\ref{prop:red}, $G_n\to0$ and $H_n\to0$ in probability, for every level $\y>0$.
\end{corollary}

\begin{proof}
By Proposition~\ref{prop:wp}(a), $\E\xt^{n,s}_T=\varepsilon_np_n(T-s)$, and $\int_0^Tp_n(T-s)\dd s=(K_n*\iota_n)(T)\le K(T)$ ($K_n\le K$ is nondecreasing and $\iota_n$ is a probability density). For $x\ge0$ we have $0\le x^2-((x-\varsigma)^+)^2\le2\varsigma x$ (for $x\le\varsigma$ the middle term is $x^2\le2\varsigma x$ since $x\le2\varsigma$; for $x>\varsigma$ it equals $2\varsigma x-\varsigma^2$). Applied with $x=\xt^{n,s}_T$ inside the definitions of $G_n$ and $G^\varsigma_n$, this gives
\begin{equation}\label{eq:gap}
\begin{split}
0\le\E\big[G_n-G^\varsigma_n\big]&=\frac1{\varepsilon_n}\int_0^T\E\Big[(\xt^{n,s}_T)^2-\big((\xt^{n,s}_T-\varsigma)^+\big)^2\Big]\dd s\\
&\le\frac{2\varsigma}{\varepsilon_n}\int_0^T\E\xt^{n,s}_T\dd s\le2\varsigma\,K(T)\qquad\text{for all }n .
\end{split}
\end{equation}
For $\delta>0$, $\{G_n>\delta\}\subset\{G^\varsigma_n>\delta/2\}\cup\{G_n-G^\varsigma_n>\delta/2\}$, so Markov's inequality and \eqref{eq:gap} give $\PP(G_n>\delta)\le\PP(G^\varsigma_n>\delta/2)+4\varsigma K(T)/\delta$. Let $n\to\infty$ (Proposition~\ref{prop:red}), then $\varsigma\downarrow0$. Finally $0\le H_n\le G_n$ by \eqref{eq:HG}.
\end{proof}

\subsection{A marked Paley--Zygmund criterion}\label{sec:PZ}

By Corollary~\ref{cor:PUH}, pathwise uniqueness would force $H_n\to0$ in probability, while by the first-moment bound \Qone{}, proved in Section~\ref{sec:Q1} (Proposition~\ref{prop:EH}), $\E H_n\ge\mu_*>0$. The plain Paley--Zygmund inequality would turn this into a contradiction if $\E H_n^2$ were bounded, but we can't control this term (heuristically it does not look bounded). The next lemma splits $H_n$ into a part controlled in $L^2$ by a pair integral over marked immigrants and a part controlled in $L^1$ by a one-immigrant quantity. It is used in Theorem~\ref{thm:markPZ}.

\begin{definition}[Marks]\label{def:mark}
Let $I\subset[0,\infty)$ be an interval. A mark is a family of events $(E_s)_{s\in I}$ such that $(s,\omega)\mapsto\one_{E_s}(\omega)$ is jointly measurable. If the events are attached to immigrants indexed by their birth times $s$, the immigrant born at $s$ is called marked (on $\omega$) if $\omega\in E_s$. 
\end{definition}

This is not a marking in the sense of marked point processes \cite{LP17}: $E_s$ is not an independent label but an event that, in our application, is determined by the Brownian increments after $s$.

\begin{lemma}[Marked Paley--Zygmund]\label{lem:markPZ}
Let $(x^s)_{s\in I}$ be nonnegative random variables, jointly measurable in $(s,\omega)$, let $\varepsilon,\y>0$, and let $(E_s)_{s\in I}$ be a mark (Definition~\ref{def:mark}). Set $H:=\y^2\varepsilon^{-1}\Leb\{s\in I:x^s>\y\}$, $H^\sharp:=\y^2\varepsilon^{-1}\Leb\{s\in I:x^s>\y,\ \omega\in E_s\}$, $H^\flat:=H-H^\sharp\ge0$, and
\begin{gather*}
\beta:=\frac1\varepsilon\int_I\PP(\{x^s>\y\}\cap E_s^c)\dd s,\\
\Phi^\sharp:=\frac1{\varepsilon^2}\int_I\!\!\int_I\PP\big(\{x^s>\y\}\cap E_s\cap \{x^{s'}>\y\}\cap E_{s'}\big)\dd s\dd s'.
\end{gather*}
\begin{enumerate}[label=(\alph*)]
\item\label{lem:markPZ_a} $\E H^\flat=\y^2\beta$ and $\E(H^\sharp)^2=\y^4\Phi^\sharp$.
\item\label{lem:markPZ_b} If $\E H\ge\mu>\y^2\beta$ and $\Phi^\sharp<\infty$, then $\PP\big(H\ge\frac12(\mu-\y^2\beta)\big)\ge(\mu-\y^2\beta)^2/(4\y^4\Phi^\sharp)$.
\end{enumerate}
\end{lemma}

\begin{proof}
Throughout, write $A_s:=\{x^s>\y\}\cap E_s$ (mass is alive above $\y$ and marked) and $A^\flat_s:=\{x^s>\y\}\cap E_s^c$ (mass is alive above $\y$ and not marked). By the joint measurability of $(s,\omega)\mapsto x^s(\omega)$ and $(s,\omega)\mapsto\one_{E_s}(\omega)$, the indicators $(s,\omega)\mapsto\one_{A_s}(\omega)$ and $(s,\omega)\mapsto\one_{A^\flat_s}(\omega)$ are jointly measurable, so the integrals below are random variables and Tonelli's theorem applies.

\emph{Step 1 (the three functionals as integrals).}\phantomsection\label{lem:markPZ_proof_step_1} Writing Lebesgue measures as integrals of indicators,
\[
H=\frac{\y^2}\varepsilon\int_I\one_{\{x^s>\y\}}\dd s,\qquad H^\sharp=\frac{\y^2}\varepsilon\int_I\one_{A_s}\dd s,\qquad H^\flat=\frac{\y^2}\varepsilon\int_I\one_{A^\flat_s}\dd s .
\]
For the last identity: $\{x^s>\y\}$ is the disjoint union of $A_s$ and $A^\flat_s$, so $\one_{\{x^s>\y\}}=\one_{A_s}+\one_{A^\flat_s}$, and integrating over $s\in I$ gives $H=H^\sharp+H^\flat$. In particular $0\le H^\sharp\le H$ and $H^\flat=H-H^\sharp\ge0$. All three are bounded by $\y^2|I|/\varepsilon$.

\emph{Step 2 (first moment of $H^\flat$; first half of (a)).}\phantomsection\label{lem:markPZ_proof_step_2} By Tonelli's theorem,
\[
\E H^\flat=\frac{\y^2}\varepsilon\int_I\E\one_{A^\flat_s}\dd s=\frac{\y^2}\varepsilon\int_I\PP\big(\{x^s>\y\}\cap E^c_s\big)\dd s=\y^2\beta .
\]

\emph{Step 3 (second moment of $H^\sharp$; second half of (a)).}\phantomsection\label{lem:markPZ_proof_step_3} The square of an integral is a double integral: for a nonnegative jointly measurable $f$, $\big(\int_If(s)\dd s\big)^2=\int_I\int_If(s)f(s')\dd s\dd s'$. With $f(s)=\one_{A_s}$,
\[
(H^\sharp)^2=\frac{\y^4}{\varepsilon^2}\int_I\int_I\one_{A_s}\one_{A_{s'}}\dd s\dd s'=\frac{\y^4}{\varepsilon^2}\int_I\int_I\one_{A_s\cap A_{s'}}\dd s\dd s' .
\]
By Tonelli's theorem, $\E(H^\sharp)^2=\frac{\y^4}{\varepsilon^2}\int_I\int_I\PP(A_s\cap A_{s'})\dd s\dd s'=\y^4\Phi^\sharp$. This proves (a).

\emph{Step 4 (the Paley--Zygmund inequality).}\phantomsection\label{lem:markPZ_proof_step_4} We use it in the following form: if $Z\ge0$ and $0<\E Z^2<\infty$, then
\begin{equation}\label{eq:PZ}
\PP\big(Z\ge\tfrac12\E Z\big)\ge\frac{(\E Z)^2}{4\,\E Z^2}.
\end{equation}
Indeed, split $\E Z$ according to whether $Z<\frac12\E Z$ or not, and apply the Cauchy--Schwarz inequality to the second part:
\[
\E Z=\E\big[Z\one_{\{Z<\frac12\E Z\}}\big]+\E\big[Z\one_{\{Z\ge\frac12\E Z\}}\big]\le\tfrac12\E Z+\big(\E Z^2\big)^{1/2}\PP\big(Z\ge\tfrac12\E Z\big)^{1/2}.
\]
Subtracting $\frac12\E Z$ and squaring gives \eqref{eq:PZ}.

\emph{Step 5 (proof of (b)).}\phantomsection\label{lem:markPZ_proof_step_5} Assume $\E H\ge\mu>\y^2\beta$ and $\Phi^\sharp<\infty$. 

\emph{The marked part has a positive mean:} by Step~1 and Step~2,
\[
\E H^\sharp=\E H-\E H^\flat\ge\mu-\y^2\beta>0 .
\]
\emph{Its second moment is finite and positive:} $\E(H^\sharp)^2=\y^4\Phi^\sharp<\infty$ by Step~3, and $\E(H^\sharp)^2>0$ because $H^\sharp\ge0$ has positive mean. We apply \eqref{eq:PZ} to $Z=H^\sharp$:
\[
\PP\big(H^\sharp\ge\tfrac12\E H^\sharp\big)\ge\frac{(\E H^\sharp)^2}{4\,\E(H^\sharp)^2}\ge\frac{(\mu-\y^2\beta)^2}{4\y^4\Phi^\sharp},
\]
where the last step uses $\E H^\sharp\ge\mu-\y^2\beta>0$ in the numerator and Step~3 in the denominator. Next, we pass from $H^\sharp$ to $H$: on the event $\{H^\sharp\ge\frac12\E H^\sharp\}$ we have, by Step~1 and the bound on $\E H^\sharp$,
\[
H\ge H^\sharp\ge\tfrac12\E H^\sharp\ge\tfrac12\big(\mu-\y^2\beta\big),
\]
so this event is contained in $\{H\ge\frac12(\mu-\y^2\beta)\}$. Hence $\PP\big(H\ge\frac12(\mu-\y^2\beta)\big)\ge(\mu-\y^2\beta)^2/(4\y^4\Phi^\sharp)$, which is (b).
\end{proof}

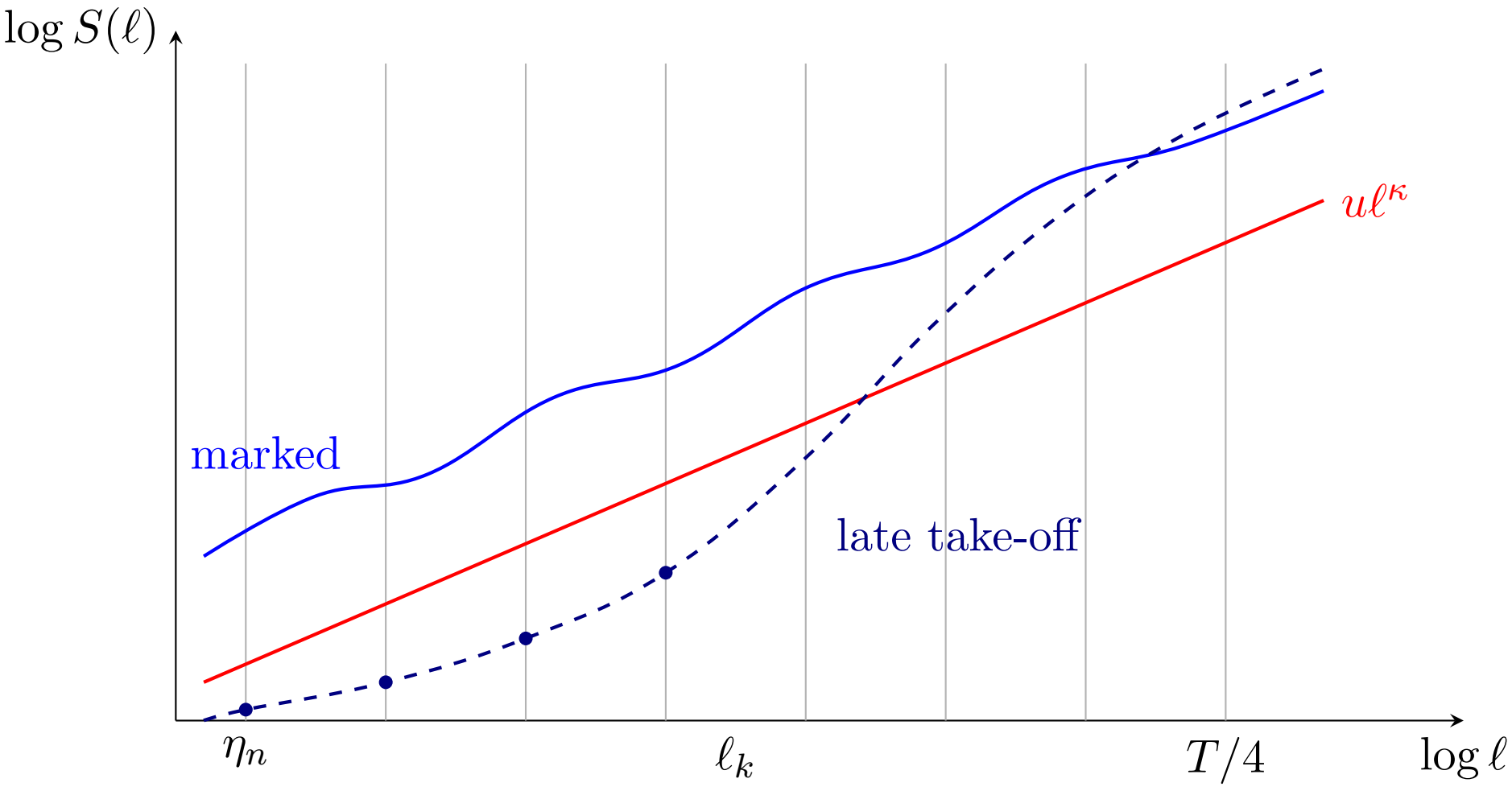
\begin{figure}[H]
\centering
\begin{tikzpicture}[x=1.15cm,y=0.9cm,>=stealth]
\draw[->] (0,0) -- (9.2,0) node[below] {$\log\ell$};
\draw[->] (0,0) -- (0,6.3) node[left] {$\log S(\ell)$};
\foreach \x in {0.5,1.5,...,7.5} \draw[gray!60] (\x,0) -- (\x,6);
\node[below] at (0.5,0) {$\eta_n$};
\node[below] at (7.5,0) {$T/4$};
\node[below] at (4,0) {$\ell_k$};
\draw[thick,red] (0.2,0.35) -- (8.2,4.75) node[right] {$u\ell^\kappa$};
\draw[thick,blue] plot[smooth,tension=0.7] coordinates {(0.2,1.5) (1.0,2.05) (1.8,2.25) (2.7,2.95) (3.6,3.25) (4.5,3.95) (5.4,4.3) (6.3,4.95) (7.2,5.25) (8.2,5.75)};
\node[blue,above left] at (1.3,2.15) {marked};
\draw[thick,blue!50!black,dashed] plot[smooth,tension=0.7] coordinates {(0.2,0.0) (0.5,0.1) (1.5,0.35) (2.5,0.75) (3.5,1.35) (4.5,2.4) (5.4,3.6) (6.3,4.6) (7.2,5.35) (8.2,5.95)};
\node[blue!50!black,below right] at (4.6,2.0) {late take-off};
\foreach \x/\y in {0.5/0.1,1.5/0.35,2.5/0.75,3.5/1.35} \fill[blue!50!black] (\x,\y) circle (1.6pt);
\end{tikzpicture}
\caption{The mass-profile mark, schematically, on doubly logarithmic axes. The integrated mass $S(\ell)=\int_s^{s+\ell}\xh^{n,s}_r\dd r$ of an immigrant must lie above the line $u\ell^\kappa$ (red) at every dyadic lag between $\etan$ and $T/4$ (grey). The solid curve is marked. The dashed curve belongs to an immigrant that may still survive, but took off late: it fails the mark at the small lags (dots). Such survivors are rare (Theorem~\ref{thm:M1}). Excluding them removes the pairs of immigrants that survive on the same piece of noise (Theorem~\ref{thm:MP}).}\label{fig:fig_mark}
\end{figure}

\begin{remark}[\texorpdfstring{An example of a mark}{An example of a mark}]\label{rem:markexample}
In Lemma~\ref{lem:markPZ} the mark is an arbitrary jointly measurable family of events and the lemma is true, but useless, for a trivial mark such as $E_s=\emptyset$ (then $H^\sharp=0$ and $\y^2\beta=\E H$). The mark used in this paper is the mass-profile mark, defined before Theorem~\ref{thm:M1}: with the dyadic lags $\ell_k=2^{-k}T/4$, $0\le k\le J_n$, down to the cutoff time $\etan$, a level $u\in(0,1]$ and an exponent $\kappa>0$,
\[
E^{n,u}_s:=\bigcap_{k=0}^{J_n}\Big\{\int_s^{s+\ell_k}\xh^{n,s}_r\dd r\ \ge\ u\,\ell_k^\kappa\Big\},
\]
where $\xh^{n,s}$ is the point immigrant of mass $2\varepsilon_n$ born at $s$. It is determined by the Brownian increments after $s$ (Corollary~\ref{cor:M1pulse}). This mark is not trivial: for $\y\in(0,\yzero]$ and $u$ with $\Bone\sqrt u<\cQ|I|$, the first-moment bound (Theorem~\ref{thm:Q1}) and the cost bound (Corollary~\ref{cor:M1pulse}) give
\[
\liminf_{n\to\infty}\frac1{\varepsilon_n}\int_I\PP\big(\{\xt^{n,s}_T>\y\}\cap E^{n,u}_s\big)\dd s\ \ge\ \cQ|I|-\Bone\sqrt u>0 ,
\]
so for large $n$ the event $E^{n,u}_s$ has probability at least of order $\varepsilon_n$ for a set of $s$ of positive measure. Conversely, $\PP(E^{n,u}_s)\le2\cS\varepsilon_n(u\ell_0^\kappa)^{-1/2}$ by the L\'evy tail (Lemma~\ref{lem:levy}(b)). So the mark is an event of the same order $\varepsilon_n$ as survival, and the marked immigrants are, up to a small fraction, the surviving ones. Figure~\ref{fig:fig_mark} illustrates the mark, and Remark~\ref{rem:marking} explains the heuristics behind this choice.
\end{remark}

\begin{remark}[What the marking does, in simple terms]\label{rem:marking}

  \emph{The problem.} $H_n$ counts (up to the factor $b/\y^2$) the conditional expected number of immigrants that are still above the level $\y$ at time $T$, given $B$. Its mean is of order one (Proposition~\ref{prop:EH}), and pathwise uniqueness would force $H_n\to0$ in probability (Corollary~\ref{cor:PUH}). To rule this out with the Paley--Zygmund inequality, one needs $\E H_n^2$, i.e.\ the probability that two immigrants born at $s<s'$ both survive, integrated over $(s,s')$. All immigrants are driven by the same Brownian motion, so two immigrants born close together can survive together, for the same reason: a favourable stretch of noise right after both birth times. Heuristically this makes the plain pair integral diverge like $\log\frac1{\etan}$ (cf.\ Remark~\ref{rem:calib}).

\emph{What the mark does.} A mark is a rule that declares some survivors marked. It is an event $E_s$ determined by the noise after the birth time $s$, not an independent label as in marked point processes. Lemma~\ref{lem:markPZ} splits $H_n$ into marked and unmarked survivors and treats the two parts differently. For the unmarked survivors only their mean is needed, and it must be small: this is the one-immigrant cost $\beta_n$. For the marked survivors the second moment is needed, but only over pairs of marked immigrants: this is the term $\Phi^\sharp_n$. A good mark therefore has to do two opposite things at once: it must be weak enough that almost all survivors are marked, and strong enough that marked survivors do not cluster.

\emph{The mark we use.} An immigrant is marked if it has taken off at every time scale: its integrated mass $\int_s^{s+\ell}\xh^{n,s}_r\dd r$ is at least $u\ell^\kappa$ at all dyadic lags $\ell\in[\etan,T/4]$ (Section~\ref{sec:M1}; here $\xh^{n,s}$ is the point immigrant of mass $2\varepsilon_n$ born at $s$, and the mark and the lags $\ell_k=2^{-k}T/4$ are defined precisely before Theorem~\ref{thm:M1}). The two requirements then become the two conditions on $\kappa$.
\begin{itemize}
\item \emph{Few unmarked survivors ($\kappa>2-2\alpha$).} An immigrant that has spent little mass up to the lag $\ell$ (below $u\ell^\kappa$) carries only a small mean to time $T$, of order $\varepsilon_n\sqrt u\,\ell^{\kappa/2+\alpha-1}$ (Theorem~\ref{thm:M1}). Summed over the dyadic lags this is finite, and small for small $u$, if $\kappa/2+\alpha-1>0$. So survivors that fail the mark at some scale are rare (Corollary~\ref{cor:M1pulse}).
\item \emph{No clustering of marked survivors ($\kappa<2$).} Let $s<s'$ with lag $r=s'-s$. If the older immigrant is marked, then by time $s'$ it has already spent mass at least $ur^\kappa$. This is a large deviation that has already happened at time $s'$: by the L\'evy tail bound (Lemma~\ref{lem:levy}) it has probability at most a constant times $\varepsilon_n(ur^\kappa)^{-1/2}$. The newer immigrant depends only on the noise after $s'$, hence is independent of this event, and survives with probability of order $\varepsilon_n$. So a marked pair at lag $r$ costs at most about $\varepsilon_n^2r^{-\kappa/2}$, and $\int_0r^{-\kappa/2}\dd r<\infty$ iff $\kappa<2$ (Theorem~\ref{thm:MP}).
\end{itemize}

\emph{Heuristic picture.} Clustering happens when two immigrants owe their survival to the same piece of noise. The mark forces each survivor to have ``paid for'' its own success at every scale down to the lag between the two immigrants. Then the older one's success is already decided by the time the younger one is born, and the younger one has to succeed on fresh noise. Marking thus converts a correlation into a product of two one-immigrant probabilities, at the price of discarding the few survivors that took off late.

\emph{Why $\alpha>0$ matters.} Both requirements hold for some $\kappa$ exactly when $2-2\alpha<2$, i.e.\ $\alpha>0$. For Feller's CIR ($\alpha=0$) the window is empty: no mass profile is at the same time weak enough to keep almost all survivors and strong enough to decorrelate them, and both bounds diverge logarithmically (Remark~\ref{rem:calib}). This is consistent with pathwise uniqueness at $\alpha=0$, where survivors born close together are ordered by comparison and, heuristically, cluster.

\emph{Relation to the truncated second moment method.} The marking is an instance of a standard method. When the second moment of a counting variable is inflated by rare, strongly correlated configurations, one applies the Paley--Zygmund inequality to a restricted count, consisting of the objects that satisfy a condition at every scale. The condition is chosen so that the restricted first moment is essentially unchanged while the restricted second moment is of the order of the first moment squared. For the maximum of branching random walk the condition is a barrier on the ancestral path of a particle (the modified second moment method, see e.g.\ \cite{BDZ16}). For thick points of the Gaussian free field it is a condition on the circle averages at all dyadic radii (perfect thick points, \cite{HMP10}). In our setting the objects are immigrants, the scales are the dyadic lags $\ell_k$, and the barrier is the lower barrier $u\ell^\kappa$ on the integrated mass. Two features are specific to our setting: the condition is placed on the integrated mass, whose large values have a kernel-free tail (Lemma~\ref{lem:levy}), and the restriction only needs to give a positive probability (Theorem~\ref{thm:markPZ}), not a sharp asymptotic.
\end{remark}

\noindent The next theorem is the criterion that the rest of the paper verifies: one mark whose unmarked alive immigrants carry less than the \Qone{} mass, together with a bounded marked pair integral, rules out pathwise uniqueness.

\begin{theorem}[Non-PU from a marked pair bound]\label{thm:markPZ}
Let $(k_n)$ satisfy \Pone{}, let \eqref{eq:coupling} hold, and let $\y>0$. Assume the first-moment bound \Qone{} in the form: there are $\cQ>0$ and $n_3$ with $\E H_n\ge\mu_*:=\y^2\cQ|I|$ for $n\ge n_3$ (by Proposition~\ref{prop:EH}, Section~\ref{sec:Q1}, this holds for every $\y\in(0,\yzero]$). For each $n$ let $(E^n_s)_{s\in I}$ be a mark, and let $\beta_n$, $\Phi^\sharp_n$ be $\beta$, $\Phi^\sharp$ of Lemma~\ref{lem:markPZ} for $x^s=\xt^{n,s}_T$ and $\varepsilon=\varepsilon_n$. Assume there are $\betastar<\cQ|I|$, $\Phisharp<\infty$ and $n_\sharp$ with $\beta_n\le\betastar$ and $\Phi^\sharp_n\le\Phisharp$ for $n\ge n_\sharp$. Then for $n\ge\max(n_3,n_\sharp)$,
\[
\PP\Big(H_n\ge\tfrac12\y^2\big(\cQ|I|-\betastar\big)\Big)\ge\frac{(\cQ|I|-\betastar)^2}{4\Phisharp}>0 ,
\]
and $\PU(b)$ fails for every $b>0$.
\end{theorem}

\begin{proof}
\emph{Step 1 (Paley--Zygmund).}\phantomsection\label{thm:markPZ_proof_step_1} For $n\ge\max(n_3,n_\sharp)$, \Qone{} gives $\E H_n\ge\mu_*=\y^2\cQ|I|>\y^2\betastar\ge\y^2\beta_n$. Lemma~\ref{lem:markPZ}(b) with $\mu=\mu_*$, together with $\mu_*-\y^2\beta_n\ge\y^2(\cQ|I|-\betastar)$ and $\Phi^\sharp_n\le\Phisharp$, gives the inequality.

\emph{Step 2 (non-PU).}\phantomsection\label{thm:markPZ_proof_step_2} By Step~1, $H_n$ does not tend to $0$ in probability. If $\PU(b_0)$ held for some $b_0>0$, Corollary~\ref{cor:PUH} would give $H_n\to0$ in probability.
\end{proof}

\subsection{Proof of Theorem~\ref{thm:main}}\label{sec:conclusion}

The proof uses three inputs that are proved later: the first moment \Qone{}, Theorem~\ref{thm:Q1} and Proposition~\ref{prop:EH} (Section~\ref{sec:Q1}), the cost of the mark \Mone{}, Corollary~\ref{cor:M1pulse} (Section~\ref{sec:M1}), and the marked pair bound \MPb{}, Theorem~\ref{thm:MP} (Section~\ref{sec:MP}).

\begin{proof}[Proof of Theorem~\ref{thm:main}]
\emph{Step 1 (reduction to $\nu=1$).}\phantomsection\label{thm:main_proof_step_1} By Lemma~\ref{lem:scal}, $\PU_\nu(b)\Leftrightarrow\PU(b/\nu^2)$. So it suffices to show that $\PU(b)$ fails for every $b>0$.

\emph{Step 2 (the family).}\phantomsection\label{thm:main_proof_step_2} Let $(k_n)$ be family B of Lemma~\ref{lem:famB}. Hence, it satisfies \Pone{}, \Ponef{} and \Ptwo{}. Take $\varepsilon_n=\etan$, $w_n=\etan^2$. \eqref{eq:coupling} holds by Remark~\ref{rem:family}.

\emph{Step 3 (parameters).}\phantomsection\label{thm:main_proof_step_3} Fix $\y\in(0,\yzero]$ (Theorem~\ref{thm:Q1}) and $\kappa\in(2-2\alpha,2)$ (the interval is nonempty because $\alpha>0$). Let $\Bone$ be the constant of Corollary~\ref{cor:M1pulse}, which it depends on $\y$, $\kappa$, $T$, $\alpha$ and $\cflat$, but not on $u$. Choose $u\in(0,1]$ with $\Bone\sqrt u<\cQ|I|$, and put $\betastar:=\frac12(\Bone\sqrt u+\cQ|I|)<\cQ|I|$ and $\Phisharp:=\frac{4K(T)}\y(1+\cS \Mkappa(u))<\infty$ (finite because $\kappa<2$; $\cS$ is the constant of Lemma~\ref{lem:levy}, and $\Mkappa(u)$ is defined before Theorem~\ref{thm:MP}).

\emph{Step 4 (the hypotheses of Theorem~\ref{thm:markPZ}).}\phantomsection\label{thm:main_proof_step_4} Let $E^n_s:=E^{n,u}_s$ be the mark of Corollary~\ref{cor:M1pulse}. By Corollary~\ref{cor:M1pulse}, $\limsup_n\beta_n(u)\le\Bone\sqrt u<\betastar$, so $\beta_n(u)\le\betastar$ for all large $n$. By Theorem~\ref{thm:MP}, $\Phi^\sharp_n(u)\le\Phisharp$ for all $n$ with $\etan\le T/4$, i.e.\ for all large $n$ ($\etan\to0$).

\emph{Step 5.}\phantomsection\label{thm:main_proof_step_5} Theorem~\ref{thm:markPZ} (whose hypothesis \Qone{} holds by Proposition~\ref{prop:EH}, since $\y\le\yzero$) gives that $\PU(b)$ fails for every $b>0$.
\end{proof}

\begin{remark}\label{rem:scope}
The proof is by contradiction. The second proof in Section~\ref{app:coupling} obtains two solutions as a subsequential limit, without an explicit description. Proposition~\ref{prop:red} lets $b\downarrow0$ with the initial value $0$, so that $\PP(X_T>\varsigma/2)\to0$. For $x_0>0$ this fails, and the scaling of Lemma~\ref{lem:scal} moves $x_0$ and $b$ together. Section~\ref{sec:general} replaces this step by an atom bound and a transfer at zeros, which covers $x_0>0$, $b=0$ and mean reversion.
\end{remark}

\subsection{A second proof: two solutions on one Brownian motion}\label{app:coupling}

This subsection gives a direct construction of the two solutions of Theorem~\ref{thm:main}. It uses the same ingredients as the proof by contradiction, but no pathwise-uniqueness argument for \eqref{eq:rcir}; the proof by contradiction is kept because Section~\ref{sec:general} builds on its pathwise-uniqueness side.

The proof of Theorem~\ref{thm:main} in Section~\ref{sec:conclusion} is by contradiction. The next results give a second proof of Theorem~\ref{thm:main} in which two different solutions on one Brownian motion are obtained as a joint limit of two copies of the Poisson-immigration scheme with independent immigration and driven by the same $B$. It reuses Corollary~\ref{cor:lb} and the immigrant side (Sections~\ref{sec:Q1}--\ref{sec:MP} and Lemma~\ref{lem:markPZ}), but not Proposition~\ref{prop:red}, Corollary~\ref{cor:PUH}, Lemma~\ref{lem:close}(c), Proposition~\ref{prop:H3}(b), the Yamada--Watanabe theorem for \eqref{eq:rcir}, or Lusin's and Dugundji's theorems.

\noindent\emph{Setting.} Let $(k_n)$ be family~B, $\varepsilon_n=\etan$, $w_n=\etan^2$, and $b>0$. Let $\Pi_n,\Pi'_n$ be Poisson processes on $[0,\infty)$ with intensity $(b/\varepsilon_n)\dd s$, such that $\Pi_n,\Pi'_n,B$ are independent, and let $(\cF_t)$ be the augmentation of $\sigma(\Pi_n,\Pi'_n)\vee\sigma(B_r:r\le t)$; as in Lemma~\ref{lem:meas}(b), it satisfies the usual conditions and $B$ is an $(\cF_t)$-Brownian motion. Put $V^n:=\Phi_n(\Pi_n,B)$ and $V'^n:=\Phi_n(\Pi'_n,B)$. Fix $\y\in(0,\yzero]$, $\kappa\in(2-2\alpha,2)$, $u$, $\betastar$ and $\Phisharp$ as in Step~3 of the proof of Theorem~\ref{thm:main}, let $n_4\ge n_3$ be such that $\beta_n(u)\le\betastar$ and $\Phi^\sharp_n(u)\le\Phisharp$ for $n\ge n_4$ (Step~4 there), and put
\[
c_H:=\tfrac12\y^2\big(\cQ|I|-\betastar\big),\qquad p_0:=\frac{(\cQ|I|-\betastar)^2}{4\Phisharp},\qquad \bar b_0:=\frac{p_0\,\y}{8K(T)} .
\]
These constants and $n_4$ do not depend on $b$: they are defined through lone immigrants, which are functionals of $B$ alone.

\begin{lemma}[Two copies]\label{lem:twocopies}
\begin{enumerate}[label=(\alph*)]
\item\label{lem:twocopies_a} $B$ is an $(\cF_t)$-Brownian motion, and $V^n$, $V'^n$ are continuous, nonnegative, $(\cF_t)$-adapted solutions of the equation with kernel $k_n$ and inputs $g^{\Pi_n}_n$, $g^{\Pi'_n}_n$ respectively.
\item\label{lem:twocopies_b} $\Var(V^n_T\,|\,B)=\frac12\E[(V^n_T-V'^n_T)^2\,|\,B]$ a.s.
\end{enumerate}
\end{lemma}

\begin{proof}
(a)\phantomsection\label{lem:twocopies_proof_a} $B$ is independent of $(\Pi_n,\Pi'_n)$, so $B_{t+\cdot}-B_t$ is independent of $\cF_t$. Lemma~\ref{lem:meas}(b) with $\Lambda=\Pi_n$ gives the claims for the augmentation of $\sigma(\Pi_n)\vee\sigma(B_r:r\le t)$, which is contained in $\cF_t$. Adaptedness persists, and the stochastic integral $\int_0^tk_n(t-r)\sqrt{V^n_r}\dd B_r$ is the same for both filtrations, since in both it is the limit in probability of the same left Riemann sums \cite{RY}. The same holds for $V'^n$.
(b)\phantomsection\label{lem:twocopies_proof_b} With $f_{\mathfrak w}(\mu):=\Phi_n(\mu,{\mathfrak w})_T$, independence and Fubini's theorem give that, for $\PP_B$-a.e.\ ${\mathfrak w}$, $f_{\mathfrak w}(\Pi_n)$ and $f_{\mathfrak w}(\Pi'_n)$ are i.i.d.\ regular conditional versions of $V^n_T$, $V'^n_T$ given $B={\mathfrak w}$, square integrable by Proposition~\ref{prop:H5}. For i.i.d.\ square integrable $Y,Y'$, $\E(Y-Y')^2=2\Var Y$.
\end{proof}

\begin{proposition}[A variance lower bound without PU]\label{prop:varlb}
If $b\in(0,\bar b_0]$, then for all $n\ge n_4$,
\[
\E\Var(V^n_T\,|\,B)\ge\frac{c_Hp_0}{32}\,b,\qquad\text{equivalently}\qquad\E(V^n_T-V'^n_T)^2\ge\frac{c_Hp_0}{16}\,b .
\]
\end{proposition}

\begin{proof}

\emph{Step 1 (conditional bound).}\phantomsection\label{prop:varlb_proof_step_1} Let $\varsigma:=\y/2$ and $p^\varsigma_n:=\PP(V^n_T\le\varsigma\,|\,B)$ (as in Corollary~\ref{cor:lb}). By Corollary~\ref{cor:lb} (whose proof uses Lemmas~\ref{lem:mecke}, \ref{lem:cmpthr}, \ref{lem:meas}, \ref{lem:stab}, Remark~\ref{rem:versions} and Proposition~\ref{prop:H5}, but not PU), $b\,(p^\varsigma_n)^2G^\varsigma_n\le\Var(V^n_T|B)$ a.s.

\emph{Step 2 ($G^\varsigma_n$ dominates $H_n$).}\phantomsection\label{prop:varlb_proof_step_2} For $x>\y$, $((x-\varsigma)^+)^2\ge(\y-\varsigma)^2=\frac14\y^2$. Since $I\subset[0,T]$, $G^\varsigma_n\ge\frac1{\varepsilon_n}\int_I\frac14\y^2\one_{\{\xt^{n,s}_T>\y\}}\dd s=\frac14H_n$.

\emph{Step 3 ($p^\varsigma_n$ is close to $1$).}\phantomsection\label{prop:varlb_proof_step_3} $\E V^n_T=\int g^\mu_n(T)\,\PP_{\Pi_n}(\dd\mu)=b(K_n*\iota_n)(T)\le bK(T)$ (Lemma~\ref{lem:meas}(b), Proposition~\ref{prop:wp}(a), Lemma~\ref{lem:shot}). By Markov's inequality, $\E[1-p^\varsigma_n]=\PP(V^n_T>\varsigma)\le2bK(T)/\y$, hence $\PP(p^\varsigma_n<\frac12)\le4bK(T)/\y\le\frac12p_0$ for $b\le\bar b_0$.

\emph{Step 4 (the immigrant side).}\phantomsection\label{prop:varlb_proof_step_4} For $n\ge n_4$, Step~1 of the proof of Theorem~\ref{thm:markPZ} (which uses only Proposition~\ref{prop:EH} and Lemma~\ref{lem:markPZ}) gives $\PP(H_n\ge c_H)\ge p_0$.

\emph{Step 5.}\phantomsection\label{prop:varlb_proof_step_5} On $\{H_n\ge c_H\}\cap\{p^\varsigma_n\ge\frac12\}$, which has probability at least $p_0-\frac12p_0$, Steps~2 and~4 give $(p^\varsigma_n)^2G^\varsigma_n\ge\frac14\cdot\frac14c_H$. So $\E[(p^\varsigma_n)^2G^\varsigma_n]\ge\frac{c_Hp_0}{32}$, and Step~1 gives the first claim. The second follows from Lemma~\ref{lem:twocopies}(b).
\end{proof}

\begin{lemma}[Joint closedness]\label{lem:jointclose}
The laws of $(V^n,V'^n,B)$ on $C([0,\infty))^3$ are tight. Every limit point is the law of a triple $(X,X',W)$ on a filtered space on which $W$ is a Brownian motion and $X$, $X'$ are nonnegative, continuous, adapted solutions of \eqref{eq:rcir} with data $(b,1)$, both driven by $W$.
\end{lemma}

\begin{proof}
The idea is to run the proofs of Proposition~\ref{prop:H3}(a) and Lemma~\ref{lem:close}(a),(b) for the vector of both copies. Every step concerns one solution at a time, except Step~4 of Lemma~\ref{lem:close}, which identifies the filtration of the limit.

\emph{Step 1 (inputs).}\phantomsection\label{lem:jointclose_proof_step_1} Let $\Omega_n$ be the event of Step~1 of the proof of Proposition~\ref{prop:H3}, and $\Omega'_n$ the same event for $\Pi'_n$; both lie in $\cF_0$ and $\PP(\Omega_n^c)=\PP(\Omega_n'^c)\to0$. Let $\tilde V^n$, $\tilde V'^n$ be the modified solutions of Step~2 there, with $\cF_0$-measurable inputs $\gamma_n$, $\gamma'_n$; by Lemma~\ref{lem:twocopies}(a) and the argument there they solve their equations for $(\cF_t)$ and $B$. Put $N^n:=\int\sqrt{\tilde V^n}\dd B$, $N'^n:=\int\sqrt{\tilde V'^n}\dd B$.

\emph{Step 2 (tightness).}\phantomsection\label{lem:jointclose_proof_step_2} The steps of the proof of Lemma~\ref{lem:close}, applied to each copy, give tightness of the laws of $(\tilde V^n,B,N^n)$ and of $(\tilde V'^n,B,N'^n)$, hence of $Z^n:=(\tilde V^n,\tilde V'^n,B,N^n,N'^n)$ on $C([0,\infty))^5$.

\emph{Step 3 (the limit filtration).}\phantomsection\label{lem:jointclose_proof_step_3} Let $\bar\varrho$ be a limit point along $n'$, and $(X,X',W,M,M')$ the coordinate process. For each $t$, $Z^n|_{[0,t]}$ is $\cF_t$-measurable and $B_{t+\cdot}-B_t$ is independent of $\cF_t$ with the Wiener law. Step~4 of the proof of Lemma~\ref{lem:close}, with $Z^n$ in place of $(X^n,B^n,N^n)$, shows that $W$ is a Brownian motion for the usual augmentation $(\cG_t)$ of $\sigma(X_r,X'_r,W_r,M_r,M'_r:r\le t)$, that $X,X'\ge0$, and that $\E X_t,\E X'_t\le bK(t)$.

\emph{Step 4 (identification).}\phantomsection\label{lem:jointclose_proof_step_4} Steps~5 and~6 of the proof of Lemma~\ref{lem:close} use only the pair (solution, its martingale) of one copy, $W$, and the fact that $W$ is a $(\cG_t)$-Brownian motion with respect to which the limit processes are adapted. Applied to $(X,M)$ and to $(X',M')$ they give $X=bK+k*(\sqrt X\dd W)$ and $X'=bK+k*(\sqrt{X'}\dd W)$.

\emph{Step 5 (back to $V^n$).}\phantomsection\label{lem:jointclose_proof_step_5} $(V^n,V'^n,B)=(\tilde V^n,\tilde V'^n,B)$ on $\Omega_n\cap \Omega'_n$, so the laws of the two triples have the same limit points (as in Step~4 of the proof of Proposition~\ref{prop:H3}).
\end{proof}

\begin{theorem}[Two solutions on one Brownian motion]\label{thm:coupling}
Let $b\in(0,\bar b_0]$. Along a subsequence, $(V^n,V'^n,B)$ converges in law to a triple $(X,X',W)$ as in Lemma~\ref{lem:jointclose}, and
\[
\E(X_T-X'_T)^2\ge\frac{c_Hp_0}{16}\,b>0 .
\]
In particular $X$ and $X'$ are two solutions of \eqref{eq:rcir} with data $(b,1)$ on one filtered space with one Brownian motion, and $\PP(X\ne X')>0$. Consequently $\PU_\nu(b)$ fails for all $b,\nu>0$. 
\end{theorem}
This is a second proof of Theorem~\ref{thm:main}.

\begin{proof}
\emph{Step 1 (limit).}\phantomsection\label{thm:coupling_proof_step_1} By Lemma~\ref{lem:jointclose} a subsequence converges in law to such a triple.

\emph{Step 2 (separation).}\phantomsection\label{thm:coupling_proof_step_2} By Proposition~\ref{prop:H5} applied to each copy, $\sup_n\E[(V^n_T)^4+(V'^n_T)^4]<\infty$, and $(V^n_T-V'^n_T)^4\le8((V^n_T)^4+(V'^n_T)^4)$, hence $(V^n_T-V'^n_T)^2$ is uniformly integrable. The map $(y,y',w)\mapsto(y_T-y'_T)^2$ is continuous, so along the subsequence $\E(X_T-X'_T)^2=\lim\E(V^n_T-V'^n_T)^2\ge\frac{c_Hp_0}{16}b$ by Proposition~\ref{prop:varlb}.

\emph{Step 3 (all data).}\phantomsection\label{thm:coupling_proof_step_3} Lemma~\ref{lem:scal} maps two solutions on one filtered space with one Brownian motion to two such solutions and preserves $X\ne X'$. With $c=\lambda^{-2H}$ it maps data $(b,1)$ to $(\lambda^\alpha b,1)$, and $\{\lambda^\alpha b:\lambda>0\}=(0,\infty)$; with $c=\nu^2$, $\lambda=1$ it maps $(b,1)$ to $(\nu^2b,\nu)$. So for all $b,\nu>0$ there are two different solutions with data $(b,\nu)$ on one Brownian motion, i.e.\ $\PU_\nu(b)$ fails.
\end{proof}

\begin{remark}[On the second proof]\label{rem:coupling}
\begin{enumerate}[label=(\roman*)]
\item\label{rem:coupling_i} The second proof uses the Yamada--Watanabe theorem only for the finite-dimensional Markovian lifts (Proposition~\ref{prop:wp}), where the classical Yamada--Watanabe theorem suffices. It uses the immigrant side, hence the atom through Theorem~\ref{thm:Q1} (Remark~\ref{rem:noatom}). The proof of Proposition~\ref{prop:atom}(b) takes the atom of one solution from Theorem~\ref{thm:FGW} and transfers it to all solutions by Theorem~\ref{thm:affine}(c), so the argument here does not invoke uniqueness in law.
\item\label{rem:coupling_ii} It is constructive up to the choice of a subsequence: for $b\le\bar b_0$ and $\nu=1$ the two solutions are limits of one scheme with two independent immigration processes, on one Brownian motion. By Lemma~\ref{lem:twocopies}(b), the conditional variance of the scheme given the noise is half the mean-square distance between the two copies.
\item\label{rem:coupling_iii} We do not know whether the whole sequence converges, nor whether the limit is conditionally i.i.d.\ given $W$ (conditional independence is not preserved under weak convergence in general).
\item\label{rem:coupling_iv} For $x_0=0$ and $\lambda>0$ the construction extends (Proposition~\ref{prop:couplingG}). For $x_0>0$ we do not know how to carry out Step~3 of the proof of Proposition~\ref{prop:varlb}: the mean of the scheme at $T$ is at least $x_0$ for $\lambda=0$, and the scaling does not make $x_0$ and $b$ small simultaneously (Remark~\ref{rem:scope}).
\end{enumerate}
\end{remark}

\section{\texorpdfstring{Laplace transforms and the first moment}{Laplace transforms and the first moment}}\label{sec:Q1}

This section proves the first-moment bound \Qone{}, which enters the proof of Theorem~\ref{thm:main} through Proposition~\ref{prop:EH}. It collects the affine transform formulas, the L\'evy tail of the immigrant integral, the Riccati equation of the rough kernel and the atom.

\subsection{Laplace transforms}

We will use affine transform formulas from the literature. In both, the Riccati equation is written with the constant $\frac12=\frac{\nu^2}2$ for $\nu=1$.

\begin{theorem}[Affine formulas, \cite{AJEE,AJLP}]\label{thm:affine}
\begin{enumerate}[label=(\alph*)]
\item\label{thm:affine_a} \cite[(2.8), Ex.~2.2(ii)]{AJEE} Let $\tilde k$ be a bounded completely monotone kernel, $\vartheta\ge0$ deterministic and locally bounded, $\gamma:=\tilde k*\vartheta$, and $\tilde x\ge0$ a continuous solution of $\tilde x=\gamma+\tilde k*(\sqrt{\tilde x}\dd B)$. For $v>0$ let $\tilde\varphi_v\ge0$ solve $\tilde\varphi_v=v\tilde k-\frac12\tilde k*\tilde\varphi_v^2$. Then
\[
\E e^{-v\tilde x_T}=\exp\Big(-v\gamma(T)+\frac12\int_0^T\tilde\varphi_v(T-r)^2\gamma(r)\dd r\Big).
\]
\item\label{thm:affine_b} \cite[Thm.~4.3, Lemma~6.3]{AJLP} For $v>0$ and for $\tilde k=k$ or $\tilde k$ a finite sum of decreasing exponentials with positive coefficients, the equation $\tilde\varphi_v=v\tilde k-\frac12\tilde k*\tilde\varphi_v^2$ has a nonnegative solution in $L^2_{\rm loc}$ (for $\tilde k$ bounded, a continuous one).
\item\label{thm:affine_c} \cite[Thm.~4.3]{AJLP} Every solution $X$ of \eqref{eq:rcir} with data $(b,1)$ satisfies $\E e^{-vX_T}=\exp\big(-b\int_0^T\varphi_v(r)\dd r\big)$ for $v>0$, $T>0$, where $\varphi_v$ is the nonnegative solution of (b) for $\tilde k=k$.
\end{enumerate}
\end{theorem}

\noindent In (a) the input $\gamma$ is admissible in the sense of \cite{AJEE} by \cite[Ex.~2.2(ii)]{AJEE}. In (c) the formula of \cite[Thm.~4.3]{AJLP} is applied to the given solution, with zero initial value and constant drift $b$. The exponential local martingale there is bounded because $\varphi_v\ge0$, and the exponent $b\int_0^T\varphi_v(s)\dd s$ is $b\,(k*m_v)(T)$ with $m_v=v-\frac12\int_0^\cdot\varphi_v^2(s)\dd s$. Independently, nonnegative weak solutions of \eqref{eq:rcir} are unique in law \cite[Thm.~6.1]{AJLP}, so (c) is a property of the common law, we however do not need this.

For $v>0$ let $\varphi^{\mathrm k}_v$ be the continuous nonnegative solution of
\begin{equation}\label{eq:ricK}
\varphi^{\mathrm k}_v=v\mathrm k-\tfrac12\mathrm k*(\varphi^{\mathrm k}_v)^2
\end{equation}
on $[0,\infty)$, which exists by Theorem~\ref{thm:affine}(b). It is unique among continuous solutions: if $\varphi$ is one, $y_j(t):=ve^{-\lambda_jt}-\frac12\int_0^te^{-\lambda_j(t-r)}\varphi(r)^2\dd r$ solve the locally Lipschitz system $y_j'=-\lambda_jy_j-\frac12(\sum_ic_iy_i)^2$, $y_j(0)=v$, and $\varphi=\sum_jc_jy_j$. Since the convolution term is nonnegative, $0\le\varphi^{\mathrm k}_v\le v\mathrm k$. The next lemma is the affine formula for density inputs. It gives the Laplace transform of pulse immigrants, which \Qone{} uses (Theorem~\ref{thm:Q1}).

\begin{lemma}[Laplace transform of density inputs]\label{lem:lapK}
\begin{enumerate}[label=(\alph*)]
\item\label{lem:lapK_a} Let $\vartheta\ge0$ be deterministic and bounded on $[0,T]$, and $X$ the solution of \eqref{eq:Kn}. Then $\E e^{-vX_T}=\exp\big(-\int_0^T\varphi^{\mathrm k}_v(T-r)\vartheta(r)\dd r\big)$ for $v>0$. In particular, for the pulse immigrant of mass $\varepsilon$ and width $w$ born at $s$ with $s+w\le T$,
\[
\E e^{-v\xt^s_T}=\exp\Big(-\varepsilon\,\frac1w\int_{T-s-w}^{T-s}\varphi^{\mathrm k}_v(\tau)\dd\tau\Big).
\]
\item\label{lem:lapK_b} For every $t\ge0$, $v\mapsto\varphi^{\mathrm k}_v(t)$ is nondecreasing on $(0,\infty)$.
\end{enumerate}
\end{lemma}

\begin{proof}
(a)\phantomsection\label{lem:lapK_proof_a} Put $\gamma:=\mathrm k*\vartheta$ and $\varphi:=\varphi^{\mathrm k}_v$. By associativity of convolution (Fubini's theorem; all integrands are nonnegative and bounded on $[0,T]$) and \eqref{eq:ricK},
\[
v\gamma(T)-\tfrac12\int_0^T\varphi(T-r)^2\gamma(r)\dd r=\big((v\mathrm k-\tfrac12\mathrm k*\varphi^2)*\vartheta\big)(T)=\int_0^T\varphi(T-r)\vartheta(r)\dd r .
\]
$\mathrm k$ is bounded and completely monotone, and $X\ge0$ (Proposition~\ref{prop:wp}(a)), so Theorem~\ref{thm:affine}(a) gives the formula. For the pulse, $\vartheta=\varepsilon w^{-1}\one_{[s,s+w]}$, and the substitution $\tau=T-r$ gives the second representation.

(b)\phantomsection\label{lem:lapK_proof_b} Fix $t>0$ and $w\in(0,t]$. By (a) with $T:=t$, $\vartheta:=w^{-1}\one_{[0,w]}$, $\E e^{-vX_t}=\exp(-w^{-1}\int_{t-w}^t\varphi^{\mathrm k}_v)$. The left side is nonincreasing in $v$ because $X_t\ge0$, so $w^{-1}\int_{t-w}^t\varphi^{\mathrm k}_v$ is nondecreasing in $v$. Let $w\downarrow0$; $\varphi^{\mathrm k}_v$ is continuous. The case $t=0$ is not covered, since it needs $w\le t$; but there \eqref{eq:ricK} gives directly $\varphi^{\mathrm k}_v(0)=v\mathrm k(0)-\tfrac12\big(\mathrm k*(\varphi^{\mathrm k}_v)^2\big)(0)=vC$, which is increasing in $v$.
\end{proof}

The next lemma is the kernel-free input of the whole marked argument: the integral of a point immigrant has a L\'evy-type tail with a constant that does not depend on $\mathrm k$. It is used in Lemma~\ref{lem:kill} (cost of the mark) and in Theorem~\ref{thm:MP} (marked pair bound). We write the memory function of Lemma~\ref{lem:kid} as $h=\sum_{i=1}^{m-1}\gamma_ie^{-\zeta_it}$, and set
\[
\cS:=\sqrt{2/\pi}.
\]

\begin{lemma}[L\'evy tail of the immigrant integral]\label{lem:levy}
Let $x=x^s$ be the point immigrant of mass $\varepsilon$ born at $s$, and $S_t:=\int_s^{s+t}x_u\dd u$ for $t\in[0,\infty]$.
\begin{enumerate}[label=(\alph*)]
\item\label{lem:levy_a} For $\theta\ge0$ the system
\[
\psi'=\theta-a\psi+\sum_{i=1}^{m-1}\gamma_i\chi_i-\tfrac{C^2}2\psi^2,\qquad\chi_i'=\psi-\zeta_i\chi_i,\qquad\psi(0)=\chi_i(0)=0,
\]
has a unique solution $(\psi_\theta,\chi_{\theta,i})$ on $[0,\infty)$; all its coordinates are nonnegative and nondecreasing, and $\psi_\theta(t)\le\psi_\infty(\theta):=(\sqrt{\rho_0^2+2C^2\theta}-\rho_0)/C^2\le\sqrt{2\theta}/C$. For every $t\ge0$, $\E e^{-\theta S_t}=e^{-C\varepsilon\psi_\theta(t)}$.
\item\label{lem:levy_b} For all $t\in[0,\infty]$, $\theta\ge0$ and $u>0$: $\E e^{-\theta S_t}\ge e^{-\varepsilon\sqrt{2\theta}}$ and $\PP(S_t\ge u)\le \cS\,\varepsilon\,u^{-1/2}$.
\end{enumerate}
\end{lemma}

\begin{proof}
The immigrant $x$, together with its memory coordinates $\Upsilon_i(u):=\int_s^u\gamma_ie^{-\zeta_i(u-r)}x_r\dd r$, $1\le i\le m-1$ (so that $\sum_i\Upsilon_i=h*_sx$; see Step~3),  forms an $m$-dimensional affine diffusion $(x,\Upsilon_1,\dots,\Upsilon_{m-1})$ whose drift matrix is Metzler (nonnegative off-diagonal entries, by $h\ge0$). Such systems are called cooperative, and they preserve the componentwise order \cite{Smi95,HS05}. Its Riccati system is cooperative as well, starts below its unique nonnegative equilibrium and increases towards it. An exponential martingale gives the Laplace transform. Part (b) follows from a nonnegative `mass' semimartingale and the Dambis--Dubins--Schwarz theorem (Step~4).

\emph{Step 1 (equilibrium).}\phantomsection\label{lem:levy_proof_step_1} We use the integral of the memory function: by Lemma~\ref{lem:kid},
\begin{equation}\label{eq:levy-h}
\int_0^\infty h(r)\dd r=\sum_{i=1}^{m-1}\frac{\gamma_i}{\zeta_i}=a-\rho_0 .
\end{equation}
For $\theta>0$ the equilibria in $[0,\infty)^m$ satisfy $\chi_i=\psi/\zeta_i$ and, by \eqref{eq:levy-h}, $\theta-\rho_0\psi-\frac{C^2}2\psi^2=0$. The only nonnegative root is $\psi_\infty(\theta)$, and $\psi_\infty(\theta)\le\sqrt{2C^2\theta}/C^2$ since $\rho_0\ge0$. Set $\chi_{\infty,i}:=\psi_\infty/\zeta_i$. (For $\theta=0$ the solution is $0$.)

\emph{Step 2 (monotone and bounded).}\phantomsection\label{lem:levy_proof_step_2} The right-hand side of the Riccati system in (a) is a polynomial in $(\psi,\chi_1,\dots,\chi_{m-1})$, hence locally Lipschitz, so a unique solution exists on a maximal interval $[0,t_*)$. Its derivative $D:=(\psi',\chi_1',\dots)$ solves $D'=M(t)D$ with $M=\begin{pmatrix}-a-C^2\psi&\gamma^\top\\\mathbf 1&-\operatorname{diag}(\zeta)\end{pmatrix}$, which is Metzler, and $D(0)=(\theta,0,\dots,0)\ge0$. We use positivity for Metzler systems (see, e.g., \cite{Smi95,FR00}): if $M(t)$ is a continuous matrix on $[0,t_1]$ with nonnegative off-diagonal entries and $D'=M(t)D$ with $D(0)\ge0$ componentwise, then $D\ge0$ on $[0,t_1]$. Indeed, with $\bar\lambda\ge\max_{[0,t_1]}\max_i|M_{ii}|$, $E:=e^{\bar\lambda t}D$ solves $E'=(M+\bar\lambda I)E$ with an entrywise nonnegative matrix, and the Picard iterates $E^{k+1}(t)=E(0)+\int_0^t(M(r)+\bar\lambda I)E^k(r)\dd r$, $E^0\equiv E(0)$, are nonnegative and converge uniformly to $E$. Applied on every $[0,t_1]\subset[0,t_*)$, this shows that all coordinates are nondecreasing, hence $\ge0$. By Step~1 the differences $(\psi_\infty-\psi,\chi_{\infty,i}-\chi_i)$ solve
\begin{gather*}
(\psi_\infty-\psi)'=-\Big(a+\tfrac{C^2}2(\psi+\psi_\infty)\Big)(\psi_\infty-\psi)+\sum_i\gamma_i(\chi_{\infty,i}-\chi_i),\\
(\chi_{\infty,i}-\chi_i)'=(\psi_\infty-\psi)-\zeta_i(\chi_{\infty,i}-\chi_i),
\end{gather*}
again a Metzler system with nonnegative initial value. By the positivity of Metzler systems they stay $\ge0$. So the solution is bounded and $t_*=\infty$.

\emph{Step 3 (the affine formula).}\phantomsection\label{lem:levy_proof_step_3} By Lemma~\ref{lem:drift}(b) and $x\ge0$, $\dd x=(-ax+\sum_i\Upsilon_i)\dd u+C\sqrt x\dd B$ with $\Upsilon_i(u):=\int_s^u\gamma_ie^{-\zeta_i(u-r)}x_r\dd r\ge0$, so that $\sum_i\Upsilon_i=h*_sx$ and $\dd \Upsilon_i=(\gamma_ix-\zeta_i\Upsilon_i)\dd u$, $\Upsilon_i(s)=0$. Fix $t$ and set, for $u\in[0,t]$, $Y_u:=\theta S_u+\psi(t-u)x_{s+u}+\sum_i\chi_i(t-u)\Upsilon_i(s+u)\ge0$ and $F_u:=e^{-Y_u}\in(0,1]$. By It\^o's formula, $\dd F=F(-\dd Y+\frac12\dd\langle Y\rangle)$ with $\dd\langle Y\rangle=C^2\psi(t-u)^2x\dd u$, and the $\dd u$-part of $-\dd Y+\frac12\dd\langle Y\rangle$ is
\[
x\Big(-\theta+\psi'+a\psi-\sum_i\gamma_i\chi_i+\tfrac{C^2}2\psi^2\Big)+\sum_i\Upsilon_i\big(-\psi+\chi_i'+\zeta_i\chi_i\big)=0
\]
(all functions at $t-u$). So $F$ is a bounded local martingale, hence a martingale, and $\E e^{-\theta S_t}=\E F_t=F_0=e^{-C\varepsilon\psi(t)}$, since $x_s=C\varepsilon$, $\Upsilon_i(s)=0$ and $\psi(0)=\chi_i(0)=0$.

\emph{Step 4 ((b): a mass martingale).}\phantomsection\label{lem:levy_proof_step_4} With $\Upsilon_i$ as in Step~3, put $Y_u:=x_u+\sum_i\Upsilon_i(u)/\zeta_i\ge x_u\ge0$ for $u\ge s$ (for $m=1$, $Y=x$). By Lemma~\ref{lem:drift}(b) and \eqref{eq:levy-h}, $\dd Y=(-ax+\sum_i\Upsilon_i+\sum_i(\gamma_i/\zeta_i)x-\sum_i\Upsilon_i)\dd u+C\sqrt x\dd B=-\rho_0x\dd u+C\sqrt x\dd B$, $Y_s=C\varepsilon$. So $N_t:=\int_s^tC\sqrt{x_u}\dd B_u=Y_t-C\varepsilon+\rho_0S_{t-s}\ge-C\varepsilon$, and $\langle N\rangle_t=C^2S_{t-s}$. By the Dambis--Dubins--Schwarz theorem \cite{RY}, $N=\beta_{\langle N\rangle}$ for a Brownian motion $\beta$ (on an enlarged space if necessary). Then $\beta\ge-C\varepsilon$ on $[0,\langle N\rangle_\infty)$. We use three facts on the first passage time $\tau_c:=\inf\{v:\beta_v=-c\}$ of a Brownian motion $\beta$ to a level $-c<0$ \cite{RY}: 

(i)\phantomsection\label{lem:levy_proof_step_4_i} $\beta$ takes values below $-c$ in every interval $(\tau_c,\tau_c+\delta)$, $\delta>0$, a.s. 
(ii)\phantomsection\label{lem:levy_proof_step_4_ii} $\E e^{-\lambda\tau_c}=e^{-c\sqrt{2\lambda}}$ for $\lambda\ge0$.

(iii)\phantomsection\label{lem:levy_proof_step_4_iii} $\PP(\tau_c>v)=\PP(|\beta_v|<c)$ for $v>0$ (reflection principle), and $\tau_c$ has a continuous law. 

With $\tau:=\tau_{C\varepsilon}$, (i) gives $C^2S_\infty=\langle N\rangle_\infty\le\tau$ a.s. Hence, for $t\in[0,\infty]$, since $S_t\le S_\infty$ and by (ii), $\E e^{-\theta S_t}\ge\E e^{-(\theta/C^2)\tau}=e^{-C\varepsilon\sqrt{2\theta/C^2}}=e^{-\varepsilon\sqrt{2\theta}}$, and by (iii) and the bound $\PP(|\beta_v|<c)\le2c/\sqrt{2\pi v}$ (the Gaussian density is at most $1/\sqrt{2\pi v}$), $\PP(S_t\ge u)\le\PP(\tau\ge C^2u)=\PP(\tau>C^2u)=\PP(|\beta_{C^2u}|<C\varepsilon)\le\frac{2C\varepsilon}{\sqrt{2\pi C^2u}}=\cS\varepsilon u^{-1/2}$.
\end{proof}

\noindent\emph{Sanity check.} For one rate with $\lambda_1=0$ (Feller's diffusion, $\rho_0=0$) the formula gives $\E e^{-\theta S_\infty}=e^{-\varepsilon\sqrt{2\theta}}$: the total integral is the first passage time of a Brownian motion to the level $\varepsilon$, whose tail is $\PP(S_\infty>u)\sim\varepsilon\sqrt{2/(\pi u)}$, so $\cS=\sqrt{2/\pi}$ is asymptotically sharp. (Steps~1--3 give the Laplace bound also through the Riccati system; Step~4 gives both bounds directly. Step~4 uses only the drift form with $h\ge0$ (so $\Upsilon_i\ge0$) and $\rho_0\ge0$. It applies directly with $\sqrt x$ replaced by any nonnegative diffusion coefficient, the bracket then being $C^2\int\sigma(x)^2$.)

\subsection{The Riccati equation of the rough kernel, and the atom}

We take the atom from the work of Friesen, Gerhold and Wiedermann \cite{FGW}; see also Bourdon and Jeannin \cite[Thm.~3]{BJ}.

\begin{theorem}[The atom; Friesen--Gerhold--Wiedermann {\cite{FGW}}]\label{thm:FGW}
For the pure fractional kernel $t^{a-1}/\Gamma(a)$, $a\in(\frac12,1)$, zero mean reversion, initial value $x_0\ge0$, drift $b_F>0$ and volatility $\sigma>0$, the nonnegative weak solution of the Volterra square-root equation satisfies, for all $t>0$,
\begin{gather*}
\PP(X_t=0)=\exp\big(-C_*(a)\Lambda_a(t)/\sigma^2\big)>0,\qquad C_*(a)=\frac{2(2a-1)\Gamma(1-a)}{\Gamma(2-2a)},\\
\Lambda_a(t)=x_0\frac{\Gamma(1-a)}{\Gamma(2-2a)}t^{1-2a}+\frac{b_F}{1-a}t^{1-a} .
\end{gather*}
\end{theorem}

\noindent This is stated in \cite{FGW} (arXiv version v2, Section~1.4) as the global lower bound (1.9), $\PP(X_t=0)\ge\exp(-C_*(a)\Lambda_a(t)/\sigma^2)$, together with the exact formula for zero mean reversion stated directly after (1.9). Both follow \cite[Thm.~1.6]{FGW}, the local two-sided bound for regularly varying kernels. \cite{FGW} state that the nonnegative weak solution is unique in law (referring to \cite[Thm.~6.1]{AJLP}). With $a=1-\alpha$, $b_F=\Gamma(1-\alpha)b$, $\sigma=\Gamma(1-\alpha)$ and $x_0=0$ the equation is \eqref{eq:rcir} with data $(b,1)$. We only use $\PP(X_t=0)>0$: for $x_0=0$ and one $t>0$ in Proposition~\ref{prop:atom}, which applies the theorem to the solution of \cite{FGW} itself and transfers the value of $\PP(X_T=0)$ to every solution through Theorem~\ref{thm:affine}(c), without using uniqueness in law, and for $x_0\ge0$, $b_F=\Gamma(1-\alpha)(b+1)$ and every $t>0$ in Lemma~\ref{lem:atomG}, which applies it to the limit solution of Lemma~\ref{lem:closeG}(b) with $\lambda=0$, identifying laws by Theorem~\ref{thm:VH}. The exact value is used only in Remark~\ref{rem:Calpha}.

The atom of rough CIR enters the proof at exactly one point: Theorem~\ref{thm:Q1} needs the limit Riccati profile $\varphi_\infty=\lim_{v\to\infty}\varphi_v$ to be finite at positive times. For the power kernel this is $\Catom<\infty$ (Proposition~\ref{prop:atom}(b)), and by \eqref{eq:atomformula} $\Catom<\infty$ is equivalent to $\PP(X_T=0)>0$ for one (equivalently, every) solution. We take the latter from Theorem~\ref{thm:FGW}, applied to the solution of \cite{FGW} itself. (See Remark~\ref{rem:noatom}.)
 (Proposition~\ref{prop:red} takes existence from Lemma~\ref{lem:close}(b). Lemma~\ref{lem:atomG} takes the atom directly from Theorem~\ref{thm:FGW}. Proposition~\ref{prop:red} does not use the atom.) The first of the next two results compares the Riccati solutions of $k_n$ and $k$ at a fixed Laplace argument and is also the step of Theorem~\ref{thm:Q1} that removes the dependence on $n$.

\begin{lemma}[Kernel stability at fixed $v$]\label{lem:kstab}
Let $(k_n)$ satisfy \Pone{}, let $v>0$ and $T'>0$, let $\varphi^{(n)}_v$ be the Riccati solutions of $k_n$ (\eqref{eq:ricK} for $\mathrm k=k_n$), and let $\varphi_v\ge0$ be a solution in $L^2_{\rm loc}$ of $\varphi_v=vk-\frac12k*\varphi_v^2$ (Theorem~\ref{thm:affine}(b)). Then:
\begin{enumerate}[label=(\alph*)]
\item\label{lem:kstab_a} $\varphi_v$ has a version that is continuous on $(0,T']$, and $\sup_{a'\le t\le T'}|\varphi^{(n)}_v(t)-\varphi_v(t)|\to0$ for every $a'\in(0,T')$;
\item\label{lem:kstab_b} the nonnegative solution $\varphi_v$ is unique up to null sets;
\item\label{lem:kstab_c} for every $t>0$, $v\mapsto\varphi_v(t)$ (continuous version) is nondecreasing, and $0\le\varphi_v\le vk$.
\end{enumerate}
\end{lemma}

\begin{proof}
\emph{Step 1 (the difference).}\phantomsection\label{lem:kstab_proof_step_1} Since the convolution terms in both Riccati equations are nonnegative,
\begin{equation}\label{eq:kstab-dom}
0\le\varphi^{(n)}_v\le vk_n\le vk\quad\text{on }(0,\infty),\qquad0\le\varphi_v\le vk\quad\text{a.e.}
\end{equation}
Subtracting the two equations, $\Delta^\varphi_n:=\varphi^{(n)}_v-\varphi_v$ satisfies, for a.e.\ $t\in(0,T']$,
\begin{multline*}
\Delta^\varphi_n(t)=v\big(k_n(t)-k(t)\big)-\frac12\int_0^t\big(k_n-k\big)(t-r)\,\varphi_v(r)^2\dd r\\
-\frac12\int_0^tk_n(t-r)\big(\varphi^{(n)}_v(r)+\varphi_v(r)\big)\Delta^\varphi_n(r)\dd r .
\end{multline*}
By \eqref{eq:kstab-dom}, $\varphi^{(n)}_v(r)+\varphi_v(r)\le2vk(r)$ and $k_n(t-r)\le k(t-r)$, so, a.e.\ on $(0,T']$,
\begin{align*}
  &|\Delta^\varphi_n|\le \Xi_n+\mathcal V|\Delta^\varphi_n|,\qquad \Xi_n(t):=v|k_n(t)-k(t)|+\frac12\int_0^t|k_n-k|(t-r)\,\varphi_v(r)^2\dd r,\\
  &(\mathcal Vf)(t):=v\int_0^tk(t-r)k(r)f(r)\dd r .
\end{align*}

\emph{Step 2.}\phantomsection\label{lem:kstab_proof_step_2} We use the Beta integrals to represent integrals connected to the kernel: for $m\in\N_0$ and $t>0$,
\begin{equation}\label{eq:kstab-beta}
\int_0^t(t-r)^{-\alpha}r^{-2\alpha+2Hm}\dd r=\mathrm B\big(1-\alpha,2H(m+1)\big)\,t^{-\alpha+2H(m+1)},
\end{equation}
(the exponents $-\alpha$ and $-2\alpha+2Hm$ are $>-1$, and $1-3\alpha+2Hm=-\alpha+2H(m+1)$), together with $\Gamma(x+1)/\Gamma(x+1-\alpha)\le(x+1)^\alpha$ for $x>0$ (Gautschi's inequality), which gives
\[
\mathrm B(1-\alpha,x)=\frac{\Gamma(1-\alpha)\Gamma(x)}{\Gamma(x+1-\alpha)}\le\frac{\Gamma(1-\alpha)(x+1)^\alpha}x\qquad(x>0).
\]
\emph{Bounds on $\Xi_n$ and $\Delta^\varphi_n$.} Since $|k_n-k|=k-k_n\le k$ and by \eqref{eq:kstab-dom} and \eqref{eq:kstab-beta} with $m=0$, for $t\in(0,T']$,
\begin{align*}
  &\Xi_n(t)\le vk(t)+\frac{v^2}2\int_0^tk(t-r)k(r)^2\dd r=vt^{-\alpha}+\frac{v^2}2\mathrm B(1-\alpha,2H)\,t^{2H}t^{-\alpha}\le c_Et^{-\alpha},\\
  &c_E:=v+\frac{v^2}2\mathrm B(1-\alpha,2H)T'^{2H},
\end{align*}
and $|\Delta^\varphi_n|\le\varphi^{(n)}_v+\varphi_v\le2vk$ a.e. 

\emph{Powers of $\mathcal V$.} By \eqref{eq:kstab-beta} and induction over $j$,
\[
\mathcal V^j[r\mapsto r^{-\alpha}](t)=v^j\prod_{i=1}^j\mathrm B(1-\alpha,2Hi)\,t^{-\alpha+2Hj}\le\frac{\big(v\Gamma(1-\alpha)\big)^j(1+2Hj)^{j\alpha}}{(2H)^jj!}\,t^{2Hj}\,t^{-\alpha},
\]
using Gautschi's inequality with $x=2Hi\le2Hj$. Since $\alpha<1$, $(1+2Hj)^{j\alpha}/j!$ decays faster than any geometric sequence, so $\mathcal S(t):=\sum_{j\ge0}\mathcal V^j[r\mapsto r^{-\alpha}](t)\le c_{\mathcal S}t^{-\alpha}$ on $(0,T']$ for a constant $c_{\mathcal S}$. 

\emph{Iteration.} $\mathcal V$ is linear and preserves nonnegativity, so iterating Step~1 $J$ times gives
\[
|\Delta^\varphi_n|\le\sum_{j<J}\mathcal V^jE_n+\mathcal V^J|\Delta^\varphi_n|\le\sum_{j<J}\mathcal V^jE_n+2v\,\mathcal V^J[r\mapsto r^{-\alpha}]\quad\text{a.e.\ on }(0,T'],
\]
and the last term tends to $0$ as $J\to\infty$, being a term of the convergent series $\mathcal S$. So $|\Delta^\varphi_n|\le\sum_{j\ge0}\mathcal V^jE_n$ a.e.\ on $(0,T']$.

\emph{Step 3 (pointwise convergence).}\phantomsection\label{lem:kstab_proof_step_3} Fix $t\in(0,T']$. Then $\Xi_n(t)\to0$: the first term by \Pone{}, the second by dominated convergence, since $|k_n-k|(t-r)\varphi_v(r)^2\to0$ for $r\in(0,t)$ and is dominated by $v^2k(t-r)k(r)^2$, which is integrable over $r\in(0,t)$ as $2\alpha<1$. By induction over $j$ and dominated convergence (with the bound $\Xi_n\le c_Er^{-\alpha}$ of Step~2), $\mathcal V^jE_n(t)\to0$ for every $j$, and $\sum_j\mathcal V^jE_n(t)\le c_E\mathcal S(t)<\infty$ uniformly in $n$. By dominated convergence for series, $\sum_j\mathcal V^jE_n(t)\to0$. Hence $\Delta^\varphi_n\to0$ a.e.\ on $(0,T']$.

\emph{Step 4 (equicontinuity on $[a',T']$).}\phantomsection\label{lem:kstab_proof_step_4} We use the derivative bound for completely monotone kernels: for $\tilde k(t)=\sum_jc_je^{-\lambda_jt}$ with $c_j>0$, $\lambda_j\ge0$, and $t>0$, $\max_{\lambda\ge0}\lambda e^{-\lambda t/2}=2/(et)$ gives
\begin{equation}\label{eq:kstab-deriv}
\begin{gathered}
|\tilde k'(t)|=\sum_jc_j\lambda_je^{-\lambda_jt/2}e^{-\lambda_jt/2}\le\frac2{et}\tilde k(t/2),\\
\text{so}\qquad|k_n'(t)|\le\frac2{et}k(t/2)=\frac{2^{1+\alpha}}e\,t^{-1-\alpha}.
\end{gathered}
\end{equation}
Let $a'\le t<t'\le T'$ and $\delta:=t'-t$. Since $|k_n'|$ is nonincreasing, \eqref{eq:kstab-deriv} gives $|k_n(t')-k_n(t)|\le\frac{2^{1+\alpha}}ea'^{-1-\alpha}\delta$. Next, with $\varphi^{(n)}_v(r)^2\le v^2k(r)^2=v^2r^{-2\alpha}$ by \eqref{eq:kstab-dom},
\begin{multline*}
\Big|\int_0^{t'}k_n(t'-r)\varphi^{(n)}_v(r)^2\dd r-\int_0^tk_n(t-r)\varphi^{(n)}_v(r)^2\dd r\Big|\le\int_t^{t'}k_n(t'-r)\varphi^{(n)}_v(r)^2\dd r\\+\int_0^{a'/2}\big|k_n(t'-r)-k_n(t-r)\big|\varphi^{(n)}_v(r)^2\dd r+\int_{a'/2}^t\big|k_n(t'-r)-k_n(t-r)\big|\varphi^{(n)}_v(r)^2\dd r .
\end{multline*}
\emph{First term:} for $r\ge t\ge a'$, $\varphi^{(n)}_v(r)^2\le v^2a'^{-2\alpha}$, and $\int_t^{t'}k_n(t'-r)\dd r\le\int_0^\delta u^{-\alpha}\dd u=\delta^{1-\alpha}/(1-\alpha)$. 

\emph{Second term:} for $r\le a'/2$ we have $t-r\ge a'/2$, so by \eqref{eq:kstab-deriv} the term is at most $\frac{2^{1+\alpha}}e(a'/2)^{-1-\alpha}\delta\,v^2\int_0^{a'/2}k(r)^2\dd r$.

\emph{Third term:} for $r\ge a'/2$, $\varphi^{(n)}_v(r)^2\le v^2(a'/2)^{-2\alpha}$, and since $k_n$ is nonincreasing, with $u=t-r$,
\begin{align*}
\int_{a'/2}^t\big(k_n(t-r)-k_n(t'-r)\big)\dd r&\le\int_0^t\big(k_n(u)-k_n(u+\delta)\big)\dd u\\
&=\int_0^\delta k_n(u)\dd u-\int_t^{t+\delta}k_n(u)\dd u\le\frac{\delta^{1-\alpha}}{1-\alpha}.
\end{align*}
All bounds are uniform in $n$. Since $\varphi^{(n)}_v(t)=vk_n(t)-\frac12\int_0^tk_n(t-r)\varphi^{(n)}_v(r)^2\dd r$, and $0\le\varphi^{(n)}_v\le va'^{-\alpha}$ on $[a',T']$ by \eqref{eq:kstab-dom}, the sequence $(\varphi^{(n)}_v)_n$ is uniformly bounded and equicontinuous on $[a',T']$.

\emph{Step 5 (conclusion).}\phantomsection\label{lem:kstab_proof_step_5} By the Arzel\`a--Ascoli theorem every subsequence has a further subsequence converging uniformly on $[a',T']$. By Step~3 the limit equals $\varphi_v$ a.e. Two such limits are continuous and agree a.e., hence everywhere. So the limit is a continuous version of $\varphi_v$, independent of the subsequence, and the whole sequence converges uniformly on $[a',T']$. Letting $a'\downarrow0$ along a sequence gives a continuous version on $(0,T']$. This yields statement (a). 

For (b): Steps~1--3 use only that $\varphi_v\ge0$ solves the equation, so two nonnegative solutions are both a.e.\ limits of $(\varphi^{(n)}_v)$, hence equal a.e. 

For (c): by Lemma~\ref{lem:lapK}(b), $v\mapsto\varphi^{(n)}_v(t)$ is nondecreasing, and the monotonicity passes to the limit by (a). $0\le\varphi_v\le vk$ holds a.e.\ by \eqref{eq:kstab-dom}, hence everywhere on $(0,T']$ for the continuous version, since both sides are continuous there.
\end{proof}
In what follows $\varphi_v$ denotes the continuous version on $(0,\infty)$ (Lemma~\ref{lem:kstab} with $T'$ arbitrary; family B of Lemma~\ref{lem:famB} has \Pone{}, so such a family exists).

\begin{proposition}[Homogeneity of the limit profile, and the atom]\label{prop:atom}
\begin{enumerate}[label=(\alph*)]
\item\label{prop:atom_a} For $v,\lambda,t>0$: $\varphi_{v\lambda^{2H}}(t)=\lambda^{1-\alpha}\varphi_v(\lambda t)$.
\item\label{prop:atom_b} $\varphi_\infty(t):=\lim_{v\to\infty}\varphi_v(t)$ exists for $t>0$, and $\varphi_\infty(t)=\Catom t^{\alpha-1}$ with a constant $\Catom\in(0,\infty)$. The convergence $\varphi_v\uparrow\varphi_\infty$ is uniform on compact subsets of $(0,\infty)$.
\item\label{prop:atom_c} For $b>0$, solutions of \eqref{eq:rcir} with data $(b,1)$ exist, and every such solution $X$ satisfies $\PP(X_T=0)=\exp(-b\Catom T^\alpha/\alpha)$ for every $T>0$. In particular $\PP(X_T>0)\to0$ as $b\downarrow0$, for fixed $T$.
\end{enumerate}
\end{proposition}

\begin{proof}
(a)\phantomsection\label{prop:atom_proof_a} Take $\psi(t):=\lambda^{1-\alpha}\varphi_v(\lambda t)$. Then $\lambda^{1-\alpha}vk(\lambda t)=v\lambda^{1-2\alpha}k(t)$, and with $r=\lambda u$,
\[
\lambda^{1-\alpha}\int_0^{\lambda t}(\lambda t-r)^{-\alpha}\varphi_v(r)^2\dd r=\lambda^{2-2\alpha}\int_0^t(t-u)^{-\alpha}\varphi_v(\lambda u)^2\dd u=\int_0^tk(t-u)\psi(u)^2\dd u .
\]
So $\psi\ge0$ solves the Riccati equation with $v\lambda^{2H}$ in place of $v$. Lemma~\ref{lem:kstab}(b) and continuity imply that $\psi=\varphi_{v\lambda^{2H}}$.

(b)\phantomsection\label{prop:atom_proof_b} By Lemma~\ref{lem:kstab}(c) the limit exists in $[0,\infty]$. Letting $v\to\infty$ in (a) (with $\lambda$ fixed) gives $\varphi_\infty(\lambda t)=\lambda^{\alpha-1}\varphi_\infty(t)$, so $\varphi_\infty(t)=\Catom t^{\alpha-1}$ with $\Catom:=\varphi_\infty(1)\in[0,\infty]$. 

\emph{Positivity:} if $\Catom=0$, then $\varphi_\infty\equiv0$, hence $\varphi_v\equiv0$ for all $v$, which contradicts $\varphi_v=vk-\frac12k*\varphi_v^2$. 

\emph{Finiteness:} let $X$ be any solution with data $(b,1)$. Such a solution exists by Lemma~\ref{lem:close}(b), applied to the solutions of Proposition~\ref{prop:wp}(a) for $k_n$ of Lemma~\ref{lem:famB} and $\vartheta\equiv b$ (input $bK_n\to bK$ uniformly on compacts, Lemma~\ref{lem:shot}). By Theorem~\ref{thm:affine}(c), $\E e^{-vX_T}=\exp(-b\int_0^T\varphi_v)$. As $v\to\infty$, $e^{-vX_T}\downarrow\one_{\{X_T=0\}}$ and $\int_0^T\varphi_v(s)\dd s\uparrow\int_0^T\varphi_\infty(s)\dd s=\Catom T^\alpha/\alpha$ (monotone convergence on both sides), so
\begin{equation}\label{eq:atomformula}
\PP(X_T=0)=\exp\big(-b\Catom T^\alpha/\alpha\big)\qquad(\text{in }[0,1]).
\end{equation}
Let $X^{\rm F}$ be a nonnegative continuous weak solution to which Theorem~\ref{thm:FGW} applies, for $a=1-\alpha$, $b_F=\Gamma(1-\alpha)b$, $\sigma=\Gamma(1-\alpha)$, $x_0=0$. After passing to the usual augmentation of its filtration (its Brownian motion stays Brownian, and the stochastic integral, a limit in probability of left Riemann sums \cite{RY}, is unchanged), it is a solution with data $(b,1)$ in the sense of Definition~\ref{def:sol}. The computation above applies to every solution with data $(b,1)$, so \eqref{eq:atomformula} holds for $X^{\rm F}$ as well, and $\PP(X^{\rm F}_T=0)>0$ by Theorem~\ref{thm:FGW}. Hence, we have that $\Catom<\infty$. (This uses Theorem~\ref{thm:affine}(c) for $X^{\rm F}$, not uniqueness in law: the affine formula gives every solution the same Laplace transform of $X_T$.) 

\emph{Uniformity:} on a compact subset of $(0,\infty)$ the $\varphi_v$ are continuous and nondecreasing in $v$, and the limit is continuous. Dini's theorem gives uniform convergence along $v\in\N$, and monotonicity in $v$ extends it to $v\to\infty$.

(c)\phantomsection\label{prop:atom_proof_c} Existence was shown in (b). For any solution, the computation of (b) gives \eqref{eq:atomformula} with the now finite $\Catom$.
\end{proof}

\begin{remark}[The value of $\Catom$]\label{rem:Calpha}
Comparing \eqref{eq:atomformula} with the exact formula of Theorem~\ref{thm:FGW} ($a=1-\alpha$, $b_F=\Gamma(1-\alpha)b$, $\sigma=\Gamma(1-\alpha)$, $x_0=0$) gives $\Catom=\dfrac{2(1-2\alpha)\Gamma(\alpha)}{\Gamma(2\alpha)\Gamma(1-\alpha)}$. The proof uses only $\Catom\in(0,\infty)$. The equivalence ``$\varphi_\infty$ finite $\Leftrightarrow$ atom'' is specific to the power kernel (it rests on the scaling (a), which forces $\varphi_\infty(t)=\Catom t^{\alpha-1}$ and hence $\int_0^T\varphi_\infty(s)\dd s<\infty$ as soon as $\varphi_\infty$ is finite). For $k\equiv1$ (Feller's CIR, $\alpha=0$) the Riccati solution is $\varphi_v(t)=v/(1+vt/2)$, so $\varphi_\infty(t)=2/t$ is finite for $t>0$ although $\int_0^T\varphi_\infty(s)\dd s=\infty$ and there is no atom. The finiteness that Theorem~\ref{thm:Q1} needs holds there too (Remark~\ref{rem:calib}).
\end{remark}

\subsection{The first moment: (Q1)}

The next lemma converts a Laplace transform of the form $e^{-\varepsilon\psi}$ into a lower bound for an exceedance probability. It needs $\psi$ only at two arguments, which is what makes \Qone{} uniform in $n$.

\begin{lemma}[Exceedance from the Laplace transform]\label{lem:ineq}
Let $Y\ge0$ be a random variable, $\varepsilon>0$, and $\psi:(0,\infty)\to[0,\infty)$ nondecreasing with $\E e^{-vY}=e^{-\varepsilon\psi(v)}$ for $v>0$. Then for $z>0$,
\[
\PP(Y>z)\ge\varepsilon\Big[\psi(\tfrac1z)-\tfrac12\varepsilon\psi(\tfrac1z)^2-e\big(\psi(\tfrac2z)-\psi(\tfrac1z)\big)\Big].
\]
\end{lemma}

\begin{proof}
Set $\mu:=1/z$. We claim, for $x\ge0$,
\[
\one_{\{x>z\}}\ge(1-e^{-\mu x})-e\,(e^{-\mu x}-e^{-2\mu x}).
\]
For $x>z$ the right side is $\le1$, since $e^{-\mu x}\ge e^{-2\mu x}$. For $x=0$ it is $0$. For $0<x\le z$ put $y=\mu x\in(0,1]$. The right side is $e^{-y}\big((e^y-1)-e(1-e^{-y})\big)=e^{-y}(1-e^{-y})(e^y-e)\le0$. Taking expectations with $x=Y$ and using $\E e^{-\mu Y}=e^{-\varepsilon\psi(\mu)}$, $\E e^{-2\mu Y}=e^{-\varepsilon\psi(2\mu)}$,
\[
\PP(Y>z)\ge\big(1-e^{-\varepsilon\psi(\mu)}\big)-e\big(e^{-\varepsilon\psi(\mu)}-e^{-\varepsilon\psi(2\mu)}\big).
\]
For the first term we use $1-e^{-y}\ge y-\frac12y^2$ for $y\ge0$ (the function $1-e^{-y}-y+\frac12y^2$ vanishes at $0$ and has derivative $e^{-y}-1+y\ge0$), with $y=\varepsilon\psi(\mu)$: $1-e^{-\varepsilon\psi(\mu)}\ge\varepsilon\psi(\mu)-\frac12\varepsilon^2\psi(\mu)^2$. For the second term we use $e^{-p}-e^{-q}=\int_p^qe^{-u}\dd u\le q-p$ for $q\ge p\ge0$, with $p=\varepsilon\psi(\mu)\le q=\varepsilon\psi(2\mu)$ ($\psi$ is nondecreasing): $e^{-\varepsilon\psi(\mu)}-e^{-\varepsilon\psi(2\mu)}\le\varepsilon\big(\psi(2\mu)-\psi(\mu)\big)$. Inserting both bounds and $\mu=1/z$ gives the claim.
\end{proof}

\noindent The next theorem is \Qone{}: a lone pulse immigrant exceeds a fixed small level at time $T$ with probability at least a constant times its mass, uniformly in $n$ and in the birth time $s\in I$. It is the lower bound for $\E H_n$ in Proposition~\ref{prop:EH}. Put
\[
\cQ:=\tfrac14\Catom T^{\alpha-1}.
\]

\begin{theorem}[(Q1) uniformly in $n$]\label{thm:Q1}
Let $(k_n)$ satisfy \Pone{}, and let $\varepsilon_n\to0$, $w_n\to0$ (the specific choice $\varepsilon_n=\etan$, $w_n=\etan^2$ is not needed). There is $\yzero=\yzero(\alpha,T)>0$ such that for every $\y\in(0,\yzero]$ there is $n_0(\y)$ with
\[
\PP(\xt^{n,s}_T>\y)\ge \cQ\,\varepsilon_n\qquad\text{for all }n\ge n_0(\y)\text{ and }s\in I .
\]
\end{theorem}

\begin{proof}
Lemma~\ref{lem:ineq} reduces the claim to window averages of $\varphi^{(n)}_v$ at $v=\frac1\y,\frac2\y$ over windows in $[T/4,T]$. Lemma~\ref{lem:kstab} replaces $k_n$ by $k$, and for small $\y$ both values are close to $\varphi_\infty$.

\emph{Step 1 (the rough kernel).}\phantomsection\label{thm:Q1_proof_step_1} Set $\mathfrak c(z,\tau):=\varphi_{1/z}(\tau)-e(\varphi_{2/z}(\tau)-\varphi_{1/z}(\tau))$ for $z>0$. By Proposition~\ref{prop:atom}(b), as $z\downarrow0$, $\varphi_{1/z}$ and $\varphi_{2/z}$ converge to $\varphi_\infty$ uniformly on $[T/4,T]$, so $\mathfrak c(z,\cdot)\to\varphi_\infty\ge \Catom T^{\alpha-1}$ uniformly on $[T/4,T]$. Choose $\yzero$ with $\mathfrak c(z,\tau)$$\ge\frac34\Catom T^{\alpha-1}$ for $z\le\yzero$ and $\tau\in[T/4,T]$.

\emph{Step 2 (pulses).}\phantomsection\label{thm:Q1_proof_step_2} Fix $\y\le\yzero$ and let $n$ be so large that $w_n\le T/4$. For $s\in I$ the window $W_s:=[T-s-w_n,T-s]$ lies in $[T/4,T]$. By Lemma~\ref{lem:lapK}(a), $\E e^{-v\xt^{n,s}_T}=e^{-\varepsilon_n\psi_{n,s}(v)}$ with $\psi_{n,s}(v):=w_n^{-1}\int_{W_s}\varphi^{(n)}_v$, which is nondecreasing in $v$ by Lemma~\ref{lem:lapK}(b). Lemma~\ref{lem:ineq} gives
\begin{gather*}
\varepsilon_n^{-1}\PP(\xt^{n,s}_T>\y)\ge\frac1{w_n}\int_{W_s}\mathfrak c_n(\y,\tau)\dd\tau-\tfrac12\varepsilon_n\psi_{n,s}(\tfrac1\y)^2,\\
\mathfrak c_n(\y,\tau):=\varphi^{(n)}_{1/\y}(\tau)-e\big(\varphi^{(n)}_{2/\y}(\tau)-\varphi^{(n)}_{1/\y}(\tau)\big).
\end{gather*}
By Lemma~\ref{lem:kstab}(a), $\mathfrak c_n(\y,\cdot)\to \mathfrak c(\y,\cdot)$ uniformly on $[T/4,T]$, so for large $n$ the window average of $\mathfrak c_n(\y,\cdot)$ is at least $\frac12\Catom T^{\alpha-1}$, uniformly in $s\in I$. And $\psi_{n,s}(1/\y)\le\y^{-1}k(T/4)$, since $0\le\varphi^{(n)}_v\le vk_n\le vk$ (the bound $0\le\varphi^{\mathrm k}_v\le v\mathrm k$ after \eqref{eq:ricK}, and \Pone{}), so $\frac12\varepsilon_n\psi_{n,s}(1/\y)^2\le\frac14\Catom T^{\alpha-1}$ for large $n$.
\end{proof}

\noindent The next proposition collects what \Qone{} and Markov's inequality give for the counting functional. Fix $\y\in(0,\yzero]$ and put $n_3:=n_0(\y)$ and
\[
\mu_*:=\y^2\cQ|I| .
\]

\begin{proposition}[Mean of $H_n$]\label{prop:EH}
Let $(k_n)$ satisfy \Pone{} and $\varepsilon_n\to0$, $w_n\to0$. Then for all $n$, $\pi_n(s):=\PP(\xt^{n,s}_T>\y)$ satisfies $\int_I\pi_n\le\varepsilon_nK(T)/\y$, and $\E H_n=\y^2\varepsilon_n^{-1}\int_I\pi_n\le\y\,K(T)$.
For $n\ge n_3$, $\E H_n\ge\mu_*$.
\end{proposition}

\begin{proof}
By Fubini's theorem (Lemma~\ref{lem:pulseshift}), $\E H_n=\y^2\varepsilon_n^{-1}\int_I\pi_n$. By Markov's inequality and Proposition~\ref{prop:wp}(a), $\pi_n(s)\le\E\xt^{n,s}_T/\y=\varepsilon_np_n(T-s)/\y$, and $\int_Ip_n(T-\cdot)\le(K_n*\iota_n)(T)\le K(T)$. The lower bound is Theorem~\ref{thm:Q1}.
\end{proof}

\begin{remark}[\texorpdfstring{Where the atom enters}{Where the atom enters}]\label{rem:noatom}
In the proof of Theorem~\ref{thm:main} the atom enters only through Theorem~\ref{thm:Q1}, i.e.\ through $\Catom<\infty$ (Proposition~\ref{prop:atom}(b)), i.e.\ through the finiteness of the limit Riccati profile $\varphi_\infty$ on $[T/4,T]$. Existence of solutions of \eqref{eq:rcir}, used in Proposition~\ref{prop:red}, is taken from Lemma~\ref{lem:close}(b). In Section~\ref{sec:general} the atom is used once more, and only through its positivity, for the transfer at zeros (Lemma~\ref{lem:atomG}). A proof of \Qone{} that uses neither the atom nor the affine structure, from the forward curve and a kernel-free tail, is given in the forthcoming paper mentioned in the introduction.
\end{remark}

\section{The one-immigrant cost of the mark}\label{sec:M1}

This section proves the cost bound \Mone{}, Corollary~\ref{cor:M1pulse}. Subsections~\ref{subsec:fwd} and \ref{subsec:pp} provide two tools: forward curves, and the domination of pulses by point immigrants.

\subsection{Forward curves}\label{subsec:fwd}

The cost estimate (Lemma~\ref{lem:cost}) replaces the terminal value of an immigrant by its conditional mean at an earlier time. The next lemma computes that conditional mean.

\begin{lemma}[Forward curve]\label{lem:fwd}
Let $x=x^s$ be the point immigrant of mass $\varepsilon$ born at $s<T$, and $t\in[s,T]$. Put
\[
\mathsf w_t(v):=\frac1C\int_t^T\mathrm k(T-v')\,h(v'-v)\dd v'\ \ge0\qquad(s\le v\le t).
\]
Then, a.s.,
\[
\E[x_T\,|\,\cF_t]=\frac{\mathrm k(T-t)}C\,x_t+\int_s^t\mathsf w_t(v)\,x_v\dd v .
\]
The same formula holds for the pulse immigrant $\xt^s$ of mass $\varepsilon$ and width $w$ in place of $x$, for $t\in[s+w,T]$.
\end{lemma}

\begin{proof}
After time $t$ the immigrant solves a linear equation in expectation, driven by the memory it has accumulated before $t$. Its solution is explicit by \eqref{eq:kid}, because $\mathrm k/C$ is the solution of the homogeneous equation started from $1$. We verify the identity against every event of $\cF_t$.
\begin{enumerate}
  \item{(T-i)} For an $\cF_t$-measurable integrable $z_0$ and an $\cF_t$-measurable continuous function $\mathfrak f\ge0$ on $[t,T]$, the function
\[
Z(v):=\frac{\mathrm k(v-t)}Cz_0+\frac1C\int_t^v\mathrm k(v-w)\mathfrak f(w)\dd w
\]
satisfies $Z'(v)=\mathfrak f(v)-aZ(v)+\int_t^vh(v-u)Z(u)\dd u$ on $[t,T]$ and $Z(t)=z_0$. Indeed, differentiating and using $\mathrm k(0)=C$ and \eqref{eq:kid},
\[
Z'(v)=\mathfrak f(v)+\frac{(-a\mathrm k+h*\mathrm k)(v-t)}Cz_0+\frac1C\int_t^v(-a\mathrm k+h*\mathrm k)(v-w)\mathfrak f(w)\dd w ,
\]
and $\int_t^vh(v-u)Z(u)\dd u=\frac{(h*\mathrm k)(v-t)}Cz_0+\frac1C\int_t^v\mathfrak f(w)\int_w^vh(v-u)\mathrm k(u-w)\dd u\dd w$, where the inner integral is $(h*\mathrm k)(v-w)$.
\end{enumerate}

\emph{Step 1 (the equation after $t$).}\phantomsection\label{lem:fwd_proof_step_1} Set $\mathfrak f(u):=\int_s^th(u-r)x_r\dd r$ for $u\ge t$. It is $\cF_t$-measurable, continuous and $\ge0$. By Lemma~\ref{lem:drift}(b), for $v\in[t,T]$,
\[
x_v=x_t+\int_t^v\Big(-ax_u+\mathfrak f(u)+\int_t^uh(u-r)x_r\dd r\Big)\dd u+C\int_t^v\sqrt{x_u}\dd B_u .
\]
Let $Z$ be the function of (T-i) with $z_0=x_t$; it satisfies the same equation without the stochastic integral.

\emph{Step 2 (testing against $\Lambda\in\cF_t$).}\phantomsection\label{lem:fwd_proof_step_2} Fix $\Lambda\in\cF_t$ and put $D(v):=\E[(x_v-Z(v))\one_\Lambda]$ for $v\in[t,T]$. By Proposition~\ref{prop:wp}(c), $\E\sup_{[s,T]}x<\infty$, so $D$ is bounded, the stochastic integral has mean $0$ on $\Lambda$, and Fubini's theorem applies:
\begin{gather*}
D(v)=\int_t^v\Big(-aD(u)+\int_t^uh(u-r)D(r)\dd r\Big)\dd u,\\
\text{so}\qquad|D(v)|\le(a+h(0)T)\int_t^v|D(u)|\dd u .
\end{gather*}
Gr\"onwall's lemma gives $D\equiv0$. Hence $\E[x_T|\cF_t]=Z(T)$.

\emph{Step 3 (the weights).}\phantomsection\label{lem:fwd_proof_step_3} $Z(T)=\frac{\mathrm k(T-t)}Cx_t+\frac1C\int_t^T\mathrm k(T-v')\int_s^th(v'-v)x_v\dd v\dd v'$, and Tonelli's theorem gives the stated form.
\end{proof}

\noindent\emph{Pulses.} For $t\ge s+w$, Lemma~\ref{lem:drift}(a) gives for $\xt^s$ on $[t,T]$ the same equation as in Step~1 (the input $C\vartheta$ vanishes after $s+w$), with $\mathfrak f(u)=\int_s^th(u-r)\xt^s_r\dd r$, and Steps~2--3 apply verbatim (moments by Proposition~\ref{prop:wp}(a)).

\noindent\emph{Sanity check.} For one rate, $h\equiv0$ and $\E[x_T|\cF_t]=x_te^{-\lambda_1(T-t)}$, the conditional mean of the Markov process $\dd x=-\lambda_1x\dd t+C\sqrt x\dd B$. Taking expectations at $t=s$ gives $\E x_T=\varepsilon\mathrm k(T-s)$, as in Proposition~\ref{prop:wp}(c).

\subsection{Pulses below point immigrants}\label{subsec:pp}

The counting functional $H_n$ of Section~\ref{sec:criterion} is built from pulses, while the cost estimate and the L\'evy tail concern point immigrants. Lemma~\ref{lem:win} and the theorem following it show that a pulse lies below the point immigrant of twice its mass born at the same time, outside an event of small probability. It is used in Corollary~\ref{cor:M1pulse}.

\begin{lemma}[Window moments]\label{lem:win}
Let $\varepsilon,w>0$ with $Cw\le\varepsilon$, $s\ge0$, $M\ge1$, and let $\gamma\ge0$ be measurable with $\gamma\le MC$ on $[0,w]$. Let $x\ge0$ be continuous and adapted with $x_t=\varepsilon\gamma(t-s)+\int_s^t\mathrm k(t-v)\sqrt{x_v}\dd B_v$ for $t\in[s,s+w]$ and $\E\sup_{[s,s+w]}x^j<\infty$ for all $j\ge1$. Put
\[
\mathsf I:=\int_s^{s+w}x_u\dd u,\qquad\Sigma:=\sup_{s\le u\le s+w}\Big|\int_s^u\sqrt{x_v}\dd B_v\Big| .
\]
Then for every $j\ge1$: (a) $\|\mathsf I\|_j\le(2M+\mathsf c_j^2)\,\varepsilon Cw$; (b) $\E\Sigma^j\le\mathsf c_j^j\big((2M+\mathsf c_{\max(j/2,1)}^2)\varepsilon Cw\big)^{j/2}$.
\end{lemma}

\begin{proof}
At each fixed time BDG bounds the Volterra stochastic integral by the square root of the mass already spent; Minkowski's inequality integrates this over the window, and $Cw\le\varepsilon$ absorbs the resulting quadratic term. Throughout, $\|Y\|_p:=(\E|Y|^p)^{1/p}$ for $p>0$.

 Since $\mathsf I\le w\sup_{[s,s+w]}x$, the assumption $\E\sup_{[s,s+w]}x^j<\infty$ gives $\|\mathsf I\|_j<\infty$.

\emph{Step 1 (one time).}\phantomsection\label{lem:win_proof_step_1} Fix $u\in[s,s+w]$ and put $N_r:=\int_s^r\mathrm k(u-v)\sqrt{x_v}\dd B_v$, $r\in[s,u]$. This is a continuous martingale with $N_u=\mathcal M_u:=\int_s^u\mathrm k(u-v)\sqrt{x_v}\dd B_v$ and, since $\mathrm k\le\mathrm k(0)=C$ and $[s,u]\subset[s,s+w]$,
\[
\langle N\rangle_u=\int_s^u\mathrm k(u-r)^2x_r\dd r\le C^2\mathsf I .
\]
By the BDG inequality, $\|\mathcal M_u\|_j\le\mathsf c_jC\,\|\mathsf I\|_{j/2}^{1/2}$. By the ordering of $L^p$ spaces (on a domain with finite measure), we have $\|\mathsf I\|_{j/2}\le\|\mathsf I\|_j$. Hence
\begin{equation}\label{eq:win1}
\|\mathcal M_u\|_j\le\mathsf c_jC\,\|\mathsf I\|_j^{1/2}\qquad\text{for every }u\in[s,s+w].
\end{equation}

\emph{Step 2 (integrate).}\phantomsection\label{lem:win_proof_step_2} For $u\in[s,s+w]$ we have $u-s\in[0,w]$, so $\varepsilon\gamma(u-s)\le M\varepsilon C$ and $x_u\le M\varepsilon C+|\mathcal M_u|$. Integrating over the window, $\mathsf I\le M\varepsilon Cw+\int_s^{s+w}|\mathcal M_u|\dd u$. Take $\|\cdot\|_j$ ($j\ge1$): by the triangle inequality and then Minkowski's integral inequality $\|\int_s^{s+w}|\xi_u|\dd u\|_j\le\int_s^{s+w}\|\xi_u\|_j\dd u$, and finally \eqref{eq:win1},
\[
\|\mathsf I\|_j\le M\varepsilon Cw+\int_s^{s+w}\|\mathcal M_u\|_j\dd u\le M\varepsilon Cw+\mathsf c_jCw\,\|\mathsf I\|_j^{1/2}.
\]

\emph{Step 3 (absorb).}\phantomsection\label{lem:win_proof_step_3} Put $z:=\|\mathsf I\|_j$, $a_1:=M\varepsilon Cw$, $a_2:=\mathsf c_jCw$. Step~2 is now phrased as $z\le a_1+a_2z^{1/2}$. Since $(z^{1/2}-a_2)^2\ge0$, $a_2z^{1/2}\le\frac12z+\frac12a_2^2$, so $z\le a_1+\frac12z+\frac12a_2^2$. As $z<\infty$, we may subtract $\frac12z$ and get $z\le2a_1+a_2^2$, i.e.
\[
\|\mathsf I\|_j\le2M\varepsilon Cw+\mathsf c_j^2C^2w^2\le(2M+\mathsf c_j^2)\,\varepsilon Cw,
\]
where $C^2w^2=(Cw)\,Cw\le\varepsilon Cw$ because $Cw\le\varepsilon$. This yields (a).

\emph{Step 4 ((b)).}\phantomsection\label{lem:win_proof_step_4} The martingale $u\mapsto\int_s^u\sqrt{x_v}\dd B_v$ has bracket $\mathsf I$ at time $s+w$, so BDG gives $\E\Sigma^j\le\mathsf c_j^j\,\E\mathsf I^{j/2}$. If $j\ge2$, then $\E\mathsf I^{j/2}=\|\mathsf I\|_{j/2}^{j/2}$ and (a) with $j/2\ge1$ in place of $j$ applies. If $1\le j<2$, Jensen's inequality gives $\E\mathsf I^{j/2}=\|\mathsf I\|_{j/2}^{j/2}\le\|\mathsf I\|_1^{j/2}$, and (a) with $1$ in place of $j$ applies. In both cases $\E\mathsf I^{j/2}\le\big((2M+\mathsf c_{\max(j/2,1)}^2)\varepsilon Cw\big)^{j/2}$, which yields (b).
\end{proof}
\begin{theorem}[Pulses below point immigrants of double mass]\label{thm:pp}
Let $\varepsilon,w>0$ with $Cw\le\varepsilon$, $q\ge2$ and $s\in[0,T-w]$. Let $\xt^s$ be the pulse immigrant of mass $\varepsilon$ and width $w$ and $\xh^s$ the point immigrant of mass $2\varepsilon$, both born at $s$ and driven by $B$. There is an event $\cW^s\in\cF_{s+w}$ such that
\begin{enumerate}[label=(\alph*)]
\item\label{thm:pp_a} a.s.\ on $\cW^s$, $\xt^s\le\xh^s$ on $[s,T]$;
\item\label{thm:pp_b} $\PP\big((\cW^s)^c\big)\le\mathsf C_q\big((aw)^q+(Cw/\varepsilon)^{q/2}\big)$, with $\mathsf C_q:=2\cdot8^q\big((4+\mathsf c_q^2)^q+\mathsf c_q^q(4+\mathsf c_{q/2}^2)^{q/2}\big)$.
\end{enumerate}
\end{theorem}
\begin{proof}
On the window $[s,s+w]$ the pulse rises from $0$ to at most about $C\varepsilon$, and the point immigrant falls from $2C\varepsilon$ by at most a small amount, if the masses spent and the martingale parts are small. Lemma~\ref{lem:win} gives a control on them, making sure they are small. On the good event the pulse lies below the point immigrant on the whole window, so its value at $s+w$ and the memory it carries past $s+w$ are both smaller. Lemma~\ref{lem:cmp} propagates the order. Only $h\ge0$ and $\int h\le a$ are used on the window.

\emph{Step 1 (the good event).}\phantomsection\label{thm:pp_proof_step_1} Both immigrants satisfy the hypotheses of Lemma~\ref{lem:win} on $[s,s+w]$ (recall $Cw\le\varepsilon$): the pulse $\xt^s$ with $\gamma=\mathrm k*w^{-1}\one_{[0,w]}\le C$ and $M=1$, the point immigrant $\xh^s$ with mass $\varepsilon$, $\gamma=2\mathrm k\le2C$ and $M=2$. The moment hypotheses hold by Proposition~\ref{prop:wp}. Write
\[
\tilde{\mathsf I}:=\int_s^{s+w}\xt^s_u\dd u,\quad\tilde\Sigma:=\sup_{s\le u\le s+w}\Big|\int_s^u\sqrt{\xt^s_v}\dd B_v\Big|,\qquad\hat{\mathsf I},\ \hat\Sigma\ \text{likewise for }\xh^s,
\]
and define
\[
\cW^s:=\big\{a\tilde{\mathsf I}\le\tfrac18C\varepsilon\big\}\cap\big\{a\hat{\mathsf I}\le\tfrac18C\varepsilon\big\}\cap\big\{\tilde\Sigma\le\tfrac18\varepsilon\big\}\cap\big\{\hat\Sigma\le\tfrac18\varepsilon\big\}\in\cF_{s+w}.
\]

\emph{Step 2 (order on the window).}\phantomsection\label{thm:pp_proof_step_2} By Lemma~\ref{lem:drift}(a) with $\vartheta=\varepsilon w^{-1}\one_{[s,s+w]}$, and since $\xt^s=0$ on $[0,s]$ (Lemma~\ref{lem:pulseshift}),
\[
\dd\xt^s=\big(C\varepsilon w^{-1}\one_{[s,s+w]}-a\xt^s+h*_s\xt^s\big)\dd t+C\sqrt{\xt^s}\dd B\ \text{ on }[s,\infty),\qquad\xt^s_s=0,
\]
and by Lemma~\ref{lem:drift}(b),
\[
\dd\xh^s=\big(-a\xh^s+h*_s\xh^s\big)\dd t+C\sqrt{\xh^s}\dd B\ \text{ on }[s,\infty),\qquad\xh^s_s=2C\varepsilon .
\]
Both are nonnegative (Proposition~\ref{prop:wp}). Fix $u\in[s,s+w]$ and integrate from $s$ to $u$. The memory term is controlled as follows: for $z\ge0$, by Tonelli's theorem and $\int_0^\infty h(s)\dd s\le a$ (Lemma~\ref{lem:kid}),
\begin{equation}\label{eq:pp-mem}
0\le\int_s^u(h*_sz)(v)\dd v=\int_s^uz_r\int_r^uh(v-r)\dd v\dd r\le a\int_s^{s+w}z_r\dd r .
\end{equation}
\emph{Pulse:} drop $-a\int_s^u\xt^s\le0$, use $\int_s^uC\varepsilon w^{-1}\one_{[s,s+w]}\le C\varepsilon$, \eqref{eq:pp-mem} with $z=\xt^s$, and $|\int_s^u\sqrt{\xt^s}\dd B|\le\tilde\Sigma$.

\emph{Point immigrant:} drop $\int_s^u(h*_s\xh^s)\ge0$, use $a\int_s^u\xh^s\le a\hat{\mathsf I}$ and $|\int_s^u\sqrt{\xh^s}\dd B|\le\hat\Sigma$. On $\cW^s$ this gives, for all $u\in[s,s+w]$,
\[
\xt^s_u\le C\varepsilon+a\tilde{\mathsf I}+C\tilde\Sigma\le\tfrac54C\varepsilon,\qquad\xh^s_u\ge2C\varepsilon-a\hat{\mathsf I}-C\hat\Sigma\ge\tfrac74C\varepsilon .
\]

\emph{Step 3 (after the window).}\phantomsection\label{thm:pp_proof_step_3} Put $t_0:=s+w$. Splitting $h*_s$ at $t_0$, on $[t_0,T]$ both immigrants have the form of Lemma~\ref{lem:cmp} with $\bar a=a$, $\bar C=C$, $\mathfrak h=h$ and the forcings $\tilde g(t):=\int_s^{t_0}h(t-u)\xt^s_u\dd u$, $\hat g(t):=\int_s^{t_0}h(t-u)\xh^s_u\dd u$ (the pulse density vanishes after $t_0$). Both forcings are continuous and progressive. On $\cW^s$, Step~2 and $h\ge0$ give $\xt^s_{t_0}\le\xh^s_{t_0}$ and $\tilde g\le\hat g$. Lemma~\ref{lem:cmp} with $\Lambda=\cW^s$ gives (a).

\emph{Step 4 ((b)).}\phantomsection\label{thm:pp_proof_step_4} By Markov's inequality $\PP(Y>c)\le c^{-q}\E Y^q$ ($Y\ge0$, $c>0$) and Lemma~\ref{lem:win}(a) with $j=q$ and $M\le2$,
\[
\PP(a\tilde{\mathsf I}>\tfrac18C\varepsilon)+\PP(a\hat{\mathsf I}>\tfrac18C\varepsilon)\le2\Big(\frac{8a}{C\varepsilon}\Big)^q\big((4+\mathsf c_q^2)\varepsilon Cw\big)^q=2\cdot8^q(4+\mathsf c_q^2)^q(aw)^q ;
\]
by Markov's inequality and Lemma~\ref{lem:win}(b) with $j=q\ge2$ (so $\max(q/2,1)=q/2$),
\[
\PP(\tilde\Sigma>\tfrac18\varepsilon)+\PP(\hat\Sigma>\tfrac18\varepsilon)\le2\Big(\frac8\varepsilon\Big)^q\mathsf c_q^q\big((4+\mathsf c_{q/2}^2)\varepsilon Cw\big)^{q/2}=2\cdot8^q\mathsf c_q^q(4+\mathsf c_{q/2}^2)^{q/2}\Big(\frac{Cw}\varepsilon\Big)^{q/2}.
\]
By the union bound, $\PP((\cW^s)^c)$ is at most the sum of the four probabilities, which gives (b). (If $a=0$ the first two events are certain.)
\end{proof}

\subsection{\texorpdfstring{Killing and the cost of the mark}{Killing and the cost of the mark}}

In this subsection we return to one finite exponential sum $\mathrm k$ (notation of Section~\ref{sec:markov}). For a point immigrant $x=x^s$ of mass $\varepsilon$ born at $s<T$ put $\tau_s:=T-s$ and let
\[
S(\ell):=\int_s^{s+\ell}x_v\dd v,\qquad\ell\ge0,
\]
be its integrated mass up to the lag $\ell$. The aim of this subsection is to show that an immigrant whose integrated mass up to a lag $\ell$ is small carries little mean to time $T$, i.e.\ to bound $\E\big[x_T\one_{\{S(\ell)<\m\}}\big]$ (Lemma~\ref{lem:cost}).

\emph{Why the early path is what matters.} The mean at time $T$ is a weighted integral of the past path: by Lemma~\ref{lem:fwd}, $\E[x_T|\cF_t]$ is a nonnegative linear combination of $x_t$ and of the values $x_v$, $v\in[s,t]$. Since $S$ is nondecreasing, on $\{S(\ell)<\m\}$ every value $x_v$ with $v\le s+\ell$ is taken at a time at which the integrated mass $S(v-s)$ is still below $\m$. So the quantity to control is the mass that the immigrant carries while its integrated mass is below $\m$. Substituting $\dd S(\sigma)=x_{s+\sigma}\dd\sigma$, this is, pathwise,
\[
\int_0^Rx_{s+\sigma}\one_{\{S(\sigma)<\m\}}\dd\sigma=\min\big(S(R),\m\big)\le\m .
\]
In mean it is much smaller than $\m$: the integrated mass of an immigrant of mass $\varepsilon$ has a $\frac12$-stable tail, $\PP(S(R)\ge v)\le \cS\varepsilon v^{-1/2}$ (Lemma~\ref{lem:levy}(b)), so $\E\min(S(R),\m)=\int_0^\m\PP(S(R)>v)\dd v\le2\cS\varepsilon\sqrt\m$.

\emph{Killing.} We replace the indicator $\one_{\{S(\sigma)<\m\}}$ by the smooth weight $e^{-\theta S(\sigma)}$, $\theta>0$, which has the following probabilistic meaning. Let $Z_\theta$ be an exponential variable with rate $\theta>0$, independent of everything else, and kill the immigrant at the moment its integrated mass reaches $Z_\theta$, i.e.\ at rate $\theta$ per unit of integrated mass (not per unit of time). Given the path, the immigrant is still alive at lag $\sigma$ with probability $\PP(Z_\theta>S(\sigma)\,|\,x)=e^{-\theta S(\sigma)}$. Its mean while alive at lag $\sigma$ is therefore $\cE_\theta(\sigma):=\E[x_{s+\sigma}e^{-\theta S(\sigma)}]$, and the total mass it carries before it is killed is $\int_0^\infty\cE_\theta(\sigma)\dd\sigma=\E\min(S(\infty),Z_\theta)$. With $\theta=1/\m$, killing plays the role of the truncation at $\m$ above, since $\one_{\{z<\m\}}\le e\,e^{-z/\m}$: pathwise, $\int_0^Rx_{s+\sigma}\one_{\{S(\sigma)<\m\}}\dd\sigma\le e\int_0^Rx_{s+\sigma}e^{-S(\sigma)/\m}\dd\sigma$, and the mean of the right side is $e\int_0^R\cE_{1/\m}(\sigma)\dd\sigma$, which Lemma~\ref{lem:kill} computes. In the proof of Lemma~\ref{lem:cost} the indicator is replaced in exactly this way (step~(iii) of Step~1).

\emph{Why the exponential.} Two properties make the killed version convenient. First, $\sigma\mapsto e^{-\theta S(\sigma)}$ has derivative $-\theta x_{s+\sigma}e^{-\theta S(\sigma)}$, so the killed occupation integral is an exact derivative and equals $(1-e^{-\theta S(R)})/\theta$ pathwise. Its mean is then given by the Laplace transform of $S$, for which Lemma~\ref{lem:levy}(b) gives a bound with an explicit constant that does not depend on the kernel. Second, the weight $e^{-\theta S(\sigma)}$ attaches to each value $x_{s+\sigma}$ separately and is monotone in $\sigma$, so it passes through the forward-curve representation by Tonelli's theorem (Steps~1--2 of the proof of Lemma~\ref{lem:cost}). The next lemma is this kernel-free input.

\begin{lemma}[Killed occupation integral]\label{lem:kill}
For $\theta>0$ and $\sigma\ge0$ put $\cE_\theta(\sigma):=\E[x_{s+\sigma}e^{-\theta S(\sigma)}]$. Then for every $R\in(0,\infty]$,
\[
\int_0^R\cE_\theta(\sigma)\dd\sigma=\frac{1-\E e^{-\theta S(R)}}\theta\le\varepsilon\sqrt{\frac2\theta}.
\]
\end{lemma}

\begin{proof}
$x$ is continuous and nonnegative (Proposition~\ref{prop:wp}(c)), so $\sigma\mapsto e^{-\theta S(\sigma)}$ is $C^1$ with derivative $-\theta x_{s+\sigma}e^{-\theta S(\sigma)}$. For $R<\infty$, $1-e^{-\theta S(R)}=\theta\int_0^Rx_{s+\sigma}e^{-\theta S(\sigma)}\dd\sigma$ pathwise. Take expectations (Tonelli). By Lemma~\ref{lem:levy}(b), $\E e^{-\theta S(R)}\ge e^{-\varepsilon\sqrt{2\theta}}$, and $1-e^{-p}\le p$. For $R=\infty$ let $R\uparrow\infty$ on both sides (monotone convergence).
\end{proof}

The interpretation is the following: Since $\E x_{s+\sigma}=\varepsilon\mathrm k(\sigma)$, the unkilled integral is $\varepsilon \mathrm K(R)$. Killing at rate $\theta=1/\m$ leaves at most $\varepsilon\sqrt{2\m}$, regardless of the kernel: an immigrant carries mean only while its mass is of order at most $\m$.

\noindent The next lemma bounds the mean at time $T$ carried by paths whose mass up to the lag $\ell$ is small. It is used in Theorem~\ref{thm:M1}. Mass accumulated just before the mark time has a singular forward weight. Averaging the mark time over $[\ell/2,\ell]$ makes that weight integrable.
\begin{lemma}[Cost of a small early mass]\label{lem:cost}
For $0<\ell\le\tau_s/2$ and $\m>0$,
\[
\E\big[x_T\one_{\{S(\ell)<\m\}}\big]\le2\sqrt2e\,\varepsilon\sqrt\m\,\Big(\frac{\mathrm k(\tau_s-\ell)}{C\ell}+\frac{e^2\mathrm k(\tau_s/4)}{\mathrm K(\ell)}+\frac{h(\tau_s/4)\,\mathrm K(\tau_s)}C\Big).
\]
\end{lemma}

\begin{proof}
At a lag $\ell'\in[\ell/2,\ell]$ the event $\{S(\ell)<\m\}$ is contained in $\{S(\ell')<\m\}\in\cF_{s+\ell'}$, so $x_T$ may be replaced by its forward curve at $s+\ell'$, which is linear in the path of $x$ on $[s,s+\ell']$ (Lemma~\ref{lem:fwd}). The indicator $\one_{\{S(\ell')<\m\}}$ is replaced by $e\cdot e^{-S(\ell')/\m}$, and each value $x_v$ then meets a factor $e^{-S(v-s)/\m}$, which is the subject of Lemma~\ref{lem:kill}. Averaging over $\ell'$ makes the forward weight of recent mass integrable.

\emph{Step 1 (one lag).}\phantomsection\label{lem:cost_proof_step_1} Throughout, $\cE:=\cE_{1/\m}$ is the killed mean of Lemma~\ref{lem:kill} with $\theta=1/\m$. Fix $\ell'\in[\ell/2,\ell]$ and $t:=s+\ell'<T$. We bound the left side of the lemma in four steps: we enlarge the event, condition on $\cF_t$, replace the indicator by its smooth version, and move the smooth weight to the individual values of the path.

(i)\phantomsection\label{lem:cost_proof_step_1_i}~\emph{Enlarging the event.} Since $S$ is nondecreasing and $\ell'\le\ell$, we have $\{S(\ell)<\m\}\subset\{S(\ell')<\m\}$, i.e.\ $\one_{\{S(\ell)<\m\}}\le\one_{\{S(\ell')<\m\}}$. Since $x_T\ge0$, this yields $\E\big[x_T\one_{\{S(\ell)<\m\}}\big]\le\E\big[x_T\one_{\{S(\ell')<\m\}}\big]$.

(ii)\phantomsection\label{lem:cost_proof_step_1_ii}~\emph{Conditioning.} The event $\{S(\ell')<\m\}$ is determined by the path of $x$ on $[s,t]$, so it lies in $\cF_t$. Since $x_T$ is integrable ($\E x_T=\varepsilon\mathrm k(\tau_s)<\infty$), the defining property of conditional expectation gives $\E\big[x_T\one_{\{S(\ell')<\m\}}\big]=\E\big[\E[x_T|\cF_t]\,\one_{\{S(\ell')<\m\}}\big]$. By Lemma~\ref{lem:fwd}, $\E[x_T|\cF_t]$ is a nonnegative linear combination of $x_t$ and of the values $x_v$, $v\in[s,t]$.

(iii)\phantomsection\label{lem:cost_proof_step_1_iii}~\emph{Smoothing the indicator.} The indicator $\one_{\{S(\ell')<\m\}}$ on the right of (ii) is now replaced by the smooth weight $e^{-S(\ell')/\m}$ of the killing picture (before Lemma~\ref{lem:kill}). For $z\ge0$,
\begin{equation}\label{eq:cost-ind}
\one_{\{z<\m\}}\le e\,e^{-z/\m},
\end{equation}
since the right side is at least $e\cdot e^{-1}=1$ for $z<\m$. Applying \eqref{eq:cost-ind} with $z=S(\ell')$, and using $\E[x_T|\cF_t]\ge0$, (i) and (ii) give
\begin{align*}
\E\big[x_T\one_{\{S(\ell)<\m\}}\big]&\le\E\big[\E[x_T|\cF_t]\,\one_{\{S(\ell')<\m\}}\big]\\
&\le e\,\E\Big[\Big(\frac{\mathrm k(T-t)}Cx_t+\int_s^t\mathsf w_t(v)x_v\dd v\Big)e^{-S(\ell')/\m}\Big].
\end{align*}
(iv)\phantomsection\label{lem:cost_proof_step_1_iv}~\emph{Moving the weight.} The weight $e^{-S(\ell')/\m}$ is evaluated at the end time $t$, but it can be moved to the time of each value of the path: $S$ is nondecreasing, so $e^{-S(\ell')/\m}\le e^{-S(v-s)/\m}$ for $v\in[s,t]$. Each value $x_{s+\sigma}$ then carries its own weight $e^{-S(\sigma)/\m}$, and $\E[x_{s+\sigma}e^{-S(\sigma)/\m}]=\cE(\sigma)$ is exactly the killed mean of Lemma~\ref{lem:kill}. Using this in the integral term, substituting $v=s+\sigma$ and applying Tonelli's theorem ($\mathsf w_t\ge0$, $x\ge0$),
\[
\E\big[x_T\one_{\{S(\ell)<\m\}}\big]\le e\Big(\frac{\mathrm k(T-t)}C\cE(\ell')+\int_0^{\ell'}\mathsf w_{s+\ell'}(s+\sigma)\cE(\sigma)\dd\sigma\Big).
\]
\emph{Step 2 (average over the lag).}\phantomsection\label{lem:cost_proof_step_2} Average over $\ell'\in[\ell/2,\ell]$ with density $2/\ell$. Since $\mathrm k$ is nonincreasing, $\mathrm k(T-s-\ell')\le\mathrm k(\tau_s-\ell)$. By Tonelli's theorem,
\begin{gather*}
\E\big[x_T\one_{\{S(\ell)<\m\}}\big]\le\frac{2e}\ell\Big(\frac{\mathrm k(\tau_s-\ell)}C\int_{\ell/2}^\ell\cE(\sigma)\dd \sigma+\int_0^\ell\mathsf W_\ell(\sigma)\cE(\sigma)\dd\sigma\Big),\\
\mathsf W_\ell(\sigma):=\int_{\max(\sigma,\ell/2)}^\ell\mathsf w_{s+\ell'}(s+\sigma)\dd\ell'.
\end{gather*}
\emph{Step 3 (the averaged weight).}\phantomsection\label{lem:cost_proof_step_3} Fix $\sigma\in[0,\ell]$ and put $L:=\tau_s-\sigma\ge\tau_s-\ell\ge\tau_s/2$. Extend the $\ell'$-integral to $[\sigma,\ell]$, insert the definition of $\mathsf w$ (Lemma~\ref{lem:fwd}), substitute $v'=s+\sigma+z$, and use Tonelli's theorem. Since for fixed $z$, the set of $\ell'\in[\sigma,\ell]$ with $\ell'-\sigma\le z$ has length $\min(z,\ell-\sigma)$,
\[
\mathsf W_\ell(\sigma)\le\frac1C\int_\sigma^\ell\int_{\ell'-\sigma}^L\mathrm k(L-z)h(z)\dd z\dd\ell'=\frac1C\int_0^L\mathrm k(L-z)h(z)\min(z,\ell-\sigma)\dd z .
\]
On $z\le L/2$: $\mathrm k(L-z)\le\mathrm k(L/2)\le\mathrm k(\tau_s/4)$, and $\min(z,\ell-\sigma)\le\min(z,\ell)$. The remaining integral of $h$ is controlled by Lemma~\ref{lem:bern}: writing $\min(z,\ell)=\int_0^\ell\one_{\{z'<z\}}\dd z'$ and using Tonelli's theorem,
\begin{equation}\label{eq:cost-hmin}
\int_0^\infty h(z)\min(z,\ell)\dd z=\int_0^\ell\bar H(z')\dd z'\le C\int_0^\ell\Theta\le\frac{Ce^2\ell}{\mathrm K(\ell)},
\end{equation}
where $\bar H\le C\Theta$ holds by the definition of $\Theta$ (as $\rho_0\ge0$) and the last step is Lemma~\ref{lem:bern}(b). So this part is at most $\mathrm k(\tau_s/4)e^2\ell/\mathrm K(\ell)$. On $z\in[L/2,L]$: $h(z)\le h(\tau_s/4)$ ($h$ nonincreasing, $L/2\ge\tau_s/4$), $\min(z,\ell-\sigma)\le\ell$ and $\int_{L/2}^L\mathrm k(L-z)\dd z\le \mathrm K(\tau_s)$, so this part is at most $\ell h(\tau_s/4)\mathrm K(\tau_s)/C$. Hence
\[
\sup_{\sigma\in[0,\ell]}\mathsf W_\ell(\sigma)\le\ell\Big(\frac{e^2\mathrm k(\tau_s/4)}{\mathrm K(\ell)}+\frac{h(\tau_s/4)\mathrm K(\tau_s)}C\Big).
\]
\emph{Step 4 (conclusion).}\phantomsection\label{lem:cost_proof_step_4} Both integrals in Step~2 are bounded by the total killed mass. Lemma~\ref{lem:kill} with $\theta=1/\m$ and $R=\infty$ gives
\begin{equation}\label{eq:cost-total}
\int_0^\infty\cE(\sigma)\dd\sigma\le\varepsilon\sqrt{2\m}=\sqrt2\,\varepsilon\sqrt\m .
\end{equation}
Since $\cE\ge0$, the first integral in Step~2 satisfies
\[
\int_{\ell/2}^\ell\cE(\sigma)\dd\sigma\le\int_0^\infty\cE(\sigma)\dd\sigma\le\sqrt2\,\varepsilon\sqrt\m .
\]
For the second integral we take the supremum of the weight out and use Step~3:
\[
\int_0^\ell\mathsf W_\ell(\sigma)\cE(\sigma)\dd\sigma\le\sup_{\sigma\in[0,\ell]}\mathsf W_\ell(\sigma)\int_0^\infty\cE(\sigma)\dd\sigma\le\ell\Big(\frac{e^2\mathrm k(\tau_s/4)}{\mathrm K(\ell)}+\frac{h(\tau_s/4)\mathrm K(\tau_s)}C\Big)\sqrt2\,\varepsilon\sqrt\m .
\]
Inserting both bounds in Step~2 gives
\[
\E\big[x_T\one_{\{S(\ell)<\m\}}\big]\le\frac{2e}\ell\,\sqrt2\,\varepsilon\sqrt\m\,\Big(\frac{\mathrm k(\tau_s-\ell)}C+\ell\,\frac{e^2\mathrm k(\tau_s/4)}{\mathrm K(\ell)}+\ell\,\frac{h(\tau_s/4)\mathrm K(\tau_s)}C\Big),
\]
and multiplying the factor $\frac{2e}\ell$ into the bracket gives the claim, with constant $2\sqrt2e$: the first term becomes $\frac{\mathrm k(\tau_s-\ell)}{C\ell}$, while in the other two the factor $\ell$ cancels.
\end{proof}

For $\mathrm k=k_n$ and $\etan\le\ell\le T/4$ the three terms are of order $\ell^{-1}/C_n\le\ell^{\alpha-1}$, $\ell^{\alpha-1}$ and $1$. The middle one is the revival weight per unit of mass at the scale $\ell$. The lemma says that an immigrant whose mass up to $\ell$ is below $\m$ carries at most $\int_0^\m(\varepsilon v^{-3/2})(v\ell^{\alpha-1})\dd v\asymp\varepsilon\sqrt\m\ell^{\alpha-1}$ of mean: L\'evy density of the early mass times linear revival. For $\mathrm k\equiv C$ ($h\equiv0$) the bound becomes $2\sqrt2e(1+e^2)\varepsilon\sqrt\m/\ell$.

The next theorem is the one-immigrant cost of the mass-profile mark, uniformly along a family with \Pone{} and \Ponef{}. Fix $T>0$ and put
\[
\ell_0:=T/4,\qquad\ell_k:=2^{-k}\ell_0,\qquad J_n:=\max\{k\ge0:\ell_k\ge\etan\}\quad(\etan\le T/4).
\]
For $\kappa>0$ and $u\in(0,1]$, and a point immigrant $\xh^{n,s}$ of mass $\hat\varepsilon_n$ for $k_n$ with $S^{n,s}(\ell):=\int_s^{s+\ell}\xh^{n,s}(r)\dd r$, the mark is
\[
E^{n,u}_s:=\bigcap_{k=0}^{J_n}\big\{S^{n,s}(\ell_k)\ge u\,\ell_k^\kappa\big\}.
\]

\begin{theorem}[Cost of the mass-profile mark]\label{thm:M1}
Let $(k_n)$ satisfy \Pone{} and \Ponef{}, let $\kappa>2-2\alpha$, $u\in(0,1]$, $\chi:=\frac\kappa2+\alpha-1>0$, and let $\hat\varepsilon_n>0$ be arbitrary. Put
\[
h^\sharp:=\frac{16e^2}{T\cflat(T/16)^{1-\alpha}},\qquad\Aone:=2\sqrt2e\Big(k(T/4)+\frac{e^2k(T/8)}{\cflat}+(T/4)^{1-\alpha}K(T)h^\sharp\Big).
\]
Then for $n\ge n_\flat$ with $\etan\le T/16$, every $s\in I=[0,\frac{T}{2}]$ and every $\y>0$:
\begin{enumerate}[label=(\alph*)]
\item\label{thm:M1_a} $\E\big[\xh^{n,s}_T\one_{\{S^{n,s}(\ell)<\m\}}\big]\le\Aone\hat\varepsilon_n\sqrt\m\,\ell^{\alpha-1}$ for all $\ell\in[\etan,T/4]$ and $\m>0$;
\item\label{thm:M1_b} $\PP\big(\{\xh^{n,s}_T>\y\}\cap (E^{n,u}_s)^c\big)\le\dfrac{\Aone\ell_0^\chi}{\y(1-2^{-\chi})}\,\hat\varepsilon_n\sqrt u$.
\end{enumerate}
\end{theorem}

\begin{proof}
\emph{Step 1 (the memory constant).}\phantomsection\label{thm:M1_proof_step_1} By Lemma~\ref{lem:bern}(c) for $k_n$ at $t=T/8$, and \Ponef{} at $T/16\in[\etan,T]$, $h_n(T/8)/C_n\le16e^2/(TK_n(T/16))\le h^\sharp$.

\emph{Step 2 ((a)).}\phantomsection\label{thm:M1_proof_step_2} Let $s\in I=[0,T/2]$, so the remaining time $\tau_s=T-s$ (defined before Lemma~\ref{lem:kill}) lies in $[T/2,T]$, and $\ell\le T/4\le\tau_s/2$. We apply Lemma~\ref{lem:cost} to $k_n$. By \Pone{} and monotonicity of $k$ and $h_n$: $k_n(\tau_s-\ell)\le k(T/4)$, $k_n(\tau_s/4)\le k(T/8)$, $K_n(\tau_s)\le K(T)$, $h_n(\tau_s/4)\le h_n(T/8)$. We now bound each of the three terms in the bracket of Lemma~\ref{lem:cost} by a constant times $\ell^{\alpha-1}$.
\begin{itemize}
\item \emph{First term.} Since $C_n=\etan^{-\alpha}$ and $\ell\ge\etan$, we have $1/(C_n\ell)=\etan^\alpha/\ell\le\ell^{\alpha-1}$, so $\dfrac{k_n(\tau_s-\ell)}{C_n\ell}\le k(T/4)\,\ell^{\alpha-1}$.
\item \emph{Second term.} By \Ponef{}, $1/K_n(\ell)\le\ell^{\alpha-1}/\cflat$, so $\dfrac{e^2k_n(\tau_s/4)}{K_n(\ell)}\le\dfrac{e^2k(T/8)}{\cflat}\,\ell^{\alpha-1}$.
\item \emph{Third term.} By Step~1, $h_n(\tau_s/4)/C_n\le h_n(T/8)/C_n\le h^\sharp$, and $1\le(T/4)^{1-\alpha}\ell^{\alpha-1}$ since $\ell\le T/4$, so $\dfrac{h_n(\tau_s/4)K_n(\tau_s)}{C_n}\le h^\sharp K(T)\le(T/4)^{1-\alpha}K(T)h^\sharp\,\ell^{\alpha-1}$.
\end{itemize}
Adding the three bounds and multiplying by the prefactor $2\sqrt2e\,\hat\varepsilon_n\sqrt\m$ of Lemma~\ref{lem:cost} gives
\begin{align*}
\E\big[\xh^{n,s}_T\one_{\{S^{n,s}(\ell)<\m\}}\big]&\le2\sqrt2e\Big(k(T/4)+\frac{e^2k(T/8)}{\cflat}+(T/4)^{1-\alpha}K(T)h^\sharp\Big)\hat\varepsilon_n\sqrt\m\,\ell^{\alpha-1}\\
&=\Aone\hat\varepsilon_n\sqrt\m\,\ell^{\alpha-1},
\end{align*}
which yields (a).

\emph{Step 3 ((b)).}\phantomsection\label{thm:M1_proof_step_3} Set $\m_k:=u\ell_k^\kappa$ for $0\le k\le J_n$. The lags satisfy $\ell_k\in[\etan,T/4]$: $\ell_0=T/4$, and $\ell_k\ge\ell_{J_n}\ge\etan$ by the definition of $J_n$. So (a) applies at each lag $\ell=\ell_k$ with $\m=\m_k$.

By the definition of the mark, $(E^{n,u}_s)^c=\bigcup_{k=0}^{J_n}\{S^{n,s}(\ell_k)<\m_k\}$, so
\[
\PP\big(\{\xh^{n,s}_T>\y\}\cap (E^{n,u}_s)^c\big)\le\sum_{k=0}^{J_n}\E\big[\one_{\{\xh^{n,s}_T>\y\}}\one_{\{S^{n,s}(\ell_k)<\m_k\}}\big].
\]
Since $\xh^{n,s}_T\ge0$, we have $\one_{\{\xh^{n,s}_T>\y\}}\le\xh^{n,s}_T/\y$ pointwise. Multiplying by $\one_{\{S^{n,s}(\ell_k)<\m_k\}}$ and taking expectations, then using (a), gives for each $k$
\[
\E\big[\one_{\{\xh^{n,s}_T>\y\}}\one_{\{S^{n,s}(\ell_k)<\m_k\}}\big]\le\frac1\y\,\E\big[\xh^{n,s}_T\one_{\{S^{n,s}(\ell_k)<\m_k\}}\big]\le\frac{\Aone\hat\varepsilon_n}\y\sqrt{u\ell_k^\kappa}\,\ell_k^{\alpha-1}=\frac{\Aone\hat\varepsilon_n\sqrt u}\y\,\ell_k^\chi,
\]
where $\chi=\frac\kappa2+\alpha-1$.

Since $\ell_k=2^{-k}\ell_0$ and $\chi>0$, $\sum_{k=0}^{J_n}\ell_k^\chi\le\ell_0^\chi\sum_{k\ge0}2^{-k\chi}=\ell_0^\chi/(1-2^{-\chi})$. Summing the bound of the previous step over $k$ gives
\[
\PP\big(\{\xh^{n,s}_T>\y\}\cap (E^{n,u}_s)^c\big)\le\frac{\Aone\ell_0^\chi}{\y(1-2^{-\chi})}\,\hat\varepsilon_n\sqrt u .\qedhere
\]
\end{proof}

\noindent The counting functional is built from pulses, not point immigrants. The next corollary defines the mark through the point immigrant of double mass born at the same time, which is a functional of the same Brownian increments and, by Theorem~\ref{thm:pp}, lies above the pulse outside a small event.

\begin{corollary}[Cost of the mark for pulses]\label{cor:M1pulse}
Let $(k_n)$ satisfy \Pone{}, \Ponef{}, \Ptwo{}, let $\varepsilon_n=\etan$, $w_n=\etan^2$, $\y>0$, $\kappa>2-2\alpha$, $u\in(0,1]$, and let $E^{n,u}_s$ be the mark of Theorem~\ref{thm:M1} for the point immigrants $\xh^{n,s}$ of mass $\hat\varepsilon_n:=2\varepsilon_n$. Then $(E^{n,u}_s)_{s\in I}$ is a mark (in the sense of Lemma~\ref{lem:markPZ}), $E^{n,u}_s=\{\Psi'_n(B_{s+\cdot}-B_s)\in A_n\}$ for a Borel map $\Psi'_n$ and a Borel set $A_n$, and
\begin{gather*}
\limsup_{n\to\infty}\beta_n(u)\le\Bone\sqrt u,\qquad\beta_n(u):=\frac1{\varepsilon_n}\int_I\PP\big(\{\xt^{n,s}_T>\y\}\cap (E^{n,u}_s)^c\big)\dd s,\\
\Bone:=\frac{2\Aone|I|\ell_0^\chi}{\y(1-2^{-\chi})}.
\end{gather*}
\end{corollary}

\begin{proof}
\emph{Step 1 (the mark).}\phantomsection\label{cor:M1pulse_proof_step_1} We show that $E^{n,u}_s$ is a Borel function of the increments $B_{s+\cdot}-B_s$, and that $(s,\omega)\mapsto\one_{E^{n,u}_s}(\omega)$ is jointly measurable.

\emph{(i) The mark as a function of the increments.}\phantomsection\label{cor:M1pulse_proof_step_1_i} By Proposition~\ref{prop:wp}(c) with mass $2\varepsilon_n$, there is a Borel map $\Psi^{\rm pt}_{2\varepsilon_n}:C([0,\infty))\to C([0,\infty))$ with $\xh^{n,s}_{s+\cdot}=\Psi^{\rm pt}_{2\varepsilon_n}(B_{s+\cdot}-B_s)$ a.s. For $\ell>0$ let
\[
\mathcal I_\ell:C([0,\infty))\to\R,\qquad\mathcal I_\ell(z):=\int_0^\ell z(r)\dd r .
\]
Each $\mathcal I_\ell$ is a real-valued map, and it is continuous for the topology of locally uniform convergence, since $|\mathcal I_\ell(z)-\mathcal I_\ell(z')|\le\ell\sup_{[0,\ell]}|z-z'|$. The integrated mass is $S^{n,s}(\ell)=\int_0^\ell\xh^{n,s}_{s+r}\dd r=\mathcal I_\ell(\xh^{n,s}_{s+\cdot})$. Put
\[
\Psi'_n:=\big(\mathcal I_{\ell_0},\dots,\mathcal I_{\ell_{J_n}}\big)\circ\Psi^{\rm pt}_{2\varepsilon_n}:C([0,\infty))\to\R^{J_n+1},\qquad A_n:=\prod_{k=0}^{J_n}\big[u\,\ell_k^\kappa,\infty\big).
\]
Then $\Psi'_n$ is Borel, $A_n$ is closed, and $E^{n,u}_s=\{\Psi'_n(B_{s+\cdot}-B_s)\in A_n\}$ up to a null set. We take the right side as the definition of $E^{n,u}_s$. This changes the event only on a null set and does not affect any probability below

\emph{(ii) Joint measurability.}\phantomsection\label{cor:M1pulse_proof_step_1_ii} The map $(s,\omega)\mapsto B_{s+\cdot}(\omega)-B_s(\omega)\in C([0,\infty))$ is continuous in $s$ for each $\omega$, since $B(\omega)$ is continuous, and measurable in $\omega$ for each $s$. As $C([0,\infty))$ is a separable metric space, such a map is jointly measurable on $I\times\Omega$. Composing it with the Borel function $\one_{A_n}\circ\Psi'_n$ shows that $(s,\omega)\mapsto\one_{E^{n,u}_s}(\omega)$ is jointly measurable. So $(E^{n,u}_s)_{s\in I}$ is a mark in the sense of Definition~\ref{def:mark}.

\emph{Step 2 (pulse below point immigrant).}\phantomsection\label{cor:M1pulse_proof_step_2} Fix $q>2/(1-\alpha)$ (so $q>2$). For $n$ with $\etan\le\min(1,T/4)$: $C_nw_n=\etan^{2-\alpha}\le\etan=\varepsilon_n$, $s\le T/2\le T-w_n$, $a_nw_n=a_n\etan\cdot\etan\le a_*\etan$ by \Ptwo{}, and $C_nw_n/\varepsilon_n=\etan^{1-\alpha}$. So the hypotheses of Theorem~\ref{thm:pp} hold with $\varepsilon=\varepsilon_n$, $w=w_n$, $C=C_n$ and $a=a_n$. Let $\cW^s\in\cF_{s+w_n}$ be the event of that theorem: on it, the masses spent and the martingale parts of both immigrants on the window $[s,s+w_n]$ are small (Step~1 of its proof). By Theorem~\ref{thm:pp}(a), $\xt^{n,s}\le\xh^{n,s}$ on $[s,T]$ a.s.\ on $\cW^s$. By Theorem~\ref{thm:pp}(b), inserting $a_nw_n\le a_*\etan$ and $C_nw_n/\varepsilon_n=\etan^{1-\alpha}$,
\[
\PP\big((\cW^s)^c\big)\le\mathsf C_q\big((a_nw_n)^q+(C_nw_n/\varepsilon_n)^{q/2}\big)\le\mathsf C_q\big((a_*\etan)^q+\etan^{(1-\alpha)q/2}\big)=:\delta'_n .
\]
Since $\{\xt^{n,s}_T>\y\}\cap\cW^s\subset\{\xh^{n,s}_T>\y\}$ up to a null set,
\[
\PP\big(\{\xt^{n,s}_T>\y\}\cap (E^{n,u}_s)^c\big)\le\PP\big(\{\xh^{n,s}_T>\y\}\cap (E^{n,u}_s)^c\big)+\delta'_n .
\]
\emph{Step 3.}\phantomsection\label{cor:M1pulse_proof_step_3} Integrate over $I$, divide by $\varepsilon_n$, and use Theorem~\ref{thm:M1}(b) with $\hat\varepsilon_n=2\varepsilon_n$ (for $n\ge n_\flat$, $\etan\le T/16$): $\beta_n(u)\le\Bone\sqrt u+|I|\delta'_n/\varepsilon_n$, and $\delta'_n/\varepsilon_n=\mathsf C_q(a_*^q\etan^{q-1}+\etan^{(1-\alpha)q/2-1})\to0$ because $q>1$ and $(1-\alpha)q/2>1$.
\end{proof}

\section{The marked pair integral}\label{sec:MP}

For $\kappa\in(0,2)$ and $u\in(0,1]$ put
\begin{gather*}
\m(r):=u2^{-\kappa}\min(r,\ell_0)^\kappa,\\
\Mkappa(u):=\int_0^{T/2}\m(r)^{-1/2}\dd r=2^{\kappa/2}u^{-1/2}\ell_0^{1-\kappa/2}\,\frac{2-\kappa/2}{1-\kappa/2}<\infty
\end{gather*}
($\int_0^{\ell_0}r^{-\kappa/2}\dd r=\ell_0^{1-\kappa/2}/(1-\kappa/2)$ and $\int_{\ell_0}^{2\ell_0}\ell_0^{-\kappa/2}\dd r=\ell_0^{1-\kappa/2}$). The next theorem bounds the pair integral over marked pairs. Of the four events in its integrand it keeps only two: the mark of the older immigrant, which implies a large mass fixed at the birth time of the newer immigrant, and the exceedance of the newer immigrant, which is independent of that event.

\begin{theorem}[Marked pair bound]\label{thm:MP}
Let $(k_n)$ satisfy \Pone{}, let \eqref{eq:coupling} hold with $\varepsilon_n=\etan$, let $\y>0$, $\kappa\in(0,2)$, $u\in(0,1]$, and let $E^{n,u}_s$ be the mark of Theorem~\ref{thm:M1} for the point immigrants $\xh^{n,s}$ of mass $2\varepsilon_n$. Recall that $\xt^{n,s}$ is the lone pulse immigrant of Definition~\ref{def:config}(d). Then for every $n$ with $\etan\le T/4$,
\begin{multline*}
\Phi^\sharp_n(u):=\frac1{\varepsilon_n^2}\int_I\!\!\int_I\PP\big(\{\xt^{n,s}_T>\y\}\cap E^{n,u}_s\cap \{\xt^{n,s'}_T>\y\}\cap E^{n,u}_{s'}\big)\dd s\dd s'\\
\le\frac{4K(T)}\y\big(1+\cS \Mkappa(u)\big).
\end{multline*}
\end{theorem}

\begin{proof}
The main idea is that for an ordered pair $s<s'$ we keep only two of the four events: the mark of the older immigrant and the exceedance of the newer one. If the gap $r=s'-s$ is not too short, the mark forces the older immigrant to have accumulated a large mass by time $s'$. This event is fixed at time $s'$ and is rare by the L\'evy tail. The exceedance of the newer immigrant is independent of it. For short gaps we keep only the exceedance. Integrating over the pair gives the claim.

\emph{Step 1 (reduction to ordered pairs).}\phantomsection\label{thm:MP_proof_step_1} The integrand of $\Phi^\sharp_n(u)$ is symmetric in $(s,s')$, and the diagonal $\{s=s'\}$ is a Lebesgue null set in $I^2$. Hence
\[
\Phi^\sharp_n(u)=\frac2{\varepsilon_n^2}\iint_{\{(s,s')\in I^2:\,s<s'\}}\PP\big(\{\xt^{n,s}_T>\y\}\cap E^{n,u}_s\cap\{\xt^{n,s'}_T>\y\}\cap E^{n,u}_{s'}\big)\dd s\dd s' .
\]
For $s<s'$ we drop the events $\{\xt^{n,s}_T>\y\}$ and $E^{n,u}_{s'}$, so the integrand is at most
\[
p(s,s'):=\PP\big(E^{n,u}_s\cap\{\xt^{n,s'}_T>\y\}\big),
\]
and we write $r:=s'-s\in(0,T/2]$ for the gap. The exceedance probability of the newer immigrant is $\pi_n(s'):=\PP(\xt^{n,s'}_T>\y)$. By Proposition~\ref{prop:EH},
\begin{equation}\label{eq:MP-pi}
\int_I\pi_n(s')\dd s'\le\frac{\varepsilon_nK(T)}\y,
\end{equation}
by Markov's inequality (it holds for every $\y>0$ and uses neither Theorem~\ref{thm:Q1} nor $\y\le\yzero$).

\emph{Step 2 (long gaps: the old mark fixes a large mass at time $s'$).}\phantomsection\label{thm:MP_proof_step_2} Let $r\ge\ell_{J_n}$, where $\ell_k=2^{-k}\ell_0$, $\ell_0=T/4$ and $J_n$ are as in the definition of the mark before Theorem~\ref{thm:M1}, and put
\[
G:=\big\{S^{n,s}(r)\ge\m(r)\big\},\qquad S^{n,s}(r)=\int_s^{s'}\xh^{n,s}_v\dd v .
\]
Since $\xh^{n,s}$ is adapted, $G\in\cF_{s'}$. We claim $E^{n,u}_s\subset G$. The function $S^{n,s}$ is nondecreasing, because $\xh^{n,s}\ge0$. If $r\ge\ell_0$, then on $E^{n,u}_s$ we have $S^{n,s}(r)\ge S^{n,s}(\ell_0)\ge u\ell_0^\kappa\ge u2^{-\kappa}\ell_0^\kappa=\m(r)$. If $\ell_{J_n}\le r<\ell_0$, then $r\in[\ell_{k+1},\ell_k)$ for some $k$ with $k+1\le J_n$, and on $E^{n,u}_s$
\[
S^{n,s}(r)\ge S^{n,s}(\ell_{k+1})\ge u\ell_{k+1}^\kappa=u2^{-\kappa}\ell_k^\kappa\ge u2^{-\kappa}r^\kappa=\m(r).
\]
This proves the claim. Two further facts give the bound on $p(s,s')$.
\begin{itemize}
\item \emph{Independence.} By Lemma~\ref{lem:pulseshift}, $\xt^{n,s'}_T$ is independent of $\cF_{s'}$, and $G\in\cF_{s'}$. So $\PP(G\cap\{\xt^{n,s'}_T>\y\})=\PP(G)\,\pi_n(s')$.
\item \emph{L\'evy tail.} $\xh^{n,s}$ is a point immigrant of mass $2\varepsilon_n$, so Lemma~\ref{lem:levy}(b) with $t=r$ and level $\m(r)$ gives $\PP(G)\le \cS\,2\varepsilon_n\,\m(r)^{-1/2}$.
\end{itemize}
Together with $E^{n,u}_s\subset G$,
\begin{equation}\label{eq:MP-long}
p(s,s')\le\PP\big(G\cap\{\xt^{n,s'}_T>\y\}\big)=\PP(G)\,\pi_n(s')\le2\cS\varepsilon_n\,\m(r)^{-1/2}\,\pi_n(s')\qquad(r\ge\ell_{J_n}).
\end{equation}

\emph{Step 3 (short gaps).}\phantomsection\label{thm:MP_proof_step_3} For $r<\ell_{J_n}$ we drop the mark as well: $p(s,s')\le\pi_n(s')$.

\emph{Step 4 (integration over the older birth time).}\phantomsection\label{thm:MP_proof_step_4} Fix $s'\in I$. By Steps~2 and~3, for every $s\in I$ with $s<s'$,
\[
p(s,s')\le\pi_n(s')\Big(\one_{\{s'-s<\ell_{J_n}\}}+2\cS\varepsilon_n\,\m(s'-s)^{-1/2}\Big).
\]
We integrate over $s$. For the first term, the set of $s$ with $0<s'-s<\ell_{J_n}$ has length at most $\ell_{J_n}$, and $\ell_{J_n}<2\etan=2\varepsilon_n$: by maximality of $J_n$, $\ell_{J_n+1}=\ell_{J_n}/2<\etan$. For the second term, substituting $r=s'-s$ and using $s'\le T/2$,
\[
\int_{\{s\in I:\,s<s'\}}\m(s'-s)^{-1/2}\dd s=\int_0^{s'}\m(r)^{-1/2}\dd r\le\int_0^{T/2}\m(r)^{-1/2}\dd r=\Mkappa(u).
\]
Hence
\[
\int_{\{s\in I:\,s<s'\}}p(s,s')\dd s\le\pi_n(s')\big(2\varepsilon_n+2\cS\varepsilon_n\Mkappa(u)\big)=2\varepsilon_n\big(1+\cS \Mkappa(u)\big)\,\pi_n(s').
\]

\emph{Step 5 (conclusion).}\phantomsection\label{thm:MP_proof_step_5} By Tonelli's theorem, Step~4 and \eqref{eq:MP-pi},
\begin{align*}
\iint_{\{(s,s')\in I^2:\,s<s'\}}p(s,s')\dd s\dd s'&\le2\varepsilon_n\big(1+\cS \Mkappa(u)\big)\int_I\pi_n(s')\dd s'\\
&\le\frac{2\varepsilon_n^2K(T)}\y\big(1+\cS \Mkappa(u)\big).
\end{align*}
Multiplying by $2/\varepsilon_n^2$ (Step~1) gives $\Phi^\sharp_n(u)\le\frac{4K(T)}\y\big(1+\cS \Mkappa(u)\big)$.
\end{proof}

\begin{remark}\label{rem:MP}
The theorem uses one property of the mark: on it, the older immigrant has a mass that is fixed at the newer immigrant's birth and has probability $O(\varepsilon_n\m(r)^{-1/2})$. Every mechanism by which the older immigrant could help the newer one survive acts through the newer immigrant, whose exceedance probability $\pi_n(s')$ is that of a lone immigrant, whatever the older immigrant did before $s'$. Pairs that carry the (heuristic) logarithm of the unmarked pair integral have small old masses. Such pairs contain an unmarked immigrant and do not enter $\Phi^\sharp_n$. In Lemma~\ref{lem:markPZ} the unmarked immigrants are removed from $H_n$, at the cost of the first-moment term $\beta_n$, which Corollary~\ref{cor:M1pulse} bounds.
\end{remark}

\section{Nonzero data and mean reversion}\label{sec:general}

This section proves that rough CIR, with or without mean reversion, is pathwise unique only for the trivial data. The immigrant-side results of Sections~\ref{sec:Q1}--\ref{sec:MP} (with Lemma~\ref{lem:markPZ} and the constructions of Section~\ref{sec:poisson}) are used without change. Two things are new. The first is an atom bound: pathwise uniqueness for an input whose density is at least $b>0$ up to a time $T$ forces the solution to have $\PP(X_T=0)\le1-\pflat$, with $\pflat>0$ independent of the input (Theorem~\ref{thm:atomG}). For mean reversion this needs a perturbation of the immigrant side (Lemma~\ref{lem:pertG}). The second is a transfer at the zeros of a solution, where the restarted problem has an input of this kind and, near a time at which the solution sits at $0$, a conditional atom close to $1$.

\subsection{Statement}

For $\lambda\ge0$, $x_0,b\ge0$ and $\nu>0$ consider
\begin{equation}\label{eq:rcirG}
X_t=x_0+\int_0^tk(t-s)(b-\lambda X_s)\dd s+\nu\int_0^tk(t-s)\sqrt{X_s}\dd B_s,\qquad t\ge0.
\end{equation}
Solutions and $\PU$ are defined as in Definition~\ref{def:sol}, with \eqref{eq:rcirG} in place of \eqref{eq:rcir} and we write $\PU_{\lambda,\nu}(x_0,b)$.

\begin{theorem}\label{thm:main2}
Let $\alpha\in(0,\frac12)$, $\nu>0$, $\lambda\ge0$ and $x_0,b\ge0$. Pathwise uniqueness holds for \eqref{eq:rcirG} among nonnegative continuous solutions if and only if $x_0=b=0$. In that case $X\equiv0$ is the only solution.
\end{theorem}

\begin{corollary}[The rough Heston model]\label{cor:hestonG}
Let $\rho\in[-1,1]$, $S_0>0$, $\lambda\ge0$, $\nu>0$, $(x_0,b)\ne(0,0)$. The system $\dd S=S\sqrt X\dd W$, $W=\rho B+\sqrt{1-\rho^2}B^\perp$, with $X$ solving \eqref{eq:rcirG} with Brownian motion $B$, is not pathwise unique: on some filtered space with Brownian motions $(B,B^\perp)$ there are two solutions $(S^i,X^i)$ with $\PP(S^1\ne S^2)>0$.
\end{corollary}

Theorem~\ref{thm:main} is the case $x_0=\lambda=0$. The proof below does not use the step $b\downarrow0$ of Proposition~\ref{prop:red} (it reuses Steps~1--4 of its proof), but it uses the first-moment bound\ (Theorem~\ref{thm:Q1}), together with Corollary~\ref{cor:M1pulse} and Theorem~\ref{thm:MP}.

\subsection{The Volterra Heston model}\label{subsec:VH}
We use the following results of Abi Jaber and El Euch \cite{AJEE}.

\noindent\emph{Setting} \cite[Sec.~2]{AJEE}. For a kernel $k$, $\lambda\ge0$, $\nu>0$, $\rho\in[-1,1]$, $S_0>0$ and a deterministic input $g_0$ consider
\begin{gather}
\dd S_t=S_t\sqrt{V_t}\dd W_t,\qquad W=\rho B+\sqrt{1-\rho^2}B^\perp,\label{eq:VHS}\\
V_t=g_0(t)+\int_0^tk(t-s)\big(-\lambda V_s\dd s+\nu\sqrt{V_s}\dd B_s\big),\qquad t\ge0,\label{eq:VHeq}
\end{gather}
with independent Brownian motions $B,B^\perp$. Write $\Delta_hf:=f(\cdot+h)$, and let $L$ be the resolvent of the first kind of $k$ ($k*L=1$). The hypotheses on the kernel are:
\begin{itemize}
\item[(H0)]\phantomsection\label{thm:VH_H0} $k\in L^2_{\rm loc}$, and there is $\gamma\in(0,2]$ with $\int_0^hk(t)^2\dd t=O(h^\gamma)$ and $\int_0^T(k(t+h)-k(t))^2\dd t=O(h^\gamma)$ as $h\downarrow0$, for every $T>0$;
\item[(H1)]\phantomsection\label{thm:VH_H1} $k$ is nonnegative, not identically zero, nonincreasing and continuous on $(0,\infty)$, and $L$ is nonnegative with $s\mapsto L([s,s+t])$ nonincreasing for every $t\ge0$.
\end{itemize}
The set of admissible inputs $\mathcal G_k$ \cite[(2.5)]{AJEE} consists of the functions $g$ on $[0,\infty)$ that are locally H\"older continuous of every order $<\gamma/2$, satisfy $g(0)\ge0$, and satisfy \cite[(2.4)]{AJEE}
\[
\Delta_hg-(\Delta_hk*L)(0)\,g-\dd(\Delta_hk*L)*g\ge0\qquad\text{for all }h\ge0 .
\]
For a solution $V$ of \eqref{eq:VHeq} and $t_0\ge0$, the adjusted forward curve \cite[(1.4)]{AJEE} is
\[
g_{t_0}(x):=\E\Big[V_{t_0+x}+\lambda\int_0^xk(x-s)V_{t_0+s}\dd s\,\Big|\,\cF_{t_0}\Big],\qquad x\ge0.
\]

\begin{theorem}[\texorpdfstring{Volterra Heston model}{Volterra Heston model}, {\cite[Thm.~2.1, Thm.~2.3, Thm.~3.1]{AJEE}}]\label{thm:VH}
Let $k$ satisfy \Hzero{}, and let the shifted kernels $\Delta_hk$ satisfy \Hone{} for all $h\in[0,1]$. Let $\lambda\ge0$, $\nu>0$, $\rho\in[-1,1]$, $S_0>0$ and $g_0\in\mathcal G_k$.
\begin{enumerate}[label=(\alph*)]
\item\label{thm:VH_a} \emph{Existence} \cite[Thm.~2.1]{AJEE}. \eqref{eq:VHS}--\eqref{eq:VHeq} has a continuous weak solution $(S,V)$ with values in $[0,\infty)^2$. The paths of $V$ are locally H\"older continuous of every order $<\gamma/2$, and $\sup_{t\le T}\E|V_t|^p<\infty$ for all $p\ge1$ and $T>0$.
\item\label{thm:VH_b} \emph{Uniqueness in law} \cite[Thm.~2.3]{AJEE}. Continuous weak solutions of \eqref{eq:VHS}--\eqref{eq:VHeq} with values in $[0,\infty)^2$ are unique in law. (The proof identifies the law through an exponential-affine transform formula with a Riccati--Volterra equation.)
\item\label{thm:VH_c} \emph{Forward curves} \cite[Thm.~3.1]{AJEE}. For $t_0\ge0$, $(S_{t_0+\cdot},V_{t_0+\cdot})$ solves \eqref{eq:VHS}--\eqref{eq:VHeq} with $S_0$ replaced by $S_{t_0}$, $g_0$ by $g_{t_0}$, and $(B,B^\perp)$ by the Brownian motions $(B_{t_0+\cdot}-B_{t_0},B^\perp_{t_0+\cdot}-B^\perp_{t_0})$, which are independent of $\cF_{t_0}$. Moreover, $\mathcal G_k$ is stochastically invariant: a.s., $g_t\in\mathcal G_k$ for all $t\ge0$.
\end{enumerate}
\end{theorem}

\begin{remark}[\texorpdfstring{Admissible inputs and the variance equation}{Admissible inputs and the variance equation}]\label{rem:VHsets}
\begin{enumerate}[label=(\roman*)]
\item\label{rem:VHsets_i} \emph{Admissible inputs used here} \cite[Ex.~2.2(ii)]{AJEE}. If $V_0\ge0$, $\theta\in L^2_{\rm loc}$ and $\theta(s)\dd s+V_0L(\dd s)\ge0$, then $V_0+k*\theta\in\mathcal G_k$.
\item\label{rem:VHsets_ii} \emph{The variance equation alone.} Every continuous nonnegative solution $V$ of \eqref{eq:VHeq} on a filtered space with a Brownian motion $B$ extends to a solution $(S,V)$ of \eqref{eq:VHS}--\eqref{eq:VHeq} after adjoining an independent Brownian motion $B^\perp$. So Theorem~\ref{thm:VH}(a),(b) give existence and uniqueness in law for continuous nonnegative solutions of \eqref{eq:VHeq}, with the moment bounds of (a).
\end{enumerate}
\end{remark}

\noindent The hypotheses hold for the kernels used here. For $k=t^{-\alpha}$: \Hzero{} holds with $\gamma=2H$ (by $\int_0^hk^2=h^{2H}/(2H)$ and \eqref{eq:close-kinc}, which holds for $k$ itself by the same convexity argument). $k$ and its shifts are completely monotone, and the resolvent of the first kind of a completely monotone kernel is $\gamma_0\delta_0+\ell(t)\dd t$ with $\gamma_0\ge0$ and $\ell$ completely monotone (\cite[Thm.~5.5.4]{GLS}, as quoted in \cite[Ex.~3.6]{AJLP}), so \Hone{} holds for them. For $t^{-\alpha}$ itself $L(\dd t)=\cL t^{\alpha-1}\dd t$ with $\cL:=1/\mathrm B(1-\alpha,\alpha)$. For bounded completely monotone kernels \Hzero{} holds with $\gamma=1$ (as in Theorem~\ref{thm:affine}(a)).

\subsection{Equations with mean reversion}

For an input $g$ and $\lambda\ge0$, the equation $\Eq{\lambda}(g)$ is
\begin{equation}\label{eq:EG}
X_t=g(t)+\int_0^tk(t-r)\big(-\lambda X_r\dd r+\sqrt{X_r}\dd B_r\big),
\end{equation}
with solutions and $\PU_\lambda(g)$ as in Definition~\ref{def:sol}. For a finite exponential sum $\mathrm k$ (Section~\ref{sec:markov}) and a deterministic, measurable, locally bounded $\vartheta\ge0$, the equation with kernel $\mathrm k$ is
\begin{equation}\label{eq:KnG}
X_t=(\mathrm k*\vartheta)(t)+\int_0^t\mathrm k(t-u)\big(-\lambda X_u\dd u+\sqrt{X_u^+}\dd B_u\big).
\end{equation}

\begin{lemma}[Mean reversion for $\mathrm k$]\label{lem:mrG}
Let $\lambda\ge0$.
\begin{enumerate}[label=(\alph*)]
\item\label{lem:mrG_a} A continuous adapted solution of \eqref{eq:KnG} satisfies $X_t=\int_0^t\big(C\vartheta-(a+\lambda C)X_u+(h*X)(u)\big)\dd u+C\int_0^t\sqrt{X^+_u}\dd B_u$.
\item\label{lem:mrG_b} Proposition~\ref{prop:wp}(a),(b), Lemma~\ref{lem:stab} and Lemma~\ref{lem:meas} hold for \eqref{eq:KnG}, with $a+\lambda C$ in place of $a$, except that the two moment identities are replaced by $\E X_t\le(\mathrm k*\vartheta)(t)$ (for $\lambda=0$ they hold as stated). We write $\Phi^\lambda_n$ for the Borel map of Lemma~\ref{lem:meas} for $k_n$, and $F^\lambda_n(B,\mu)$, $\xt^{n,s,\lambda}:=\Phi^\lambda_n(\delta_s,B)$.
\item\label{lem:mrG_c} (Comparison in $\lambda$.) If $\lambda\ge\lambda'\ge0$, $\vartheta\le\vartheta'$, and $X,X'$ solve \eqref{eq:KnG} with $(\vartheta,\lambda)$, $(\vartheta',\lambda')$ on one $B$, then $X\le X'$ a.s.
\item\label{lem:mrG_d} For every $n$, $s\in[0,T]$: $0\le\xt^{n,s,\lambda}\le\xt^{n,s}$ a.s., and $D^s:=\xt^{n,s}_T-\xt^{n,s,\lambda}_T$ satisfies $\E D^s\le\lambda\varepsilon_n\CD(T)$ with $\CD(T):=\mathrm B(1-\alpha,1-\alpha)T^{2H}$.
\end{enumerate}
\end{lemma}

\begin{proof}
\emph{(a).}\phantomsection\label{lem:mrG_proof_a} The arguments are the same as in Lemma~\ref{lem:drift}(a) with $\dd A:=(\vartheta-\lambda X)\dd u+\sqrt{X^+}\dd B$: $\dd X=C\dd A+(\mathrm k'*\dd A)\dd t$ and $\mathrm k'*\dd A=-aX+h*X$ by \eqref{eq:kid}, since $X=\mathrm k*\dd A$.

\emph{(b).}\phantomsection\label{lem:mrG_proof_b} \emph{Existence:} the lift system of the proof of Proposition~\ref{prop:wp}(a) acquires the drift $-\lambda X$ in each coordinate ($\dd V^j=(-\lambda X-\lambda_jV^j)\dd t+\sqrt{X^+}\dd B$, $V^j_0=0$, $X:=\mathrm k*\vartheta+\sum_jc_jV^j$, so that time enters only through the continuous input $\mathrm k*\vartheta$, as in Proposition~\ref{prop:wp}(a)). Its coefficients are continuous with linear growth, so Skorokhod's weak existence theorem (see \cite{IW,SV}) applies. 

\emph{Sign:} in the proof there, the drift of $X^-$ on $\{X<0\}$ is $-C\vartheta+(a+\lambda C)X-h*X\le h*X^-$. 

\emph{Moments:} in the proof of Lemma~\ref{lem:apriori}, \eqref{eq:pathbound} becomes $|X_t|\le\Gamma_R+2C\sup_{u\le t}|N_u|+\lambda C\int_0^t|X_u|\dd u$, so $|X_t|\le(\Gamma_R+2C\sup_{u\le t}|N_u|)e^{\lambda CR}$ by Gr\"onwall's lemma, and the localisation goes through. The mean is $\E X_t=(\mathrm k*\vartheta)(t)-\lambda\int_0^t\mathrm k(t-u)\E X_u\dd u\le(\mathrm k*\vartheta)(t)$ for $X\ge0$. 

\emph{Uniqueness, monotonicity, stability:} Lemma~\ref{lem:cmp} and the proof of Lemma~\ref{lem:stab} with $\bar a=a+\lambda C$. Both use only $\bar a\ge0$. 

\emph{Lemma~\ref{lem:meas}:} its proof uses only (b) of Proposition~\ref{prop:wp}, the stability bound and the equation through left Riemann sums; the drift integral $-\lambda\int_0^t\mathrm k(t-u)V_u\dd u$ is a pathwise functional and passes through Step~6 unchanged.

\emph{(c).}\phantomsection\label{lem:mrG_proof_c} By (a), $X$ has the drift form of Lemma~\ref{lem:cmp} with $\bar a=a+\lambda'C$, $\mathfrak h=h$ and $g^1_u=C\vartheta(u)-(\lambda-\lambda')CX_u\le C\vartheta(u)\le C\vartheta'(u)=g^2_u$, since $X\ge0$; $X'$ has $g^2$. Lemma~\ref{lem:cmp} gives $X\le X'$.

\emph{(d).}\phantomsection\label{lem:mrG_proof_d} The first claim is (c) with $\vartheta=\vartheta'$, $\lambda'=0$. Subtracting the equations, $D^s=\lambda\int_0^Tk_n(T-r)\xt^{n,s,\lambda}_r\dd r+\int_0^Tk_n(T-r)(\sqrt{\xt^{n,s}_r}-\sqrt{\xt^{n,s,\lambda}_r})\dd B_r$. The stochastic integral has mean $0$ (moments by (b)). By the first claim and Proposition~\ref{prop:wp}(a), $\E\xt^{n,s,\lambda}_r\le\E\xt^{n,s}_r=\varepsilon_np_n(r-s)\le\varepsilon_n(k*\iota_n)(r-s)$, so with $k_n\le k$, $\E D^s\le\lambda\varepsilon_n\int\iota_n(w)(k*k)(T-s-w)\dd w\le\lambda\varepsilon_n\CD(T)$, since $(k*k)(v)=\mathrm B(1-\alpha,1-\alpha)v^{2H}$ is nondecreasing and $\iota_n$ is a probability density.
\end{proof}

\begin{lemma}[Closedness with mean reversion]\label{lem:closeG}
Let $\lambda\ge0$ and let $(k_n)$, $g$, $\gamma_n$, $B^n$ be as in Lemma~\ref{lem:close}, with continuous adapted $X^n\ge0$ such that $X^n_t=\gamma_n(t)+\int_0^tk_n(t-r)(-\lambda X^n_r\dd r+\sqrt{X^n_r}\dd B^n_r)$ a.s.\ for every $t$. Then 
\begin{enumerate}[label=(\alph*)]
  \item\label{lem:closeG_a}  the laws of $(X^n,B^n)$ are tight; 
  \item\label{lem:closeG_b}  every limit point is the law of a solution $(X,W)$ of $\Eq{\lambda}(g)$ with $\E X_t\le g(t)$;
  \item\label{lem:closeG_c}  if $\PU_\lambda(g)$ holds, there is a Borel map $F^{g,\lambda}$ with $\Law(X^n,B^n)\Rightarrow\Law(F^{g,\lambda}(W),W)$.
\end{enumerate}
\end{lemma}

\begin{proof}
Put $Y^n:=k_n*(\sqrt{X^n}\dd B^n)$ and $\mathcal D^n:=k_n*X^n\ge0$, so $X^n=\gamma_n-\lambda\mathcal D^n+Y^n\le\gamma_n+Y^n$. Step~1 of the proof of Lemma~\ref{lem:close} holds by the moment part of Lemma~\ref{lem:mrG}(b) (its pathwise bound needs only $\gamma_n$ bounded on $[0,R]$, as in Lemma~\ref{lem:apriori}). Steps~0, 2 and~3 use the equation only through $X^n\le\gamma_n+Y^n$ (for the pathwise bound and the moment induction) and through $Y^n$ (for BDG and the increments) and they give the same uniform moments, $\E X^n_t\le\E\gamma_n(t)$, and tightness of $(Y^n,N^n,B^n)$, hence tightness of $\sup_{t\le R}X^n_t$. For $s<t\le R$, $|\mathcal D^n_t-\mathcal D^n_s|\le2K(t-s)\sup_{[0,R]}X^n$ ($k_n$ is nonincreasing and $\int_0^\delta k_n\le K(\delta)$), so $(\mathcal D^n)$ is tight by Arzel\`a--Ascoli. This yields (a). In a limit, realised a.s.\ by Skorokhod's representation, $\mathcal D^n\to k*X$ locally uniformly, because $|k_n*X^n-k*X|\le\sup_{[0,R]}X^n\int_0^R(k-k_n)+K(R)\sup_{[0,R]}|X^n-X|$ on $[0,R]$ and $\int_0^R(k-k_n)\to0$ by \Pone{} and dominated convergence. The identification of the limit of $Y^n$ as $k*(\sqrt X\dd W)$ for a filtration for which $W$ is Brownian is the remaining part of the proof of Lemma~\ref{lem:close}, applied with $Y^n$ in place of $X^n-\gamma_n$. Where that proof bounds increments of $X^n$, the increment of $\lambda\mathcal D^n$ adds at most $2\lambda\sup_{[0,R]}X^n\,K(|t-s|)$ pathwise and, by Tonelli's theorem, at most $2\lambda K(|t-s|)\sup_{v\le R}\E X^n_v\le2\lambda K(|t-s|)\Gamma_R$ in expectation (and $2\lambda K(|t-s|)\sup_{v\le R}\|X^n_v\|_2$ in $L^2$, by Minkowski's inequality). The Skorokhod representation is only used to identify $\mathcal D=k*X$, and the filtration argument is run on the laws. So $X=g-\lambda k*X+k*(\sqrt X\dd W)$. (c) follows from (b) and the Yamada--Watanabe theorem (Remark~\ref{rem:kurtz}) as in Lemma~\ref{lem:close}(c).
\end{proof}

\subsection{The atom bound}

The atom bound (Theorem~\ref{thm:atomG}) is applied to the equation restarted at a zero, whose input is the forward curve at that time (Proposition~\ref{prop:rstG}). To run the immigration argument for such an input, we need a constant immigration rate $b>0$ on a time interval $[0,T]$ that can be split off from the input and replaced by Poisson immigration. The following class of inputs has this property, and Lemma~\ref{lem:fwdG} shows that the forward curves at zeros belong to it.
\begin{definition}[Inputs admitting immigration]\label{def:seedG}
Let $T,b>0$.
\begin{enumerate}[label=(\alph*)]
\item\label{def:seedG_a} $\mathfrak S_T(b)$ is the set of functions $g$ on $[0,\infty)$ of the form
\[
g(t)=(k*\vartheta)(t)=\int_0^tk(t-u)\,\vartheta(u)\dd u,\qquad t\ge0,
\]
where the density $\vartheta:[0,\infty)\to[0,\infty)$ is Borel and locally integrable, and
\begin{enumerate}[label=(\roman*)]
\item\label{def:seedG_a_i} $g$ is finite and continuous on $[0,\infty)$;
\item\label{def:seedG_a_ii} $\vartheta(u)\ge b$ for almost every $u\in[0,T]$.
\end{enumerate}
\item\label{def:seedG_b} For $g\in\mathfrak S_T(b)$ put
\[
\vartheta_0:=\vartheta-b\one_{[0,T)},\qquad K^{(T)}(t):=\big(k*\one_{[0,T)}\big)(t)=\int_0^{\min(t,T)}k(t-u)\dd u .
\]
By (ii), $\vartheta_0\ge0$ almost everywhere, and $g=k*\vartheta_0+bK^{(T)}$. So $g$ is the sum of the input $k*\vartheta_0$ of a nonnegative density and the input $bK^{(T)}$ of immigration at the constant rate $b$ during $[0,T)$. On $[0,T]$, we have that $K^{(T)}=K$.
\end{enumerate}
\end{definition}

Fix $d_n:=\sup_{t\le \bar R_n}(K-K_n)$ with $\bar R_n\to\infty$ chosen so that $d_n\to0$ (possible, since: $K_n\uparrow K$ pointwise, the $K_n$ are nondecreasing and $K$ is continuous, so the convergence is uniform on compacts, as in Step~4 of the proof of Lemma~\ref{lem:shot}), and $\mathsf T_n:=\min(n,d_n^{-1/2})$. Then $\mathsf T_nd_n\to0$.

\begin{lemma}[Approximation of the base, and restricted immigration]\label{lem:baseG}
\begin{enumerate}[label=(\alph*)]
\item\label{lem:baseG_a} Let $\vartheta'\ge0$ be Borel and locally integrable with $k*\vartheta'$ finite and continuous. Then $0\le k_n*(\vartheta'\wedge \mathsf T_n)\le k*\vartheta'$ and $\sup_{t\le R}|k*\vartheta'-k_n*(\vartheta'\wedge \mathsf T_n)|\to0$ for every $R$.
\item\label{lem:baseG_b} Let $\Pi^T_n:=\Pi_n|_{[0,T)}$. Under \eqref{eq:coupling}, $\sup_{t\le R}|g^{\Pi^T_n}_n-bK^{(T)}|\to0$ in probability for every $R$.
\end{enumerate}
\end{lemma}

\begin{proof}
(a)\phantomsection\label{lem:baseG_proof_a} For $t\le R\le \bar R_n$ and $N\le \mathsf T_n$, $0\le k*\vartheta'-k_n*(\vartheta'\wedge \mathsf T_n)\le k*(\vartheta'-\vartheta'\wedge N)+\mathsf T_n(K-K_n)(t)$, using $k-k_n\ge0$. The last term is $\le \mathsf T_nd_n\to0$. The functions $k*(\vartheta'\wedge N)$ are continuous, nondecreasing in $N$ and converge pointwise to the continuous $k*\vartheta'$, so uniformly on $[0,R]$ (Dini's theorem).

(b)\phantomsection\label{lem:baseG_proof_b} $g^{\Pi^T_n}_n=g^{\Pi_n}_n-g^{\Pi_n|_{[T,\infty)}}_n$, and the second term vanishes on $[0,T]$ and equals a time shift by $T$ of $g^{\Pi'}_n$ for the Poisson process $\Pi':=\Pi_n|_{[T,\infty)}-T$, which has the law of $\Pi_n$. Lemma~\ref{lem:shot} applies to both terms and $bK-bK((\cdot-T)^+)=bK^{(T)}$.
\end{proof}

For the rest of this subsection fix $\lambda\ge0$, $b,T>0$ and $g\in\mathfrak S_T(b)$, with $\vartheta_0$ as in Definition~\ref{def:seedG}(b), so that $g=k*\vartheta_0+bK^{(T)}$. We approximate the equation $\Eq{\lambda}(g)$ (the rough equation \eqref{eq:EG} with input $g$ and mean reversion $\lambda$) by \eqref{eq:KnG} with kernel $k_n$ and a density with two parts:
\begin{itemize}
\item the truncated base density $\vartheta_0\wedge\mathsf T_n$, which is deterministic and bounded, and whose input approximates $k*\vartheta_0$ by Lemma~\ref{lem:baseG}(a);
\item the immigration density $\vartheta^\mu_n$ of Definition~\ref{def:config}(b) for the configuration $\mu=\Pi^T_n=\Pi_n|_{[0,T)}$, whose input approximates $bK^{(T)}$ by Lemma~\ref{lem:baseG}(b).
\end{itemize}
Lemma~\ref{lem:meas}, extended to mean reversion by Lemma~\ref{lem:mrG}(b), also holds for the density $\vartheta_0\wedge\mathsf T_n+\vartheta^\mu_n$, with the same proof, since the added density is deterministic and bounded. Let $\Phi^{\lambda,g}_n:\cN\times C([0,\infty))\to C([0,\infty))$ be the resulting Borel map, and put $V^{n,\lambda}:=\Phi^{\lambda,g}_n(\Pi^T_n,B)$. The lone immigrants $\xt^{n,s,\lambda}=\Phi^\lambda_n(\delta_s,B)$ of Lemma~\ref{lem:mrG}(b) carry no base. We also put
\begin{gather*}
p^{\varsigma,\lambda}_n:=\PP(V^{n,\lambda}_T\le\varsigma\mid B),\qquad G^\lambda_n:=\frac1{\varepsilon_n}\int_0^T(\xt^{n,s,\lambda}_T)^2\dd s,\\
G^{\varsigma,\lambda}_n:=\frac1{\varepsilon_n}\int_0^T\big((\xt^{n,s,\lambda}_T-\varsigma)^+\big)^2\dd s.
\end{gather*}
By Lemma~\ref{lem:mrG}(d), $\E\xt^{n,s,\lambda}_T\le\E\xt^{n,s}_T$, so \eqref{eq:gap} holds for $G^\lambda_n$, $G^{\varsigma,\lambda}_n$.

\begin{proposition}[The PU side with a base]\label{prop:redG}
Let $(k_n)$ satisfy \Pone{} and \eqref{eq:coupling} hold. If $\PU_\lambda(g)$ holds and $X:=F^{g,\lambda}(B)$, then $\limsup_n\PP(G^{\varsigma,\lambda}_n>\delta)\le\PP(X_T>\varsigma/2)$ for all $\varsigma,\delta>0$.
\end{proposition}

\begin{proof}
\emph{Step 1 (moments and the conditional lower bound).}\phantomsection\label{prop:redG_proof_step_1} By Lemma~\ref{lem:mrG}(c), applied to each deterministic configuration and transferred to the Poisson configuration by Fubini's theorem as in Lemma~\ref{lem:meas}(c), $V^{n,\lambda}\le V^{n,0}$ and the same with $\Pi^T_n+\delta_s$ in place of $\Pi^T_n$. The proof of Proposition~\ref{prop:H5}, with the bounded deterministic input $k_n*(\vartheta_0\wedge \mathsf T_n)\le\sup_{[0,T]}k*\vartheta_0$ added and the restriction to $[0,T)$ only lowering the shot noise, bounds the right sides. So $\sup_n\E(V^{n,\lambda}_T)^4<\infty$ and $\E\Phi^{\lambda,g}_n(\Pi^T_n+\delta_s,B)_T^2<\infty$. Lemma~\ref{lem:cmpthr} holds for $\Phi^{\lambda,g}_n$, because its proof uses only the two comparisons of Lemma~\ref{lem:meas}(c), which hold by Lemma~\ref{lem:mrG}(b),(c) (for the lone immigrant: density $\vartheta^{\delta_s}_n\le\vartheta_0\wedge \mathsf T_n+\vartheta^{\mu+\delta_s}_n$, equal $\lambda$). The proof of Corollary~\ref{cor:lb}, with immigrants born in $[0,T)$ only, gives $b(p^{\varsigma,\lambda}_n)^2G^{\varsigma,\lambda}_n\le\Var(V^{n,\lambda}_T|B)$.

\emph{Step 2 (convergence).}\phantomsection\label{prop:redG_proof_step_2} As in the proof of Proposition~\ref{prop:H3}, with Lemma~\ref{lem:baseG} in place of Lemma~\ref{lem:shot}: on an $\cF_0$-event $\Omega_n$ with $\PP(\Omega_n^c)\to0$ the input $k_n*(\vartheta_0\wedge \mathsf T_n)+g^{\Pi^T_n}_n$ is uniformly close to $g$ on $[0,R_n']$, $R_n'\to\infty$. Off of $\Omega_n$ replace $V^{n,\lambda}$ by the solution with the deterministic density $\vartheta\wedge \mathsf T_n$, whose input converges to $g$ by Lemma~\ref{lem:baseG}(a). Lemma~\ref{lem:closeG}(c) gives $\Law(V^{n,\lambda},B)\Rightarrow\Law(F^{g,\lambda}(W),W)$.

The remaining steps repeat Steps~1--4 of the proof of Proposition~\ref{prop:red}, with $V^{n,\lambda}$, $p^{\varsigma,\lambda}_n$, $G^{\varsigma,\lambda}_n$ and $X=F^{g,\lambda}(B)$ in place of $V^n$, $p^\varsigma_n$, $G^\varsigma_n$ and $X=F^b(B)$. Step~2 here replaces Proposition~\ref{prop:H3}, and Step~1 here replaces Proposition~\ref{prop:H5} and Corollary~\ref{cor:lb}.

\emph{Step 3 ($V^{n,\lambda}_T\to X_T$ in probability).}\phantomsection\label{prop:redG_proof_step_3} By Step~2, $\Law(V^{n,\lambda},B)\Rightarrow\Law(F^{g,\lambda}(W),W)$. The argument of Step~1 of the proof of Proposition~\ref{prop:red} (Lusin's theorem for $F^{g,\lambda}$ and Dugundji's extension theorem) uses only this weak convergence, and gives $V^{n,\lambda}\to X$ in probability, in particular $V^{n,\lambda}_T\to X_T$.

\emph{Step 4 (the conditional variance vanishes).}\phantomsection\label{prop:redG_proof_step_4} Along an a.s.\ convergent subsequence, Fatou's lemma and Step~1 give $\E X_T^4\le\sup_n\E(V^{n,\lambda}_T)^4<\infty$. So $((V^{n,\lambda}_T-X_T)^2)_n$ is bounded in $L^2$, hence uniformly integrable, and Step~3 and Vitali's theorem give $\E(V^{n,\lambda}_T-X_T)^2\to0$. Since $X_T$ is $\sigma(B)$-measurable, $\Var(V^{n,\lambda}_T|B)\le\E[(V^{n,\lambda}_T-X_T)^2|B]$. With the conditional lower bound of Step~1,
\[
b\,\E\big[(p^{\varsigma,\lambda}_n)^2G^{\varsigma,\lambda}_n\big]\le\E\Var(V^{n,\lambda}_T|B)\le\E(V^{n,\lambda}_T-X_T)^2\to0 .
\]

\emph{Step 5 ($p^{\varsigma,\lambda}_n\to1$ on $\{X_T\le\varsigma/2\}$).}\phantomsection\label{prop:redG_proof_step_5} Since $\{X_T\le\varsigma/2\}\in\sigma(B)$ and $1-p^{\varsigma,\lambda}_n=\PP(V^{n,\lambda}_T>\varsigma\mid B)$,
\[
\E\big[(1-p^{\varsigma,\lambda}_n)\one_{\{X_T\le\varsigma/2\}}\big]=\PP\big(\{V^{n,\lambda}_T>\varsigma\}\cap\{X_T\le\varsigma/2\}\big)\le\PP\big(|V^{n,\lambda}_T-X_T|>\varsigma/2\big)\to0 .
\]

\emph{Step 6 (conclusion).}\phantomsection\label{prop:redG_proof_step_6} Let $\delta>0$. On $\{G^{\varsigma,\lambda}_n>\delta\}\cap\{X_T\le\varsigma/2\}$, either $p^{\varsigma,\lambda}_n\ge\frac12$, and then $(p^{\varsigma,\lambda}_n)^2G^{\varsigma,\lambda}_n>\delta/4$, or $p^{\varsigma,\lambda}_n<\frac12$, and then $1-p^{\varsigma,\lambda}_n>\frac12$. By Markov's inequality,
\[
\PP(G^{\varsigma,\lambda}_n>\delta)\le\PP(X_T>\varsigma/2)+\frac4\delta\,\E\big[(p^{\varsigma,\lambda}_n)^2G^{\varsigma,\lambda}_n\big]+2\,\E\big[(1-p^{\varsigma,\lambda}_n)\one_{\{X_T\le\varsigma/2\}}\big].
\]
By Steps~4 and~5 the last two terms tend to $0$, which gives the claim. (The bound $\PP(X_T>\varsigma/2)\le2bK(T)/\varsigma$ and the limit $b\downarrow0$ of Step~4 of the proof of Proposition~\ref{prop:red} are not used here.)
\end{proof}

Let $(k_n)$ be family~B with $\varepsilon_n=\etan$, $w_n=\etan^2$. Then \eqref{eq:coupling} holds and Theorem~\ref{thm:Q1} applies, with the threshold $\yzero=\yzero(\alpha,T)$ and the constant $\cQ=\frac14\Catom T^{\alpha-1}$ of that theorem. Fix $T>0$, $\y\in(0,\yzero/2]$ (so that Theorem~\ref{thm:Q1} can be applied at the level $2\y\le\yzero$ in Lemma~\ref{lem:pertG}), $\kappa\in(2-2\alpha,2)$, and $u\in(0,1]$ with $\Bone\sqrt u<\cQ|I|$, where $\Bone$ is the constant of Corollary~\ref{cor:M1pulse} at the level $\y$. Put $\betastar:=\frac12(\Bone\sqrt u+\cQ|I|)<\cQ|I|$ (as in Step~3 of the proof of Theorem~\ref{thm:main}), $\Phisharp:=\frac{4K(T)}\y(1+\cS \Mkappa(u))$, and
\begin{equation}\label{eq:pflatG}
\Aflat:=\y^2(\cQ|I|-\betastar),\qquad \pflat(T):=\frac{(\cQ|I|-\betastar)^2}{\Phisharp},\qquad\lflat(T):=\frac{\pflat(T)\Aflat}{32\,\y\,|I|\,\CD(T)}.
\end{equation}

Let $\thr(x):=\y\min(\y,(x-\y)^+)$ for $x\ge0$. Then $\y^2\one_{\{x\ge2\y\}}\le\thr(x)\le\y^2\one_{\{x>\y\}}\le x^2$, and $\thr$ is nondecreasing and $\y$-Lipschitz. With the marks $E^{n,u}_s$ of Corollary~\ref{cor:M1pulse} put
\[
\tilde H^\lambda_n:=\frac1{\varepsilon_n}\int_I\thr(\xt^{n,s,\lambda}_T)\dd s,\qquad\tilde H^\sharp_n:=\frac1{\varepsilon_n}\int_I\thr(\xt^{n,s}_T)\one_{E^{n,u}_s}\dd s,\qquad\Delta^\lambda_n:=\frac\y{\varepsilon_n}\int_ID^s\dd s.
\]

\begin{lemma}[The immigrant side with mean reversion]\label{lem:pertG}
Let $(k_n)$ be family~B, $\varepsilon_n=\etan$, $w_n=\etan^2$, $\lambda\ge0$, $\mathsf q\in(0,\frac12)$. For all large $n$: $\tilde H^\lambda_n\ge\tilde H^\sharp_n-\Delta^\lambda_n$ a.s., $\E\Delta^\lambda_n\le\y|I|\lambda \CD(T)$, $\tilde H^\lambda_n\le G^\lambda_n$, and $\PP(\tilde H^\sharp_n>2\mathsf q\Aflat)\ge(1-2\mathsf q)^2\pflat(T)$.
\end{lemma}

\begin{proof}
\emph{Comparison.} By Lemma~\ref{lem:mrG}(d) and the properties of $\thr$, $\thr(\xt^{n,s,\lambda}_T)\ge\thr(\xt^{n,s}_T)-\y D^s\ge\thr(\xt^{n,s}_T)\one_{E^{n,u}_s}-\y D^s$ for a.e.\ $(s,\omega)$ (all versions are jointly measurable: for $(s,\omega)\mapsto\xt^{n,s,\lambda}_T(\omega)$ by Lemma~\ref{lem:meas} applied to $\Phi^\lambda_n(\delta_s,B)$, using Lemma~\ref{lem:mrG}(b); Lemma~\ref{lem:pulseshift}, Corollary~\ref{cor:M1pulse}). Integrating yields the first claim, and Lemma~\ref{lem:mrG}(d) the second. $\thr(x)\le x^2$ gives the third.

\emph{First moment.} $\thr(x)\one_E\ge\y^2\one_{\{x\ge2\y\}}-\y^2\one_{\{x>\y\}}\one_{E^c}$. Theorem~\ref{thm:Q1} at the level $2\y\le\yzero$ gives $\PP(\xt^{n,s}_T\ge2\y)\ge\PP(\xt^{n,s}_T>2\y)\ge \cQ\varepsilon_n$ for $n\ge n_0(2\y)$ and $s\in I$, and Corollary~\ref{cor:M1pulse} at the level $\y$ gives $\beta_n(u)\le\betastar$ for large $n$, so $\E\tilde H^\sharp_n\ge\y^2(\cQ|I|-\beta_n(u))\ge \Aflat$ for large $n$.

\emph{Second moment.} $\tilde H^\sharp_n\le H^\sharp_n$, the marked part of $H_n$ at the level $\y$, so $\E(\tilde H^\sharp_n)^2\le\y^4\Phi^\sharp_n(u)\le\y^4\Phisharp$ (Lemma~\ref{lem:markPZ}(a), Theorem~\ref{thm:MP}).

\emph{Paley--Zygmund.} We use the Paley--Zygmund inequality in its general form \cite{PZ32}: if $Z\ge0$, $0<\E Z^2<\infty$ and $\theta\in[0,1)$, then $\PP(Z>\theta\E Z)\ge(1-\theta)^2(\E Z)^2/\E Z^2$ (the proof of \eqref{eq:PZ} applies with $\theta$ in place of $\frac12$, splitting according to $Z\le\theta\E Z$ or $Z>\theta\E Z$). We apply it with $Z=\tilde H^\sharp_n$ and $\theta=2\mathsf q\in(0,1)$. $\{\tilde H^\sharp_n>2\mathsf q\E\tilde H^\sharp_n\}\subset\{\tilde H^\sharp_n>2\mathsf q\Aflat\}$ and $(\E\tilde H^\sharp_n)^2/\E(\tilde H^\sharp_n)^2\ge \Aflat^2/(\y^4\Phisharp)=\pflat(T)$.
\end{proof}

\begin{theorem}[Pathwise uniqueness bounds the atom]\label{thm:atomG}
Let $T>0$ and the constants be as above. For every $\lambda\in[0,\lflat(T)]$, $b>0$ and $g\in\mathfrak S_T(b)$: if $\PU_\lambda(g)$ holds, then every solution of $\Eq{\lambda}(g)$ satisfies $\PP(X_T=0)\le1-\frac18\pflat(T)$.
\end{theorem}

\begin{proof}
\emph{Step 0 (reduction to one solution).}\phantomsection\label{thm:atomG_proof_step_0} Let $(k_n)$ be family~B with $\varepsilon_n=\etan$, $w_n=\etan^2$, so \eqref{eq:coupling} holds. By $\PU_\lambda(g)$ and the Yamada--Watanabe theorem (Remark~\ref{rem:kurtz}), all solutions of $\Eq{\lambda}(g)$ have the law of $X:=F^{g,\lambda}(B)$. So it suffices to show $\PP(X_T>0)\ge\frac18\pflat(T)$. Throughout, $n$ is large enough for Lemma~\ref{lem:pertG}, which we use with $\mathsf q=\frac14$.

\emph{Step 1 (lower bound from the marked immigrants).}\phantomsection\label{thm:atomG_proof_step_1} By Lemma~\ref{lem:pertG}, $\tilde H^\lambda_n\ge\tilde H^\sharp_n-\Delta^\lambda_n$, so
\[
\{\tilde H^\sharp_n>\tfrac12\Aflat\}\subset\{\tilde H^\lambda_n>\tfrac14\Aflat\}\cup\{\Delta^\lambda_n>\tfrac14\Aflat\}.
\]
Lemma~\ref{lem:pertG} with $\mathsf q=\frac14$ gives $\PP(\tilde H^\sharp_n>\frac12\Aflat)\ge\frac14\pflat(T)$, and Markov's inequality with $\E\Delta^\lambda_n\le\y|I|\lambda \CD(T)$ (Lemma~\ref{lem:pertG}) gives $\PP(\Delta^\lambda_n>\frac14\Aflat)\le4\y|I|\lambda \CD(T)/\Aflat$. Hence
\[
\PP(\tilde H^\lambda_n>\tfrac14\Aflat)\ge\PP(\tilde H^\sharp_n>\tfrac12\Aflat)-\PP(\Delta^\lambda_n>\tfrac14\Aflat)\ge\tfrac14\pflat(T)-\frac{4\y|I|\lambda \CD(T)}{\Aflat}.
\]

\emph{Step 2 (upper bound through the truncated functional).}\phantomsection\label{thm:atomG_proof_step_2} By Lemma~\ref{lem:pertG}, $\tilde H^\lambda_n\le G^\lambda_n$. Let $\varsigma>0$. Splitting $G^\lambda_n=G^{\varsigma,\lambda}_n+(G^\lambda_n-G^{\varsigma,\lambda}_n)$,
\[
\{\tilde H^\lambda_n>\tfrac14\Aflat\}\subset\{G^{\varsigma,\lambda}_n>\tfrac18\Aflat\}\cup\{G^\lambda_n-G^{\varsigma,\lambda}_n>\tfrac18\Aflat\}.
\]
By \eqref{eq:gap} for $G^\lambda_n$ (which holds by the remark after the definition of $G^{\varsigma,\lambda}_n$), $\E[G^\lambda_n-G^{\varsigma,\lambda}_n]\le2\varsigma K(T)$, so Markov's inequality gives
\[
\PP(\tilde H^\lambda_n>\tfrac14\Aflat)\le\PP(G^{\varsigma,\lambda}_n>\tfrac18\Aflat)+\frac{16\varsigma K(T)}{\Aflat}.
\]

\emph{Step 3 (limits).}\phantomsection\label{thm:atomG_proof_step_3} Combining Steps~1 and~2 and letting $n\to\infty$, Proposition~\ref{prop:redG} with $\delta=\frac18\Aflat$ gives
\[
\tfrac14\pflat(T)-\frac{4\y|I|\lambda \CD(T)}{\Aflat}\le\PP(X_T>\varsigma/2)+\frac{16\varsigma K(T)}{\Aflat}.
\]
As $\varsigma\downarrow0$, $\PP(X_T>\varsigma/2)\uparrow\PP(X_T>0)$ and the last term vanishes, so $\PP(X_T>0)\ge\frac14\pflat(T)-4\y|I|\lambda \CD(T)/\Aflat$.

\emph{Step 4 (choice of $\lambda$).}\phantomsection\label{thm:atomG_proof_step_4} For $\lambda\le\lflat(T)=\pflat(T)\Aflat/(32\y|I|\CD(T))$ (see \eqref{eq:pflatG}) we have $4\y|I|\lambda \CD(T)/\Aflat\le\frac18\pflat(T)$. Hence $\PP(X_T>0)\ge\frac18\pflat(T)$, that is, $\PP(X_T=0)\le1-\frac18\pflat(T)$.
\end{proof}

\begin{corollary}[Small horizons]\label{cor:smallG}
Fix the constants at $T=1$, $\pflat:=\pflat(1)$, $\lflat:=\lflat(1)$. Let $\lambda\ge0$, $s>0$ with $\lambda s^{1-\alpha}\le\lflat$, $b>0$, $g\in\mathfrak S_s(b)$. If $\PU_\lambda(g)$ holds, then $\PP(X_s=0)\le1-\frac18\pflat$ for every solution of $\Eq{\lambda}(g)$.
\end{corollary}

\begin{proof}
As in Lemma~\ref{lem:scal} ($c=s^{-2H}$, time scale $s$), $X$ solves $\Eq{\lambda}(g)$ iff $Y_t:=s^{-2H}X_{st}$ solves $\Eq{\lambda s^{1-\alpha}}(d_sg)$ with $d_sg(t):=s^{-2H}g(st)$ and the Brownian motion $s^{-1/2}B_{s\cdot}$. The drift term transforms as $s^{-2H}\int_0^{st}(st-r)^{-\alpha}\lambda X_r\dd r=\lambda s^{1-\alpha}(k*Y)(t)$. The map is a bijection of solutions, so $\PU_\lambda(g)\Leftrightarrow\PU_{\lambda s^{1-\alpha}}(d_sg)$. Moreover $d_s(k*\vartheta)=k*\vartheta_s$ with $\vartheta_s(r)=s^\alpha\vartheta(sr)$, so $d_sg\in\mathfrak S_1(s^\alpha b)$. We apply Theorem~\ref{thm:atomG} at $T=1$.
\end{proof}

\subsection{Forward curves and restart at zeros}

For $0\le t_0<t$ let $m_{t_0,t}$ be the measure on $[0,t_0]$ with density $\cL(t-t_0)^{1-\alpha}(t_0-r)^{\alpha-1}/(t-r)$, $r\in[0,t_0)$, and put $|m_{t_0,t}|:=m_{t_0,t}([0,t_0])$ and $L(r):=\cL r^{\alpha-1}$, so that $k*L\equiv1$.

\begin{lemma}[Prediction measure]\label{lem:predG}
Let $0\le t_0<t$ and $u:=t-t_0$.
\begin{enumerate}[label=(\alph*)]
\item\label{lem:predG_a} For $r\in[0,t_0)$: $k(t-r)=\int_{(r,t_0]}k(s-r)\,m_{t_0,t}(\dd s)$. Hence $\int_0^{t_0}k(t-r)\psi(r)\dd r=\int_{[0,t_0]}(k*\psi)(s)\,m_{t_0,t}(\dd s)$ for bounded Borel $\psi$ on $[0,t_0]$.
\item\label{lem:predG_b} $1-|m_{t_0,t}|=\cL\int_0^u(u-r)^{-\alpha}(t_0+r)^{\alpha-1}\dd r=(k*L(t_0+\cdot))(u)$.
\item\label{lem:predG_c} For bounded Borel $f\ge0$ on $[0,t_0]$, $t_0>0$, there is a nonincreasing $\eta^f\ge0$ in $L^1_{\rm loc}([0,\infty))$ with $\int_{[0,t_0]}f\dd m_{t_0,t_0+u}=(k*\eta^f)(u)$ for $u>0$.
\end{enumerate}
\end{lemma}

\begin{proof}
Recall $\cL=1/\mathrm B(1-\alpha,\alpha)$, since $(k*L)(t)=\cL\int_0^t(t-s)^{-\alpha}s^{\alpha-1}\dd s=\cL\mathrm B(1-\alpha,\alpha)$, and $K(t)=\int_0^tk(q)\dd q$.

\emph{(a)}\phantomsection\label{lem:predG_proof_a} Fix $r\in[0,t_0)$ and put $w:=t_0-r>0$. Since $t-s=u+(t_0-s)$, the density of $m_{t_0,t}$ at $s\in[0,t_0)$ is $\cL u^{1-\alpha}(t_0-s)^{\alpha-1}/(u+t_0-s)$. With the variable $v:=t_0-s$, which runs through $(0,w)$ when $s$ runs through $(r,t_0)$, we have $s-r=w-v$ and $t-r=u+w$. So the claim $k(t-r)=\int_{(r,t_0]}k(s-r)\,m_{t_0,t}(\dd s)$ becomes
\begin{equation}\label{eq:predG-a}
\cL u^{1-\alpha}\int_0^wv^{\alpha-1}(u+v)^{-1}(w-v)^{-\alpha}\dd v=(u+w)^{-\alpha}.
\end{equation}
Hence the left side of \eqref{eq:predG-a} equals $\cL(u+w)^{-\alpha}\int_0^1y^{-\alpha}(1-y)^{\alpha-1}\dd y=\cL\mathrm B(1-\alpha,\alpha)(u+w)^{-\alpha}=(u+w)^{-\alpha}$. This proves the first claim of (a).
Let $\psi$ be bounded and Borel on $[0,t_0]$. The function $(r,s)\mapsto k(s-r)\one_{\{r<s\}}|\psi(r)|$ is integrable with respect to $\dd r\,m_{t_0,t}(\dd s)$ on $[0,t_0]^2$:
\begin{align*}
\int_{[0,t_0]}\int_0^sk(s-r)|\psi(r)|\dd r\,m_{t_0,t}(\dd s)&\le\|\psi\|_\infty\int_{[0,t_0]}K(s)\,m_{t_0,t}(\dd s)\\
&\le\|\psi\|_\infty K(t_0)|m_{t_0,t}|<\infty,
\end{align*}
where $K$ is nondecreasing and $|m_{t_0,t}|\le1$ by (b) (whose proof does not use (a)). So we may insert the first claim and exchange the integrals by Fubini's theorem:
\begin{align*}
\int_0^{t_0}k(t-r)\psi(r)\dd r&=\int_0^{t_0}\psi(r)\int_{(r,t_0]}k(s-r)\,m_{t_0,t}(\dd s)\dd r\\
&=\int_{[0,t_0]}\int_0^sk(s-r)\psi(r)\dd r\,m_{t_0,t}(\dd s),
\end{align*}
and the inner integral on the right is $(k*\psi)(s)$.

\emph{(b)}\phantomsection\label{lem:predG_proof_b} With $v:=t_0-s$, the definition of $m_{t_0,t}$ gives
\[
|m_{t_0,t}|=\cL u^{1-\alpha}\int_0^{t_0}v^{\alpha-1}(u+v)^{-1}\dd v.
\]
The same integral over $(0,\infty)$ equals $1$, since with $v=uz$, $\cL u^{1-\alpha}\int_0^\infty v^{\alpha-1}(u+v)^{-1}\dd v=\cL\mathrm B(\alpha,1-\alpha)=1$.
Hence $|m_{t_0,t}|\le1$ and $1-|m_{t_0,t}|=\cL u^{1-\alpha}\int_{t_0}^\infty v^{\alpha-1}(u+v)^{-1}\dd v$. We substitute $v=\frac{(t_0+r)u}{u-r},\qquad r\in(0,u)$, which gives $1-|m_{t_0,t}|=\cL\int_0^u(u-r)^{-\alpha}(t_0+r)^{\alpha-1}\dd r$, and the right side is $(k*L(t_0+\cdot))(u)$ since $L(t_0+r)=\cL(t_0+r)^{\alpha-1}$.

\emph{(c)}\phantomsection\label{lem:predG_proof_c} For $a>0$ and $u\ge0$, set $\mathsf f_a(u):=u^{1-\alpha}/(a+u)$. Let $u>0$. The density of $m_{t_0,t_0+u}$ at $r\in[0,t_0)$ is $\cL u^{1-\alpha}(t_0-r)^{\alpha-1}/(u+t_0-r)=\cL(t_0-r)^{\alpha-1}\mathsf f_{t_0-r}(u)$, so
\begin{equation}\label{eq:predG-c1}
\int_{[0,t_0]}f\dd m_{t_0,t_0+u}=\cL\int_0^{t_0}f(r)(t_0-r)^{\alpha-1}\mathsf f_{t_0-r}(u)\dd r.
\end{equation}
So it suffices to write each $\mathsf f_a$ as $k*\eta_a$ with an explicit $\eta_a\ge0$, to bound $\eta_a$ uniformly in $a$, and then to average over $a=t_0-r$ as in \eqref{eq:predG-c1}.
Fix $a>0$ and put $P_a:=L*\mathsf f_a$. With the variable $y=v/u$, $P_a(u)=\cL\int_0^1(1-y)^{\alpha-1}y^{1-\alpha}\frac u{a+uy}\dd y, u\ge0$.
The weight $(1-y)^{\alpha-1}y^{1-\alpha}$ is integrable on $(0,1)$, and $\partial_u\big(u/(a+uy)\big)=a/(a+uy)^2\in(0,1/a]$. By dominated convergence we may differentiate under the integral, so $P_a\in C^1([0,\infty))$, $P_a(0)=0$, and $\eta_a(u):=P_a'(u)=\cL\int_0^1(1-y)^{\alpha-1}y^{1-\alpha}\frac a{(a+uy)^2}\dd y$.
The integrand is nonnegative and nonincreasing in $u$, so $\eta_a\ge0$ is nonincreasing and $\eta_a(u)\le\eta_a(0)=\frac{\cL\mathrm B(2-\alpha,\alpha)}a=\frac{1-\alpha}a$,since $\mathrm B(2-\alpha,\alpha)=(1-\alpha)\mathrm B(1-\alpha,\alpha)$.
All functions involved are nonnegative, so convolution is associative by Tonelli's theorem, and $k*L=1$ gives $k*P_a=(k*L)*\mathsf f_a=1*\mathsf f_a$, that is,$\int_0^uk(v)P_a(u-v)\dd v=\int_0^u\mathsf f_a(v)\dd v,\qquad u\ge0$.
We differentiate both sides in $u$. The right side has derivative $\mathsf f_a(u)$. On the left, the derivative is $k(u)P_a(0)+\int_0^uk(v)P_a'(u-v)\dd v$. The boundary term vanishes since $P_a(0)=0$. Hence $(k*\eta_a)(u)=\mathsf f_a(u)$ for $u>0$.
 There is a constant $\Ceta$, depending only on $\alpha$, such that
\begin{equation}\label{eq:predG-eta}
\eta_a(u)\le \Ceta a^{-1}\min\big(1,(u/a)^{\alpha-2}\big),\qquad a,u>0.
\end{equation}
For $u\le a$ this follows from the previous calculations. Let $u>a$, and split the $y$-integral at $\frac12$. On $(0,\frac12]$ we use $(1-y)^{\alpha-1}\le2^{1-\alpha}$ and the variable $z=uy/a$:
\[
\int_0^{1/2}y^{1-\alpha}\frac a{(a+uy)^2}\dd y\le a^{-1}\Big(\frac au\Big)^{2-\alpha}\int_0^\infty z^{1-\alpha}(1+z)^{-2}\dd z=a^{-1}\Big(\frac ua\Big)^{\alpha-2}\mathrm B(2-\alpha,\alpha).
\]
On $[\frac12,1)$ we use $y^{1-\alpha}\le1$ and $a/(a+uy)^2\le4a/u^2=4a^{-1}(u/a)^{-2}\le4a^{-1}(u/a)^{\alpha-2}$ (as $u/a>1$), and $\int_{1/2}^1(1-y)^{\alpha-1}\dd y=2^{-\alpha}/\alpha$. This proves \eqref{eq:predG-eta}. Consequently
\begin{equation}\label{eq:predG-eta2}
a^{\alpha-1}\eta_a(u)\le \Ceta u^{\alpha-2},\qquad a,u>0,
\end{equation}
because $a^{\alpha-2}\le u^{\alpha-2}$ if $u\le a$, and $a^{\alpha-2}(u/a)^{\alpha-2}=u^{\alpha-2}$ if $u>a$.
We set $\eta^f(u):=\cL\int_0^{t_0}f(r)(t_0-r)^{\alpha-1}\eta_{t_0-r}(u)\dd r,\quad u>0$. By \eqref{eq:predG-eta2} with $a=t_0-r$, $\eta^f(u)\le \cL \Ceta\|f\|_\infty t_0u^{\alpha-2}<\infty$. Since $f\ge0$ and each $\eta_a$ is nonnegative and nonincreasing, so is $\eta^f$. By Tonelli's theorem, the previous calculations and \eqref{eq:predG-c1}, for $u>0$,
\begin{align*}
(k*\eta^f)(u)&=\cL\int_0^{t_0}f(r)(t_0-r)^{\alpha-1}(k*\eta_{t_0-r})(u)\dd r\\
&=\cL\int_0^{t_0}f(r)(t_0-r)^{\alpha-1}\mathsf f_{t_0-r}(u)\dd r=\int_{[0,t_0]}f\dd m_{t_0,t_0+u}.
\end{align*}
Let $R>0$. For $v\in(0,R)$ we have $k(R-v)=(R-v)^{-\alpha}\ge R^{-\alpha}$, so by the previous calculations and (b),
\begin{align*}
\int_0^R\eta^f(v)\dd v&\le R^\alpha(k*\eta^f)(R)=R^\alpha\int_{[0,t_0]}f\dd m_{t_0,t_0+R}\\
&\le R^\alpha\|f\|_\infty|m_{t_0,t_0+R}|\le R^\alpha\|f\|_\infty<\infty.
\end{align*}
Hence $\eta^f\in L^1_{\rm loc}([0,\infty))$.
\end{proof}

Let $X$ solve $\Eq{\lambda}(g)$ with $g=x_0+bK$ on a filtered space with Brownian motion $B$, and $N:=\int_0^\cdot\sqrt X\dd B$. For $t\ge0$, $u>0$ put
\begin{equation}\label{eq:fwdG}
G_t(u):=x_0+bK(t+u)-\lambda\int_0^tk(t+u-r)X_r\dd r+k(u)N_t+\int_0^tk'(t+u-w)N_w\dd w.
\end{equation}
By It\^o's product rule \cite{RY} (the factor $r\mapsto k(t+u-r)$ is $C^1$ on $[0,t]$), $G_t(u)=g(t+u)+\int_0^tk(t+u-r)(-\lambda X_r\dd r+\dd N_r)$ a.s.\ for each $(t,u)$.

\begin{lemma}[Forward curves]\label{lem:fwdG}
\begin{enumerate}[label=(\alph*)]
\item\label{lem:fwdG_a} Outside one null set, for all $t\ge0$ and $u>0$: $G_t(u)=x_0(1-|m_{t,t+u}|)+bK(u)+\int_{[0,t]}X_s\,m_{t,t+u}(\dd s)$; and $(t,u)\mapsto G_t(u)$ extends continuously to $[0,\infty)^2$ with $G_t(0)=X_t$.
\item\label{lem:fwdG_b} Outside the same null set, at every $t>0$ with $X_t=0$: $G_t=k*\vartheta_t$ on $[0,\infty)$ with $\vartheta_t:=b+x_0L(t+\cdot)+\eta^{X|_{[0,t]}}$ (Lemma~\ref{lem:predG}(c)), and $G_t\in\mathfrak S_s(b+x_0\cL(t+s)^{\alpha-1})$ for every $s>0$ for which this number is positive.
\item\label{lem:fwdG_c} For fixed $t$, $G_t(u)=\E[X_{t+u}+\lambda\int_0^uk(u-v)X_{t+v}\dd v\mid\cF_t]$ a.s.: $G_t$ is the adjusted forward curve of \cite[(1.4)]{AJEE}.
\end{enumerate}
\end{lemma}

\begin{proof}
\emph{Moments.} By Theorem~\ref{thm:VH}(b) and Remark~\ref{rem:VHsets}(ii), $X$ has the law of the solution of Theorem~\ref{thm:VH}(a), so $\sup_{t\le R}\E X_t^p<\infty$ for every $R>0$ and $p\ge1$. We use this with $p=1$ in the stochastic Fubini theorem below. The process $N$ is a continuous local martingale with $\langle N\rangle_t=\int_0^tX_r\dd r$. By the BDG inequality, Jensen's inequality and the Kolmogorov--Chentsov theorem, $N$ is locally H\"older continuous of every order $<\frac12$.

\emph{(a), fixed $(t,u)$.}\phantomsection\label{lem:fwdG_proof_a} Fix $t\ge0$ and $u>0$, and write $m:=m_{t,t+u}$. We apply Lemma~\ref{lem:predG} with $t_0:=t$ and with $t+u$ in place of $t$. Its part (a) then gives
\begin{equation}\label{eq:fwdG-k}
k(t+u-r)=\int_{(r,t]}k(s-r)\,m(\dd s),\qquad r\in[0,t).
\end{equation}
Set $\dd A_r:=-\lambda X_r\dd r+\dd N_r$ and $(k*\dd A)(s):=\int_0^sk(s-r)\dd A_r$. By the identity after \eqref{eq:fwdG},
\[
G_t(u)=g(t+u)+\int_0^tk(t+u-r)\dd A_r\quad\text{a.s.}
\]
We transform the two parts of the last integral separately.

\emph{Drift part.} Fix a path. Since $X$ is continuous, $\psi:=-\lambda X|_{[0,t]}$ is bounded and Borel, so the second claim of Lemma~\ref{lem:predG}(a) gives
$-\lambda\int_0^tk(t+u-r)X_r\dd r=-\lambda\int_{[0,t]}\int_0^sk(s-r)X_r\dd r\,m(\dd s)$.
\emph{Stochastic part.} Inserting \eqref{eq:fwdG-k} gives $\int_0^tk(t+u-r)\dd N_r=\int_0^t\Big(\int_{[0,t]}k(s-r)\one_{\{r<s\}}\,m(\dd s)\Big)\sqrt{X_r}\dd B_r$. We exchange the $\dd B_r$-integral and the $m(\dd s)$-integral by the stochastic Fubini theorem \cite{Ver}. For the integrand $(s,r)\mapsto k(s-r)\one_{\{r<s\}}\sqrt{X_r}$ this theorem requires that $\int_{[0,t]}\big(\E\int_0^sk(s-r)^2X_r\dd r\big)^{1/2}m(\dd s)<\infty$, which holds by the by the moment bound above, since $\alpha<\frac12$ and $|m|\le1$ (Lemma~\ref{lem:predG}(b)). Hence, a.s. $\int_0^tk(t+u-r)\dd N_r=\int_{[0,t]}\int_0^sk(s-r)\dd N_r\,m(\dd s)$.
Adding the two parts, $\int_0^tk(t+u-r)\dd A_r=\int_{[0,t]}(k*\dd A)(s)\,m(\dd s)$ a.s.
By the equation \eqref{eq:EG}, $(k*\dd A)(s)=X_s-g(s)$, and $g=x_0+bK$. The second claim of Lemma~\ref{lem:predG}(a) with $\psi\equiv1$ gives $\int_{[0,t]}K\dd m=\int_0^tk(t+u-r)\dd r=K(t+u)-K(u)$. Hence
\[
\int_0^tk(t+u-r)\dd A_r=\int_{[0,t]}X\dd m-x_0|m|-b\big(K(t+u)-K(u)\big)\quad\text{a.s.}
\]
Adding $g(t+u)=x_0+bK(t+u)$, we obtain $G_t(u)=x_0(1-|m_{t,t+u}|)+bK(u)+\int_{[0,t]}X_s\,m_{t,t+u}(\dd s)$ a.s.

\emph{(a), all $(t,u)$.} Both sides are continuous in $(t,u)\in[0,\infty)\times(0,\infty)$ outside one null set. For \eqref{eq:fwdG}: $k'(t+u-w)$ is continuous and bounded by $|k'(u)|$, $N$ is continuous, and $\int_0^tk(t+u-r)X_r\dd r$ is continuous by dominated convergence. For the right side: $m_{t,t+u}$ is the image of the Beta$(1-\alpha,\alpha)$ law under $\beta\mapsto t-u(1-\beta)/\beta$ restricted to $[0,t]$ (change variables in the density), so $\int X\dd m_{t,t+u}=\E_\beta\big[X_{t-u(1-\beta)/\beta}\one_{\{u(1-\beta)/\beta\le t\}}\big]$, which is continuous in $(t,u)$ for $u>0$ by dominated convergence ($X$ continuous; the boundary event has probability continuous in $(t,u)$), and so is $|m_{t,t+u}|$. Agreement on a countable dense set gives agreement everywhere. At $u\downarrow0$, $u(1-\beta)/\beta\to0$, so the right side tends to $x_0\cdot0+0+X_t$. Together with the joint continuity of the right-hand formula on $[0,\infty)^2$ (dominated convergence in $\beta$) this gives the continuous extension with $G_t(0)=X_t$.

\emph{(b).}\phantomsection\label{lem:fwdG_proof_b} By (a), Lemma~\ref{lem:predG}(b),(c) and $bK=k*b$, $G_t(u)=(k*\vartheta_t)(u)$ for $u>0$. All three densities are nonnegative, $x_0L(t+\cdot)\le x_0\cL t^{\alpha-1}$, so $\vartheta_t$ is locally integrable. $G_t$ is continuous with $G_t(0)=X_t=0$, so $k*\vartheta_t$ is continuous on $[0,\infty)$ with value $0$ at $0$. On $[0,s]$, $\vartheta_t\ge b+x_0\cL(t+s)^{\alpha-1}$ since $L$ is decreasing.

\emph{(c).}\phantomsection\label{lem:fwdG_proof_c} Fix $t\ge0$ and $u>0$. By \eqref{eq:EG} at time $t+u$, splitting the drift integral at $t$ and substituting $r=t+v$ on $[t,t+u]$,
\[
X_{t+u}+\lambda\int_0^uk(u-v)X_{t+v}\dd v=g(t+u)-\lambda\int_0^tk(t+u-r)X_r\dd r+\int_0^{t+u}k(t+u-r)\dd N_r.
\]
The first two terms on the right are $\cF_t$-measurable: $g$ is deterministic, and the integral uses $X$ only on $[0,t]$.

For the last term, we keep the first argument of the kernel fixed at $t+u$ and put
\[
M_s:=\int_0^sk(t+u-r)\dd N_r=\int_0^sk(t+u-r)\sqrt{X_r}\dd B_r,\qquad s\in[0,t+u].
\]
The integrand $r\mapsto k(t+u-r)\sqrt{X_r}$ does not depend on $s$, and $\E\int_0^{t+u}k(t+u-r)^2X_r\dd r<\infty$ by the moment bound, since $\alpha<\frac12$. So $M$ is an $L^2$-martingale on $[0,t+u]$, and $\E[M_{t+u}\mid\cF_t]=M_t=\int_0^tk(t+u-r)\dd N_r$. (The process $s\mapsto\int_0^sk(s-r)\dd N_r$ is not a martingale, since its integrand changes with $s$.)

Taking the conditional expectation given $\cF_t$ of the display, we obtain
\begin{multline*}
\E\Big[X_{t+u}+\lambda\int_0^uk(u-v)X_{t+v}\dd v\,\Big|\,\cF_t\Big]\\
=g(t+u)-\lambda\int_0^tk(t+u-r)X_r\dd r+\int_0^tk(t+u-r)\dd N_r\quad\text{a.s.,}
\end{multline*}
and the right side is $G_t(u)$ by the identity after \eqref{eq:fwdG}.
\end{proof}

\begin{lemma}[Joint uniqueness]\label{lem:cherG}
Let $g\in\mathcal G_k$ and $\lambda\ge0$. All nonnegative continuous solutions of $\Eq{\lambda}(g)$, on all filtered spaces, have one joint law $\varrho^\lambda_g$ of $(X,B)$. $\PU_\lambda(g)$ holds iff $\varrho^\lambda_g=\Law(F(W),W)$ for a Borel $F$.
\end{lemma}

\begin{proof}
\emph{The idea.} Weak uniqueness holds by Theorem~\ref{thm:VH}. Split $B$ into the part $W$ driven on $\{X=0\}$ and the rest $N'$. A Girsanov shift of $W$ leaves the equation unchanged (its integrand vanishes there), so weak uniqueness makes $W$ conditionally Gaussian given $X$, and $N'$ is a functional of $X$, because the martingale $M:=\int\sqrt X\dd B$ is one.

\emph{Step 1 ($M$ is a functional of $X$).}\phantomsection\label{lem:cherG_proof_step_1} With $L(\dd r)=\cL r^{\alpha-1}\dd r$, $L*k=1$, the stochastic Fubini theorem \cite{Ver} gives $L*(X-g)=L*k*(-\lambda X\dd r+\dd M)=-\lambda\int_0^\cdot X+M$, so $M_t=\int_0^tL(t-r)(X_r-g(r))\dd r+\lambda\int_0^tX_r\dd r=:\Phi_t(X)$ for all $t$ a.s.\ (both sides continuous).

\emph{Step 2 (the degenerate part).}\phantomsection\label{lem:cherG_proof_step_2} For $t\ge0$ set $Z_t:=\one_{\{X_t=0\}}$ and
\[
W_t:=\int_0^tZ_s\dd B_s,\qquad N'_t:=\int_0^t(1-Z_s)\dd B_s,\qquad A_t:=\int_0^tZ_s\dd s,
\]
so that $B=W+N'$ and $A_t$ is the time that $X$ spends at $0$ up to time $t$. Then $W$ is a continuous local martingale with quadratic variation $\langle W\rangle_t=\int_0^tZ_s^2\dd s=A_t$, and $A$ is a functional of $X$. Let $\mathfrak h$ be a bounded deterministic step function on $[0,T]$. Since $\int_0^T\mathfrak h^2\dd A\le T\|\mathfrak h\|_\infty^2$, Novikov's criterion shows that $\cE:=\exp(\int_0^T\mathfrak h\dd W-\frac12\int_0^T\mathfrak h^2\dd A)$ is a martingale density. Under $\PP^{\mathfrak h}:=\cE\cdot\PP$, the process $B^{\mathfrak h}:=B-\int_0^\cdot\mathfrak h_sZ_s\dd s$ is a Brownian motion by Girsanov's theorem, and $\sqrt X\dd B=\sqrt X\dd B^{\mathfrak h}$ since $\sqrt XZ=0$. So $X$ is a solution under $\PP^{\mathfrak h}$, driven by $B^{\mathfrak h}$, and weak uniqueness gives $\Law_{\PP^{\mathfrak h}}(X)=\Law_\PP(X)$, that is, $\E[\cE F(X)]=\E[F(X)]$ for every bounded Borel $F$. Hence $\E[\cE\mid X]=1$, and since $\int_0^T\mathfrak h^2\dd A$ is a functional of $X$,
\[
\E\Big[\exp\Big(\int_0^T\mathfrak h\dd W\Big)\,\Big|\,X\Big]=\exp\Big(\frac12\int_0^T\mathfrak h^2\dd A\Big)\quad\text{a.s.}
\]
Now fix $\ell\in\N$ and times $0\le t_1<\dots<t_\ell\le T$, and take $\mathfrak h=\sum_{i=1}^\ell c_i\one_{[0,t_i]}$ with $c\in\R^\ell$. Then $\int_0^T\mathfrak h\dd W=\sum_ic_iW_{t_i}$ and $\int_0^T\mathfrak h^2\dd A=\sum_{i,i'}c_ic_{i'}A_{t_i\wedge t_{i'}}$, so
\begin{equation}\label{eq:cherG-lap}
\E\Big[\exp\Big(\sum_{i=1}^\ell c_iW_{t_i}\Big)\,\Big|\,X\Big]=\exp\Big(\frac12\sum_{i,i'=1}^\ell c_ic_{i'}A_{t_i\wedge t_{i'}}\Big)\quad\text{a.s.}
\end{equation}
For each fixed $c$ the exceptional null set may depend on $c$. We remove this dependence in two steps. First, the rational vectors $c$ are countably many, so \eqref{eq:cherG-lap} holds for all rational $c$ outside one null set. Second, let $\mu_X$ be a regular conditional law of $(W_{t_1},\dots,W_{t_\ell})$ given $X$, so that the left side of \eqref{eq:cherG-lap} is the Laplace transform $c\mapsto\int e^{c\cdot w}\mu_X(\dd w)$. Outside the null set it is finite at every rational $c$. Since every $c\in\R^\ell$ is a convex combination of finitely many rational vectors and $c\mapsto e^{c\cdot w}$ is convex, it is finite on all of $\R^\ell$, and then continuous by dominated convergence. The right side is continuous in $c$ as well. Two continuous functions that agree on the rational vectors agree on $\R^\ell$. A Laplace transform that is finite on $\R^\ell$ determines the law, so $\mu_X$ is the centred Gaussian law with covariance matrix $(A_{t_i\wedge t_{i'}})_{i,i'\le\ell}$. As $\ell$ and the times are arbitrary, given $X$ the process $W$ is a centred Gaussian process with covariance $A_{s\wedge t}$. So $\Law(X,W)$ is a function of $\Law(X)$.

\emph{Step 3 (the nondegenerate part).}\phantomsection\label{lem:cherG_proof_step_3} $N'=\int(1-Z)X^{-1/2}\dd M$, and $M=\Phi(X)$ is a continuous local martingale with $\dd\langle M\rangle=X\dd s$. We fix $T$. For $m,j\in\N$ let $H_m(s,x):=\one_{\{x_s>0\}}\min(x_s^{-1/2},m)$ and $H_{m,j}(s,x):=j\int_{(s-1/j)^+}^sH_m(r,x)\dd r$, which is bounded, continuous in $s$ and non-anticipative. Then
\[
\E\int_0^T(\one_{\{X_s>0\}}X_s^{-1/2}-H_m(s,X))^2X_s\dd s\to0\quad \text{ as }m\to\infty,
\]
by dominated convergence, since the integrand is at most $1$, and for fixed $m$, 
\[
\int_0^T(H_m-H_{m,j})(s,X)^2X_s\dd s\to0\quad \text{a.s.}
\]
as $j\to\infty$ by Lebesgue's differentiation theorem for the bounded function $H_m(\cdot,X)$ and dominated convergence. For fixed $(m,j)$, $\int_0^\cdot H_{m,j}(s,X)\dd M_s$ is the uniform limit in probability on $[0,T]$ of the left Riemann sums $\Psi_{m,j,q}(X):=\sum_iH_{m,j}(t_i,X)(\Phi_{t_{i+1}\wedge\cdot}(X)-\Phi_{t_i\wedge\cdot}(X))$, $t_i=iT/q$, $q\to\infty$ \cite{RY}. These are fixed Borel functionals of the path. By Doob's inequality, convergence of the integrands in $L^2(\dd\langle M\rangle\otimes\dd\PP)$ (for $m\to\infty$ as shown, for $j\to\infty$ by dominated convergence with the bound $4m^2\int_0^TX_s\dd s$) gives uniform convergence in probability of the integrals. Hence, $N'$ is an iterated limit in probability of the $\Psi_{m,j,q}(X)$. Choose the indices recursively: given $m$, choose $j(m)$ and then $q(m)$ such that for every $j'\ge j(m)$ there is $q_0(j')$ with $\PP(\|\Psi_{m,j',q'}(X)-\Psi_{m,j(m),q(m)}(X)\|_\infty>2^{-m})<2^{-m}$ for all $q'\ge q_0(j')$. This is possible since $\int H_{m,j}\dd M\to\int H_m\dd M$ uniformly in probability as $j\to\infty$. Then choose a subsequence $m_i$ along which $\Psi_i:=\Psi_{m_i,j(m_i),q(m_i)}$ satisfies $\PP(\|\Psi_{i+1}(X)-\Psi_i(X)\|_\infty>2^{-i})<2^{-i}$. These choices depend only on $\Law(X)$. By Borel--Cantelli, $\Psi_i(X)$ converges a.s.\ uniformly on $[0,T]$, and its limit is $N'$ (limits in probability are unique). With $\Psi:=\lim\Psi_i$ where the limit exists and $0$ otherwise, $N'=\Psi(X)$ a.s.\ on $[0,T]$, for every solution, with $\Psi$ depending only on $\Law(X)$. So far $T$ was fixed, and $\Psi=\Psi^{(T)}$ depends on $T$. To obtain one functional on $[0,\infty)$, we carry out the construction for each $T\in\N$ and put $\Psi(x)_t:=\Psi^{(T)}(x)_t$ for $t\in[T-1,T)$, $T\in\N$. For each $T\in\N$, $N'=\Psi^{(T)}(X)$ on $[0,T]$ outside a null set $\mathcal Z_T$. Outside the null set $\bigcup_{T\in\N}\mathcal Z_T$ we then have $N'_t=\Psi(X)_t$ for all $t\ge0$. Hence $B=\Psi(X)+W$ and $\Law(X,B)$ is determined by $\Law(X,W)$, hence by $\Law(X)$, which is unique.

\emph{Equivalence.} By the Yamada--Watanabe theorem (Remark~\ref{rem:kurtz}), $\PU_\lambda(g)$ implies $X=F(B)$. Conversely, if $\varrho^\lambda_g=\Law(F(W),W)$, two solutions on one $B$ both have this joint law, which is carried by the Borel graph of $F$, so both equal $F(B)$.
\end{proof}

\begin{proposition}[Restart at stopping times]\label{prop:rstG}
Let $X$ solve \eqref{eq:rcirG} with $\nu=1$, $\lambda\ge0$, and let $\theta$ be a stopping time with $\PP(\theta<\infty)>0$.
\begin{enumerate}[label=(\alph*)]
\item\label{prop:rstG_a} $G_\theta\in\mathcal G_k$ a.s.\ on $\{\theta<\infty\}$, and for a.e.\ $\omega\in\{\theta<\infty\}$, a regular conditional law of $(X_{\theta+\cdot},B_{\theta+\cdot}-B_\theta)$ given $\cF_\theta$ is $\varrho^\lambda_{G_\theta(\omega)}$.
\item\label{prop:rstG_b} If $\PU_{\lambda,1}(x_0,b)$ holds, then outside a null set $\PU_\lambda(G_\theta(\omega))$ holds for every $\omega\in\{\theta<\infty\}$.
\end{enumerate}
\end{proposition}

\begin{proof}
\emph{(a), admissibility.}\phantomsection\label{prop:rstG_proof_a} For deterministic $t$, $G_t\in\mathcal G_k$ a.s.\ by Lemma~\ref{lem:fwdG}(c) and Theorem~\ref{thm:VH}(c) (applied to the solution of Theorem~\ref{thm:VH}(a). Since $G_t$ is a Borel functional of $X|_{[0,t]}$ by \eqref{eq:fwdG} and Step~1 of the proof of Lemma~\ref{lem:cherG}, and all solutions have the same law, the statement holds for every solution. $\mathcal G_k$ is Borel in $C([0,\infty))$, since $\{g(0)\ge0\}$ and \cite[(2.4)]{AJEE} define a closed set by the dominated convergence argument below, and local H\"older continuity of every order $<\gamma/2$ is a countable intersection of countable unions of closed sets). Hence on $\{\theta=t_i\}$ for countably valued $\theta$. For general $\theta$ take countably valued stopping times $\theta_j\downarrow\theta$. By Lemma~\ref{lem:fwdG}(a), $G_{\theta_j}\to G_\theta$ pointwise and boundedly on compacts. $G_\theta$ is locally H\"older of every order $<H$: for the stochastic part 
\[
S_t(u):=k(u)N_t+\int_0^tk'(t+u-w)N_w\dd w=k(t+u)N_t+\int_0^tk'(t+u-w)(N_w-N_t)\dd w,
\]
this follows from $|N_w-N_t|\le C_\omega(t-w)^{\frac12-\epsilon}$ and $|N_t|\le C_\omega t^{\frac12-\epsilon}$ on $[0,T']$, which give $|\partial_uS_t(u)|\le|k'(t+u)||N_t|+\int_0^t|k''(t+u-w)||N_w-N_t|\dd w\le C'_\omega u^{H-1-\epsilon}$ for $t\le T'$, $u\le1$. 

For $x_0+bK(t+\cdot)$ it is clear, and for the drift part $|\int_0^tk(t+u-r)X_r\dd r-\int_0^tk(t+u'-r)X_r\dd r|\le2\sup_{[0,t+1]}X\,K(|u-u'|)$ with $K(\delta)=\delta^{1-\alpha}/(1-\alpha)$, $1-\alpha>H$. $G_\theta(0)=X_\theta\ge0$. The inequality \cite[(2.4)]{AJEE} passes to the limit by dominated convergence, since it is linear in $g$ and involves $g$ pointwise and against a nonnegative measure of mass at most $1$. So $G_\theta\in\mathcal G_k$.

\emph{(a), conditional law.} On $\{\theta<\infty\}$, $X_{\theta+u}=G_\theta(u)+\int_0^uk(u-v)(-\lambda X_{\theta+v}\dd v+\sqrt{X_{\theta+v}}\dd B'_v)$ with $B':=B_{\theta+\cdot}-B_\theta$. Indeed, for deterministic $\theta=t$ this is \eqref{eq:EG} with Lemma~\ref{lem:fwdG}(a) and the time shift of stochastic integrals. Hence it holds on each $\{\theta=t_i\}$ for countably valued $\theta$. For general $\theta$ take countably valued stopping times $\theta_j\downarrow\theta$ and fix $u$: $X_{\theta_j+u}\to X_{\theta+u}$ and $G_{\theta_j}(u)\to G_\theta(u)$ by continuity (Lemma~\ref{lem:fwdG}(a)). 
The drift integrals converge pathwise by dominated convergence, and 
\[
\int_{\theta_j}^{\theta_j+u}k(\theta_j+u-r)\sqrt{X_r}\dd B_r\to\int_\theta^{\theta+u}k(\theta+u-r)\sqrt{X_r}\dd B_r
\]
in $L^2$, by It\^o's isometry, the $L^2$-continuity of translations of $k\one_{(0,\infty)}$ and the moments of $X$, on $\{\theta\le R\}$ and after localisation on $\{\sup_{[0,R+u+1]}X\le m\}$, so that the convergence holds in probability (the integrands $k(\theta_j+u-r)\one_{\{\theta_j<r<\theta_j+u\}}$ converge for a.e.\ $r$, and their squared norms against $X_r\dd r\,\dd\PP$ converge by dominated convergence).

Let $\mu^\theta_\omega$ be a regular conditional law of $(X_{\theta+\cdot},B')$ given $\cF_\theta$, evaluated at $\omega$. The upper index records the stopping time $\theta$. It is a probability measure on $C([0,\infty))^2$. On $C([0,\infty))^2$ let $(X^\circ,B^\circ)$ be the coordinate process, $X^\circ_t(x,w):=x_t$ and $B^\circ_t(x,w):=w_t$, and let $(\mathcal F^\circ_t)$ be its natural filtration. We show that for a.e.\ $\omega$, under $\mu^\theta_\omega$, $X^\circ$ is a nonnegative solution of $\Eq{\lambda}(G_\theta(\omega))$ driven by the Brownian motion $B^\circ$.

\emph{$B^\circ$ is a Brownian motion under $\mu^\theta_\omega$.} For $s\ge0$, the increments of $B'$ after time $s$ are independent of $\cF_\theta\vee\sigma\big((X_{\theta+v},B'_v):v\le s\big)$. We test this independence on a countable family of events that generates these $\sigma$-fields, for rational $s$. The disintegration formula then gives, for a.e.\ $\omega$, that under $\mu^\theta_\omega$ the increments of $B^\circ$ after $s$ are independent of $\mathcal F^\circ_s$ for all rational $s$, and by continuity for all $s$. So $B^\circ$ is an $(\mathcal F^\circ_t)$-Brownian motion under $\mu^\theta_\omega$.

\emph{The equation under $\mu^\theta_\omega$.} Fix a rational $r>0$. For $q\in\N$ put $v_i:=ir/q$ and define the Borel functional
\[
S_q(x,w):=\sum_{i=0}^{q-1}k(r-v_i)\sqrt{x_{v_i}}\,(w_{v_{i+1}}-w_{v_i}).
\]
For $v\in[v_i,v_{i+1})$ the integrand of this Riemann sum is $k(r-v_i)\sqrt{x_{v_i}}$, and $k(r-v_i)\le k(r-v)$ since $k$ is decreasing. So, after localisation on $\{\sup_{[0,r]}X_{\theta+\cdot}\le m\}$, It\^o's isometry and dominated convergence give $S_q(X_{\theta+\cdot},B')\to\int_0^rk(r-v)\sqrt{X_{\theta+v}}\dd B'_v$ in probability under $\PP$, although the integrand is unbounded at $v=r$. Choose a subsequence $(q_j)$ along which this convergence holds $\PP$-a.s., and put $S:=\limsup_jS_{q_j}$, a Borel functional. The drift integral $D(x):=\int_0^rk(r-v)x_v\dd v$ is a Borel functional as well. Hence
\[
X_{\theta+r}=G_\theta(r)-\lambda D(X_{\theta+\cdot})+S(X_{\theta+\cdot},B')\quad\PP\text{-a.s.},
\]
and by the disintegration formula, for a.e.\ $\omega$,
\[
X^\circ_r=G_\theta(\omega)(r)-\lambda D(X^\circ)+S(X^\circ,B^\circ)\quad\mu^\theta_\omega\text{-a.s.}
\]
Under $\mu^\theta_\omega$, $B^\circ$ is a Brownian motion, so the same argument gives $S_q(X^\circ,B^\circ)\to\int_0^rk(r-v)\sqrt{X^\circ_v}\dd B^\circ_v$ in probability. Since $S_{q_j}(X^\circ,B^\circ)\to S(X^\circ,B^\circ)$ $\mu^\theta_\omega$-a.s.\ (again by the disintegration formula), $S(X^\circ,B^\circ)$ equals this stochastic integral $\mu^\theta_\omega$-a.s. As there are countably many rational $r$, the equation holds for all rational $r$ outside one $\mu^\theta_\omega$-null set. Both sides are continuous in $r$ ($G_\theta(\omega)$ by Lemma~\ref{lem:fwdG}(a), the stochastic integral by the $L^2$-continuity of translations of $k$), so it holds for all $r\ge0$. Since $X\ge0$, also $\mu^\theta_\omega(X^\circ\ge0)=1$. By Lemma~\ref{lem:cherG}, $\mu^\theta_\omega=\varrho^\lambda_{G_\theta(\omega)}$.

\emph{(b).}\phantomsection\label{prop:rstG_proof_b} By the Yamada--Watanabe theorem (Remark~\ref{rem:kurtz}), $X=F(B)$ for a Borel $F$. With $Z:=(\theta,B_{\cdot\wedge\theta})$, $B=\beta(Z,B')$ for the Borel map $\beta(t_0,v,w)_t:=v(t\wedge t_0)+w((t-t_0)^+)$, so $X_{\theta+\cdot}=\Psi(Z,B')$ with $\Psi(t_0,v,w):=F(\beta(t_0,v,w))_{t_0+\cdot}$. $B'$ is a Brownian motion independent of $\cF_\theta$ (strong Markov property), and the disintegration formula gives, for a.e.\ $\omega$, that $\Law(\Psi(Z(\omega),W),W)$ is a regular conditional law of $(X_{\theta+\cdot},B')$. By (a) it equals $\varrho^\lambda_{G_\theta(\omega)}$, which is therefore carried by a Borel graph. By Lemma~\ref{lem:cherG}, $\PU_\lambda(G_\theta(\omega))$ holds.
\end{proof}

\subsection{Proof of Theorem~\ref{thm:main2} and Corollary~\ref{cor:hestonG}}

\begin{lemma}[Constant inputs for $\mathrm k$]\label{lem:constG}
Let $\mathrm k$ be a finite exponential sum, $x_0\ge0$, $\lambda\ge0$, and $\vartheta\ge0$ deterministic, measurable and locally bounded. Consider
\begin{equation}\label{eq:constG}
X_t=x_0+(\mathrm k*\vartheta)(t)+\int_0^t\mathrm k(t-u)\big(-\lambda X_u\dd u+\sqrt{X_u^+}\dd B_u\big),
\end{equation}
and put $\rho(u):=a-\int_0^uh$. Then $\rho\ge\rho_0\ge0$, and:
\begin{enumerate}[label=(\alph*)]
\item\label{lem:constG_a} every continuous adapted solution satisfies $X_t=x_0+\int_0^t\big(C\vartheta-(a+\lambda C)X_u+(h*X)(u)+x_0\rho(u)\big)\dd u+C\int_0^t\sqrt{X_u^+}\dd B_u$;
\item\label{lem:constG_b} on every filtered space with a Brownian motion, \eqref{eq:constG} has a continuous adapted solution, unique up to indistinguishability. It is nonnegative and has moments of all orders, uniformly on compacts;
\item\label{lem:constG_c} (comparison) if $\vartheta\le\vartheta'$ and $\lambda\ge\lambda'\ge0$, the solutions $X$, $X'$ of \eqref{eq:constG} with $(x_0,\vartheta,\lambda)$, $(x_0,\vartheta',\lambda')$ on one $B$ satisfy $X\le X'$ a.s.
\end{enumerate}
\end{lemma}

\begin{proof}
$\rho\ge\rho_0\ge0$, because $h\ge0$ and $\int_0^\infty h=a-\rho_0$ \eqref{eq:rho0}.

(a)\phantomsection\label{lem:constG_proof_a} As in Lemma~\ref{lem:mrG}(a), with $\dd A:=(\vartheta-\lambda X)\dd u+\sqrt{X^+}\dd B$ and $X-x_0=\mathrm k*\dd A$: $\dd X=C\dd A+(\mathrm k'*\dd A)\dd t$, and by \eqref{eq:kid} $\mathrm k'*\dd A=-a(X-x_0)+h*(X-x_0)=-aX+h*X+x_0\rho$. 

(b)\phantomsection\label{lem:constG_proof_b} \emph{Existence:} the lift system $\dd V^j=(-\lambda X-\lambda_jV^j)\dd t+\sqrt{X^+}\dd B$, $V^j_0=0$, $X:=x_0+\mathrm k*\vartheta+\sum_jc_jV^j$, has continuous coefficients of linear growth (time enters only through the continuous input $\mathrm k*\vartheta$, as in Lemma~\ref{lem:mrG}(b)), so by the classical weak existence results (see \cite{IW,SV}) give a weak solution, and It\^o's product rule shows that $X$ solves \eqref{eq:constG}.

\emph{Sign:} This step is done as in the proof of Proposition~\ref{prop:wp}(a). By (a), on $\{X<0\}$ the drift of $X^-$ is $-C\vartheta+(a+\lambda C)X-h*X-x_0\rho\le h*X^-$, since $\rho\ge0$ and $X^-_0=0$.

\emph{Moments:} as in Lemma~\ref{lem:mrG}(b), with $\Gamma_R:=x_0+\sup_{[0,R]}\mathrm k*\vartheta$. 

\emph{Uniqueness and strong form:} This follows from (c) with equal data, then the Yamada--Watanabe theorem (Remark~\ref{rem:kurtz}) as in Proposition~\ref{prop:wp}(a). 

(c)\phantomsection\label{lem:constG_proof_c} By (a), $X$ and $X'$ have the drift form of Lemma~\ref{lem:cmp} with $\bar a=a+\lambda'C$, $\mathfrak h=h$, $Y^1_0=Y^2_0=x_0$, $g^1_u=C\vartheta(u)-(\lambda-\lambda')CX_u+x_0\rho(u)\le C\vartheta'(u)+x_0\rho(u)=g^2_u$ (as $X\ge0$). Lemma~\ref{lem:cmp} gives $X\le X'$.
\end{proof}

\begin{lemma}[The atom]\label{lem:atomG}
Let $\lambda\ge0$, $x_0,b\ge0$, $(x_0,b)\ne(0,0)$, $\nu=1$. Every solution of \eqref{eq:rcirG} satisfies $\PP(X_t=0)>0$ for every $t>0$.
\end{lemma}

\begin{proof}
Let $(k_n)$ be family~B. On one space with one $B$ let $X^{n,\lambda}$ and $X^{n,0}$ be the solutions of \eqref{eq:constG} for $k_n$ with $(x_0,\vartheta\equiv b,\lambda)$ and $(x_0,\vartheta\equiv b+1,0)$. By Lemma~\ref{lem:constG}(c), $X^{n,\lambda}\le X^{n,0}$. The inputs $x_0+bK_n$ and $x_0+(b+1)K_n$ converge uniformly on compacts to $x_0+bK$ and $x_0+(b+1)K$ (Lemma~\ref{lem:shot}), so by Lemma~\ref{lem:closeG}(a) the triples $(X^{n,\lambda},X^{n,0},B)$ are tight. They converge in law aslong a subsequence to $(Y^\lambda,Y^0,W)$, and $Y^\lambda\le Y^0$ a.s.\ by the portmanteau theorem. By Lemma~\ref{lem:closeG}(b) applied to each pair, $Y^\lambda$ is a solution of \eqref{eq:rcirG} with $(x_0,b,\lambda)$, and $Y^0$ a solution with $(x_0,b+1,0)$. By Theorem~\ref{thm:VH}(b) and Remark~\ref{rem:VHsets}(ii) (the inputs $x_0+bK$, $x_0+(b+1)K$ lie in $\mathcal G_k$ by Remark~\ref{rem:VHsets}(i)) their laws are those of every such solution. Hence $\PP(X_t=0)=\PP(Y^\lambda_t=0)\ge\PP(Y^0_t=0)$, which is positive by Theorem~\ref{thm:FGW} (initial value $x_0\ge0$, drift $b+1>0$, no mean reversion; with $a=1-\alpha$, $b_F=\Gamma(1-\alpha)(b+1)$, $\sigma=\Gamma(1-\alpha)$).
\end{proof}

\begin{proof}[Proof of Theorem~\ref{thm:main2}]
\emph{Step 0 (reductions).}\phantomsection\label{thm:main2_proof_step_0} Multiplying \eqref{eq:rcirG} by $\nu^{-2}$ maps solutions with $(x_0,b,\lambda,\nu)$ bijectively to solutions with $(x_0/\nu^2,b/\nu^2,\lambda,1)$ on the same space and Brownian motion, so let $\nu=1$. If $x_0=b=0$, the process $0$ is a solution, every solution has its law by Theorem~\ref{thm:VH}(b) and Remark~\ref{rem:VHsets}(ii), so every solution is $0$ and PU holds. Let $(x_0,b)\ne(0,0)$, suppose $\PU_{\lambda,1}(x_0,b)$, and let $X$ be a solution ($x_0+bK\in\mathcal G_k$ by Remark~\ref{rem:VHsets}(i), so solutions exist by Theorem~\ref{thm:VH}(a) and Remark~\ref{rem:VHsets}(ii)). By Lemma~\ref{lem:atomG}, $\PP(X_t=0)>0$ for all $t>0$.

\emph{Step 1 (a good time).}\phantomsection\label{thm:main2_proof_step_1} For rational $r>0$ let $\theta_r:=\inf\{v\ge r:X_v=0\}$, a stopping time. For each $\omega$, the set $\{t\ge0:\theta_r(\omega)=t\}$ is $\{\theta_r(\omega)\}$ or empty, so it has Lebesgue measure $0$. By Fubini's theorem,
\[
\int_0^\infty\PP(\theta_r=t)\dd t=\E\big[\mathrm{Leb}\{t\ge0:\theta_r=t\}\big]=0,
\]
so $\PP(\theta_r=t)=0$ for all $t$ outside a Lebesgue null set $\mathcal Z_r$. Since there are countably many rational $r$, we can fix $t>0$ outside $\bigcup_r\mathcal Z_r$. Then $\PP(\theta_r=t\text{ for some rational }r)=0$.

\emph{Step 2 (the martingale).}\phantomsection\label{thm:main2_proof_step_2} Let $r_j\uparrow t$ be rationals, $\sigma_j:=\theta_{r_j}\wedge t$, $\mathsf Z:=\one_{\{X_t=0\}}$, $\mathsf N_j:=\E[\mathsf Z\mid\cF_{\sigma_j}]$. The $\sigma_j$ are nondecreasing stopping times with $r_j\le\sigma_j\le t$, and $X_t=\lim X_{\sigma_j}$ is $\bigvee_k\cF_{\sigma_j}$-measurable. By L\'evy's upward theorem \cite{RY}, $\mathsf N_j\to\mathsf Z$ a.s.

\emph{Step 3 (the conditional atom at a zero).}\phantomsection\label{thm:main2_proof_step_3} We show that $\mathsf N_j\le1-\frac18\pflat$ a.s.\ on $\{\sigma_j<t\}$ for every $j$ with $\lambda(t-r_j)^{1-\alpha}\le\lflat$. Fix such a $j$ and write $\sigma:=\sigma_j$.

\emph{(i)}\phantomsection\label{thm:main2_proof_step_3_i} Since $X_t=X_{\sigma+(t-\sigma)}$, on $\{\sigma<t\}$ we have $\mathsf Z=\mathsf h(\sigma,X_{\sigma+\cdot})$ with the Borel function $\mathsf h(v,y):=\one_{\{v<t,\ y_{t-v}=0\}}$ on $[0,\infty)\times C([0,\infty))$. Here $\sigma$ is $\cF_\sigma$-measurable, and by Proposition~\ref{prop:rstG}(a), for a.e.\ $\omega$, a regular conditional law of $(X_{\sigma+\cdot},B_{\sigma+\cdot}-B_\sigma)$ given $\cF_\sigma$ is $\varrho^\lambda_{G_\sigma(\omega)}$. The disintegration formula therefore gives, a.s.\ on $\{\sigma<t\}$,
\[
\mathsf N_j(\omega)=\int\mathsf h\big(\sigma(\omega),x\big)\,\varrho^\lambda_{G_\sigma(\omega)}(\dd x,\dd w)=\varrho^\lambda_{G_\sigma(\omega)}\big(X^\circ_{t-\sigma(\omega)}=0\big),
\]
where $X^\circ$ is the first coordinate, as in the proof of Proposition~\ref{prop:rstG}.

\emph{(ii) The hypotheses of Corollary~\ref{cor:smallG}.}\phantomsection\label{thm:main2_proof_step_3_ii} Let $\omega\in\{\sigma<t\}$ lie outside the null sets of Lemma~\ref{lem:fwdG}(b) and Proposition~\ref{prop:rstG}(b), and put $s:=t-\sigma(\omega)>0$. First, $\sigma(\omega)$ is a zero of $X$: we have $\sigma(\omega)=\theta_{r_j}(\omega)<t$, the infimum defining $\theta_{r_j}$ is attained since $X$ is continuous, and $\sigma(\omega)\ge r_j>0$. Second, Lemma~\ref{lem:fwdG}(b) at this zero gives $G_\sigma(\omega)\in\mathfrak S_s(b+x_0\cL(\sigma(\omega)+s)^{\alpha-1})=\mathfrak S_s(b_t)$ with $b_t:=b+x_0\cL t^{\alpha-1}$, and $b_t>0$ since $(x_0,b)\ne(0,0)$. Third, Proposition~\ref{prop:rstG}(b) gives $\PU_\lambda(G_\sigma(\omega))$. Fourth, $s\le t-r_j$, so $\lambda s^{1-\alpha}\le\lambda(t-r_j)^{1-\alpha}\le\lflat$.

\emph{(iii) Conclusion.}\phantomsection\label{thm:main2_proof_step_3_iii} Under $\varrho^\lambda_{G_\sigma(\omega)}$ the first coordinate $X^\circ$ is a solution of $\Eq{\lambda}(G_\sigma(\omega))$. By (ii), Corollary~\ref{cor:smallG} applies with the input $G_\sigma(\omega)$, the horizon $s$ and $b_t$ in place of $b$, and gives $\varrho^\lambda_{G_\sigma(\omega)}(X^\circ_s=0)\le1-\frac18\pflat$. By (i), $\mathsf N_j\le1-\frac18\pflat$ a.s.\ on $\{\sigma_j<t\}$.

\emph{Step 4 (contradiction).}\phantomsection\label{thm:main2_proof_step_4} Since $r_j\uparrow t$, there is $j_0$ with $\lambda(t-r_j)^{1-\alpha}\le\lflat$ for all $j\ge j_0$. Let $\omega\in\{X_t=0\}$ lie outside the null set of Step~1 and outside the null sets of Steps~2 and~3 (one for each $j$, so countably many). For every $j$ we have $r_j\le t$ and $X_t(\omega)=0$, so $\theta_{r_j}(\omega)\le t$. By Step~1, $\theta_{r_j}(\omega)\ne t$. Hence $\sigma_j(\omega)=\theta_{r_j}(\omega)<t$ for every $j$, and Step~3 gives $\mathsf N_j(\omega)\le1-\frac18\pflat$ for all $j\ge j_0$. On the other hand, Step~2 gives $\mathsf N_j(\omega)\to\mathsf Z(\omega)=1$. Since $1-\frac18\pflat<1$, no such $\omega$ exists, so $\PP(X_t=0)=0$. This contradicts $\PP(X_t=0)>0$ from Step~0. Hence $\PU_{\lambda,1}(x_0,b)$ fails.
\end{proof}

\begin{proof}[Proof of Corollary~\ref{cor:hestonG}]
\emph{Step 1 (two variance processes).}\phantomsection\label{cor:hestonG_proof_step_1} By Theorem~\ref{thm:main2}, pathwise uniqueness fails for \eqref{eq:rcirG}: on some filtered probability space $(\Omega,\cF,(\cF_t),\PP)$ with a Brownian motion $B$ there are two solutions $X^1,X^2$ with $\PP(X^1\ne X^2)>0$.

\emph{Step 2 (adjoining $B^\perp$).}\phantomsection\label{cor:hestonG_proof_step_2} We take the product of this space with a space carrying a Brownian motion $B^\perp$, with the product filtration. Since $B^\perp$ is independent of $\cF_\infty$, the process $B$ is still a Brownian motion for the enlarged filtration, and the stochastic integrals against $B$ do not change. So $X^1$ and $X^2$ are still solutions of \eqref{eq:rcirG}. The process $W:=\rho B+\sqrt{1-\rho^2}B^\perp$ is a Brownian motion.

\emph{Step 3 (two price processes).}\phantomsection\label{cor:hestonG_proof_step_3} For $i=1,2$ put
\[
S^i_t:=S_0\exp\Big(\int_0^t\sqrt{X^i_r}\dd W_r-\frac12\int_0^tX^i_r\dd r\Big),\qquad t\ge0.
\]
By It\^o's formula, $\dd S^i=S^i\sqrt{X^i}\dd W$, so $(S^1,X^1)$ and $(S^2,X^2)$ are two solutions of the system on one filtered space with the Brownian motions $(B,B^\perp)$.

\emph{Step 4 ($S^1\ne S^2$ with positive probability).}\phantomsection\label{cor:hestonG_proof_step_4} Suppose that $S^1=S^2$ a.s. Then $\log S^1=\log S^2$ a.s., so the two continuous semimartingales $\log S^i=\log S_0+\int_0^\cdot\sqrt{X^i_r}\dd W_r-\frac12\int_0^\cdot X^i_r\dd r$ have the same quadratic variation:
\[
\int_0^tX^1_r\dd r=\langle\log S^1\rangle_t=\langle\log S^2\rangle_t=\int_0^tX^2_r\dd r\qquad\text{for all }t\ge0,\ \text{a.s.}
\]
Since $X^1$ and $X^2$ are continuous, differentiating in $t$ gives $X^1=X^2$ a.s., which contradicts $\PP(X^1\ne X^2)>0$. Hence $\PP(S^1\ne S^2)>0$.
\end{proof}

\begin{remark}[Comments]\label{rem:G}
\begin{enumerate}[label=(\roman*)]
\item\label{rem:G_i} The atom bound replaces the step $b\downarrow0$ of Proposition~\ref{prop:red}: the input enters the PU side only through the limit solution, and only at the fixed time $T$. The transfer applies the bound at zeros $\sigma$ close to a time $t$ with $X_t=0$, where the conditional atom tends to $1$; no small-ball property of the solution is used.
\item\label{rem:G_ii} Mean reversion is handled by comparing mean-reverting lone immigrants with the immigrants of Sections~\ref{sec:poisson} and \ref{sec:Q1}--\ref{sec:MP} on one noise; only the mean of the difference is needed, and it is $O(\lambda\varepsilon_n)$. A Lipschitz threshold $\thr$ turns this into an $O(\lambda)$ loss in the counting functional. The zoom at the zeros makes $\lambda$ small.
\item\label{rem:G_iii} For $b=0<x_0$ the immigration rate at a zero $\sigma$ is supplied by the memory of the initial value, $x_0L(\sigma+\cdot)\ge x_0\cL(\sigma+s)^{\alpha-1}$ on $[0,s]$.
\item\label{rem:G_iv} \emph{Where the atom enters, and whether the transfer can avoid it.} Lemma~\ref{lem:pertG}, Theorem~\ref{thm:atomG}, Corollary~\ref{cor:smallG} and Proposition~\ref{prop:couplingG} use the atom only through the first-moment bound, Theorem~\ref{thm:Q1} (Remark~\ref{rem:noatom}). Beyond this, the proof of Theorem~\ref{thm:main2} uses it a second time, through Lemma~\ref{lem:atomG}, in Step~4: the transfer produces, a.s.\ on $\{X_t=0\}$, conditional probabilities $\mathsf N_j\to1$ that the atom bound caps at $1-\frac18\pflat$, and this is a contradiction only if $\PP(X_t=0)>0$. Less is needed: by Step~1 it suffices that $\PP(X_t=0)>0$ for a set of $t$ of positive Lebesgue measure, i.e.\ (Fubini) that with positive probability the zero set of $X$ has positive Lebesgue measure. We do not see how to obtain this without the affine structure. ($X$ is not a semimartingale for $\alpha>0$; heuristically, the bracket $\dd\langle N\rangle=X\dd t$ of its martingale part $N=\int\sqrt X\dd B$ vanishes on $\{X=0\}$, so occupation-time arguments for $N$ give no information on the zero set; and the pathwise-uniqueness side, Theorem~\ref{thm:atomG}, gives only upper bounds on $\PP(X_T=0)$.) A route that would avoid this second use is a coupled restart: two copies with independent immigration restarted at a zero $\sigma$ with the input $G_\sigma\in\mathfrak S_s(b_t)$, as in Proposition~\ref{prop:couplingG}. It would need the restarted scheme to be small at the final time with high probability (Step~4 of the proof of Proposition~\ref{prop:couplingG}), i.e.\ an upper bound on $G_\sigma$ after the zoom of Corollary~\ref{cor:smallG}, which Lemma~\ref{lem:fwdG} does not provide. Heuristically, by scaling the zoomed forward curve $s^{-2H}G_\sigma(s\,\cdot)$ is of order one, not small, so the obstacle is structural, the same as for $x_0>0$ in Remark~\ref{rem:coupling}(iv), rather than a missing estimate. We have not attempted this. So the transfer at zeros, as it stands, needs the atom (or the positive-measure property of the zero set). For $x_0=0$ the coupling route of Proposition~\ref{prop:couplingG} avoids this second use and the positive-measure property, but not Theorem~\ref{thm:Q1}. (In addition to the atom, the transfer uses Theorem~\ref{thm:VH}, and through it the affine structure: in Lemma~\ref{lem:fwdG} (moments), in the proof of Lemma~\ref{lem:cherG} (weak uniqueness), in Proposition~\ref{prop:rstG}(a), in Lemma~\ref{lem:atomG} and in Step~0.)
\item\label{rem:G_v} Not covered: $\lambda<0$ (\cite{AJEE} is stated for $\lambda\ge0$), and kernels other than $t^{-\alpha}$.
\end{enumerate}
\end{remark}

\begin{proposition}[The second proof with mean reversion]\label{prop:couplingG}
Let $x_0=0$, $\lambda\ge0$, $b,\nu>0$. On one filtered space with one Brownian motion there are two nonnegative continuous solutions of \eqref{eq:rcirG} that differ with positive probability, obtained (after the scaling of Step~5 below) as a subsequential joint limit of two copies with independent immigration of the mean-reverting scheme. More precisely, fix $T>0$ and the constants of \eqref{eq:pflatG}, let $b_1:=\pflat(T)\y/(64K(T))$, and let $\Pi_n,\Pi'_n,(\cF_t)$ be as in Section~\ref{app:coupling}, in this proposition $V^{n,\lambda}:=\Phi^\lambda_n(\Pi_n,B)$ (no base, immigrants on $[0,\infty)$) and $V'^{n,\lambda}:=\Phi^\lambda_n(\Pi'_n,B)$. If $\nu=1$, $b\le b_1$ and $\lambda\le\lflat(T)$, then for all large $n$ (uniformly in such $b,\lambda$)
\[
\E(V^{n,\lambda}_T-V'^{n,\lambda}_T)^2\ge\frac{\Aflat\,\pflat(T)}{512}\,b,
\]
and every subsequential limit $(X,X',W)$ of $(V^{n,\lambda},V'^{n,\lambda},B)$ consists of two solutions of \eqref{eq:rcirG} with data $(0,b,\lambda,1)$ driven by $W$ with $\E(X_T-X'_T)^2\ge \Aflat \pflat(T)b/512$.
\end{proposition}

\begin{proof}
We follow the second proof of Section~\ref{app:coupling}. The conditional variance of $V^{n,\lambda}_T$ given $B$ is half the mean squared distance of the two copies, and it is bounded below by $b(p^{\varsigma,\lambda}_n)^2G^{\varsigma,\lambda}_n$. The immigrant side of Lemma~\ref{lem:pertG} (in place of Theorem~\ref{thm:markPZ}) makes $G^{\varsigma,\lambda}_n$ large with probability $\ge\frac18\pflat(T)$, and a first-moment bound, by comparison in $\lambda$, makes $p^{\varsigma,\lambda}_n\ge\frac12$ outside an event of probability $\le\frac1{16}\pflat(T)$ when $b\le b_1$. Steps~1--6 treat $\nu=1$, $b\le b_1$, $\lambda\le\lflat(T)$. Step~7 reaches all coefficients by scaling.

\emph{Step 1 (conditional variance and the two copies).}\phantomsection\label{prop:couplingG_proof_step_1} Let $\varsigma:=\y/2$ and $p^{\varsigma,\lambda}_n:=\PP(V^{n,\lambda}_T\le\varsigma\mid B)$. We apply Step~1 of the proof of Proposition~\ref{prop:redG} with base $\vartheta_0=0$ and immigrants on $[0,\infty)$. Immigrants born after $T$ do not change $V^{n,\lambda}_T$, by Lemma~\ref{lem:stab} and Lemma~\ref{lem:mrG}(b). It gives
\[
b\,(p^{\varsigma,\lambda}_n)^2G^{\varsigma,\lambda}_n\le\Var(V^{n,\lambda}_T\mid B)\quad\text{a.s.}
\]
Moreover $\sup_n\E(V^{n,\lambda}_T)^4<\infty$, since $V^{n,\lambda}\le V^{n,0}$ by Lemma~\ref{lem:mrG}(c) and $\sup_n\E(V^{n,0}_T)^4<\infty$ by Proposition~\ref{prop:H5}. Given $B$, the copies $V^{n,\lambda}$ and $V'^{n,\lambda}$ are independent and identically distributed, so, as in Lemma~\ref{lem:twocopies}(b),
\[
\Var(V^{n,\lambda}_T\mid B)=\tfrac12\E\big[(V^{n,\lambda}_T-V'^{n,\lambda}_T)^2\mid B\big]\quad\text{a.s.}
\]

\emph{Step 2 (comparison of the functionals).}\phantomsection\label{prop:couplingG_proof_step_2} Recall $\thr(x)\le\y^2\one_{\{x>\y\}}$. For $x>\y$ we have $x-\varsigma>\y/2$, so $((x-\varsigma)^+)^2\ge\frac14\y^2\ge\frac14\thr(x)$. For $x\le\y$, $\thr(x)=0$. Hence $((x-\varsigma)^+)^2\ge\frac14\thr(x)$ for all $x\ge0$, and since $I\subset[0,T]$,
\[
G^{\varsigma,\lambda}_n=\frac1{\varepsilon_n}\int_0^T\big((\xt^{n,s,\lambda}_T-\varsigma)^+\big)^2\dd s\ge\frac1{4\varepsilon_n}\int_I\thr(\xt^{n,s,\lambda}_T)\dd s=\frac14\tilde H^\lambda_n.
\]

\emph{Step 3 (the immigrant side).}\phantomsection\label{prop:couplingG_proof_step_3} By Lemma~\ref{lem:pertG} with $\mathsf q=\frac14$, $\tilde H^\lambda_n\ge\tilde H^\sharp_n-\Delta^\lambda_n$, so $\{\tilde H^\sharp_n>\frac12\Aflat\}\subset\{\tilde H^\lambda_n>\frac14\Aflat\}\cup\{\Delta^\lambda_n\ge\frac14\Aflat\}$. With $\PP(\tilde H^\sharp_n>\frac12\Aflat)\ge\frac14\pflat(T)$ and Markov's inequality for $\Delta^\lambda_n$, for all large $n$,
\[
\PP\big(\tilde H^\lambda_n>\tfrac14\Aflat\big)\ge\tfrac14\pflat(T)-\frac{4\y|I|\lambda \CD(T)}{\Aflat}\ge\tfrac18\pflat(T),
\]
where the last inequality uses $\lambda\le\lflat(T)$ and \eqref{eq:pflatG}. The threshold in $n$ does not depend on $(b,\lambda)$: $\tilde H^\sharp_n$ is defined through immigrants without mean reversion, and $\E\Delta^\lambda_n\le\y|I|\lambda \CD(T)$ holds for every $n$ by Lemma~\ref{lem:mrG}(d).

\emph{Step 4 ($p^{\varsigma,\lambda}_n\ge\frac12$ with high probability).}\phantomsection\label{prop:couplingG_proof_step_4} By Lemma~\ref{lem:mrG}(c), $\E V^{n,\lambda}_T\le\E V^{n,0}_T=b(K_n*\iota_n)(T)\le bK(T)$. Since $1-p^{\varsigma,\lambda}_n=\PP(V^{n,\lambda}_T>\varsigma\mid B)$, Markov's inequality, used twice, gives
\[
\PP\big(p^{\varsigma,\lambda}_n<\tfrac12\big)\le2\,\E\big[1-p^{\varsigma,\lambda}_n\big]=2\,\PP(V^{n,\lambda}_T>\varsigma)\le\frac{2bK(T)}{\varsigma}=\frac{4bK(T)}{\y}\le\tfrac1{16}\pflat(T)
\]
for $b\le b_1=\pflat(T)\y/(64K(T))$.

\emph{Step 5 (the lower bound for the scheme).}\phantomsection\label{prop:couplingG_proof_step_5} Let $\mathcal E_n:=\{\tilde H^\lambda_n>\frac14\Aflat\}\cap\{p^{\varsigma,\lambda}_n\ge\frac12\}$. By Steps~3 and~4, $\PP(\mathcal E_n)\ge\frac18\pflat(T)-\frac1{16}\pflat(T)=\frac1{16}\pflat(T)$ for all large $n$. On $\mathcal E_n$, Step~2 gives $(p^{\varsigma,\lambda}_n)^2G^{\varsigma,\lambda}_n\ge\frac14\cdot\frac14\tilde H^\lambda_n\ge\frac14\cdot\frac14\cdot\frac14\Aflat=\frac1{64}\Aflat$. With Step~1,
\begin{align*}
\E(V^{n,\lambda}_T-V'^{n,\lambda}_T)^2&=2\,\E\Var(V^{n,\lambda}_T\mid B)\ge2b\,\E\big[(p^{\varsigma,\lambda}_n)^2G^{\varsigma,\lambda}_n\one_{\mathcal E_n}\big]\\
&\ge2b\cdot\frac{\Aflat}{64}\cdot\frac{\pflat(T)}{16}=\frac{\Aflat\,\pflat(T)}{512}\,b,
\end{align*}
which is the claim of the proposition.

\emph{Step 6 (the limit).}\phantomsection\label{prop:couplingG_proof_step_6} The joint closedness of Lemma~\ref{lem:jointclose} holds for the mean-reverting scheme, with Lemma~\ref{lem:closeG} in place of Lemma~\ref{lem:close}. In Step~1 of the proof of Lemma~\ref{lem:jointclose}, the modified solutions use the solution of \eqref{eq:KnG} with $\vartheta=b\bar\iota_n$ (Lemma~\ref{lem:mrG}(b)), and the drift integral commutes with $\one_{\Omega_n}$ pathwise. In the proof of Lemma~\ref{lem:closeG}, the Skorokhod representation is taken for the joint vector of both copies, their martingales and their drift terms. Every other step treats one solution at a time, and the limit filtration is identified as in Step~3 of the proof of Lemma~\ref{lem:jointclose}. So every subsequential limit $(X,X',W)$ consists of two solutions of \eqref{eq:rcirG} with data $(0,b,\lambda,1)$ driven by $W$. By Step~1, $((V^{n,\lambda}_T-V'^{n,\lambda}_T)^2)_n$ is bounded in $L^2$, hence uniformly integrable, so the bound of Step~5 passes to the limit, $\E(X_T-X'_T)^2\ge \Aflat \pflat(T)b/512$, as in Theorem~\ref{thm:coupling}.

\emph{Step 7.}\phantomsection\label{prop:couplingG_proof_step_7} Multiplying \eqref{eq:rcirG} by $\nu^{-2}$ maps solutions with $(0,b,\lambda,\nu)$ to solutions with $(0,b/\nu^2,\lambda,1)$ on the same space (Step~0 of the proof of Theorem~\ref{thm:main2}), so let $\nu=1$. For $\mu>0$, the map $X\mapsto\mu^{-2H}X_{\mu\cdot}$ of the proof of Corollary~\ref{cor:smallG}, with the Brownian motion $\mu^{-1/2}B_{\mu\cdot}$, maps solutions with $(0,b,\lambda,1)$ bijectively to solutions with $(0,\mu^\alpha b,\mu^{1-\alpha}\lambda,1)$. It maps two solutions on one Brownian motion to two solutions on one Brownian motion, and keeps them different. Given $(b^*,\lambda^*)$ with $b^*>0$, $\lambda^*\ge0$, choose $\mu$ so large that $b:=\mu^{-\alpha}b^*\le b_1$ and $\lambda:=\mu^{\alpha-1}\lambda^*\le\lflat(T)$. This is possible since $0<\alpha<1$. Steps~1--6 give two different solutions with $(0,b,\lambda,1)$ on one Brownian motion, and the map turns them into two different solutions with $(0,b^*,\lambda^*,1)$.
\end{proof}
\section{\texorpdfstring{Discussion and open problems}{Discussion and open problems}}\label{sec:discussion}

\begin{remark}[Where $\alpha$ is used and the case $\alpha=0$]\label{rem:calib}
\begin{enumerate}[label=(\roman*)]
\item\label{rem:calib_i} $\alpha<\frac12$: the coupling satisfies $\varepsilon_nC_n^2=\etan^{1-2\alpha}\to0$, which the convergence of the Poisson-immigration solutions (Lemma~\ref{lem:shot}, Proposition~\ref{prop:H3}) uses.
\item\label{rem:calib_ii} In the proof of Theorem~\ref{thm:main}, the atom is used only in Theorem~\ref{thm:Q1}, through $\Catom<\infty$ (Proposition~\ref{prop:atom}(b)), i.e.\ through the finiteness of $\varphi_\infty$ on $[T/4,T]$. Proposition~\ref{prop:red} and Corollary~\ref{cor:PUH} do not use it. 
\item\label{rem:calib_iii} $\alpha>0$, through the window $(2-2\alpha,2)$ for $\kappa$: the cost of the mark (Theorem~\ref{thm:M1}) needs $\kappa>2-2\alpha$, the marked pair bound (Theorem~\ref{thm:MP}) needs $\kappa<2$.
\end{enumerate}

Let marks be defined by levels $\m_k>0$ at the dyadic lags $\ell_k$, $0\le k\le N$, that are nonincreasing in $k$ (for general levels the mark only gives the running maximum $\max_{j\ge k+1}\m_j$ as a lower bound on the mass of a marked immigrant at lag $r$, and the comparison below needs a reindexing). The bound of Theorem~\ref{thm:M1}(b) is then governed by the sum $S:=\sum_{k\le N}\m_k^{1/2}/\mathrm K(\ell_k)$ (the middle term of Lemma~\ref{lem:cost}), and the bound of Theorem~\ref{thm:MP} by $\mathcal J:=\sum_{k<N}\ell_{k+1}\m_{k+1}^{-1/2}$ (on a marked immigrant, $S^{n,s}(r)\ge\m_{k+1}$ for $r\in[\ell_{k+1},\ell_k)$). By the Cauchy--Schwarz inequality,
\[
\sum_{k=1}^{N}\Big(\frac{\ell_k}{\mathrm K(\ell_k)}\Big)^{1/2}=\sum_{k=1}^N\Big(\frac{\m_k^{1/2}}{\mathrm K(\ell_k)}\cdot\ell_k\m_k^{-1/2}\Big)^{1/2}\le S^{1/2}\mathcal J^{1/2}.
\]
So the two bounds can stay bounded as $N\to\infty$ (i.e.\ as $\etan\to0$) only if $\sum_k(\ell_k/\mathrm K(\ell_k))^{1/2}<\infty$. When $\mathrm K(\ell)\asymp\ell\,\mathrm k(\ell)$ this is $\sum_k\mathrm k(2^{-k})^{-1/2}<\infty$. For $t^{-\alpha}$ (and, through \Pone{}, \Ponef{}, for $k_n$ on $[\etan,T]$) the terms are of order $\ell_k^{\alpha/2}$ and the sum converges. The profile $\m_k=u\ell_k^\kappa$ with $\kappa\in(2-2\alpha,2)$ makes both $S$ and $\mathcal J$ finite. For $k\equiv1$ every term equals $1$, and $S\cdot \mathcal J\ge N^2$, with $N\asymp\log\frac1{\etan}$. This statement concerns the two bounds, not the quantities $\beta_n$ and $\Phi^\sharp_n$ themselves.

\emph{Feller's CIR ($\alpha=0$, $k_n\equiv k\equiv1$, any $\varepsilon_n\to0$, $w_n\to0$).} We have checked that the proofs of Propositions~\ref{prop:H3}, \ref{prop:H5}, \ref{prop:red}, Corollary~\ref{cor:PUH} and Theorem~\ref{thm:Q1} use only \Pone{}, the coupling conditions \eqref{eq:coupling}, pathwise uniqueness of the limit equation, and the finiteness and positivity of $\varphi_\infty$ on $[T/4,T]$, provided that in Step~1 of the proof of Theorem~\ref{thm:Q1} Proposition~\ref{prop:atom}(b) is replaced by the explicit Riccati solution. For $k\equiv1$ one has $k_n=k$, so Lemma~\ref{lem:kstab} is not needed, and $\varphi_v(t)=v/(1+vt/2)$ (Remark~\ref{rem:Calpha}) converges to $\varphi_\infty(t)=2/t$ uniformly on $[T/4,T]$ as $v\to\infty$, which is what Step~1 uses. Proposition~\ref{prop:atom}, which relies on the homogeneity of the power kernel, is not available there. For $k\equiv1$ all of these hold: Feller's CIR is pathwise unique \cite{IW}, and $\varphi_\infty(t)=2/t$ (a lone Feller immigrant of mass $\varepsilon$ born at $s$ survives to $T$ with probability $1-e^{-2\varepsilon/(T-s)}$). Hence, for Feller lone immigrants on one Brownian motion, $H_n\to0$ in probability while $\y^2c^{\rm F}_{\rm Q}|I|\le\E H_n\le\y T$ for large $n$, with $c^{\rm F}_{\rm Q}=\frac14\cdot\frac2T$ (Proposition~\ref{prop:EH} with $K(T)=T$): the mean of $H_n$ is carried by events of vanishing probability, and $(H_n)$ is not uniformly integrable. This is a consequence of Steps~1--2 of Section~\ref{subsec:strategy} that can be tested independently (we have not tested it numerically). It is consistent with the theorem: at $\alpha=0$ the argument fails only at Steps~4--5, where the window for $\kappa$ is empty and the bounds of Theorems~\ref{thm:M1} and \ref{thm:MP} diverge logarithmically, as the Cauchy--Schwarz inequality above forces.
\end{remark}

\subsection{Open problems}
Two questions are left open. 

(i) For the H\"older coefficient $|x|^\xi$ with the kernel $t^{-\alpha}$, is pathwise uniqueness true at the endpoint $\xi=\frac1{2(1-\alpha)}$ of the Mytnik--Salisbury--Pr\"omel--Scheffels range? (The range below the endpoint is the subject of the forthcoming paper mentioned in the introduction.) Our method needs room on both sides of the exponent and gives nothing in the exact boundary setting. 

(ii) Theorem~\ref{thm:main} concerns the approximations with immigration of Section~\ref{sec:poisson}. Whether the standard multi-factor approximations, with the deterministic input $bK_n$, converge in probability, and if so to which solution, is open. Without pathwise uniqueness, convergence in law \cite{AJE19} does not imply it.

\appendix
\section{\texorpdfstring{Convergence of the Poisson-immigration solutions}{Convergence of the Poisson-immigration solutions}}\label{app:conv}

The convergence of $V^n$ needs the random inputs to converge uniformly on compacts. The next lemma proves this by an integration by parts against the compensated counting process.

\begin{lemma}[Shot-noise inputs]\label{lem:shot}
For every $R>0$,
\begin{gather*}
\E\sup_{t\le R}\big|g^{\Pi_n}_n(t)-b\,(K_n*\iota_n)(t)\big|^2\le8C_n^2\big(4b\varepsilon_nR+b^2w_n^2\big),\\
\sup_{t\le R}\big(|K_n-K|+|K_n*\iota_n-K|\big)\to0 .
\end{gather*}
Moreover $\E g^{\Pi_n}_n(t)=b\,(K_n*\iota_n)(t)\le b\,K(t)$. Hence, under \eqref{eq:coupling}, $\sup_{t\le R}|g^{\Pi_n}_n-bK|\to0$ in probability.
\end{lemma}

\begin{proof}
\emph{Step 1 (centring).}\phantomsection\label{lem:shot_proof_step_1} $\E\vartheta^{\Pi_n}_n(v)=b\int_0^\infty\iota_n(v-s)\dd s=b\bar\iota_n(v)$, and $k_n*(b\bar\iota_n)=b\,K_n*\iota_n$. By Fubini's theorem, $\E g^{\Pi_n}_n=b\,K_n*\iota_n$, and $K_n*\iota_n\le K$ because $K_n\le K$ is nondecreasing and $\iota_n$ is a probability density. We set $\hat Z_n(r):=\int_0^r(\vartheta^{\Pi_n}_n-b\bar\iota_n)=\varepsilon_n\sum_{s\in\Pi_n}\bar\iota_n(r-s)-b\int_0^r\bar\iota_n$. $\hat Z_n$ is absolutely continuous with $\hat Z_n(0)=0$.

\emph{Step 2 (integration by parts).}\phantomsection\label{lem:shot_proof_step_2} $k_n$ is $C^1$ and nonincreasing with $\int_0^t|k_n'|\le C_n$, so
\[
g^{\Pi_n}_n(t)-b(K_n*\iota_n)(t)=\int_0^tk_n(t-r)\dd\hat Z_n(r)=C_n\hat Z_n(t)+\int_0^tk_n'(t-r)\hat Z_n(r)\dd r ,
\]
whose modulus is at most $2C_n\sup_{r\le t}|\hat Z_n(r)|$.

\emph{Step 3 (comparison with the compensated process).}\phantomsection\label{lem:shot_proof_step_3} We set $\tilde\Pi_n(v):=\varepsilon_n\Pi_n[0,v]-bv$, a martingale with $\E\tilde\Pi_n(R)^2=b\varepsilon_nR$. Each $\bar\iota_n(r-s)\in[0,1]$ equals $1$ for $s\le r-w_n$ and $0$ for $s\ge r$, and $(r-w_n)^+\le\int_0^r\bar\iota_n\le r$. In addition $\Pi_n(\{0\})=0$ a.s. So $\tilde\Pi_n((r-w_n)^+)-bw_n\le\hat Z_n(r)\le\tilde\Pi_n(r)+bw_n$, and $\sup_{r\le R}|\hat Z_n|\le\sup_{v\le R}|\tilde\Pi_n(v)|+bw_n$. Doob's inequality gives $\E\sup_{v\le R}\tilde\Pi_n(v)^2\le4b\varepsilon_nR$.
The first claim now follows with Step~2 and $(x+y)^2\le2x^2+2y^2$.

\emph{Step 4 (deterministic part).}\phantomsection\label{lem:shot_proof_step_4} For $r\ge0$,
\[
|(K_n*\iota_n)(r)-K_n(r)|\le\sup_{v\le w_n}\int_{(r-v)^+}^rk_n(s)\dd s\le\int_0^{w_n}k(s)\dd s=\frac{w_n^{1-\alpha}}{1-\alpha}.
\]
The $K_n$ are nondecreasing and converge pointwise to the continuous $K$ (dominated convergence, \Pone{}). The convergence is uniform on $[0,R]$: given $\kappa>0$, choose a grid $0=p_0<\dots<p_m=R$ with $K(p_{i+1})-K(p_i)\le\kappa$. For $t\in[p_i,p_{i+1}]$ monotonicity gives $|K_n(t)-K(t)|\le\max_j|K_n(p_j)-K(p_j)|+\kappa$. With $w_n\to0$ this gives the second claim. The last claim follows from Chebyshev's inequality and \eqref{eq:coupling}.
\end{proof}

The next lemma is a limit theorem for Volterra equations whose kernels $k_n$ increase to $k$ and whose inputs are random, $\cF_0$-measurable, and uniformly close to a deterministic limit. It gives existence for \eqref{eq:rcir} and, under PU, the convergence of the Poisson-immigration solutions.

\begin{lemma}[Closedness]\label{lem:close}
Let $(k_n)$ satisfy \Pone{}, and let $g:[0,\infty)\to[0,\infty)$ be continuous. For each $n$ let $(\Omega^n,\mathcal A^n,(\cF^n_t),\PP^n)$ be a filtered space with an $(\cF^n_t)$-Brownian motion $B^n$, an $\cF^n_0$-measurable random element $\gamma_n\ge0$ of $C([0,\infty))$, and a continuous adapted $X^n\ge0$ with $X^n_t=\gamma_n(t)+\int_0^tk_n(t-r)\sqrt{X^n_r}\dd B^n_r$ a.s.\ for every $t$. Assume that for every $R>0$, $\rho_n(R):=\operatorname{ess\,sup}_\omega\sup_{t\le R}|\gamma_n(t)-g(t)|$ is finite for large $n$ and tends to $0$. Then:
\begin{enumerate}[label=(\alph*)]
\item\label{lem:close_a} the laws of $(X^n,B^n)$ on $C([0,\infty))^2$ are tight;
\item\label{lem:close_b} every limit point is the law of a pair $(X,W)$ on a filtered space on which $W$ is a Brownian motion, $X\ge0$ is continuous and adapted, $\E X_t\le g(t)$, and $X_t=g(t)+\int_0^tk(t-r)\sqrt{X_r}\dd W_r$ a.s.\ for every $t$;
\item\label{lem:close_c} if pathwise uniqueness holds for this equation among nonnegative continuous solutions, there is a Borel map $F^g$ such that $\Law(X^n,B^n)\Rightarrow\Law(F^g(W),W)$, $W$ a Wiener process.
\end{enumerate}
\end{lemma}

\begin{proof}
\emph{Step 0 (normalisation).}\phantomsection\label{lem:close_proof_step_0} Fix $R\ge1$, $n_R$ with $\rho_n(R)\le1$ for $n\ge n_R$, and $\Gamma_R:=1+\max_{[0,R]}g$. Then $0\le\gamma_n\le\Gamma_R$ on $[0,R]$ a.s.\ for $n\ge n_R$. Tightness on $C([0,\infty))$ is tightness of the restrictions to every $[0,R]$, and finitely many $n$ do not matter, so below $n\ge n_R$ and $t\le R$. Set $N^n:=\int_0^\cdot\sqrt{X^n}\dd B^n$ and $Y^n:=X^n-\gamma_n$.

\emph{Step 1 (integrability at fixed $n$).}\phantomsection\label{lem:close_proof_step_1} Lemma~\ref{lem:apriori} applies to $X^n$ (kernel $k_n$, input $\gamma_n$ bounded by $\Gamma_R$ on $[0,R]$), so $\E\sup_{t\le R}(X^n_t)^q<\infty$ for every $q$. This bound depends on $n$ and we only use it to justify Step~2.

\emph{Step 2 (moments uniform in $n$).}\phantomsection\label{lem:close_proof_step_2} By Step~1, $s\mapsto\int_0^sk_n(t-r)\sqrt{X^n_r}\dd B^n_r$, $s\le t$, is an $L^2$-martingale with terminal value $Y^n_t$, so $\E Y^n_t=0$ and
\[
\E X^n_t=\E\gamma_n(t)\le\Gamma_R=:\mathsf M_1 .
\]
Higher moments follow by induction over $p\in\{1,2,4,\dots\}$. By BDG, $\E|Y^n_t|^{2p}\le\mathsf c_{2p}^{2p}\E\big(\int_0^tk_n(t-r)^2X^n_r\dd r\big)^p$. We use Jensen's inequality in the form
\begin{equation}\label{eq:close-jensen}
\Big(\int f\dd\lambda\Big)^p\le\lambda([0,t])^{p-1}\int f^p\dd\lambda\qquad(\lambda\text{ a finite measure on }[0,t],\ f\ge0,\ p\ge1),
\end{equation}
here with $\lambda=k_n(t-r)^2\dd r$, whose mass is at most $\int_0^Rk^2=Q_R$ since $k_n\le k$. This gives
\[
\E|Y^n_t|^{2p}\le\mathsf c_{2p}^{2p}Q_R^{p-1}\int_0^tk(t-r)^2\E(X^n_r)^p\dd r\le\mathsf c_{2p}^{2p}Q_R^p\mathsf M_p .
\]
With $X^n_t=\gamma_n(t)+Y^n_t$ and $(x+y)^{2p}\le2^{2p-1}(x^{2p}+y^{2p})$,
\[
\sup_{t\le R}\E(X^n_t)^{2p}\le\mathsf M_{2p}:=2^{2p-1}\big(\Gamma_R^{2p}+\mathsf c_{2p}^{2p}Q_R^p\mathsf M_p\big).
\]
The constants $\mathsf M_p$ depend only on $(\alpha,R,g,p)$.

\emph{Step 3 (increments; (a)).}\phantomsection\label{lem:close_proof_step_3} For $0\le s<t\le R$ with $\delta:=t-s\le1$,
\[
Y^n_t-Y^n_s=\int_s^tk_n(t-r)\sqrt{X^n_r}\dd B^n_r+\int_0^s\big(k_n(t-r)-k_n(s-r)\big)\sqrt{X^n_r}\dd B^n_r .
\]
The first term involves $\int_0^\delta k_n^2\le\int_0^\delta k^2=\delta^{2H}/(2H)$. For the second we need the kernel increments: for $0<\delta\le1$,
\begin{equation}\label{eq:close-kinc}
\int_0^R\big(k_n(u)-k_n(u+\delta)\big)^2\dd u\le C_*\delta^{2H},\qquad C_*:=\frac1{2H}+\frac{4^{1+\alpha}}{1+2\alpha},
\end{equation}
uniformly in $n$. Indeed, on $(0,\delta)$ the integrand is at most $k_n(u)^2\le u^{-2\alpha}$, which integrates to $\delta^{2H}/(2H)$. For $u\ge\delta$, $k_n$ is convex and nonincreasing, so $k_n(u)-k_n(u+\delta)\le\delta|k_n'(u)|$ and $k_n(u/2)\ge k_n(u/2)-k_n(u)\ge\frac u2|k_n'(u)|$. Hence $k_n(u)-k_n(u+\delta)\le2\delta k_n(u/2)/u\le2^{1+\alpha}\delta u^{-1-\alpha}$, whose square integrates over $[\delta,\infty)$ to $4^{1+\alpha}\delta^{2H}/(1+2\alpha)$.

Now let $p\in\{2,4,\dots\}$. Apply BDG to each term, then \eqref{eq:close-jensen} with $\lambda=k_n(t-r)^2\dd r$ on $[s,t]$ (mass $\le\delta^{2H}/(2H)$) for the first and with $\lambda=(k_n(t-r)-k_n(s-r))^2\dd r$ on $[0,s]$ (mass $\le C_*\delta^{2H}$ by \eqref{eq:close-kinc} with $u=s-r$) for the second, and Step~2:
\[
\E|Y^n_t-Y^n_s|^{2p}\le\mathsf A_p\delta^{2Hp},\qquad\mathsf A_p:=2^{2p-1}\mathsf c_{2p}^{2p}\mathsf M_p\big((2H)^{-p}+C_*^p\big).
\]
Likewise, BDG and \eqref{eq:close-jensen} with $\lambda=\dd r$ on $[s,t]$ give $\E|N^n_t-N^n_s|^{2p}\le\mathsf c_{2p}^{2p}\mathsf M_p\delta^p$. Let $p_*$ be the smallest power of two with $p_*\ge2$ and $2Hp_*>1$. For $|t-s|>1$ split $[s,t]$ into at most $R$ intervals of length $\le1$ and use Minkowski's inequality (this multiplies the constants by $R^{2p_*}$). We now use Kolmogorov's tightness criterion \cite{RY}: if continuous processes $Z^n$ on $[0,R]$ satisfy $Z^n_0=0$ and $\E|Z^n_t-Z^n_s|^{a}\le A|t-s|^{1+b}$ for some $a,b,A>0$ independent of $n$, their laws are tight in $C([0,R])$. It applies to $(Y^n)$ and $(N^n)$ with $a=2p_*$ and $1+b=2Hp_*$, resp.\ $1+b=p_*$. The inputs $\gamma_n$ converge to $g$ uniformly on $[0,R]$, a.s., so their laws are tight and the $B^n$ have the Wiener law. Hence the laws of $(X^n,B^n,N^n)$ are tight on $C([0,\infty))^3$. This proves (a). For later use we note the following: for $u,v\le R$ with $|u-v|\le1$,
\begin{equation}\label{eq:incr}
\E|X^n_u-X^n_v|\le2\rho_n(R)+\omega_g(|u-v|)+\mathsf A_{p_*}^{1/(2p_*)}|u-v|^{H},
\end{equation}
where $\omega_g$ is the modulus of continuity of $g$ on $[0,R]$.

\emph{Step 4 (the limit noise is Brownian for the joint filtration).}\phantomsection\label{lem:close_proof_step_4} Let $\bar\varrho$ be a limit point of the laws of $(X^n,B^n,N^n)$ along a subsequence $n'$ (every limit point of the laws of $(X^n,B^n)$ is a marginal of such a $\bar\varrho$), and let $(X,W,M)$ be the coordinate process on $C([0,\infty))^3$ under $\bar\varrho$. Fix $t$, $f_1$ bounded continuous on $C([0,t])^3$ and $f_2$ bounded continuous on $C([0,\infty))$. In the prelimit, $(X^n,B^n,N^n)|_{[0,t]}$ is $\cF^n_t$-measurable and $B^n_{t+\cdot}-B^n_t$ is independent of $\cF^n_t$ with the Wiener law, so
\[
\E\big[f_1\big((X^n,B^n,N^n)|_{[0,t]}\big)f_2(B^n_{t+\cdot}-B^n_t)\big]=\E\big[f_1\big((X^n,B^n,N^n)|_{[0,t]}\big)\big]\,\E f_2(\beta),
\]
$\beta$ a Wiener process. Restriction and shift are continuous, so the identity passes to $\bar\varrho$. By the monotone class theorem, $W_{t+\cdot}-W_t$ is independent of $\cF^0_t:=\sigma(X_r,W_r,M_r:r\le t)$ with the Wiener law. Applying this at $t+\epsilon$ and letting $\epsilon\downarrow0$ gives independence of $\cF^0_{t+}$ (null sets do not matter). So $W$ is a Brownian motion for the usual augmentation $(\cG_t)$ of $(\cF^0_t)$, and $X,M$ are continuous and $(\cG_t)$-adapted. $X\ge0$ by the portmanteau theorem. And $\E X_r\le g(r)$: $\E[X_r\wedge c]=\lim_{n'}\E[X^{n'}_r\wedge c]\le\lim_{n'}\E\gamma_{n'}(r)=g(r)$ for every $c$.

\emph{Step 5 (the limit of $N^n$ is the It\^o integral).}\phantomsection\label{lem:close_proof_step_5} Fix $t\le R$, $t_i:=it/k$, $\lfloor r\rfloor_k:=t_i$ on $[t_i,t_{i+1})$, and $S_k(x,w):=\sum_{i<k}\sqrt{x_{t_i}^+}(w_{t_{i+1}}-w_{t_i})$, a continuous function. By It\^o's isometry, the elementary inequality $(\sqrt x-\sqrt y)^2\le|x-y|$ for $x,y\ge0$, and \eqref{eq:incr} (for $t/k\le1$),
\begin{align*}
\E\big(N^n_t-S_k(X^n,B^n)\big)^2&=\E\int_0^t\big(\sqrt{X^n_r}-\sqrt{X^n_{\lfloor r\rfloor_k}}\big)^2\dd r\\
&\le t\Big(2\rho_n(R)+\omega_g(t/k)+\mathsf A_{p_*}^{1/(2p_*)}(t/k)^{H}\Big).
\end{align*}
For $c>0$, $z\mapsto z^2\wedge c$ is bounded and continuous, so along $n'$, $\E_{\bar\varrho}[(M_t-S_k(X,W))^2\wedge c]\le \mathsf r_k:=t(\omega_g(t/k)+\mathsf A_{p_*}^{1/(2p_*)}(t/k)^{H})$, and letting $c\uparrow\infty$, $\E_{\bar\varrho}(M_t-S_k(X,W))^2\le \mathsf r_k\to0$. On the other hand, $X$ is continuous and $(\cG_t)$-adapted and $W$ is a $(\cG_t)$-Brownian motion (Step~4), so by the convergence of left Riemann sums used in Step~6 of the proof of Lemma~\ref{lem:meas} \cite{RY}, $S_k(X,W)\to\int_0^t\sqrt{X_r}\dd W_r$ in probability. Hence $M_t=\int_0^t\sqrt{X_r}\dd W_r$ a.s.\ for every $t$, and by continuity $M=\int\sqrt X\dd W$ up to indistinguishability; $M$ is a continuous $(\cG_t)$-local martingale with $\langle M\rangle=\int X\dd r$.

\emph{Step 6 (kernel truncation and identification).}\phantomsection\label{lem:close_proof_step_6} Fix $t\le R$ and $\delta\in(0,1]$, and put $k_\delta:=k(\cdot+\delta)\in C^1([0,\infty))$; $0\le k-k_\delta\le k$. Put $\Gamma_{\delta,t}(m):=k(\delta)m_t+\int_0^tk'(t-r+\delta)m_r\dd r$. Since $k'$ is integrable on $[\delta,t+\delta]$, $\Gamma_{\delta,t}$ is continuous on $C([0,\infty))$. For every continuous semimartingale $m$ with $m_0=0$, It\^o's product rule applied to $r\mapsto k_\delta(t-r)m_r$ on $[0,t]$ gives $k_\delta(0)m_t=\int_0^tk_\delta(t-r)\dd m_r-\int_0^tk_\delta'(t-r)m_r\dd r$, that is,
\begin{equation}\label{eq:close-ibp}
\Gamma_{\delta,t}(m)=\int_0^tk_\delta(t-r)\dd m_r ;
\end{equation}
we use this for $m=N^n$ and $m=M$. 

\emph{Prelimit:} by \eqref{eq:close-ibp},
\[
X^n_t-\gamma_n(t)-\Gamma_{\delta,t}(N^n)=\int_0^t(k_n-k_\delta)(t-r)\sqrt{X^n_r}\dd B^n_r=:\varsigma^n_\delta(t),
\]
and by It\^o's isometry, Step~2 and $|k_n-k_\delta|\le(k-k_n)+(k-k_\delta)$,
\[
\E\varsigma^n_\delta(t)^2\le\Gamma_R\int_0^R(k_n-k_\delta)^2\le2\Gamma_R\Big(\int_0^R(k-k_n)^2+r_R(\delta)\Big),\qquad r_R(\delta):=\int_0^R(k-k_\delta)^2 .
\]
The first integral tends to $0$ as $n\to\infty$ (Remark~\ref{rem:family}), and $r_R(\delta)\to0$ as $\delta\downarrow0$ by dominated convergence. 

\emph{Limit:} $|X^n_t-g(t)-\Gamma_{\delta,t}(N^n)|\le|\varsigma^n_\delta(t)|+\rho_n(R)$, so, truncating as in Step~5,
\[
\E_{\bar\varrho}\big(X_t-g(t)-\Gamma_{\delta,t}(M)\big)^2\le\limsup_{n'}\big(2\E\varsigma^{n'}_\delta(t)^2+2\rho_{n'}(R)^2\big)\le4\Gamma_Rr_R(\delta).
\]
In the limit, by Step~5 and $\E X_r\le\Gamma_R$, $\int_0^tk(t-r)\sqrt{X_r}\dd W_r$ exists as an $L^2$ integral, and by \eqref{eq:close-ibp} and It\^o's isometry $\E(\Gamma_{\delta,t}(M)-\int_0^tk(t-r)\sqrt{X_r}\dd W_r)^2\le\Gamma_Rr_R(\delta)$. Hence $\E(X_t-g(t)-\int_0^tk(t-r)\sqrt{X_r}\dd W_r)^2\le10\Gamma_Rr_R(\delta)$ for every $\delta\in(0,1]$. Letting $\delta\downarrow0$ proves (b).

\emph{Step 7 ((c)).}\phantomsection\label{lem:close_proof_step_7} By (b) a solution exists. With pathwise uniqueness, the Yamada--Watanabe theorem (Remark~\ref{rem:kurtz}) gives a Borel $F^g$ such that every nonnegative continuous solution satisfies $X=F^g(W)$ a.s. So every limit point is $\Law(F^g(W),W)$, and with (a) the whole sequence converges.
\end{proof}

\noindent\emph{Sanity checks.} The kernel enters the uniform bounds only through $k_n\le k$ and convexity (Steps~2,~3), and the identification only through $\int_0^R(k-k_n)^2\to0$ (Step~6): these are the two uses of \Pone{}. With $\gamma_n=bK_n$ (deterministic) the lemma shows that \eqref{eq:rcir} with data $(b,1)$ has a solution, which is used in Proposition~\ref{prop:atom}.

The next proposition is the convergence of the Poisson-immigration solutions. Part~(b) is the form used under PU in Proposition~\ref{prop:red}.

\begin{proposition}[Convergence of the Poisson-immigration solutions]\label{prop:H3}
Assume \eqref{eq:coupling}, and let $V^n=\Phi_n(\Pi_n,B)$.
\begin{enumerate}[label=(\alph*)]
\item\label{prop:H3_a} The laws of $(V^n,B)$ are tight, and every limit point is the law of a solution of \eqref{eq:rcir} with data $(b,1)$ (with its Brownian motion).
\item\label{prop:H3_b} If $\PU(b)$ holds, then $\Law(V^n,B)\Rightarrow\Law(F^b(W),W)$, where $F^b$ is the Borel map of Remark~\ref{rem:kurtz} for \eqref{eq:rcir} with data $(b,1)$.
\end{enumerate}
\end{proposition}

\begin{proof}
Lemma~\ref{lem:close} needs inputs close to $bK$ uniformly in $\omega$, but the shot-noise input is close only in probability. On an $\cF_0$-event of small probability we replace the Poisson-immigration solution by the solution with the mean input. This changes the law of the pair by at most the probability of the event.

\emph{Step 1 (a diagonal truncation event).}\phantomsection\label{prop:H3_proof_step_1} For $j\ge1$ let $P_n(j):=\PP(\sup_{t\le j}|g^{\Pi_n}_n(t)-bK(t)|>1/j)$. Lemma~\ref{lem:shot} yields that $P_n(j)\to0$ as $n\to\infty$ for each $j$. Choose $N'_1<N'_2<\cdots$ with $P_n(j)\le1/j$ for $n\ge N'_j$, and for $n\ge N'_1$ let $j(n):=\max\{j\le n:N'_j\le n\}$. Then $j(n)\to\infty$ and $P_n(j(n))\le1/j(n)$. Put $R'_n:=j(n)$, $\rho'_n:=1/j(n)$ and
\[
\Omega_n:=\Big\{\sup_{t\le R'_n}\big|g^{\Pi_n}_n(t)-bK(t)\big|\le\rho'_n\Big\}\in\sigma(\Pi_n)\subset\cF_0,\qquad\PP(\Omega_n^c)\le\rho'_n\to0 .
\]
\emph{Step 2 (the modified solution).}\phantomsection\label{prop:H3_proof_step_2} Let $\bar X^n$ be the solution of Proposition~\ref{prop:wp}(a) for $k_n$ and $\vartheta=b\bar\iota_n$, whose input is $b(K_n*\iota_n)$, which is $(\cF_t)$-adapted and nonnegative. We set $\tilde V^n:=V^n\one_{\Omega_n}+\bar X^n\one_{\Omega_n^c}$ and $\gamma_n:=g^{\Pi_n}_n\one_{\Omega_n}+b(K_n*\iota_n)\one_{\Omega_n^c}$, an $\cF_0$-measurable random element of $C([0,\infty))$, $\gamma_n\ge0$. For bounded $\cF_0$-measurable $Z$ and progressive $\phi$ with $\int_0^t\phi^2<\infty$ a.s., $Z\int_0^t\phi\dd B=\int_0^tZ\phi\dd B$. With Lemma~\ref{lem:meas}(b) (for $V^n$) and the equation of $\bar X^n$,
\[
\tilde V^n_t=\gamma_n(t)+\int_0^tk_n(t-r)\sqrt{\tilde V^n_r}\dd B_r\qquad\text{a.s.}
\]
\emph{Step 3 (Lemma~\ref{lem:close}).}\phantomsection\label{prop:H3_proof_step_3} Fix $R$. For $n$ with $R'_n\ge R$, $\sup_{t\le R}|\gamma_n-bK|\le\max(\rho'_n,\rho^K_n(R))$ with $\rho^K_n(R):=\sup_{t\le R}|b(K_n*\iota_n)-bK|\to0$ (Lemma~\ref{lem:shot}). So Lemma~\ref{lem:close} applies to $(\tilde V^n,B,\gamma_n)$ with $g=bK$: the laws of $(\tilde V^n,B)$ are tight with limit points as in Lemma~\ref{lem:close}(b), and under $\PU(b)$ they converge to $\Law(F^b(W),W)$ by Lemma~\ref{lem:close}(c).

\emph{Step 4 (back to $V^n$).}\phantomsection\label{prop:H3_proof_step_4} $(V^n,B)=(\tilde V^n,B)$ on $\Omega_n$, so $|\E f(V^n,B)-\E f(\tilde V^n,B)|\le2\|f\|_\infty\PP(\Omega_n^c)\to0$ for bounded measurable $f$. Hence the two sequences of laws have the same limit points and converge together.
\end{proof}

\begin{proposition}[Moments]\label{prop:H5}
Assume \eqref{eq:coupling}. Then $\sup_n\E(V^n_T)^4<\infty$, and $\E\,\Phi_n(\Pi_n+\delta_s,B)_T^2<\infty$ for all $n$ and $s$.
\end{proposition}

\begin{proof}
Conditionally on $\Pi_n$, the input is a fixed bounded function. For such an input the first two moments are explicit, and BDG bounds the fourth. Averaging over $\Pi_n$ then needs only pointwise moments of the shot noise. Recall $Q_T=\int_0^Tk(u)^2\dd u$.

\emph{Step 1 (fixed input).}\phantomsection\label{prop:H5_proof_step_1} Let $\mu\in\cN$, $\gamma:=g^\mu_n$ (bounded on $[0,T]$) and $X:=F_n(B,\mu)$. By Proposition~\ref{prop:wp}(a), for $t\le T$,
\[
\E X_t=\gamma(t),\qquad\E X_t^2=\gamma(t)^2+\int_0^tk_n(t-r)^2\gamma(r)\dd r .
\]
Write $X_t=\gamma(t)+Y_t$ with $Y_t:=\int_0^tk_n(t-r)\sqrt{X_r}\dd B_r$, and use $(x+y)^4\le8(x^4+y^4)$. BDG for the martingale $s\mapsto\int_0^sk_n(t-r)\sqrt{X_r}\dd B_r$, $s\in[0,t]$, at $s=t$, and the Cauchy--Schwarz inequality for the measure $k_n(t-r)^2\dd r$ on $[0,t]$, whose mass is $\int_0^tk_n(t-r)^2\dd r\le\int_0^Tk(u)^2\dd u=Q_T$ (as $k_n\le k$), give
\[
\E X_t^4\le8\gamma(t)^4+8\mathsf c_4^4\,\E\Big(\int_0^tk_n(t-r)^2X_r\dd r\Big)^2\le8\gamma(t)^4+8\mathsf c_4^4Q_T\int_0^tk(t-r)^2\,\E X_r^2\dd r .
\]

\emph{Step 2 (shot-noise moments).}\phantomsection\label{prop:H5_proof_step_2} Fix $t\le T$. Since $p_n=0$ on $(-\infty,0]$, only immigrants born before $t$ contribute to the input at time $t$:
\begin{gather*}
g^{\Pi_n}_n(t)=\int_{[0,\infty)}\varepsilon_np_n(t-s)\,\Pi_n(\dd s)=\sum_{s\in\Pi_n,\,s<t}\varepsilon_np_n(t-s),\\
0\le\varepsilon_np_n(t-s)\le\varepsilon_nC_n\le\bar e .
\end{gather*}
By the cumulant formula for Poisson integrals \cite{LP17}, applied to the integrand $s\mapsto\varepsilon_np_n(t-s)$ and the intensity $\frac b{\varepsilon_n}\dd s$, the $m$-th cumulant of $g^{\Pi_n}_n(t)$ is
\begin{align*}
\frac b{\varepsilon_n}\int_0^t\big(\varepsilon_np_n(t-s)\big)^m\dd s&\le\frac b{\varepsilon_n}\,\bar e^{m-1}\int_0^t\varepsilon_np_n(t-s)\dd s\\
&=b\bar e^{m-1}\int_0^tp_n(u)\dd u\le b\bar e^{m-1}K(T),
\end{align*}
since $\int_0^tp_n(u)\dd u=(K_n*\iota_n)(t)\le K(T)$. A moment of order $m\le4$ is a sum over the set partitions of $\{1,\dots,m\}$ (at most $15$) of products of cumulants. Hence, $\E g^{\Pi_n}_n(t)^m\le\mathsf M'_m:=15\max(1,bK(T))^m\max(1,\bar e)^m$ for $m\le4$, uniformly in $n$ and $t\le T$.

\emph{Step 3 (average).}\phantomsection\label{prop:H5_proof_step_3} By Lemma~\ref{lem:meas}(b), $\E(V^n_r)^j=\int_{\cN}\E\big[F_n(B,\mu)_r^j\big]\,\PP_{\Pi_n}(\dd\mu)$ for $j\in\{2,4\}$ and $r\le T$. With Step~1 and Fubini's theorem, for $r\le T$,
\[
\E(V^n_r)^2=\E g^{\Pi_n}_n(r)^2+\int_0^rk_n(r-u)^2\,\E g^{\Pi_n}_n(u)\dd u\le\mathsf M'_2+Q_T\mathsf M'_1
\]
by Step~2, and then
\[
\E(V^n_T)^4\le8\,\E g^{\Pi_n}_n(T)^4+8\mathsf c_4^4Q_T\int_0^Tk(T-r)^2\,\E(V^n_r)^2\dd r\le8\mathsf M'_4+8\mathsf c_4^4Q_T^2\big(\mathsf M'_2+Q_T\mathsf M'_1\big).
\]
For the second claim, the input of $\Pi_n+\delta_s$ is $g^{\Pi_n}_n+\varepsilon_np_n(\cdot-s)\le g^{\Pi_n}_n+\bar e$. Lemma~\ref{lem:meas}(b) with $\Lambda=\Pi_n+\delta_s$, Step~1 and Step~2 give
\begin{align*}
\E\,\Phi_n(\Pi_n+\delta_s,B)_T^2&\le\E\big(g^{\Pi_n}_n(T)+\bar e\big)^2+\int_0^Tk_n(T-r)^2\,\E\big(g^{\Pi_n}_n(r)+\bar e\big)\dd r\\
&\le2\mathsf M'_2+2\bar e^2+Q_T(\mathsf M'_1+\bar e)<\infty .
\end{align*}
\end{proof}

\bibliographystyle{amsalpha}
\bibliography{npu_arxiv}

\end{document}